\documentclass[11pt,a4paper,reqno]{amsart}
\usepackage[T1]{fontenc}
\usepackage{lmodern}
\usepackage{amsmath,amssymb,amsthm,mathtools}
\usepackage[margin=25mm]{geometry}
\usepackage{microtype}
\usepackage{tikz,float}
\usetikzlibrary{arrows.meta,calc}
\usepackage[hidelinks]{hyperref}
\makeatletter
\renewcommand{\andify}{%
  \nxandlist{\unskip, }{\unskip, }{\unskip, }}
\let\author@andify\andify
\let\original@setaddresses\@setaddresses
\renewcommand{\@setaddresses}{%
  \begingroup
  \let\scshape\upshape
  \let\ttfamily\rmfamily
  \microtypesetup{expansion=false}%
  \original@setaddresses
  \endgroup}
\newcommand{\papercontents}{%
  \begingroup
  \def\@dotsep{4.5}%
  
    \vspace*{-1.0\baselineskip}%
    \setlength{\baselineskip}{12pt}%
  \renewcommand{\contentsnamefont}{\normalfont\Large\bfseries}%
  \renewcommand{\tocsection}[3]{%
    \@ifnotempty{##2}{%
      \@ifempty{##1}{\numberline{##2}}{##1~##2\quad}}##3}%
  \renewcommand{\tocsubsection}[3]{\numberline{##2}##3}%
  \renewcommand{\l@section}[2]{%
    \ifnum1>\c@tocdepth\else
      \par\addpenalty\@secpenalty\addvspace{.22em}%
      \begingroup
      \parindent\z@\leftskip\z@\rightskip\@pnumwidth
      \parfillskip-\@pnumwidth\@tempdima1.5em
      \normalfont\bfseries\leavevmode##1\nobreak
      \hfil\hbox to\@pnumwidth{\hss##2}\par
      \endgroup
    \fi}%
  \renewcommand{\l@subsection}{\@dottedtocline{2}{1.5em}{2.5em}}%
  \tableofcontents
  \endgroup
}
\makeatother
\numberwithin{equation}{section}
\newtheorem{theorem}{Theorem}[section]
\newtheorem{proposition}[theorem]{Proposition}
\newtheorem{lemma}[theorem]{Lemma}
\newtheorem{corollary}[theorem]{Corollary}
\theoremstyle{definition}
\newtheorem{definition}[theorem]{Definition}
\theoremstyle{remark}
\newtheorem{remark}[theorem]{Remark}
\newtheorem{example}[theorem]{Example}

\newcommand{\R}{\mathbb{R}}
\newcommand{\dd}{\,\mathrm d}

\newcommand{\N}{\mathcal N}
\newcommand{\BM}{\mathcal M}
\newcommand{\W}{\mathcal W}
\newcommand{\D}{\mathbb D}

\newcommand{\diver}{\operatorname{div}}
\newcommand{\dist}{\operatorname{dist}}
\newcommand{\curl}{\operatorname{curl}}

\newcommand{\Ccz}{C^\infty_{c,0}}

\newcommand{\e}{\varepsilon}

\title[H\"older regularity of pressure for 2D Euler]{Boundary regularity of the pressure for H\"{o}lder Euler flows
on two-dimensional Lipschitz domains}
\author{Xiaojin Bai}
\address{Xiaojin Bai: School of Mathematical Sciences, Shanghai Jiao Tong University,
No. 6 Science Buildings, 800 Dongchuan Road, Minhang District, Shanghai, China}
\email{baileymoon@sjtu.edu.cn}
\author{Siran Li}
\address{Siran Li: School of Mathematical Sciences \& CMA-Shanghai, Shanghai Jiao Tong University,
No. 6 Science Buildings, 800 Dongchuan Road, Minhang District, Shanghai, China}
\email{siran.li@sjtu.edu.cn}
\author{Tong Tang}
\address{Tong Tang: Department of Mathematics, Yangzhou University, Yangzhou, Jiangsu, China}
\email{007880@yzu.edu.cn}
\author{Lu Zhu}
\address{Lu Zhu: School of Mathematics and Laboratory of Mathematical Modeling and Intelligent Computing for Water Systems, Hohai University, Nanjing, P.R. China}
\email{zhulu@hhu.edu.cn}
\date{}
\newcommand{\AngleFigure}{%
\begin{figure}[H]
\centering
\begin{tikzpicture}[scale=.88,>=Stealth,font=\small]
\begin{scope}
\draw[thick] (2.4,0)--(0,0)--(110:2.4);
\draw[densely dashed] (2.2,0) arc[start angle=0,end angle=110,radius=2.2];
\draw[->] (.65,0) arc[start angle=0,end angle=110,radius=.65];
\node at (55:1.03) {$\omega_j$};
\fill (0,0) circle (1.5pt);
\node[below left] at (0,0) {$v_j$};
\node[below] at (1.75,0) {$\Gamma_j$};
\node[left] at (110:1.65) {$\Gamma_{j-1}$};
\node at (55:1.75) {$\Omega$};
\end{scope}
\begin{scope}[xshift=7.4cm]
\draw[thick] (2.4,0)--(0,0)--(260:2.4);
\draw[densely dashed] (2.2,0) arc[start angle=0,end angle=260,radius=2.2];
\draw[->] (.7,0) arc[start angle=0,end angle=260,radius=.7];
\node at (130:1.08) {$\omega_j$};
\fill (0,0) circle (1.5pt);
\node[below right] at (0,0) {$v_j$};
\node[below] at (1.75,0) {$\Gamma_j$};
\node[right] at (260:1.65) {$\Gamma_{j-1}$};
\node at (140:1.75) {$\Omega$};
\end{scope}
\end{tikzpicture}
\caption{Interior angles.}
\label{fig:interior-angles}
\end{figure}}

\newcommand{\SectorFigure}{%
\begin{figure}[H]
\centering
\begin{tikzpicture}[scale=1.02,>=Stealth,font=\small]
\draw[thick] (0,0)--(3.2,0) arc[start angle=0,end angle=115,radius=3.2]--cycle;
\coordinate (X) at (42:2.12);
\draw[densely dashed] (0,0)--(X);
\fill (X) circle (1.6pt) node[above right] {$x$};
\node[above left] at (42:1.45) {$r$};
\draw[->] (.6,0) arc[start angle=0,end angle=42,radius=.6];
\node at (20:.83) {$\theta$};
\draw[->] (1.02,0) arc[start angle=0,end angle=115,radius=1.02];
\node at (88:1.28) {$\omega$};
\fill (0,0) circle (1.6pt) node[below left] {$0$};
\fill (3.2,0) circle (1.6pt) node[right] {$v_+$};
\fill (115:3.2) circle (1.6pt) node[above left] {$v_-$};
\node[below] at (1.9,0) {$\Gamma_0$};
\node[left] at (115:2.05) {$\Gamma_\omega$};
\node[above right] at (52:3.2) {$\Gamma_R$};
\node at (78:2.2) {$\Omega$};
\draw[thin] (2.97,0)--(2.97,.23)--(3.2,.23);
\begin{scope}[rotate=115]
\draw[thin] (2.97,0)--(2.97,-.23)--(3.2,-.23);
\end{scope}
\end{tikzpicture}
\caption{Circular sector.}
\label{fig:sector-geometry}
\end{figure}}

\newcommand{\PolygonFigure}{%
\begin{figure}[htbp]
\centering
\begin{tikzpicture}[scale=.95,>=Stealth,font=\small]
\draw[thick] (0,0)--(3.6,0)--(3.6,1.35)--(1.35,1.35)--(1.35,3.6)--(0,3.6)--cycle;
\foreach \x/\y/\n/\pos in {0/0/1/below left,3.6/0/2/below right,3.6/1.35/3/right,1.35/1.35/4/above right,1.35/3.6/5/above right,0/3.6/6/above left}
 {\fill (\x,\y) circle(1.5pt) node[\pos] {$v_\n$};}
\node[below] at (2.8,0) {$\Gamma_1$};
\node[right] at (3.6,.7) {$\Gamma_2$};
\node[above] at (2.75,1.35) {$\Gamma_3$};
\node[right] at (1.35,2.7) {$\Gamma_4$};
\node[above] at (.65,3.6) {$\Gamma_5$};
\node[left] at (0,1.8) {$\Gamma_6$};
\node at (.65,2.6) {$\Omega$};
\draw[->,thick] (.6,0)--(1.55,0) node[midway,above] {$\tau_1$};
\draw[->,thick] (.6,0)--(.6,-.8) node[right] {$\nu_1$};
\draw[->] (1.35,1.83) arc[start angle=90,end angle=360,radius=.48];
\node[font=\footnotesize] at (.67,.98) {$\omega_4$};
\draw[densely dashed] (1.35,1.35) circle(.82);
\begin{scope}[xshift=7.2cm,yshift=1.65cm,rotate=20]
\draw[thick] (1.95,0)--(0,0)--(250:1.95);
\draw[densely dashed] (1.8,0) arc[start angle=0,end angle=250,radius=1.8];
\draw[->] (.57,0) arc[start angle=0,end angle=250,radius=.57];
\draw[densely dashed] (0,0)--(130:1.48);
\fill (130:1.48) circle(1.5pt) node[above left] {$x$};
\node[left] at (130:1.02) {$r$};
\draw[->] (.95,0) arc[start angle=0,end angle=130,radius=.95];
\node at (70:1.15) {$\theta_j$};
\node at (170:.78) {$\omega_j$};
\fill (0,0) circle(1.5pt) node[below right] {$v_j$};
\end{scope}
\end{tikzpicture}
\caption{Polygonal geometry.}
\label{fig:polygon-geometry}
\end{figure}}

\newcommand{\SharpDomainFigure}{%
\begin{figure}[htbp]
\centering
\begin{tikzpicture}[scale=2.05,>=Stealth,font=\small,line cap=round,line join=round]
\draw[thick] (0,0) circle[radius=1];
\draw[densely dashed] (1,0)--(0,0)--(60:1);
\draw[->,thin] (.32,0) arc[start angle=0,end angle=60,radius=.32];
\node at (30:.47) {$\theta$};
\node at (-.41,-.32) {$\D$};
\fill (0,0) circle (1.35pt) node[below left] {$0$};
\fill (60:1) circle (1.35pt) node[above right] {$e^{i\theta}$};
\fill (1,0) circle (1.35pt) node[below right] {$1$};
\draw[->,semithick] (1.50,0)--(2.39,0) node[midway,above] {$\Phi$};
\begin{scope}[xshift=3.34cm]
\draw[thick] (1.000000,0.000000)
  .. controls (1.000000,0.013713) and (0.999069,0.026763) .. (0.997884,0.039775)
  .. controls (0.995718,0.063568) and (0.992186,0.086725) .. (0.987574,0.109342)
  .. controls (0.981601,0.138630) and (0.973789,0.166990) .. (0.964426,0.194376)
  .. controls (0.953338,0.226806) and (0.940065,0.257865) .. (0.924959,0.287421)
  .. controls (0.907824,0.320946) and (0.888327,0.352534) .. (0.866918,0.382014)
  .. controls (0.843245,0.414611) and (0.817234,0.444628) .. (0.789456,0.471904)
  .. controls (0.759255,0.501559) and (0.726964,0.527971) .. (0.693279,0.551044)
  .. controls (0.657092,0.575830) and (0.619297,0.596762) .. (0.580688,0.613865)
  .. controls (0.539584,0.632072) and (0.497561,0.645939) .. (0.455476,0.655658)
  .. controls (0.410982,0.665933) and (0.366422,0.671573) .. (0.322654,0.672967)
  .. controls (0.276638,0.674432) and (0.231500,0.671208) .. (0.188028,0.663883)
  .. controls (0.142533,0.656217) and (0.098865,0.644065) .. (0.057674,0.628189)
  .. controls (0.014730,0.611636) and (-0.025521,0.591041) .. (-0.062618,0.567279)
  .. controls (-0.101171,0.542585) and (-0.136319,0.514478) .. (-0.167812,0.483872)
  .. controls (-0.200451,0.452152) and (-0.229169,0.417754) .. (-0.253904,0.381551)
  .. controls (-0.279478,0.344120) and (-0.300802,0.304762) .. (-0.317941,0.264254)
  .. controls (-0.335625,0.222459) and (-0.348860,0.179436) .. (-0.357751,0.135853)
  .. controls (-0.366907,0.090968) and (-0.371461,0.045482) .. (-0.371461,0.000000)
  .. controls (-0.371461,-0.045482) and (-0.366907,-0.090968) .. (-0.357751,-0.135853)
  .. controls (-0.348860,-0.179436) and (-0.335625,-0.222459) .. (-0.317941,-0.264254)
  .. controls (-0.300802,-0.304762) and (-0.279478,-0.344120) .. (-0.253904,-0.381551)
  .. controls (-0.229169,-0.417754) and (-0.200451,-0.452152) .. (-0.167812,-0.483872)
  .. controls (-0.136319,-0.514478) and (-0.101171,-0.542585) .. (-0.062618,-0.567279)
  .. controls (-0.025521,-0.591041) and (0.014730,-0.611636) .. (0.057674,-0.628189)
  .. controls (0.098865,-0.644065) and (0.142533,-0.656217) .. (0.188028,-0.663883)
  .. controls (0.231500,-0.671208) and (0.276638,-0.674432) .. (0.322654,-0.672967)
  .. controls (0.366422,-0.671573) and (0.410982,-0.665933) .. (0.455476,-0.655658)
  .. controls (0.497561,-0.645939) and (0.539584,-0.632072) .. (0.580688,-0.613865)
  .. controls (0.619297,-0.596762) and (0.657092,-0.575830) .. (0.693279,-0.551044)
  .. controls (0.726964,-0.527971) and (0.759255,-0.501559) .. (0.789456,-0.471904)
  .. controls (0.817234,-0.444628) and (0.843245,-0.414611) .. (0.866918,-0.382014)
  .. controls (0.888327,-0.352534) and (0.907824,-0.320946) .. (0.924959,-0.287421)
  .. controls (0.940065,-0.257865) and (0.953338,-0.226806) .. (0.964426,-0.194376)
  .. controls (0.973789,-0.166990) and (0.981601,-0.138630) .. (0.987574,-0.109342)
  .. controls (0.992186,-0.086725) and (0.995718,-0.063568) .. (0.997884,-0.039775)
  .. controls (0.999069,-0.026763) and (1.000000,-0.013713) .. (1.000000,-0.000000) --cycle;
\draw[densely dashed] (1,0)--(0.222222,0.000000)
  .. controls (0.250000,0.048113) and (0.276912,0.097736) .. (0.302726,0.148828)
  .. controls (0.328540,0.199921) and (0.353251,0.252483) .. (0.376639,0.306373)
  .. controls (0.400027,0.360263) and (0.422088,0.415477) .. (0.442678,0.471793)
  .. controls (0.463268,0.528109) and (0.482390,0.585523) .. (0.500000,0.643803);
\draw[densely dotted] (1,-.49)--(1,.49);
\fill (0.500000,0.643803) circle (1.35pt) node[above right] {$\Phi(e^{i\theta})$};
\fill (1,0) circle (1.35pt) node[right=2pt] {$x_0$};
\fill (.222222,0) circle (1.35pt) node[below=1pt] {$\Phi(0)$};
\node at (.02,.29) {$\Omega$};
\end{scope}
\end{tikzpicture}
\caption{The unit disk and its image under $\Phi$.}
\label{fig:sharp-domain}
\end{figure}}

\newcommand{\SharpScaleFigure}{%
\begin{figure}[htbp]
\centering
\begin{tikzpicture}[x=15.5cm,y=9.0cm,>=Stealth,font=\small,line cap=round]
\draw[->] (-.276,0)--(.294,0) node[right] {$\theta$};
\draw[->] (0,-.014)--(0,.355);
\foreach \s in {-1,1} {
 \begin{scope}[xscale=\s]
 \draw[thick] (0.000000,0.000000)
  .. controls (0.000000,0.009821) and (0.001302,0.019786) .. (0.003906,0.029927)
  .. controls (0.006510,0.040068) and (0.010417,0.050385) .. (0.015625,0.060917)
  .. controls (0.020833,0.071448) and (0.027344,0.082194) .. (0.035156,0.093199)
  .. controls (0.042969,0.104204) and (0.052083,0.115469) .. (0.062500,0.127046)
  .. controls (0.072917,0.138624) and (0.084635,0.150513) .. (0.097656,0.162777)
  .. controls (0.110677,0.175040) and (0.125000,0.187678) .. (0.140625,0.200759)
  .. controls (0.156250,0.213841) and (0.173177,0.227366) .. (0.191406,0.241417)
  .. controls (0.209635,0.255468) and (0.229167,0.270043) .. (0.250000,0.285236);
 \draw[densely dashed,semithick] (0,0) .. controls
   (0,.078567) and (.083333,.157135) .. (.25,.235702);
 \end{scope}
}
\foreach \a in {-0.25,-0.125,0.125,0.25}
 \draw (\a,.004)--(\a,-.004) node[below] {$\a$};
\foreach \b in {0.2,0.3}
 \draw (-.0024,\b)--(.0024,\b) node[left=2pt,fill=white,inner sep=1pt] {$\b$};
\draw (-.0024,.1)--(.0024,.1);
\node[below left=1pt] at (0,0) {$0$};
\draw[thin] (.195,.24418)--(.163,.319)--(.147,.319);
\node[left,inner sep=1pt] at (.148,.319) {$q(e^{i\theta})^{-1}-1$};
\draw[thin] (.166,.192066)--(.189,.130)--(.201,.130);
\node[right,inner sep=1pt] at (.201,.130) {$\frac{\sqrt{2}}{3}|\theta|^{1/2}$};
\end{tikzpicture}
\caption{The reciprocal Jacobian increment.}
\label{fig:sharp-scale}
\end{figure}}

\begin{document}
\begin{abstract}
We establish sharp boundary regularity estimates for the pressure $p$ of weak solutions to the incompressible Euler equations on bounded two-dimensional Lipschitz
domains. The velocity $u$ is assumed to be H\"{o}lder continuous in space. This problem has been studied over $C^2$-domains in the literature. In this paper, we establish the following results for $u\in\nobreak L^\infty((0,T);C^{0,\alpha}(\overline\Omega;\mathbb R^2))$ with $0<\alpha<1$. When the domain $\Omega$ is a circular sector or a simple polygon, we have
	$p(t,\cdot)\in C^{0,2\alpha}(\overline\Omega)$ for a.e.\ $t\in(0,T)$ if $0<\alpha<1/2$. If $\alpha=1/2$, then $p$ belongs to the Zygmund space $C_*^1(\overline\Omega)$ for a.e.\ $t\in(0,T)$. Moreover, if $1/2< \alpha <1$, then $p(t,\cdot) \in C^{1, 2\alpha-1}(\overline{\Omega})$ for a.e. 
	$t\in(0,T)$. In contrast, when $\Omega$ is a general bounded Lipschitz domain, the pressure lies in $C^{0,\alpha}(\overline\Omega)$ for $0<\alpha<1$.
Explicit examples show that all these regularity exponents are sharp.
Our arguments rely on refined estimates for the Neumann Green
function on domains with corners.
We use the weak momentum equation to eliminate corner singularities of order
below $2\alpha$ and time averaging to avoid a logarithmic loss at this threshold.
\end{abstract}
\maketitle
\papercontents

\raggedbottom
\section{Introduction}\label{sec:main}
Let $\Omega\subset\mathbb R^2$ be a bounded Lipschitz domain. We consider
the incompressible Euler equations on $\Omega$, which form one of the
most fundamental systems of partial differential equations (PDEs)
in fluid dynamics (\emph{cf.}~\cite{c,l,mb}):
\begin{equation}\label{eq:euler}
\left\{
\begin{aligned}
\partial_tu+\operatorname{div}(u\otimes u)+\nabla p&=0
&&\text{in }(0,T)\times\Omega,\\
\operatorname{div}u&=0
&&\text{in }(0,T)\times\Omega,\\
u\cdot\nu&=0
&&\text{on }(0,T)\times\partial\Omega.
\end{aligned}
\right.
\end{equation}
Here $u$ is the velocity field, $p$ is the pressure, and $\nu$
is the outward unit normal, defined a.e. on
$\partial\Omega$. The impermeability condition $u\cdot\nu=0$
is understood in the sense of trace. Since the pressure is determined 
up to the addition of a function in time, we impose the normalization
\begin{equation}\label{eq:pressure-normalization}
\int_\Omega p(t,x)\dd x=0
\qquad\text{for a.e. }t\in(0,T).
\end{equation}

\subsection{Euler equations on non-smooth domains}

Global weak solutions of the planar Euler equations exist even on bounded
simply connected domains with no boundary smoothness assumption, as shown
by G\'erard-Varet and Lacave~\cite{GVL2013} for initial vorticity in
$L^q$, $q>1$. For uniqueness, the geometry of the boundary plays a more
specific role. Bardos, Di Plinio, and Temam~\cite{BDPT2013} established
existence on bounded convex domains and uniqueness for bounded vorticity
on rectangles. \looseness=-1 The latter conclusion extends to simply connected domains with finitely
many straight-sided corners of opening at most $\pi/2$ and smooth boundary
elsewhere, by the conformal mapping approach of Lacave, Miot, and
Wang~\cite{LMW2014} and the elliptic estimates of Di Plinio and
Temam~\cite{DPT2015}. For larger angles, one can recover uniqueness by
controlling the initial vorticity near the corner. Lacave~\cite{Lacave2015}
treated bounded vorticity of one sign supported away from the boundary,
while Agrawal and Nahmod~\cite{AN2022} allowed nonnegative
$L^1\cap L^\infty$ vorticity to extend to the vertex of an infinite obtuse sector
from one side of its bisector. A different approach uses the observation
that, if interior particles cannot reach the boundary in finite time,
vorticity initially constant near the boundary remains so. Lacave and
Zlato\v{s}~\cite{LZ2019} proved uniqueness on bounded simply connected domains with piecewise $C^{1,1}$ boundary and corner angles less than $\pi$ when the initial vorticity is constant near the boundary.
Han and Zlato\v{s} extended this result to all bounded convex
domains~\cite{HanZlatos2021} and, for solutions with nonnegative vorticity, to a class
allowing reentrant corners~\cite{HanZlatos2023}. For arbitrary bounded
initial vorticity, Agrawal and Nahmod~\cite{LipAN2025} proved uniqueness
on bounded simply connected $C^{1,\gamma}$ domains with $\gamma>1/2$.
Beyond uniqueness, the opening angle also affects vorticity regularity.
Itoh, Miura, and Yoneda~\cite{IMY2016Growth} obtained a
sharp single-exponential growth bound for the vorticity difference
quotient at an acute corner and exhibited double-exponential growth at
a right angle. Under a symmetry assumption, they also obtained a
single-exponential upper bound near a stagnation point on the
boundary of a square~\cite{IMY2016Remark}. On an infinite acute sector of opening $\omega$,
Choi~\cite{Choi2026Sector} identified $k+\gamma=\pi/\omega-1$ as the
threshold for well-posedness in $C^{k,\gamma}$ vorticity under a
weighted H\"older assumption.
For the velocity, Guo~\cite{Guo2026Euler} determined
the sharp range of $s>2$ for global $H^s$ well-posedness in convex
wedges and obtained a sufficient condition for curvilinear polygons.

In related planar problems, corner
estimates for the Dirichlet--Neumann operator enter the work of Ming
and Wang on capillary-gravity waves with acute contact
angles~\cite{MW2017Corner,MW2024Water}. Guo and Wang established local
well-posedness for compressible ideal MHD under restrictions on the
corner angles~\cite{GW2025MHD} and justified the vanishing-viscosity
limit with Navier slip in a quarter-plane~\cite{GW2026Quarter}.
In three dimensions, Elgindi and Jeong~\cite{EJ2021Cone} constructed
Euler flows with finite-time vorticity blow-up in a polyhedral cone,
while Maz'ya and Rossmann~\cite{MR2009Polyhedra} obtained weighted
regularity estimates for the stationary Navier--Stokes equations with
mixed boundary conditions on polyhedra.

Our current work is in line with the aforementioned results concerning the Euler equations on non-smooth domains. We shall investigate the spatial regularity of pressure \emph{up to the
boundary} when the velocity field is only $C^{0,\alpha}$-continuous on 2D Lipschitz domains. 

The regularity analysis of pressure for ``chaotic'' or ``rough'' velocity has been motivated by the mathematical study of turbulence, especially in connection with Onsager's conjecture~\cite{Onsager1949}, which identifies the exponent $\alpha = 1/3$ as the critical threshold between energy conservation and possible
anomalous dissipation. On the 3D torus $\mathbb T^3$, energy conservation for $u \in C^{0,\alpha}$ with $\alpha > 1/3$ was proved by Constantin--E--Titi~\cite{CET1994} using a commutator estimate in Besov spaces and by Eyink~\cite{Eyink1994} using Fourier series under a stronger summability assumption. Feireisl et al.~\cite{f} established related energy conservation criteria for the inhomogeneous incompressible and compressible isentropic Euler systems. For $\alpha < 1/3$, Euler flows with nonconstant energy~\cite{Isett2018} or even strictly decreasing energy~\cite{BDLSV2019}
have been constructed.

\subsection{Double H\"{o}lder regularity for pressure on smooth domains}

In the whole space $\R^n$ of any dimension $n\geq 2$, it was observed by Silvestre~\cite{Silvestre2010} that if $u \in C^{0,\alpha}$ in the spatial variable, then $p$ is $2\alpha$-H\"older continuous
for $0<\alpha<1/2$ and $\nabla p$ is $(2\alpha-1)$-H\"older continuous
for $1/2<\alpha<1$.
We refer to this phenomenon as the \emph{double H\"older regularity} of pressure. Constantin~\cite{Constantin2014} further analyzed the double H\"older regularity on $\mathbb R^3$ via local pressure formulae and studied the endpoint case $\alpha = 1/2$.
Li and Zhang~\cite{LiZhangPressure} obtained analogous
Sobolev and Besov estimates on $\mathbb R^n$, including the
Zygmund estimate at $\alpha=1/2$.
See also Colombo--De Rosa--Forcella~\cite{CDRF2020} for the pressure estimates in Besov spaces and Colombo--De Rosa~\cite{CDR2020} for hypodissipative Navier--Stokes equations on {$\mathbb T^3$}. Such a gain in regularity of the pressure has been used by Isett~\cite{Isett2023} to study the time regularity of particle trajectories for non-Lipschitz Euler flows, and by De Rosa--Isett~\cite{DeRosaIsett2024}
to investigate intermittency in fully developed turbulence.

In the current work, we are primarily concerned with the regularity of pressure on \emph{bounded} Euclidean domains $\Omega \Subset \R^n$, a topic pioneered by Bardos and Titi in~\cite{BT2018}.
 This is in agreement with the understanding from the physics point of view that  \emph{boundary layers}, \emph{i.e.}, the regions in the fluid domain near the boundary $\partial\Omega$,  contribute to the onset of turbulence. For the Euler equations subject to the impermeability boundary condition, Bardos--Titi~\cite{BT2018} proved energy conservation on bounded $C^2$-domains in $\mathbb R^n$, $n\geq2$, for velocity {$u \in L^3_t C^{0,\alpha}_x$} with $\alpha>1/3$.
Subsequently, Bardos--Titi--Wiedemann~\cite{BTW2019} obtained the same result by assuming only the interior spatial H\"older $C^{0,\alpha}$-regularity of $u$ for $\alpha>1/3$ and certain mild conditions on pressure {$p$} and normal energy flux near {$\partial\Omega$}: here, the assumption on the regularity of {$p$} near the boundary plays a key role.
Bardos--Titi~\cite{BT2022} proved {$C^{0,\alpha}$} regularity of pressure for $0<\alpha<1$ on bounded simply connected {$C^2$}-domains {$\Omega \subset \R^2$}, and Bardos--Boutros--Titi~\cite{BBT2025} proved the same for bounded simply connected {$C^4$}-domains {$\Omega \subset \R^3$}. We note that the results in~\cite{ BBT2025} address the \emph{interior} double H\"older regularity of pressure for {$0<\alpha<1/2$}; indeed, estimates of the following form have been obtained:
\[
\|p\|_{C^{0,2\alpha}(\Omega')}
\leq C\|u\|_{C^{0,\alpha}(\Omega)}^2,
\qquad \Omega'\Subset\Omega,
\]
 where the constant $C$ 
 depends on $\Omega$, $\alpha$, and $\operatorname{dist}(\Omega',\partial\Omega)$.
This estimate alone does not provide a uniform bound as $\Omega'$ approaches $\partial\Omega$.

Several recent papers have made further contributions to the double H\"{o}lder regularity of pressure on bounded domains, either by weakening the regularity assumptions on the domain or by obtaining estimates \emph{up to the boundary}. For a weak solution $u$ to the Euler system~\eqref{eq:euler} of  $C^{0,\alpha}$-regularity on a bounded simply connected $C^{3,\delta}$-domain $\Omega \subset \R^n$ for any $n \geq 2$, De Rosa--Latocca--Stefani~\cite{DLS2023} showed that $p \in C^{0,2\alpha-\e}(\Omega)$ with finite $C^{0,2\alpha-\e}$-norm of $p$ up to the boundary for $0<\alpha<1/2$, where {$\delta,\e>0$} are arbitrarily small.
For $1/2<\alpha<1$, they also proved that
$p\in C^{1,2\alpha-1}(\Omega)$ on bounded simply connected
$C^{2,\delta}$-domains with $\delta\geq 2\alpha-1$.
The same authors~\cite{DLS2024} later proved that {$p \in C^{0,2\alpha}(\Omega)$} for $0<\alpha<1/2$ on any bounded simply connected {$C^{2,1}$}-domain $\Omega\subset\R^n$ for $n\geq2$,  via pseudodifferential calculus and Littlewood--Paley theory, and also proved H\"older--Zygmund regularity of order one for {$\alpha=1/2$}, strengthening the earlier log-Lipschitz estimate by Constantin \cite{Constantin2014}. For the results above, we refer the reader to~\cite{BBT2025} for discussions on the boundary condition satisfied by $p$. On the other hand, using Neumann Green functions,
Li--Wang \cite{LiWang2026} established interior double
H\"older regularity for $0<\alpha<1/2$ on  $C^2$
domains in $\mathbb R^n$, $n\geq3$, and quantified the dependence of the interior estimates on the~distance~to~$\partial\Omega$.
Recently, Latocca--Zodji~\cite{LatoccaZodji2026} obtained double H\"older--Zygmund regularity
of $p$ in space and time for $0<\alpha<1$ on bounded simply connected $C^\infty$-domains in $\R^2$.\enlargethispage{\baselineskip}

All the previously mentioned results on the regularity of pressure
for Euler flows on bounded domains were proved assuming at least
$C^2$ boundary regularity. The goal of our current paper is to extend the double H\"{o}lder regularity of pressure to 2D Lipschitz domains with corners, which, from the perspectives of PDE theories, is qualitatively different from the case of smooth domains.

\subsection{Double H\"{o}lder regularity for pressure on sectors and polygons}

We first address this question for bounded \emph{circular sectors} and \emph{simple polygons} in $\mathbb R^2$. On these special domains, we may explicitly examine the effect of corner angles on pressure regularity while retaining smooth boundary pieces away from the vertices. 

We adapt the approach taken in~\cite{LiWang2026} by the second named author and Wang to represent the pressure via the Neumann Green function. The main difficulty arises near the corners, where the Neumann Green function contains singular terms whose regularity depends on the opening angle. Thus, the estimates available for smooth boundaries cannot be applied directly at the vertices.
The pressure estimates therefore require a separate
analysis taking into account the corner singularities.

Let $\Omega$ be a bounded circular sector or the interior of a simple polygon. Let $\mathcal V:=\{v_1,\ldots,v_N\}$ be its genuine vertices; \emph{i.e.}, those vertices with interior angles different from $\pi$.

\begin{definition}\label{def, angles}
For $j \in \{1,\ldots,N\}$, we denote by
\[
 \omega_j\in(0,2\pi)\setminus\{\pi\}
\]
the interior angle at $v_j$. The first positive Neumann exponent of the vertex $v_j$ is 
\[
\kappa_j:=\frac{\pi}{\omega_j}.
\]
We call $v_j$ convex if $0<\omega_j<\pi$ and reentrant if $\pi<\omega_j<2\pi$.
\end{definition}

In Figure~\ref{fig:interior-angles}, the vertices $v_j$ in the left and right panels are convex and reentrant, respectively. The incident boundary pieces are $\Gamma_{j-1}$ and $\Gamma_j$.
\AngleFigure
\noindent
For a circular sector, the endpoints of the circular arc have angle $\pi/2$. For a sector with opening angle $\pi$, the origin is a smooth
boundary point and $\mathcal V$ consists of the two endpoints of the circular arc. For $0<\gamma<1$, we use the H\"older norm
\[
\|v\|_{C^{0,\gamma}(\overline\Omega)}
:=\|v\|_{L^\infty(\Omega)}+[v]_{C^{0,\gamma}(\overline\Omega)},
\qquad
[v]_{C^{0,\gamma}(\overline\Omega)}
:=\sup_{\substack{x,z\in\overline\Omega\\x\ne z}}
\frac{|v(x)-v(z)|}{|x-z|^\gamma}.
\]

For a jointly measurable field $v$, the condition
$v\in L^\infty((0,T);C^{0,\gamma}(\overline\Omega))$ means that
\[
\operatorname*{ess\,sup}_{0<t<T}\|v(t,\cdot)\|_{C^{0,\gamma}(\overline\Omega)}<\infty .
\]

A continuous function $f$ on $\overline\Omega$ belongs to the \emph{Zygmund space} $C_*^1(\overline\Omega)$ if 
\[
 [f]_{C_*^1(\overline\Omega)}
 :=\sup_{\substack{h\ne0\\ x,\,x+h,\,x-h\in\overline\Omega}}
 \frac{|f(x+h)-2f(x)+f(x-h)|}{|h|}<\infty .
\]
The corresponding norm is
\[
 \|f\|_{C_*^1(\overline\Omega)}
 :=\|f\|_{L^\infty(\Omega)}+[f]_{C_*^1(\overline\Omega)}.
\]
The notation $C(\cdot)$ denotes a positive constant that depends only
on the quantities listed in parentheses and may vary from one estimate
to the next.

Our first main result establishes pressure regularity up to the boundary
on circular sectors and simple polygons.

\begin{theorem}\label{thm:main}
Let $\Omega\subset\mathbb R^2$ be a bounded circular sector or the
interior of a simple polygon.
Let $(u,p)$ be a weak solution of the Euler equations
\eqref{eq:euler} with the pressure normalized by
\eqref{eq:pressure-normalization}.
Assume that
\[
u\in L^\infty\bigl((0,T);C^{0,\alpha}(\overline\Omega;\mathbb R^2)\bigr)
\qquad\text{for some }0<\alpha<1.
\]
The following conclusions hold for a.e.\ $t\in(0,T)$, with $j=1,\ldots,N$.
\begin{itemize}
    \item
If $0<\alpha<1/2$, then
$p(t,\cdot)\in C^{0,2\alpha}(\overline\Omega)$ and
\[
 \|p(t,\cdot)\|_{C^{0,2\alpha}(\overline\Omega)}
 \le
 \begin{cases}
 C(\Omega,\alpha)\|u(t,\cdot)\|_{C^{0,\alpha}(\overline\Omega)}^2,
     &\kappa_j\ne2\alpha\text{ for every }j,\\[1mm]
 C\bigl(\Omega,\alpha,T,\|u\|_{L^\infty((0,T);C^{0,\alpha}(\overline\Omega;\mathbb R^2))}\bigr),
     &\kappa_j=2\alpha\text{ for some }j.
 \end{cases}
\]

    \item
If $\alpha=1/2$, then $p(t,\cdot)\in C_*^1(\overline\Omega)$ and
\[
\|p(t,\cdot)\|_{C_*^1(\overline\Omega)}
\leq C(\Omega,\alpha)\|u(t,\cdot)\|_{C^{0,1/2}(\overline\Omega)}^2.
\]

    \item
If $1/2<\alpha<1$, then
$p(t,\cdot)\in C^{1,2\alpha-1}(\overline\Omega)$ and
\[
 \|p(t,\cdot)\|_{C^{1,2\alpha-1}(\overline\Omega)}
 \le
 \begin{cases}
 C(\Omega,\alpha)\|u(t,\cdot)\|_{C^{0,\alpha}(\overline\Omega)}^2,
       &2\alpha\notin\{\kappa_j,2\kappa_j,3\kappa_j\}
       \text{ for every }j,\\[1mm]
 C\bigl(\Omega,\alpha,T,\|u\|_{L^\infty((0,T);C^{0,\alpha}(\overline\Omega;\mathbb R^2))}\bigr),
       &2\alpha\in\{\kappa_j,2\kappa_j,3\kappa_j\}
       \text{ for some }j.
 \end{cases}
\]
\end{itemize}
Moreover, for each vertex $v_j$, it holds that
\[
 |p(t,x)-p(t,v_j)|\leq C|x-v_j|^{2\alpha}
 \qquad\text{for all }x\in\overline\Omega,
\]
where $C$ may be taken to be the right-hand side of the
corresponding norm estimate above.
In particular, $\nabla p(t,v_j)=0$ for $1/2<\alpha<1$.
\end{theorem}

\begin{remark}\label{rem:critical-geometry}
The exponent $2\alpha$ in Theorem~\ref{thm:main} is optimal.
For every $0<\alpha<1$ and any prescribed vertex $v_j$,
Example~\ref{ex:corner-sharpness} constructs a stationary Euler flow
consisting of circular vortices accumulating at $v_j$.
The velocity belongs to $C^{0,\alpha}(\overline\Omega;\mathbb R^2)$,
and the pressure has pointwise H\"older exponent $2\alpha$ at $v_j$.
At $\alpha=1/2$, Example~\ref{ex:endpoint-sharpness} uses a family
of smooth Euler flows on a square to show that the Zygmund estimate
cannot be improved to a uniform Lipschitz estimate.
\end{remark}

For our proof of Theorem~\ref{thm:main}, following the Green function approach in~\cite{BBT2025, LiWang2026}, we use representation formulae for {$p$} expressed via the \emph{Neumann Green functions}. Compared to the case of smooth domains, here we require estimates that remain valid as one approaches a vertex.

When $0<\alpha<1$ and the Euler velocity $u \in C^{0,\alpha}$
is tangent to the boundary $\partial\Omega$, the pressure $p$
(normalized to have zero mean) satisfies, for a.e.\ $t\in(0,T)$,
the duality identities
\eqref{eq:pressure-duality} on a sector and
\eqref{poly:eq:pressure-duality} on a polygon.
To estimate pressure differences, we adapt the cancellation argument
of Silvestre~\cite{Silvestre2010} and
Colombo--De Rosa~\cite{CDR2020}.
It follows from continuity and the impermeability condition
that the velocity vanishes at each genuine vertex.

For $0<\alpha<1/2$, we estimate $p$ near the $j$th vertex of
$\Omega$ by distinguishing three cases according to how the
Neumann exponent $\kappa_j$ compares with $2\alpha$.
\begin{itemize}
    \item[(i)]
When $\kappa_j>2\alpha$, we obtain double H\"older regularity of $p$
near $v_j$ directly from standard potential estimates for the Green function.

\item [(ii)]
At each vertex with $\kappa_j<2\alpha$, we separate the first
nonconstant term in the pressure expansion and prove that the
remainder has double H\"older regularity near that vertex.
These corner terms will prevent double H\"older regularity of $p$
unless all their coefficients vanish. However,
Proposition~\ref{prop:static-corner-obstruction} shows that such
coefficients can be nonzero even for a compactly supported smooth
divergence-free vector field in a reentrant sector.
To address this issue for Euler flows, we shall test the weak
momentum equation~\eqref{eq:weak-momentum} with rescaled vector
fields supported near each vertex with $\kappa_j<2\alpha$
and use~\eqref{eq:velocity-corner-decay} to show that the
corresponding corner coefficients vanish for a.e.\ $t\in(0,T)$.
The remaining terms then yield the desired double H\"older estimate near $v_j$.

\item[(iii)]
At each vertex with $\kappa_j=2\alpha$, we proceed as in (ii)
above but initially obtain a modulus of continuity with a
logarithmic correction term. To remove this correction and
recover the double H\"older regularity of $p$, we use the weak
momentum equation to estimate the time average of the truncated
corner coefficient and control its deviation from this average
by adapting the arguments of Colombo--De Rosa~\cite{CDR2020}
and Colombo--De Rosa--Forcella~\cite{CDRF2020}.
\end{itemize}

At $\alpha=1/2$, we first establish a pointwise Lipschitz
estimate for $p$ at each vertex, using the cancellation in (ii)
at reentrant vertices. Combining this estimate with localization
and the reflection argument of De Rosa--Latocca--Stefani
~\cite[Section~4.3]{DLS2024}, we obtain the Zygmund regularity
of $p$.

For $1/2<\alpha<1$, following De Rosa--Latocca--Stefani
~\cite[Section~4.2]{DLS2023}, we locally decompose $p$ into a
whole-space pressure and a harmonic remainder.
Several nonconstant terms in the corner expansion may have degree below
$2\alpha$. By adapting the argument in (ii) and using the
orthogonality of the angular modes, we show that all their
coefficients vanish. In this range, if a corner mode has degree
$2\alpha$, we also control its coefficient uniformly in scale
by the time-averaging argument in (iii) above.
We then estimate the gradient of the remainder to obtain the
$C^{1,2\alpha-1}$ regularity of $p$.

\subsection{H\"{o}lder regularity for pressure on general Lipschitz domains}

Our second main theorem concerns the pressure regularity on general bounded connected Lipschitz
domains in $\R^2$. A general Lipschitz boundary is described locally by Lipschitz graphs, whose unit normals are defined a.e. by Rademacher's theorem and may vary irregularly along the boundary.
The main difficulty is to control the Neumann potentials near such
a boundary and justify testing the weak momentum equation with
their gradients. In the following theorem we estimate the pressure on
$\overline\Omega$ with the same H\"older exponent as the velocity.

\begin{theorem}\label{lip:thm:main}
Let $\Omega\subset\mathbb R^2$ be a bounded connected Lipschitz domain.
Let $(u,p)$ be a weak solution of the Euler equations 
\eqref{eq:euler} with the pressure normalized by
\eqref{eq:pressure-normalization}.
Assume that
\begin{equation}\label{lip:regularity}
u\in L^\infty\bigl((0,T);C^{0,\alpha}(\overline\Omega;\mathbb R^2)\bigr)
\qquad\text{for some } 0<\alpha<1.
\end{equation}
Then, for a.e. {$t\in(0,T)$}, it holds that 
\begin{align*}
     p(t,\cdot)\in C^{0,\alpha}(\overline\Omega),
\end{align*}
with the following estimate
\[
\|p(t,\cdot)\|_{C^{0,\alpha}(\overline\Omega)}
\le
\begin{cases}
C(\Omega,\alpha)\|u(t,\cdot)\|_{C^{0,\alpha}(\overline\Omega)}^2,
    & \text{if }0<\alpha\leq1/2,\\[1mm]
C\bigl(\Omega,\alpha,T,\|u\|_{L^\infty((0,T);C^{0,\alpha}(\overline\Omega;\mathbb R^2))}\bigr),
    & \text{if }1/2<\alpha<1.
\end{cases}
\]
\end{theorem}

\begin{remark}\label{lip:rem:optimality}
The exponent $\alpha$ in Theorem~\ref{lip:thm:main} is optimal
even on $C^1$ domains. For every $0<\alpha<1$,
Example~\ref{lip:thm:example} constructs a bounded strictly
convex $C^{1,\alpha}$ domain $\Omega$ and a stationary Euler
flow with constant vorticity such that
$u\in C^{0,\alpha}(\overline\Omega;\mathbb R^2)$,
but $p\notin C^{0,\tau}(\overline\Omega)$ for every
$\alpha<\tau\leq1$.
\end{remark}

Our proof of Theorem~\ref{lip:thm:main} relies on the 
theory for Neumann operators developed by
Mayboroda--Mitrea~\cite{LipMM2004}.
To control the Neumann potential near the boundary, we use the
$L^2$ nontangential maximal estimate recalled by
Stefanov--Verchota~\cite{LipSV2000}.
For the underlying layer potential theory, we refer to
Verchota~\cite{LipVerchota1984}.
By inward translations, mollification, and a Bogovski\u\i\ correction,
we approximate the gradients of Neumann potentials by smooth
vector fields compactly supported in $\Omega$ and having the same
divergence. We use estimates weighted by the distance to the boundary
to pass to the limit in the nonlinear term of the weak momentum equation.
For $1/2<\alpha<1$, we further average the momentum equation
in time and recover the exponent $\alpha$ by iterating the
estimates for the spatial oscillation of $p$.

\begin{remark}\label{rem:time-relaxation}
The assumptions in Theorems~\ref{thm:main} and
\ref{lip:thm:main} can be further relaxed.
\begin{itemize}
\item[(i)]
The existence of the pressure need not be assumed.
In Proposition~\ref{prop:pressure-recovery}, we establish the
existence and uniqueness of the zero-mean pressure associated
with a weak Euler velocity $u$ of the stated regularity.

\item[(ii)]
The time integrability assumption on the spatial H\"older norm
of $u$ can be relaxed from $L^\infty(0,T)$ to
$L^2_{\mathrm{loc}}(0,T)$, with the energy bound retained.
In this case, the spatial regularity conclusions remain valid
for a.e.\ $t\in(0,T)$, with possibly time-dependent bounds
in place of $C\bigl(\Omega,\alpha,T,\|u\|_{L^\infty((0,T);C^{0,\alpha}(\overline\Omega;\mathbb R^2))}\bigr)$.
We refer to Proposition~\ref{prop:time-relaxation} for the proof.
\end{itemize}
\end{remark}

\subsection{Highlights}

The main results of our paper, Theorems~\ref{thm:main} and
\ref{lip:thm:main}, establish the \emph{boundary} regularity
of the pressure for the Euler equations on 2D domains.
We bound the relevant H\"{o}lder and Zygmund norms of $p$
over the whole domain $\overline{\Omega}$. In particular, the bounds
on $\Omega'\Subset\Omega$ are uniform as $\Omega'$ approaches
$\partial\Omega$.
On sectors and polygons, the pressure $p$ belongs to
$C^{0,2\alpha}(\overline\Omega)$ for $0<\alpha<1/2$,
to $C_*^1(\overline\Omega)$ for $\alpha=1/2$, and to
$C^{1,2\alpha-1}(\overline\Omega)$ for $1/2<\alpha<1$.
These regularity exponents are sharp at every prescribed vertex,
and the uniform modulus of continuity at $\alpha=1/2$ is optimal,
as shown in Examples~\ref{ex:corner-sharpness} and
\ref{ex:endpoint-sharpness}, respectively.
On general bounded Lipschitz domains, the estimate
$p\in C^{0,\alpha}(\overline\Omega)$ for $0<\alpha<1$
is sharp, as shown in Example~\ref{lip:thm:example}.

We also emphasize that the boundary H\"{o}lder estimates for $p$
are derived in terms of \emph{unweighted} H\"{o}lder norms,
\emph{i.e.}, without incorporating the distance to $\partial\Omega$
in the definition of the norms
(see Gilbarg--Trudinger~\cite[Chapter~4]{gt}
for distance-weighted interior norms).
In particular, the estimates remain uniform as the evaluation
points approach the boundary, including at the vertices.
In the literature on elliptic PDE theory over polyhedral domains, Dauge~\cite{d} and Kozlov--Maz'ya--Rossmann~\cite{kmr} have studied regularity estimates and corner singularities,
and Maz'ya--Rossmann~\cite{mr} have treated estimates in
both weighted and unweighted H\"{o}lder norms. 

In our work, estimates for the unweighted H\"{o}lder norm of $p$
are derived by a careful analysis of the weights.
To illustrate the idea, let us fix $\operatorname{diam}\Omega=1$
and consider
\[
\mathcal V_m=\{v\in\mathcal V:\kappa(v)<m\}
\]
for $m\in\{0,1,2,3\}$, where $\kappa(v_j):=\kappa_j$ with
$\kappa_j$ as in Definition~\ref{def, angles}.
For $x\in\Omega$ and $\delta>0$, we define the weights
\[
\W_m(x,\delta):=1+\sum_{v\in\mathcal V_m}
\bigg(\frac{\delta}{|x-v|}\bigg)^{m-\kappa(v)}.
\]
In particular, $\W_0=1$. On a circular sector, the two endpoints
of the arc have corner exponent $2$ and hence do not contribute
to $\W_1$ or $\W_2$.
In order to derive the potential estimates for the Neumann Green
function on $\Omega$, we shall encounter weighted kernel integrals,
for example,
$\int_{\Omega\cap B_r(x)}
|y-x|^{\alpha-2}\W_2(y,|y-x|)\dd y$
and
$\int_{\Omega\cap(B_1(x)\setminus B_r(x))}
{|y-x|}^{-b}\W_2(y,{|y-x|})\dd y$
for $0<\alpha<1$, $b>0$ and $r\in(0,1)$.
The bounds for such terms are obtained in
Lemmas~\ref{lem:weight-integrals} and~\ref{poly:lem:kernel-integrals}
below.

Another crucial point of our arguments is the treatment of the boundary condition for {$p$}. For smooth Euler solutions, the pressure satisfies
$\partial_\nu p=(u\otimes u):\nabla\nu$ on each smooth boundary piece. However, when the velocity $u$ is only H\"older continuous, the term $\partial_\nu(u\cdot\nu)^2$ in the
normal momentum balance requires extra care. Even for divergence-free
tangent fields, the corresponding normal difference quotients can
fail to converge in distributions when $0<\alpha<1/2$, and may fail to tend to zero when $\alpha=1/2$, as shown in~\cite[Section~10]{BBT2025}. This motivates the modified pressure
$P=p+\chi(u\cdot\nu)^2$ introduced by Bardos--Titi
\cite{BT2022}, where $\nu$ is extended along the normals
and $\chi$ is a cutoff function that equals one near the boundary.
\looseness=-1
Since $u\cdot\nu=0$ on $\partial\Omega$, the modified pressure $P$ and the original pressure $p$ have the same boundary trace. Bardos--Boutros--Titi \mbox{\cite[Theorem~2.4]{BBT2025}}
established the trace identity
$\partial_\nu P=(u\otimes u):\nabla\nu$ in $H^{-2}(\partial\Omega)$
on $C^4$ domains.
Li--Wang~\cite{LiWang2026} explored a variant of the modified pressure in their Green function
approach.

In this paper, we circumvent the issue of insufficient regularity
of the boundary data for $p$ by the following approach.
For a smooth, compactly supported scalar function $f$ of zero mean,
let $w=\mathcal N f$ denote the solution to the Neumann problem
\begin{equation*}
    \begin{cases}
        -\Delta w=f\qquad\text{in } \Omega,\\
        \partial_\nu w=0\qquad\text{on } \partial\Omega,
    \end{cases}
\end{equation*}
with the normalization $\int_\Omega w=0$.
Heuristically, we hope to test the momentum equation in its weak
formulation by $\nabla w$. But at a corner the gradient $\nabla w$
may be too singular to be a valid test function.
To overcome this issue on sectors and polygons, we construct
smooth tangent vector fields $\varphi_\varepsilon$ converging
to $\nabla w$ in $W^{1,4/3}$, with
$\operatorname{div}\varphi_\varepsilon\equiv-f$
(cf.~Bardos--Titi~\cite{BT2022} and
De Rosa--Latocca--Stefani~\cite{DLS2023}
for analogous approximations of divergence-free velocities).
By incompressibility and impermeability, we have
$\int_\Omega u(t,x)\cdot\nabla w(x)\,\mathrm{d}x=0$
for a.e.\ $t$. Passing to the limit $\varepsilon\to0$ in the
weak momentum equation, we obtain for a.e.\ $t$
\[
\int_\Omega p(t,x)f(x)\,\mathrm{d}x
=\int_\Omega u(t,x)\otimes u(t,x):D^2\mathcal N f(x)\,\mathrm{d}x.
\]

On smooth domains, the above identity coincides with the
integral formulation of De Rosa--Latocca--Stefani restricted
to homogeneous Neumann test functions
(see~\cite[Eq.~(1.4) and Section~6.1]{DLS2024}).
It also follows from the integral identity for the modified
pressure $P$ in~\cite[Definition~3.2]{BBT2025},
by substituting $P=p+\chi(u\cdot\nu)^2$ and using
$\partial_\nu w=0$.

\enlargethispage{3.1\baselineskip}
On sectors and polygons, a further difficulty arises because the
pressure identity alone does not rule out lower-order corner
singularities, as shown in Proposition~\ref{prop:static-corner-obstruction}.
For Euler flows, the weak momentum equation forces the coefficients of all
nonconstant corner modes of degree below $2\alpha$ to vanish.
At resonance, we use time averaging to bound the corresponding
coefficient uniformly.

On general Lipschitz domains, the smooth, compactly supported
approximations of $\nabla w$ constructed in Lemma~\ref{lip:lem:approximation}
preserve its divergence $-f$. Using the weighted pairing
in~\eqref{lip:eq:pairing}, we then identify the normalized pressure
in terms of the velocity for a.e.\ $t\in(0,T)$, as shown in
Proposition~\ref{prop:pressure-recovery}.
This identification plays a crucial role in the proof of
Theorem~\ref{lip:thm:main}.

\subsection{Organization}
The paper is organized as follows:
 
 We prove the double H\"{o}lder regularity of pressure on circular sectors in Section~\ref{sec:sectors} and on polygons in Section~\ref{sec:polygons}. This yields Theorem~\ref{thm:main}.

Section~\ref{sec:lipschitz} treats the case of general bounded Lipschitz domains. We prove Theorem~\ref{lip:thm:main} on the H\"{o}lder regularity of pressure with the same exponent as the velocity.

 Section~\ref{sec:optimality}  proves the optimality of the
pressure estimates in both theorems.

In the appendix, we recall some concepts and results from the
literature and present the proofs of several auxiliary results.

\section{Circular sectors}\label{sec:sectors}\label{sec:pressure}

In this section, we prove Theorem~\ref{thm:main} for circular
sectors.
Throughout this section, $\Omega$ is the bounded circular sector
\[
 \Omega=\{(r\cos\theta,r\sin\theta):0<r<R,\ 0<\theta<\omega\},
\qquad R>0,\quad 0<\omega<2\pi.
\]
A central ingredient of our proof is the construction of the
normalized Neumann Green function, together with its
explicit series representation and weighted derivative estimates. 
We then determine the pressure from the velocity by duality and
establish the local pressure estimates.

We denote the radial sides by {$\Gamma_0:=\{(r,0):0<r<R\}$} and {$\Gamma_\omega:=\{(r\cos\omega,r\sin\omega):0<r<R\}$}, and the circular arc by {$\Gamma_R:=\{(R\cos\theta,R\sin\theta):0<\theta<\omega\}$}. Its endpoints are {$v_+:=(R,0)$} and {$v_-:=(R\cos\omega,R\sin\omega)$}.
The angle at the origin is $\omega$, and the angles at $v_\pm$
are $\pi/2$.
When $\omega=\pi$, the two radial sides form a straight
diameter, and the origin is a smooth boundary point.
Thus the set of genuine vertices is
\[
\mathcal V:=
\begin{cases}
\{0,v_+,v_-\},&\omega\ne\pi,\\
\{v_+,v_-\},&\omega=\pi.
\end{cases}
\]
With $\kappa:=\pi/\omega$, we have $\kappa(v_\pm)=2$ for every
$\omega$ and, when $\omega\ne\pi$, $\kappa(0)=\kappa$.
Figure~\ref{fig:sector-geometry} shows the radial sides, the
circular arc and the polar coordinates of $x$ for $\omega<\pi$.
This notation also applies when $\pi\leq\omega<2\pi$.
\SectorFigure

The notation $C^\infty(\overline\Omega)$ denotes restrictions of smooth functions on a neighborhood of $\overline\Omega$. Functions in $C_c^\infty((0,T)\times\overline\Omega)$ have compact support in time but may have nonzero boundary values in space. We write $D^m$ for the Cartesian derivatives of order $m$, taken componentwise, with $D^0f=f$. Subscripts indicate the variable of differentiation, and $|D^m f|$ denotes the Euclidean norm. 
We sum repeated Cartesian indices from $1$ to $2$.
Unless otherwise stated, a subscripted constant depends only on the parameters
indicated by its subscripts. For example, $C_\Omega$
depends only on $\Omega$, and $C_{\Omega,\alpha}$ only on $\Omega$ and $\alpha$.
The value of $C$, with or without subscripts, may change from line to line.

\begin{definition}\label{def:weak-euler}
Let $T>0$.
Suppose
\[
u\in L^\infty\bigl((0,T);L^2(\Omega;\mathbb R^2)\bigr),
\qquad
p\in L^1_{\mathrm{loc}}\bigl((0,T);L^1(\Omega)\bigr).
\]
The pair $(u,p)$ is a \textit{weak solution} of the Euler equations
\eqref{eq:euler} if
\begin{equation}\label{eq:weak-incompressibility}
\int_0^T\int_\Omega u\cdot\nabla\chi\dd x\dd t=0
\end{equation}
for every $\chi\in C_c^\infty((0,T)\times\overline\Omega)$, and
\begin{equation}\label{eq:weak-momentum}
\int_0^T\int_\Omega
\left(u\cdot\partial_t\varphi
 +(u\otimes u):\nabla\varphi
 +p\,\operatorname{div}\varphi\right)\dd x\dd t=0
\end{equation}
for every
$\varphi\in C_c^\infty((0,T)\times\overline\Omega;\mathbb R^2)$
satisfying $\varphi\cdot\nu=0$ a.e.\ on $(0,T)\times\partial\Omega$.
\end{definition}
From \eqref{eq:weak-incompressibility} we deduce that
$\operatorname{div}u(t,\cdot)=0$ in $\Omega$ and
$u(t,\cdot)\cdot\nu=0$ on $\partial\Omega$ in the normal-trace sense
for a.e.\ $t\in(0,T)$.

\flushbottom
\subsection{The Neumann Green function}\label{sec:green}\label{subsec:sector-green}

We construct the normalized Neumann Green function for every radius $R>0$
and estimate its derivatives and their differences with respect to the pole.

For each fixed $x\in\Omega$, we seek a Neumann
Green function $G(x,\cdot)$ satisfying
\begin{equation}\label{con:pole}
G(x,\cdot)+\frac1{2\pi}\log|x-\cdot|\in H^1(\Omega),
\end{equation}
the normalization
\begin{equation}\label{eq:nor}
\int_\Omega G(x,y)\dd y=0,
\end{equation}
and the Neumann identity
\begin{equation}\label{eq:green-definition}
\int_\Omega\nabla_yG(x,y)\cdot\nabla\psi(y)\dd y
=\psi(x)-\frac1{|\Omega|}\int_\Omega\psi(y)\dd y,
\quad\psi\in C^\infty(\overline\Omega).
\end{equation}
In \eqref{con:pole} we prescribe the logarithmic singularity at $x$
and require finite Dirichlet energy near every vertex.
In particular, $G(x,\cdot)\in W^{1,\sigma}(\Omega)$ for $1\leq\sigma<2$,
so the integral in \eqref{eq:green-definition} is well defined.
We first prove the uniqueness of the normalized Neumann
Green function and then establish its existence by means
of an explicit series expansion.

\begin{lemma}\label{lem:green-uniqueness}
On a bounded circular sector $\Omega$, for each $x\in\Omega$ there is at most one normalized Neumann Green function $G(x,\cdot)$.
\end{lemma}

\begin{proof}
	Let $G_1(x,\cdot)$ and $G_2(x,\cdot)$ satisfy
	\eqref{con:pole}--\eqref{eq:green-definition}.
	Their difference belongs
	to $H^1(\Omega)$ by \eqref{con:pole}.
	Subtracting \eqref{eq:green-definition} for
	$G_1$ and $G_2$, we obtain
	\[
	\int_\Omega
	\nabla_y\bigl(G_1(x,y)-G_2(x,y)\bigr)
	\cdot\nabla\psi(y)\dd y=0,\qquad \psi\in C^\infty(\overline\Omega),
	\]
 which holds
	for every $\psi\in H^1(\Omega)$	by density of $C^\infty(\overline\Omega)$
	in $H^1(\Omega)$.
	Taking $\psi=G_1(x,\cdot)-G_2(x,\cdot)$, we obtain
	$\int_\Omega |\nabla_y(G_1(x,y)-G_2(x,y))|^2\dd y=0$.
	Since $\Omega$ is connected, the difference is constant
	and vanishes by \eqref{eq:nor}, so
	$G_1(x,\cdot)=G_2(x,\cdot)$ a.e. in $\Omega$.
\end{proof}

We identify $\mathbb R^2$ with $\mathbb C$ and write
\[
 x=re^{i\theta},\qquad y=se^{i\phi},\qquad
 r_<:=\min\{r,s\},\qquad r_>:=\max\{r,s\}.
\]
Starting from the explicit formula for the Neumann function
on the unit sector in Akel et al.~\cite[Appendix, disc sector]{ABM2022}
(see Lemma~\ref{app:lem:unit-sector-neumann}),
we construct the normalized Neumann Green function and derive
its series representation.

\begin{proposition}\label{prop:G-ex}
Let $\Omega$ be a bounded circular sector.
The normalized Neumann Green function $G$ exists and is symmetric.
For distinct $x,y\in\Omega$,
	\begin{equation}\label{eq:green-series}
	\begin{split}
	G(x,y)
	={}&\frac1\omega
	\left(
	\frac{r^2+s^2}{2R^2}
	-\log\frac{r_>}{R}-\frac34
	\right)\\
	&+\frac1\pi\sum_{n=1}^\infty\frac1n
	\left[
	\left(\frac{r_<}{r_>}\right)^{n\kappa}
	+\left(\frac{rs}{R^2}\right)^{n\kappa}
	\right]
	\cos(n\kappa\theta)\cos(n\kappa\phi).
	\end{split}
	\end{equation}
	The series converges locally uniformly off
	the diagonal in $\Omega\times\Omega$.
	We define
\[
\Phi(z):=(z/R)^\kappa=(r/R)^\kappa e^{i\kappa\theta},
	\qquad z=re^{i\theta},\quad 0<r<R,\quad 0<\theta<\omega,
\]
using the branch {$0<\arg z<\omega$}, and extend it continuously to {$\overline\Omega$}, with {$\Phi(0)=0$}.
With {$\xi:=\Phi(x)$} and {$w:=\Phi(y)$}, the series \eqref{eq:green-series} is the cosine expansion of
	\begin{equation}\label{eq:four-image-formula}
	G(x,y)
	={}\frac1\omega
	\left(
	\frac{|x|^2+|y|^2}{2R^2}-\frac34
	\right) -\frac1{2\pi}\log\left|
	(w-\xi)(w-\overline\xi)(1-w\overline\xi)(1-w\xi)
	\right|.
	\end{equation}
	For each fixed $x\in\Omega$,
	$G(x,\cdot)$ is smooth in $\Omega\setminus\{x\}$
	and admits a smooth extension across every point of
	$\partial\Omega\setminus\mathcal V$ and at the two
	outer vertices.
\end{proposition}

\begin{proof}
For fixed $x\in\Omega$, we take $z=x/R$ and $\zeta=y/R$ in the formula of
Lemma~\ref{app:lem:unit-sector-neumann} and set
\[
 \widehat N_R(x,y):=\frac{1}{4\pi}N_1(x/R,y/R)
 =-\frac{1}{2\pi}\log\left|(w-\xi)(w-\overline\xi)
                     (1-w\overline\xi)(1-w\xi)\right|.
\]
By Lemma~\ref{app:lem:unit-sector-neumann}\textup{(i)},
$\widehat N_R(x,y)+(2\pi)^{-1}\log|y-x|$ extends harmonically across $y=x$.
The function $\widehat N_R(x,\cdot)$ is harmonic in $\Omega\setminus\{x\}$. None of the four moduli
\begin{equation}\label{eq:sector-log-moduli}
 |w-\xi|,\qquad |w-\overline\xi|,\qquad |1-w\overline\xi|,\qquad |1-w\xi|
\end{equation}
vanishes at $w=0$. Since $|\Phi'(y)|=\kappa R^{-\kappa}s^{\kappa-1}$,
we have $|\nabla_y \widehat N_R(x,y)|\le Cs^{\kappa-1}$ near the origin.
This bound is square integrable since $\int_0^R s^{2\kappa-1}\dd s<\infty$.
At every other boundary point $\Phi$ extends holomorphically and the
four moduli in \eqref{eq:sector-log-moduli} are positive, so $\widehat N_R$ extends smoothly there, including at
the two outer vertices. When $\omega=\pi$, $\Phi(y)=y/R$ and the
extension is smooth at the origin as well.

We compute the normal derivatives from
Lemma~\ref{app:lem:unit-sector-neumann}\textup{(ii)} and find
\[
 \partial_{\nu_y}\widehat N_R=0\quad\text{on }\Gamma_0\cup\Gamma_\omega,
 \qquad \partial_{\nu_y}\widehat N_R=-\frac{1}{\omega R}\quad\text{on }\Gamma_R .
\]
The quadratic term $|y|^2/(2\omega R^2)$ has normal derivative zero on
the radial sides and $1/(\omega R)$ on $\Gamma_R$, and satisfies
$\Delta_y(|y|^2/(2\omega R^2))=2/(\omega R^2)=1/|\Omega|$. Thus the right-hand side $G$
of \eqref{eq:four-image-formula} satisfies the pole condition
\eqref{con:pole}, with $\partial_{\nu_y}G=0$ on the open boundary pieces
and $\Delta_yG=1/|\Omega|$ away from $x$.

For $\psi\in C^\infty(\overline\Omega)$, we integrate by parts on $\Omega$
with disks of radius $\varepsilon$ about $x$ and the origin removed.
On $\partial B_\varepsilon(x)$ the outward normal to this domain points
toward $x$. By Lemma~\ref{app:lem:unit-sector-neumann}\textup{(i)} and the smoothness of the quadratic term,
$\partial_\nu G=(2\pi\varepsilon)^{-1}+O_x(1)$. As $\varepsilon\to0$,
$\int_{\partial B_\varepsilon(x)}\psi\,\partial_\nu G\,\dd S\to\psi(x)$.
From the estimate near the origin we obtain
\[
 \left|\int_{\Omega\cap\partial B_\varepsilon(0)}
             \psi\,\partial_\nu G\,\dd S\right|
 \le C\|\psi\|_{L^\infty(\Omega)}
          (\varepsilon^\kappa+\varepsilon^2)\to0 .
\]
The weak identity \eqref{eq:green-definition} follows by passing to the
limit in the two boundary integrals.
The expression in \eqref{eq:four-image-formula} is symmetric because
$|w-\overline\xi|=|\xi-\overline w|$ and
$|1-w\overline\xi|=|1-\xi\overline w|$.

To obtain \eqref{eq:green-series}, we note that
\[
 |w-\xi|=\left(\frac{r_>}{R}\right)^\kappa
 \left|1-\left(\frac{r_<}{r_>}\right)^\kappa e^{i\kappa(\phi-\theta)}\right|,
 \qquad
 |1-w\overline\xi|
 =\left|1-\left(\frac{rs}{R^2}\right)^\kappa e^{i\kappa(\phi-\theta)}\right|.
\]
For $|w-\overline\xi|$ and $|1-w\xi|$ the same equalities hold with
$\phi+\theta$ in place of $\phi-\theta$.

When $r\ne s$, we expand the two pairs of logarithms using the identity
\[
 -\log|1-qe^{i\kappa(\phi-\theta)}|-\log|1-qe^{i\kappa(\phi+\theta)}|
 =2\sum_{n=1}^\infty\frac{q^n}{n}\cos(n\kappa\phi)\cos(n\kappa\theta),
 \quad 0\le q<1.
\]
For the first two moduli
in \eqref{eq:sector-log-moduli} we take $q=(r_</r_>)^\kappa$,
and for the last two we take $q=(rs/R^2)^\kappa$.
The two factors $(r_>/R)^\kappa$ contribute
$-\omega^{-1}\log(r_>/R)$ to \eqref{eq:four-image-formula},
completing the derivation of \eqref{eq:green-series} for $r\ne s$.

The series converges locally uniformly when $r\ne s$ by geometric
decay. Near a pair with $r=s$ and $x\ne y$, both angles
$\kappa(\phi-\theta)$ and $\kappa(\phi+\theta)$ stay a positive
distance from $2\pi\mathbb Z$. For either angle $\beta$,
the partial sums of $\cos(n\beta)$ are
then uniformly bounded. Summation by parts yields
$|\sum_{n=N}^{M}q^n\cos(n\beta)/n|\le C/N$
for $M\ge N$ and $0\le q\le1$. Hence the series also converges locally
uniformly there, and \eqref{eq:green-series} extends to $r=s$ by continuity.

Finally, for $s\ne r$, the integral of $\cos(n\kappa\phi)$ over
$0<\phi<\omega$ is zero for every $n\ge1$. The angular mean of $\widehat N_R$ is
therefore $-\omega^{-1}\log(r_>/R)$. After integration in $s$, we find
\[
 \frac1{|\Omega|}\int_\Omega \widehat N_R(x,y)\,\dd y
 =-\frac{2}{\omega R^2}\int_0^R s\log\frac{\max\{r,s\}}{R}\,\dd s
 =\frac{1-r^2/R^2}{2\omega}.
\]
The mean of $(r^2+s^2)/(2\omega R^2)$ is $r^2/(2\omega R^2)+1/(4\omega)$.
The constant $-3/(4\omega)$ therefore ensures the normalization \eqref{eq:nor}. By
Lemma~\ref{lem:green-uniqueness}, \eqref{eq:four-image-formula}
is the normalized Neumann Green function.
\end{proof}

We write $d_\Omega:=\operatorname{diam}\Omega$ and assume
$d_\Omega=1$ for the rest of this subsection.
For $m=0,1,2,3$, set
\[
 \mathcal V_m:=\{v\in\mathcal V:\kappa(v)<m\}.
\]
For $x\in\overline\Omega\setminus\mathcal V$ and $\delta>0$,
we define the weights
\begin{equation}\label{eq:sector-green-weight}
\W_m(x,\delta):=1+\sum_{v\in\mathcal V_m}
\bigg(\frac{\delta}{|x-v|}\bigg)^{m-\kappa(v)}.
\end{equation}
In particular, $\W_0=1$. For $m=1,2$, since $\kappa(v_\pm)=2$,
$\mathcal V_m$ consists only of the origin when $\omega\ne\pi$ and $\kappa<m$,
and is empty otherwise. In the half-disk case, $\W_1=\W_2=1$.

For $v\in\mathcal V$ and $x\in\Omega$ with
$|x-v|<\frac13\min_{v'\in\mathcal V\setminus\{v\}}|v-v'|$, we have
$|x-v'|\geq \frac23|v-v'|$ for every other vertex $v'$.
Hence, for $0<\delta\leq1$ and $v\in\mathcal V_m$,
\[
 1+\left(\frac{\delta}{|x-v|}\right)^{m-\kappa(v)}
 \leq\W_m(x,\delta)\leq C_\Omega
 \left[1+\left(\frac{\delta}{|x-v|}\right)^{m-\kappa(v)}\right].
\]
For the same range of $\delta$, if $v\notin\mathcal V_m$, then
$1\leq\W_m(x,\delta)\leq C_\Omega$.
We now use these weights and \eqref{eq:four-image-formula} to bound
$G(x,y)$ and its derivatives of total order at most three.

\begin{proposition}\label{prop:green-derivative-estimates}
Let $\Omega$ be a bounded circular sector of diameter one.
There exists a constant $C_\Omega>0$ such that for all distinct $x,y\in\Omega$,
	\begin{equation}\label{eq:green-zero-order-estimate}
	|G(x,y)|\leq C_\Omega\bigl(1+\bigl|\log|x-y|\bigr|\bigr),
	\end{equation}
	and, for Cartesian multi-indices $\mu,\nu$ with
	$m=|\mu|$, $n=|\nu|$, and $1\leq m+n\leq3$,
	\begin{equation}\label{eq:green-mixed-derivative-estimate}
	|D_x^\mu D_y^\nu G(x,y)|
	\leq C_\Omega |x-y|^{-m-n}\W_m(x,|x-y|)\W_n(y,|x-y|).
	\end{equation}
	Both estimates hold for distinct points
	$x,y\in\overline\Omega\setminus\mathcal V$
	by continuity up to the open boundary pieces.
\end{proposition}
\begin{proof}

Since $\log|\lambda a|=\log\lambda+\log|a|$ for $\lambda>0$
and $a\ne0$, the derivatives of order $j\ge1$ of $\log|\cdot|$
are homogeneous of degree $-j$ and bounded on the unit circle.
Thus, for distinct $z,w$ in the unit disk $\D$ and $1\le m+n\le3$,
\begin{equation}\label{eq:disk-pole-log-derivatives}
 \bigl|D_z^mD_w^n\log|z-w|\bigr|
 \leq C_{m,n}|z-w|^{-m-n}.
\end{equation}
From the identity
\begin{equation}\label{eq:disk-factor-comparison}
|1-z\overline w|^2-|z-w|^2
=(1-|z|^2)(1-|w|^2)\geq0
\end{equation}
we see that $|1-z\overline w|\geq|z-w|$.
For $|z|,|w|<1$, the first and second Cartesian derivatives of
$1-z\overline w$ are bounded, and its higher derivatives vanish.

By the chain rule, each term involving the $j$th derivative of
$\log|\cdot|$ at $1-z\overline w$ is bounded by
$C_{m,n}|1-z\overline w|^{-j}$, where $1\leq j\leq m+n$. Thus
\begin{equation}\label{eq:disk-reflected-log-derivatives}
\bigl|D_z^mD_w^n\log|1-z\overline w|\bigr|
\leq C_{m,n}\sum_{\ell=1}^{m+n}|1-z\overline w|^{-\ell} \leq C_{m,n}|z-w|^{-m-n}.
\end{equation}
The last inequality follows from
\eqref{eq:disk-factor-comparison} and $|z-w|\leq2$.

For $\xi,w$ in the upper half of the unit disk, we have
$|w-\overline\xi|^2-|w-\xi|^2=4\operatorname{Im}w\,\operatorname{Im}\xi\geq0$.
Applying \eqref{eq:disk-factor-comparison} to $(w,\xi)$ and
$(w,\overline\xi)$, we find
\begin{equation}\label{eq:sector-log-factor-bounds}
|w-\overline\xi|\geq|w-\xi|,\qquad |1-w\overline\xi|\geq|w-\xi|,\qquad |1-w\xi|\geq|w-\overline\xi|.
\end{equation}
Thus all four moduli in \eqref{eq:sector-log-moduli}
lie between $|\xi-w|$ and $2$.
Complex conjugation is an orthogonal linear map on $\mathbb R^2$, so
we can also use \eqref{eq:disk-pole-log-derivatives} and
\eqref{eq:disk-reflected-log-derivatives} to bound the derivatives of
$\log|w-\overline\xi|$ and $\log|1-w\xi|$.
For the sum of the logarithms of the four moduli in
\eqref{eq:sector-log-moduli}, it follows that
\begin{equation}\label{eq:sector-log-derivatives}
\left|D_\xi^kD_w^\ell\log\left|
(w-\xi)(w-\overline\xi)(1-w\overline\xi)(1-w\xi)
\right|\right|
\leq C|\xi-w|^{-k-\ell},
\end{equation}
for nonnegative integers $k,\ell$
with $1\leq k+\ell\leq3$.

We extend $\Phi$ to the closed infinite sector
$\{r(\cos\theta,\sin\theta):r\geq0,\ 0\leq\theta\leq\omega\}$
using the same branch of the power function as in Proposition~\ref{prop:G-ex}.
There exist constants $c_\omega,C_\omega>0$ such that for all
distinct points $z,w$ in this sector,
\begin{equation}\label{eq:power-map-distortion}
c_\omega R^{-\kappa}|z-w|(|z|+|w|)^{\kappa-1}
\leq|\Phi(z)-\Phi(w)| \leq C_\omega R^{-\kappa}|z-w|(|z|+|w|)^{\kappa-1}.
\end{equation}
If one of $z,w$ is zero, then $|z|+|w|=|z-w|$ and
\[
 |\Phi(z)-\Phi(w)|=R^{-\kappa}|z-w|^\kappa
 =R^{-\kappa}|z-w|(|z|+|w|)^{\kappa-1}.
\]
Otherwise, by symmetry, we may assume $0<|z|\leq|w|$
and write $z=|z|(\cos\theta,\sin\theta)$,
$w=|w|(\cos\phi,\sin\phi)$, and $q:=|z|/|w|$.
Then
\begin{equation}\label{eq:power-map-quotient}
\frac{R^\kappa|\Phi(z)-\Phi(w)|}
{|z-w|\,|w|^{\kappa-1}}
=
\frac{|q^\kappa e^{i\kappa\theta}-e^{i\kappa\phi}|}
{|qe^{i\theta}-e^{i\phi}|}.
\end{equation}
For $0\leq q\leq1$ and $0\leq\theta,\phi\leq\omega$, the denominator on
the right of \eqref{eq:power-map-quotient} vanishes only when $q=1$ and
$\theta=\phi$. Near this diagonal, the quotient in \eqref{eq:power-map-quotient}
can be written as
\[
 \left|\frac{q^\kappa e^{i\kappa(\theta-\phi)}-1}
 {qe^{i(\theta-\phi)}-1}\right|\longrightarrow\kappa
 \qquad\text{as }q\to1,\quad\theta-\phi\to0,
\]
since the branch of $z^\kappa$ with $1^\kappa=1$ has derivative $\kappa$ at $1$.
Off this diagonal the numerator is positive since $0\leq\kappa\theta,\kappa\phi\leq\pi$,
so $q^\kappa e^{i\kappa\theta}=e^{i\kappa\phi}$ would force $q=1$ and $\theta=\phi$. The quotient thus extends to a positive
continuous function on $[0,1]\times[0,\omega]^2$, where it has a positive
minimum and a finite maximum.
The estimate \eqref{eq:power-map-distortion} now follows from
$|w|\leq|z|+|w|\leq2|w|$.

Since $\Phi$ is holomorphic,
\[
\Phi^{(k)}(z)=R^{-\kappa}\kappa(\kappa-1)\cdots(\kappa-k+1)z^{\kappa-k},
\qquad k=1,2,3.
\]
For $a,b\geq0$ with $a+b=k$, we have
$\partial_{x_1}^a\partial_{x_2}^b\Phi(x)=i^b\Phi^{(k)}(x)$.

From the formula for $\Phi^{(k)}$ and \eqref{eq:power-map-distortion} we obtain
\begin{equation}\label{eq:sector-power-map-bounds}
\begin{gathered}
 |D^k\Phi(x)|\leq C_\Omega r^{\kappa-k},\qquad k=1,2,3,\\
 c_\Omega |x-y|(r+s)^{\kappa-1}
 \leq|\Phi(x)-\Phi(y)|\leq C_\Omega |x-y|(r+s)^{\kappa-1}.
\end{gathered}
\end{equation}
We denote the logarithm in \eqref{eq:sector-log-derivatives} by
$H(\xi,w)$ and estimate the derivatives of $H(\Phi(x),\Phi(y))$.
When $\omega=\pi$, we have $\xi=x/R$ and $w=y/R$, so that
$\partial_{x_i}=R^{-1}\partial_{\xi_i}$ and
$\partial_{y_i}=R^{-1}\partial_{w_i}$ on this composition.
Since $|\xi-w|=|x-y|/R$, it follows from \eqref{eq:sector-log-derivatives} that
\[
 |D_x^m D_y^n[H(\Phi(x),\Phi(y))]|
 = R^{-m-n}|D_\xi^m D_w^n H(\xi,w)|
 \le C |x-y|^{-m-n}.
\]

When $\omega\ne\pi$, higher derivatives of $\Phi$ also occur.
For instance, differentiating twice in $x$ yields
\[
 D_x^2[H(\Phi(x),\Phi(y))]
 =D_\xi^2 H(\xi,w)[D\Phi(x),D\Phi(x)]
  +D_\xi H(\xi,w)D^2\Phi(x).
\]
More generally, each differentiation in $x$ either acts on $H$ through $\xi=\Phi(x)$,
introducing a factor $D\Phi(x)$, or raises the order of a derivative
of $\Phi$ already present at $x$. The same applies to $y$ and $w=\Phi(y)$.
Thus, in $D_x^mD_y^n[H(\Phi(x),\Phi(y))]$, each term involving
$D_\xi^kD_w^\ell H(\xi,w)$ contains factors
\[
 D^{a_1}\Phi(x),\ldots,D^{a_k}\Phi(x),\qquad
 D^{b_1}\Phi(y),\ldots,D^{b_\ell}\Phi(y),
 \qquad \sum_{i=1}^k a_i=m,\quad \sum_{j=1}^\ell b_j=n,
\]
where each order is positive. It follows from
\eqref{eq:sector-power-map-bounds} that
\[
 \prod_{i=1}^k |D^{a_i}\Phi(x)|\le C_\Omega r^{k\kappa-m},
 \qquad
 \prod_{j=1}^\ell |D^{b_j}\Phi(y)|\le C_\Omega s^{\ell\kappa-n}.
\]
Here an empty product equals one. By \eqref{eq:sector-log-derivatives}
we have $|D_\xi^kD_w^\ell H(\xi,w)|\le C|\Phi(x)-\Phi(y)|^{-k-\ell}$.
It follows from the lower bound in \eqref{eq:sector-power-map-bounds}
that each term is bounded by
\begin{equation}\label{eq:chain-rule-scaled-term}
 \thinmuskip=2mu \medmuskip=1.5mu \thickmuskip=3mu
 C\frac{r^{k\kappa-m}s^{\ell\kappa-n}}
 {|x-y|^{k+\ell}(r+s)^{(\kappa-1)(k+\ell)}}
 =C |x-y|^{-m-n}
 \left(\frac{|x-y|}{r+s}\right)^{m+n-k-\ell}
 \left(\frac{r}{r+s}\right)^{k\kappa-m}
 \left(\frac{s}{r+s}\right)^{\ell\kappa-n}.
\end{equation}

To see when the corner weights are needed, we compare $|x-y|$ with $r+s$.
If $|x-y|<(r+s)/4$, then $|r-s|\leq |x-y|$ implies
$3/8<r/(r+s),\,s/(r+s)<5/8$. Since $k+\ell\leq m+n$,
\eqref{eq:chain-rule-scaled-term} is bounded by $C|x-y|^{-m-n}$.

If $|x-y|\geq(r+s)/4$, then $|x-y|\leq r+s\leq4|x-y|$.
For $m>0$ we have $k\geq1$, so by \eqref{eq:sector-green-weight},
\[
 \left(\frac{r}{r+s}\right)^{k\kappa-m}
 \leq
 \begin{cases}
 1, & \kappa\geq m,\\
 ((r+s)/r)^{m-\kappa}, & \kappa<m
 \end{cases}
 \leq C\W_m(x,|x-y|).
\]
For $m=0$, the left-hand side is one.
Similarly, $(s/(r+s))^{\ell\kappa-n}\leq C\W_n(y,|x-y|)$.
Since $|x-y|/(r+s)\leq1$, we conclude that
\eqref{eq:chain-rule-scaled-term} is at most
$C|x-y|^{-m-n}\W_m(x,|x-y|)\W_n(y,|x-y|)$.
	The derivative of the logarithmic expression contains only
	finitely many such terms, so their sum satisfies
	\eqref{eq:green-mixed-derivative-estimate}.

The quadratic polynomial in \eqref{eq:four-image-formula}
has bounded derivatives of orders one through three.
Since $|x-y|\leq1$ and $\W_m,\W_n\geq1$, its derivatives obey
the same bound as those of the logarithm. We have thus proved
\eqref{eq:green-mixed-derivative-estimate}.

To estimate $|G(x,y)|$, we combine
$|x-y|\leq r+s\leq2R$ with \eqref{eq:sector-power-map-bounds} to obtain
\begin{equation}\label{eq:sector-power-map-lower-bound}
|\Phi(x)-\Phi(y)|
\geq c_\Omega |x-y|^{\max\{1,\kappa\}}.
\end{equation}
By \eqref{eq:sector-log-factor-bounds}
and \eqref{eq:sector-power-map-lower-bound},
the four moduli in \eqref{eq:sector-log-moduli}
lie between $c_\Omega |x-y|^{\max\{1,\kappa\}}$ and $2$.
The logarithm of their product is therefore bounded
in absolute value by $C_\Omega\bigl(1+\bigl|\log|x-y|\bigr|\bigr)$.
Since $\omega^{-1}((|x|^2+|y|^2)/(2R^2)-3/4)$
is bounded on $\Omega\times\Omega$,
we deduce from \eqref{eq:four-image-formula} the bound
\eqref{eq:green-zero-order-estimate}.

Away from the diagonal, the Green function $G$ and its derivatives
are continuous up to $\partial\Omega\setminus\mathcal V$.
When $\omega=\pi$, continuity at the origin follows directly from
\eqref{eq:four-image-formula}, since $\Phi$ is linear.
Taking limits from within $\Omega$, we extend
\eqref{eq:green-zero-order-estimate} and
\eqref{eq:green-mixed-derivative-estimate} to distinct
$x,y\in\overline\Omega\setminus\mathcal V$.
\end{proof}

For distinct $x_1,x_2\in\Omega$, set
\[
 \rho:=|x_1-x_2|,\qquad \overline x:=\frac{x_1+x_2}{2}.
\]
We use the same notation for the pair $(x,z)$.
The midpoint $\overline x$ may lie outside $\Omega$.
To compare the Green functions with poles at $x_1$ and $x_2$, we integrate
derivatives of $G$ in the first variable along a curve in $\Omega$
joining the two poles.
In the following lemma we bound the length of the curve and
the integral of $\W_1$ along it. The proof is in
Appendix~\ref{app:auxiliary-proofs}.

\begin{lemma}\label{lem:pole-curves}
Let $\Omega$ be a bounded circular sector of diameter one. 
	There exist constants $\rho_\Omega>0$ and $C_\Omega>0$ such that any distinct
	$x_1,x_2\in\Omega$ with
	$\rho<\rho_\Omega$
	can be joined by a piecewise smooth curve
	$\gamma\subset\Omega$ of length at most $C_\Omega\rho$ satisfying
	\begin{equation}\label{eq:pole-curve-geometry}
	|z-\overline x|\leq C_\Omega\rho,
	\qquad z\in\gamma.
	\end{equation}
	For every $\delta$ with $4\rho\leq \delta\leq1$,
	\begin{equation}\label{eq:pole-curve-weighted}
	\int_\gamma\W_1(z,\delta)\dd s_z
	\leq C_\Omega\min\left\{
	\delta,\,
	\rho\bigl[\W_1(x_1,\delta)+\W_1(x_2,\delta)\bigr]
	\right\},
	\end{equation}
	where $\dd s_z$ denotes arc length along $\gamma$.
\end{lemma}

The integral bound in Lemma~\ref{lem:pole-curves} yields estimates for
$G(x_1,y)-G(x_2,y)$ and its derivatives when $y$ is far from both poles.

\begin{proposition}\label{prop:green-pole-difference}
Let $\Omega$ be a bounded circular sector of diameter one.
	There exist constants $C_\Omega>0$ and $L_\Omega\geq4$ such that for distinct
	$x_1,x_2\in\Omega$ and
	$y\in\Omega\setminus\{x_1,x_2\}$ with
	$|y-\overline x|\geq L_\Omega\rho$, and for $\ell=0,1,2$,
	\begin{equation}\label{eq:pole-difference-minimum-bound}
 \thinmuskip=2.5mu \medmuskip=2mu \thickmuskip=3mu
 \bigl|D_y^\ell\bigl(G(x_1,y)-G(x_2,y)\bigr)\bigr|
 \leq C_\Omega |y-\overline x|^{-\ell}\W_\ell(y,|y-\overline x|)
 \min\left\{1,\frac{\rho}{|y-\overline x|}
 \sum_{i=1}^2\W_1(x_i,|y-\overline x|)\right\}.
	\end{equation}
\end{proposition}

\begin{proof}
	By the triangle inequality, one can bound $|D_y^\ell\bigl(G(x_1,y)-G(x_2,y)\bigr)|$
	by applying \eqref{eq:green-zero-order-estimate}--\eqref{eq:green-mixed-derivative-estimate}
	separately at the two poles.
	To gain a factor of $\rho$ when $|y-\overline x|\geq L_\Omega\rho$,
	we integrate the derivative in the first variable along a curve joining the poles.
	Since
	\[
	|y-\overline x|=\left|\frac{(y-x_1)+(y-x_2)}2\right|
	\leq\frac{|y-x_1|+|y-x_2|}{2}\leq1,
	\]
	taking $L_\Omega>\rho_\Omega^{-1}$ ensures $\rho<\rho_\Omega$,
	where $\rho_\Omega$ is the constant in Lemma~\ref{lem:pole-curves}.
	Let $\gamma$ be the curve supplied by that lemma.
	If $L_\Omega$ also exceeds twice the constant in \eqref{eq:pole-curve-geometry},
	then $|z-\overline x|\leq |y-\overline x|/2$ on $\gamma$,
	so by the triangle inequality
	\begin{equation}\label{eq:pole-curve-distance-comparison}
	|y-\overline x|/2\leq|y-z|\leq3|y-\overline x|/2,
	\qquad z\in\gamma.
	\end{equation}
	In particular, $y\notin\gamma$.

	By \eqref{eq:sector-green-weight}
	and \eqref{eq:pole-curve-distance-comparison},
	the weights
	$\W_1(z,|y-z|)$ and $\W_\ell(y,|y-z|)$
	are bounded by constant multiples of
	$\W_1(z,|y-\overline x|)$ and $\W_\ell(y,|y-\overline x|)$, respectively.
For $\ell=0,1,2$, integrating
$\nabla_zD_y^\ell G(z,y)$ along $\gamma$
and applying \eqref{eq:green-mixed-derivative-estimate}
with total derivative order $1+\ell\leq3$, we obtain
	\begin{equation}\label{eq:pole-difference-curve-integral}
 \bigl|D_y^\ell\bigl(G(x_1,y)-G(x_2,y)\bigr)\bigr|
	\leq C_\Omega |y-\overline x|^{-\ell-1}\W_\ell(y,|y-\overline x|)
	\int_\gamma\W_1(z,|y-\overline x|)\dd s_z.
	\end{equation}
	Since $4\rho\leq |y-\overline x|\leq1$, we may take $\delta=|y-\overline x|$
	in \eqref{eq:pole-curve-weighted}. Substitution into
	\eqref{eq:pole-difference-curve-integral} yields \eqref{eq:pole-difference-minimum-bound}.
\end{proof}

We next extend $G(x,y)$ to vertex poles by taking
limits as $x\in \Omega$ approaches a vertex.

\begin{proposition}\label{prop:vertex-kernel}
Let $\Omega$ be a bounded circular sector of diameter one.
	For each $v\in\mathcal V$, there is a function $G(v,\cdot)$ such that
	for every compact $K\subset\overline\Omega\setminus\mathcal V$,
	\[
	\lim_{\substack{x\to v\\x\in\Omega}}\sup_{y\in K}
	\bigl|D_y^\ell G(x,y)-D_y^\ell G(v,y)\bigr|=0,\qquad \ell=0,1,2.
	\]
	If $\omega\ne\pi$, then
	\begin{equation}\label{eq:sector-origin-kernel}
	G(0,y)=\frac1\omega
	\bigg(\frac{|y|^2}{2R^2}-\log\frac{|y|}{R}-\frac34\bigg).
	\end{equation}
	 At the outer vertices $v_\pm$,
	\begin{equation}\label{eq:sector-outer-kernels}
	G(v_\pm,y)=\frac1\omega
	\bigg(\frac{|y|^2}{2R^2}-\frac14\bigg)
	-\frac2\pi\log|\Phi(y)\mp1|.
	\end{equation}
	For every $v\in\mathcal V$,
	$\int_\Omega G(v,y)\dd y=0$, and
	\begin{equation}\label{eq:vertex-logarithm}
	G(v,y)=-\frac{\kappa(v)}\pi\log|y-v|+O(1),
	\qquad y\to v,\quad y\in\Omega.
	\end{equation}
	There exists $C_\Omega>0$ such that, for $\ell=1,2$,
	\begin{equation}\label{eq:vertex-green-derivatives}
	|D_y^\ell G(v,y)|
	\leq C_\Omega|y-v|^{-\ell}
	\W_\ell(y,|y-v|),
	\qquad y\in\Omega.
	\end{equation}
	
\end{proposition}
\begin{proof}
	We write $\xi=\Phi(x)$ and $w=\Phi(y)$. The product in
	\eqref{eq:four-image-formula} is continuous in $\xi$ and satisfies
	\[
	 |(w-\xi)(w-\overline\xi)(1-w\overline\xi)(1-w\xi)|
	 =
	 \begin{cases}
	    |w|^2, & \xi=0,\\
	    |w\mp1|^4, & \xi=\pm1.
	 \end{cases}
	\]
	When $\omega\ne\pi$ and $x\to0$, we have $\xi\to0$. Substituting
	$\log|w|=\kappa\log(|y|/R)$ and $\kappa/\pi=1/\omega$ in
	\eqref{eq:four-image-formula}, we obtain \eqref{eq:sector-origin-kernel}.
	The endpoint formula \eqref{eq:sector-outer-kernels} follows similarly,
	since $\xi\to\pm1$ and $|x|^2\to R^2$ as $x\to v_\pm$.

	Let
	$K\subset\overline\Omega\setminus\mathcal V$ be compact.
	The four moduli in
	\eqref{eq:sector-log-moduli}
	remain bounded away from zero on $K$
	as $x$ approaches a genuine vertex.
	Since $\Phi$ is smooth near $K$,
	we may differentiate \eqref{eq:four-image-formula}
	in $y$. These derivatives converge uniformly
	through order two.

	To verify that $\int_\Omega G(b,y)\dd y=0$,
	let $b\in\mathcal V$.
	For $0<\delta<1/4$ and $x\in\Omega\cap B_\delta(b)$,
	we use $B_{2\delta}(b)\subset B_{3\delta}(x)$
	and \eqref{eq:green-zero-order-estimate} to obtain
	\begin{equation}\label{eq:vertex-kernel-local-mass}
	\int_{\Omega\cap B_{2\delta}(b)}|G(x,y)|\dd y
	\leq C_\Omega\delta^2(1+|\log\delta|).
	\end{equation}
	For fixed $\delta$, the estimate \eqref{eq:vertex-kernel-local-mass}
	holds with $G(b,y)$ in place of $G(x,y)$ by Fatou's lemma as
	$x\to b$ in $\Omega$.
	On $\Omega\setminus B_{2\delta}(b)$,
	we have $|x-y|\geq\delta$. By
	\eqref{eq:green-zero-order-estimate}, $|G(x,y)|$ is bounded uniformly in
	$x\in\Omega\cap B_\delta(b)$.
	Consequently, by dominated convergence,
	\[
	\int_{\Omega\setminus B_{2\delta}(b)}
	|G(x,y)-G(b,y)|\dd y\longrightarrow0.
	\]
	By \eqref{eq:vertex-kernel-local-mass}, the integral over
	$\Omega\cap B_{2\delta}(b)$ is at most $2C_\Omega\delta^2(1+|\log\delta|)$.
	As $\delta\to0$, we conclude
	\begin{equation}\label{eq:vertex-kernel-L1-convergence}
	G(x,\cdot)\longrightarrow G(b,\cdot)
	\quad\text{in }L^1(\Omega)
	\quad\text{as }x\to b,\quad x\in\Omega.
	\end{equation}
	By \eqref{eq:vertex-kernel-L1-convergence}, the normalization
	\eqref{eq:nor} passes to the limit, so $\int_\Omega G(b,y)\dd y=0$.

	At the sector origin when $\omega\ne\pi$,
	\eqref{eq:vertex-logarithm}
	follows directly from
	\eqref{eq:sector-origin-kernel}.
	At either outer vertex,
	$\Phi(v_\pm)=\pm1$ and $|\Phi'(v_\pm)|=\kappa/R>0$.
	By the inverse function theorem and continuity of $\Phi'$,
	there are constants $c_\Omega,C_\Omega>0$ such that
	\[
	c_\Omega|y-v_\pm|\leq|\Phi(y)\mp1|
	\leq C_\Omega|y-v_\pm|
	\]
	for $y$ sufficiently close to $v_\pm$.
	Since $\kappa(v_\pm)=2$, the expansion \eqref{eq:vertex-logarithm}
	at the outer vertices follows from this comparison and
	\eqref{eq:sector-outer-kernels}.

	Finally, we fix $v\in\mathcal V$, $y\in\Omega$, and $\ell=1,2$.
	By \eqref{eq:green-mixed-derivative-estimate}
	with $m=0$ and $n=\ell$,
	\[
	|D_y^\ell G(x,y)|
	\leq C_\Omega|x-y|^{-\ell}
	\W_\ell(y,|x-y|).
	\]
	As $x\to v$, the left-hand side converges
	to $|D_y^\ell G(v,y)|$ by the derivative
	convergence established above.
	On the right-hand side,
	$|x-y|\to|v-y|>0$, and
	$\W_\ell(y,\cdot)$ is continuous by
	\eqref{eq:sector-green-weight}.
	The estimate \eqref{eq:vertex-green-derivatives} follows in the limit.
\end{proof}

When the pole is separated from a vertex, we shall need an
integral estimate for the Hessian of the Green function near
that vertex.

\begin{lemma}\label{lem:other-corner-hessian}
Let $\Omega$ be a bounded circular sector of diameter one,
and fix $a\in\mathcal V$ and $\delta>0$.
	There exist $\varepsilon_0=\varepsilon_0(\Omega,\delta)>0$ and
	$C_{\Omega,\delta}>0$ such that
	for $0<\varepsilon<\varepsilon_0$ and $x\in\Omega$
	with $|x-a|\geq\delta$,
	\begin{equation}\label{eq:other-corner-integral}
	\int_{\Omega\cap B_\varepsilon(a)}
	|D_y^2G(x,y)|\dd y
	\leq C_{\Omega,\delta}
	\varepsilon^{\min\{\kappa(a),2\}}.
	\end{equation}
	The estimate also holds for a vertex pole $x=v\in\mathcal V$
	with $|v-a|\geq\delta$.
\end{lemma}

\begin{proof}
	We choose $\varepsilon_0<\min\{1,\delta/2\}$
	small enough that $B_{\varepsilon_0}(a)$
	remains a positive distance from every other vertex.
	For $y\in\Omega\cap B_{\varepsilon_0}(a)$
	and $|x-a|\geq\delta$, we have
	$|x-y|\geq\delta/2$.
	Applying \eqref{eq:green-mixed-derivative-estimate}
	with $m=0$ and $n=2$, and expanding $\W_2$
	by \eqref{eq:sector-green-weight}, we obtain
	\begin{equation}\label{eq:other-corner-pointwise}
	|D_y^2G(x,y)|
	\leq C_{\Omega,\delta}
	\begin{cases}
	1+|y-a|^{\kappa(a)-2}, & \kappa(a)<2,\\
	1, & \kappa(a)\geq2.
	\end{cases}
	\end{equation}
	The terms associated with the other vertices
	are bounded because their distances from
	$B_{\varepsilon_0}(a)$ have positive lower bounds.
	For a vertex pole $v$ with $|v-a|\geq\delta$,
	we deduce from \eqref{eq:vertex-green-derivatives} the same bound
	\eqref{eq:other-corner-pointwise} with $x=v$.

	Suppose $\kappa(a)<2$, which can occur only at $a=0$. We integrate
	\eqref{eq:other-corner-pointwise}
	over $\Omega\cap B_\varepsilon(a)$
	in polar coordinates centered at $a$ and obtain
	\[
	\int_{\Omega\cap B_\varepsilon(a)}
	|D_y^2G(x,y)|\dd y
	\leq C_{\Omega,\delta}
	\int_0^\varepsilon(1+r^{\kappa(a)-2})r\dd r
	\leq C_{\Omega,\delta}
	(\varepsilon^2+\varepsilon^{\kappa(a)}).
	\]
	Since $\varepsilon<1$, this is bounded by
	$C_{\Omega,\delta}\varepsilon^{\kappa(a)}$.
	For $\kappa(a)\geq2$, we use
	\eqref{eq:other-corner-pointwise}
	and $|\Omega\cap B_\varepsilon(a)|
	\leq\pi\varepsilon^2$ to obtain the bound $C_{\Omega,\delta}\varepsilon^2$.
	Thus \eqref{eq:other-corner-integral} holds in both cases.
\end{proof}

We also need the following bounds for the integrals of $\W_2$ over disks
and annuli, proved in Appendix~\ref{app:auxiliary-proofs}.

\begin{lemma}\label{lem:weight-integrals}
Let $\Omega$ be a bounded circular sector of diameter one.
	For every $x_0\in\mathbb R^2$ and $0<r\leq1$,
	\begin{equation}\label{eq:weight-mass}
	\int_{\Omega\cap B_r(x_0)}
	\W_2(y,|y-x_0|)\dd y
	\leq C_\Omega r^2.
	\end{equation}
	For every $0<\alpha<1$, $x\in\Omega$, and $0<r\leq1$,
	\begin{equation}\label{eq:pole-integral}
	\int_{\Omega\cap B_r(x)}
	|y-x|^{\alpha-2}\W_2(y,|y-x|)\dd y
	\leq C_{\Omega,\alpha}r^\alpha.
	\end{equation}
	Moreover, for every $x_0\in\mathbb R^2$, $0<a<1$,
	and exponent $b>0$,
	\begin{equation}\label{eq:hardy-integral}
	\int_{\Omega\cap\{a\leq|y-x_0|\leq1\}}
	|y-x_0|^{-b}\W_2(y,|y-x_0|)\dd y
	\leq C_{\Omega,b}
	\left(1+\int_a^1 r^{1-b}\dd r\right).
	\end{equation}
\end{lemma}

\subsection{The pressure identity}\label{subsec:duality}\label{subsec:sector-neumann}

For a sector of arbitrary diameter, we determine the pressure from
the weak momentum equation. To this end, we approximate the gradients
of Neumann potentials by smooth tangent test fields.

An integrable function on $\Omega$ has zero mean if its integral
over $\Omega$ is zero. For $1\leq q\leq\infty$, we write
\[
 L^q_0(\Omega):=
 \left\{f\in L^q(\Omega):\int_\Omega f\dd x=0\right\},
 \qquad
 \Ccz(\Omega):=
 \left\{g\in C_c^\infty(\Omega):\int_\Omega g\dd x=0\right\}.
\]
For $f\in L^{4/3}_0(\Omega)$, the \emph{Neumann potential} is
\begin{equation}\label{eq:kernel-neumann-inverse}
\N f(x):=\int_\Omega G(x,y)f(y)\,\dd y,\qquad x\in\Omega.
\end{equation}
For each $x\in\Omega$, it follows from \eqref{con:pole} that
$G(x,\cdot)\in W^{1,4/3}(\Omega)$ and hence $G(x,\cdot)\in L^4(\Omega)$.
The integral converges absolutely by H\"older's inequality. We next identify
$\N f$ as the Neumann solution and estimate its $W^{2,4/3}(\Omega)$ norm.

\begin{lemma}\label{lem:neumann-inverse}
Let $\Omega$ be a bounded circular sector.
For each $f\in L^{4/3}_0(\Omega)$, the Neumann potential $\N f$
is the unique mean-zero function in $H^1(\Omega)$ satisfying
\begin{equation}\label{eq:variational-neumann}
\int_\Omega\nabla\N f\cdot\nabla\psi\,\dd x
=\int_\Omega f\psi\,\dd x
\qquad\text{for every }\psi\in H^1(\Omega).
\end{equation}
Moreover, $\N f$ belongs to $W^{2,4/3}(\Omega)$ and satisfies
\begin{equation}\label{eq:neumann-shift}
\|\N f\|_{W^{2,4/3}(\Omega)}
\leq C_\Omega\|f\|_{L^{4/3}(\Omega)}.
\end{equation}
In particular, $-\Delta\N f=f$ in $\mathcal D'(\Omega)$ and
$\nabla\N f\cdot\nu=0$ a.e. on $\partial\Omega$,
where the boundary value is the Sobolev trace of $\nabla\N f$.
\end{lemma}
\begin{proof}
Let $f\in L_0^{4/3}(\Omega)$. On the closed subspace of
zero-mean functions in $H^1(\Omega)$, the
bilinear form
\[
(\phi,\psi)\longmapsto
\int_\Omega\nabla \phi\cdot\nabla\psi\,\dd x
\]
is continuous by the Cauchy--Schwarz inequality
and coercive by Poincar\'e's inequality.
For the linear functional
$\psi\mapsto\int_\Omega f\psi\,\dd x$,
one has
\[
\left|\int_\Omega f\psi\,\dd x\right|
\leq
\|f\|_{L^{4/3}(\Omega)}\|\psi\|_{L^4(\Omega)}
\leq
C_\Omega\|f\|_{L^{4/3}(\Omega)}\|\psi\|_{H^1(\Omega)},
\]
by H\"older's inequality and the embedding
$H^1(\Omega)\hookrightarrow L^4(\Omega)$.
We may thus apply the Lax--Milgram theorem to obtain
a unique zero-mean $w\in H^1(\Omega)$ satisfying
\[
\int_\Omega\nabla w\cdot\nabla\psi\,\dd x
=\int_\Omega f\psi\,\dd x
\qquad\text{for every zero-mean }\psi\in H^1(\Omega).
\]
The solution satisfies
\[
\|w\|_{H^1(\Omega)}
\leq C_\Omega\|f\|_{L^{4/3}(\Omega)}.
\]
Since $\int_\Omega f\dd x=0$, subtracting
$|\Omega|^{-1}\int_\Omega\psi\dd x$ from an arbitrary
$\psi\in H^1(\Omega)$ leaves both sides of the variational identity for $w$
unchanged. Thus the identity holds for every $\psi\in H^1(\Omega)$.

We first establish $W^{2,4/3}$ regularity at the origin
when $\omega\ne\pi$. For the exponent $4/3$ we have
$2-2/(4/3)=1/2<\kappa$ for every $0<\omega<2\pi$,
as required by the corner estimate below.
Let $\Sigma$ be the infinite sector with vertex at the origin
and opening angle $\omega$.
We choose $\rho>0$ so that
\[
\Omega\cap B_{2\rho}(0)
=
\Sigma\cap B_{2\rho}(0),
\]
and take $\chi\in C_c^\infty(B_{2\rho}(0))$
radial about the origin and equal to one on $B_\rho(0)$.
Since $\nabla\chi$ is tangent to both incident sides,
$\partial_\nu\chi=0$ there.
For every $\psi\in H^1(\Omega)$, the variational identity for $w$
with test function $\chi\psi$ reads
\[
\int_\Omega\chi\nabla w\cdot\nabla\psi\,\dd x
=
\int_\Omega\chi f\psi\,\dd x
-
\int_\Omega\psi\nabla w\cdot\nabla\chi\,\dd x.
\]
We expand $\nabla(\chi w)$ and integrate the term
$w\nabla\chi\cdot\nabla\psi$ by parts. Since $\partial_\nu\chi=0$,
\begin{equation}\label{eq:localized-neumann}
\int_\Omega\nabla(\chi w)\cdot\nabla\psi\,\dd x
=
\int_\Omega
\bigl(\chi f-2\nabla\chi\cdot\nabla w-(\Delta\chi)w\bigr)
\psi\,\dd x.
\end{equation}
We extend $\chi w$ by zero to
$\Sigma\setminus B_{2\rho}(0)$.
Since $\chi$ vanishes near the boundary of the ball,
the extension belongs to $H^1(\Sigma)$ and has
compact support in $\overline{\Sigma}$.
For every $\psi\in H^1(\Sigma)$, the restriction to $\Omega$ is
an admissible test in \eqref{eq:localized-neumann}. Since both integrands
vanish outside $B_{2\rho}(0)$, the same identity holds with
the integrals over $\Sigma$ and the source term
\begin{equation}\label{eq:localized-source}
\chi f-2\nabla\chi\cdot\nabla w-(\Delta\chi)w,
\end{equation}
extended by zero outside $B_{2\rho}(0)$.
By the smoothness of $\chi$ and H\"older's inequality,
\[
\|\chi f-2\nabla\chi\cdot\nabla w-(\Delta\chi)w\|_{L^{4/3}(\Sigma)}
\le C
\bigl(\|f\|_{L^{4/3}(\Omega)}+\|w\|_{H^1(\Omega)}\bigr).
\]

To apply Dauge's corner regularity theorem~\cite[Theorem~6.4]{Dauge1992}
(see Lemma~\ref{lem:dauge-regularity}) to $\chi w$ on $\Sigma$,
we verify its two hypotheses.
For condition (i), the closure of the annulus
$\{x\in\Sigma:1/2<|x|<2\}$ is covered by
finitely many interior balls and balls meeting only
one straight side, all contained in
$\{x:1/4<|x|<4\}$.
On the interior balls we apply the usual interior elliptic estimates.
On the remaining balls we first reflect the solution and source evenly
across the Neumann side and then apply the same estimates.
The annular estimate \eqref{eq:dauge-annular-estimate} on $\Sigma$
follows by summing over the finite cover.
For condition (ii), Dauge's description of the exceptional exponents
\cite[Section~3]{Dauge1992} (see Lemma~\ref{app:lem:dauge-sector-spectrum})
applies since $\pi/\omega>1/2$. Indeed, the strip
$0\leq\operatorname{Re}\lambda\leq1/2$ contains no nonzero integer
multiple of $\pi/\omega$. Applying the corner estimate to
\eqref{eq:localized-neumann} with source \eqref{eq:localized-source}
in $L^{4/3}(\Sigma)$, we conclude that $\chi w\in W^{2,4/3}(\Sigma)$
by Lemma~\ref{lem:dauge-regularity}.
Since $\chi=1$ on $B_\rho(0)$,
$w\in W^{2,4/3}(\Omega\cap B_\rho(0))$.

We next establish $W^{2,4/3}$ regularity near
the two endpoints where the circular arc meets the
radial sides. 
Let $v$ be either endpoint.
After a rotation, allowing a reflection if necessary,
the center of the sector is
the origin, $v=(R,0)$, and the domain lies locally
above the radial side through $v$, where $R$ is
the radius.
For sufficiently small $a>0$, we introduce the real coordinate map
\begin{equation}\label{eq:outer-corner-map}
\Psi(s,\theta):=Re^s(\cos \theta,\sin \theta).
\end{equation}
It maps $Q_a:=(-a,0)\times(0,a)$ onto a neighborhood
of $v$ within $\Omega$.
The sides $s=0$ and $\theta=0$ correspond to the
circular arc and the radial side, respectively.
Its inverse is
\[
s=\log\frac{|x|}{R},
\qquad \theta=\arctan\frac{x_2}{x_1},
\]
where the neighborhood is chosen so that $x_1>0$.
Both $\Psi$ and its inverse extend smoothly to
neighborhoods of the corresponding closures.
Differentiating explicitly, we find
\[
D\Psi(s,\theta)=Re^s
\begin{pmatrix}
\cos \theta&-\sin \theta\\
\sin \theta&\cos \theta
\end{pmatrix},
\qquad J(s,\theta):=\det D\Psi(s,\theta)=R^2e^{2s}.
\]
Thus $(D\Psi)^{\mathsf T}D\Psi=J I$ and $J(D\Psi)^{-1}(D\Psi)^{-\mathsf T}=I$.
Since $Re^s$ is bounded above and away from zero on $\overline{Q_a}$,
we have $w\circ\Psi\in H^1(Q_a)$ and $J(f\circ\Psi)\in L^{4/3}(Q_a)$.
Let $\eta\in C^\infty(\overline{Q_a})$ vanish near
the sides $s=-a$ and $\theta=a$.
Then $\eta\circ\Psi^{-1}$, extended by zero outside
$\Psi(Q_a)$, belongs to $H^1(\Omega)$.
By the chain rule and $J(D\Psi)^{-1}(D\Psi)^{-\mathsf T}=I$, we find
\[
\begin{aligned}
\int_{\Psi(Q_a)}
\nabla w\cdot\nabla(\eta\circ\Psi^{-1})\,\dd x &=\int_{Q_a}
\bigl((D\Psi)^{-\mathsf T}\nabla(w\circ\Psi)\bigr)
\cdot\bigl((D\Psi)^{-\mathsf T}\nabla\eta\bigr)
J\,\dd s\,\dd \theta\\
 &=\int_{Q_a}\nabla(w\circ\Psi)\cdot\nabla\eta\,\dd s\,\dd \theta.
\end{aligned}
\]
With $\eta\circ\Psi^{-1}$ as the test function,
the variational identity for $w$ becomes, after a change
of variables on the right-hand side,
\begin{equation}\label{eq:outer-corner-neumann}
\int_{Q_a}\nabla(w\circ\Psi)\cdot\nabla\eta
\,\dd s\,\dd \theta
=
\int_{Q_a}J(f\circ\Psi)\,\eta\,\dd s\,\dd \theta.
\end{equation}
Since $\eta$ need not vanish on $s=0$ or $\theta=0$,
\eqref{eq:outer-corner-neumann} includes the
homogeneous Neumann condition on both sides
in the variational sense.
On $(-a,a)^2$, define the even extensions
\[
 \widehat w(s,\theta):=(w\circ\Psi)(-|s|,|\theta|),\qquad
 \widehat f(s,\theta):=\bigl[J(f\circ\Psi)\bigr](-|s|,|\theta|).
\]
Then $\widehat w\in H^1((-a,a)^2)$ and $\widehat f\in L^{4/3}((-a,a)^2)$.
For any $\varphi\in C_c^\infty((-a,a)^2)$, take
\[
 \eta(s,\theta):=\varphi(s,\theta)+\varphi(-s,\theta)
 +\varphi(s,-\theta)+\varphi(-s,-\theta)
\]
in \eqref{eq:outer-corner-neumann}. This test function vanishes near
$s=-a$ and $\theta=a$. Changing variables in the reflected terms gives
\[
\int_{(-a,a)^2}\nabla\widehat w\cdot\nabla\varphi
\,\dd s\,\dd \theta
=
\int_{(-a,a)^2}\widehat f\,\varphi\,\dd s\,\dd \theta.
\]
Thus $-\Delta\widehat w=\widehat f$ in
$\mathcal D'((-a,a)^2)$.
Since $\widehat f\in L^{4/3}((-a,a)^2)$,
we deduce from interior elliptic regularity that
$\widehat w\in W^{2,4/3}((-a/2,a/2)^2)$.
Restricting to $Q_{a/2}$ and composing with
$\Psi^{-1}$, we obtain
$w\in W^{2,4/3}(\Psi(Q_{a/2}))$, as required near $v$.

In the interior, $w$ is locally $W^{2,4/3}$ by elliptic regularity.
At any point $x_0$ on an open straight boundary portion, including
the origin when $\omega=\pi$, we choose orthonormal coordinates
$x=x_0+s e_\tau+h e_{\rm in}$ so that the domain is locally
described by $h>0$. For small $a>0$, we define the even extensions on $(-a,a)^2$ by
\[
\widehat w(s,h)=w(x_0+s e_\tau+|h|e_{\rm in}),\qquad
\widehat f(s,h)=f(x_0+s e_\tau+|h|e_{\rm in}).
\]
For $\varphi\in C_c^\infty((-a,a)^2)$,
the variational identity for $w$, with
$\varphi(s,h)+\varphi(s,-h)$ as the test function in these coordinates, reads
\[
\int_{(-a,a)^2}\nabla\widehat w\cdot\nabla\varphi\,\dd s\,\dd h
=\int_{(-a,a)^2}\widehat f\varphi\,\dd s\,\dd h.
\]
Thus $-\Delta\widehat w=\widehat f$ in $(-a,a)^2$,
so by interior regularity
$\widehat w\in W^{2,4/3}((-a/2,a/2)^2)$.
Near a point in the interior of the circular arc,
we apply smooth-boundary regularity for the Neumann problem to obtain
$w\in W^{2,4/3}$ in a smaller neighborhood within $\Omega$.
Since the local estimates also hold near each genuine vertex, it follows
by a finite covering of $\overline\Omega$ that $w\in W^{2,4/3}(\Omega)$.
It remains to identify $w$ with the potential in
\eqref{eq:kernel-neumann-inverse}. For $x\in\Omega$, it follows from \eqref{con:pole} that
$G(x,\cdot)\in W^{1,4/3}(\Omega)\hookrightarrow L^4(\Omega)$.
By Sobolev embedding, we have $w\in W^{1,4}(\Omega)$ and
$W^{1,4}(\Omega)\hookrightarrow C^{0,1/2}(\overline\Omega)$.
We may therefore approximate $w$ in $W^{1,4}(\Omega)$ by smooth tests
in \eqref{eq:green-definition}, with convergence also at $x$.
Both sides of the variational identity for $w$ are continuous in the
$W^{1,4/3}(\Omega)$ norm of $\psi$. Indeed, $\nabla w\in L^4(\Omega)$ on the left,
and on the right $f\in L^{4/3}(\Omega)$ and
$W^{1,4/3}(\Omega)\hookrightarrow L^4(\Omega)$.
Approximating $G(x,\cdot)$ in this norm and using the zero mean of $w$, we obtain
\[
 w(x)=\int_\Omega\nabla_yG(x,y)\cdot\nabla w(y)\,\dd y
     =\int_\Omega G(x,y)f(y)\,\dd y=\N f(x).
\]
Thus $\N$ defines a linear map from
$L_0^{4/3}(\Omega)$ into $W^{2,4/3}(\Omega)$.
To prove \eqref{eq:neumann-shift}, we apply the
closed graph theorem.
Suppose that
\[
f_n\longrightarrow f
\quad\text{in }L_0^{4/3}(\Omega),
\qquad
\N f_n\longrightarrow w_*
\quad\text{in }W^{2,4/3}(\Omega).
\]
By the continuous embedding
$W^{2,4/3}(\Omega)\hookrightarrow H^1(\Omega)$, $\N f_n\to w_*$ also in
$H^1(\Omega)$.
In particular, $\int_\Omega w_*\,\dd x=0$.
For every $\psi\in H^1(\Omega)$, we may pass to the
limit in \eqref{eq:variational-neumann} to find
\[
\int_\Omega\nabla w_*\cdot\nabla\psi\,\dd x
=
\int_\Omega f\psi\,\dd x,
\]
where convergence on the right follows from
$\psi\in L^4(\Omega)$.
By uniqueness of the zero-mean solution  proved above,
$w_*=\N f$.
Thus $\N$ has a closed graph and is bounded
by the closed graph theorem, proving
\eqref{eq:neumann-shift}.

For $\psi\in C_c^\infty(\Omega)$, the identity
\eqref{eq:variational-neumann} is the distributional formulation of
$-\Delta\N f=f$ in $\mathcal D'(\Omega)$.
Since $\nabla\N f\in W^{1,4/3}(\Omega;\mathbb R^2)$,
its Sobolev trace belongs to
$L^1(\partial\Omega;\mathbb R^2)$.
For every $\psi\in C^\infty(\overline\Omega)$,
we apply Green's formula and \eqref{eq:variational-neumann} to obtain
\[
\int_{\partial\Omega}
(\nabla\N f\cdot\nu)\psi\,\dd S
=
\int_\Omega\nabla\N f\cdot\nabla\psi\,\dd x
+\int_\Omega(\Delta\N f)\psi\,\dd x
=0.
\]
On any open smooth boundary portion whose closure
avoids the vertices, every compactly supported
smooth boundary function extends to a function
in $C^\infty(\overline\Omega)$ supported near
that portion.
Using these extensions as test functions in the
boundary integral, we conclude that
$\nabla\N f\cdot\nu=0$ a.e. on
$\partial\Omega\setminus\mathcal V$.
Since $\mathcal V$ is finite, $\nabla\N f\cdot\nu=0$ a.e. on $\partial\Omega$.
\end{proof}

To test the momentum equation with $\nabla\N g$, we first examine
the behavior of $\N g$ at the origin. For $g\in\Ccz(\Omega)$,
it follows from Lemma~\ref{lem:neumann-inverse} that $\N g$ solves
the homogeneous Neumann problem near the boundary, since $g$ has
compact support in $\Omega$. We can therefore apply the following
local expansion.

\begin{lemma}\label{lem:potential-expansion}
Let $0<2\rho\le R$ and $w\in H^1(\Omega\cap B_{2\rho}(0))$.
Suppose that
\[
 \int_{\Omega\cap B_{2\rho}(0)}
 \nabla w\cdot\nabla\psi\,\dd x=0
\]
for every $\psi\in H^1(\Omega\cap B_{2\rho}(0))$ vanishing near
$|x|=2\rho$. Then there are coefficients $a$ and $b_m$, $m\ge1$, such that
\begin{equation}\label{eq:potential-expansion}
 w(r,\theta)=a+\sum_{m=1}^\infty b_m r^{m\kappa}\cos(m\kappa\theta),
 \qquad 0<r<2\rho,\quad 0\le\theta\le\omega .
\end{equation}
The series can be differentiated term by term away from the origin, and
\begin{equation}\label{eq:potential-corner-estimate}
 |D^\ell(w-a)(x)|\le C_\omega\rho^{-\kappa}
 \|w(3\rho/2,\cdot)\|_{L^2(0,\omega)}r^{\kappa-\ell},
 \qquad 0<r<\rho,\quad \ell=0,1,2,3.
\end{equation}
In particular, these conclusions apply to $w=\N g$ when $g\in\Ccz(\Omega)$
and $B_{2\rho}(0)$ is disjoint from $\operatorname{supp}g$.
The potential $\N g$ extends smoothly across each point of
$\partial\Omega\setminus\{0\}$ and, when $\omega=\pi$, across the origin.
\end{lemma}
\begin{proof}
		Away from the origin, the even reflection of $w$ across either
		radial side is harmonic. Thus $w$ is smooth up to both sides.
		We define the angular Fourier coefficients by
		\[
		w_0(r):=\frac1{\omega}
		\int_0^{\omega}w(r,\theta)\,\dd\theta,
		\qquad
		w_m(r):=\frac2{\omega}
		\int_0^{\omega}w(r,\theta)
		\cos(m\kappa\theta)\,\dd\theta,
		\quad m\geq1.
		\]
		For $\eta\in C_c^\infty((0,2\rho))$ and $m\ge0$, we substitute
		$\eta(r)\cos(m\kappa\theta)$ into the local Neumann equation
		and integrate by parts in $\theta$ to obtain
		\[
		\int_0^{2\rho}
		\left(
		rw_m'(r)\eta'(r)
		+\frac{(m\kappa)^2}{r}w_m(r)\eta(r)
		\right)\dd r=0,
		\qquad m\geq0.
		\]
		Thus the angular Fourier coefficient $w_m$ satisfies
		\[
		w_m''+\frac1rw_m'
		-\frac{(m\kappa)^2}{r^2}w_m=0
		\qquad\text{on }(0,2\rho).
		\]
		Hence there are constants $a$, $b_m$ and
		$c_m$ such that
		\[
		w_0(r)=a+c_0\log r,
		\qquad
		w_m(r)=b_m r^{m\kappa}
		+c_m r^{-m\kappa},
		\quad m\geq1.
		\]		
		Since $w\in H^1(\Omega\cap B_{2\rho}(0))$, the Cauchy--Schwarz
		inequality in $\theta$ yields
		\[
		\int_0^{2\rho}|w_m'(r)|^2r\,\dd r<\infty
		\qquad\text{for every }m\geq0.
		\]
		For $m=0$, this excludes the logarithmic term,
		since its radial derivative is $c_0/r$.
		For $m\geq1$, if $c_m\ne0$, then for all
		sufficiently small $r>0$,
		\[
		|w_m'(r)|^2r
		\geq \frac14(m\kappa)^2|c_m|^2
		r^{-2m\kappa-1},
		\]
		contradicting the integrability established above.
		Thus $c_m=0$ for every $m\geq0$.
		By completeness of the cosine basis,
		\eqref{eq:potential-expansion} holds with convergence
		in $L^2((0,\omega))$ for each fixed
		$0<r<2\rho$.

	For $0<s<2\rho$, the same inequality applied to $w_m(s)$ yields
	\[
	|b_m|s^{m\kappa}=|w_m(s)|
	\leq \left(\frac2{\omega}\right)^{1/2}
	\|w(s,\cdot)\|_{L^2(0,\omega)},\qquad m\ge1.
	\]
	The trace on this circle is smooth, including at the endpoints.
	For every integer $k\ge0$,
	\[
	\left|D^k\bigl(r^{m\kappa}\cos(m\kappa\theta)\bigr)\right|
	\le C_{k,\omega}(1+m)^k r^{m\kappa-k}.
	\]
	Hence the differentiated series converges uniformly on each closed
	annulus $0<\delta\le r\le r_*<s$, since
	$\sum_{m\ge1}(1+m)^k(r_*/s)^{m\kappa}<\infty$.
	Its sum at order zero agrees with $w$ by completeness of the cosine
	basis. Since $s<2\rho$ is arbitrary, \eqref{eq:potential-expansion}
	holds throughout the local sector, including on its two sides.
	For $s=3\rho/2$, $r<\rho$ and $0\le\ell\le3$, we obtain
	\[
	|D^\ell(w-a)(x)|
	\le C_\omega\|w(s,\cdot)\|_{L^2(0,\omega)}
	    s^{-\kappa} r^{\kappa-\ell}
	    \sum_{m=1}^\infty (1+m)^\ell (2/3)^{(m-1)\kappa},
	\]
	as claimed in \eqref{eq:potential-corner-estimate}.

For $w=\N g$ and $B_{2\rho}(0)\cap\operatorname{supp}g=\varnothing$,
the right-hand side of \eqref{eq:variational-neumann} vanishes for
the local test functions extended by zero outside $B_{2\rho}(0)$.
Thus $w$ satisfies the local homogeneous Neumann problem.
It remains to prove the asserted smooth extensions of $w$
across the boundary. Since $g$ has compact support in $\Omega$,
we choose each boundary neighborhood below disjoint from
$\operatorname{supp}g$.
At either outer vertex, we rotate and, if necessary, reflect the sector
as in the proof of Lemma~\ref{lem:neumann-inverse} and use the map
$\Psi$ in \eqref{eq:outer-corner-map}.
Since $g$ vanishes on the image of $\Psi$, the right-hand side of
\eqref{eq:outer-corner-neumann} vanishes. As in the proof of
Lemma~\ref{lem:neumann-inverse}, we reflect $w\circ\Psi$ evenly
across $s=0$ and $\theta=0$ to obtain a harmonic function in a neighborhood of the origin in the $(s,\theta)$-plane.
Its composition with $\Psi^{-1}$, expressed in the original
coordinates, is a smooth extension of $w$ near the vertex.

At a point $x_0$ on an open straight boundary portion, including
the origin when $\omega=\pi$, we use orthonormal coordinates
$x=x_0+s e_\tau+h e_{\rm in}$, with $h>0$ inside $\Omega$.
The even reflection across $h=0$ used in the proof of
Lemma~\ref{lem:neumann-inverse} now has zero source.
It is therefore harmonic on a full rectangle, which provides
a smooth extension across that side.

At an interior point of the circular arc, we rotate the coordinates
so that the point is $(R,0)$ and use $\Psi$ on
$(-a,0)\times(-a,a)$, choosing $a>0$ so that its image
also avoids the radial sides.
As in \eqref{eq:outer-corner-neumann}, $w\circ\Psi$ is harmonic
on this rectangle with homogeneous Neumann data on $s=0$.
For $\varphi\in C_c^\infty((-a,a)^2)$, we test the variational
equation with $\varphi(s,\theta)+\varphi(-s,\theta)$ and conclude
that the even extension of $w\circ\Psi$ is harmonic on $(-a,a)^2$.
Composing this extension with $\Psi^{-1}$ extends $w$ smoothly across the arc.
These cases cover $\partial\Omega\setminus\{0\}$,
and also the origin when $\omega=\pi$.
\end{proof}

To approximate $\nabla\N g$ in \eqref{eq:weak-momentum}, we adapt
the stream function construction of Bardos and Titi~\cite[Lemma~3.4]{BT2022}
for divergence-free velocities tangent to a smooth boundary.
In a related approximation, De Rosa, Latocca and Stefani~\cite[Lemma~2.1]{DLS2023}
extend and mollify the velocity before applying a Neumann correction.
Here we cut off a stream function only near the origin, where $\N g$
is harmonic, so that the divergence remains equal to $-g$.
Thus the pressure term is unchanged throughout the approximation.
For a scalar function $h$ we use 
\[
 \nabla^\perp h:=(\partial_2h,-\partial_1h).
\]
\begin{lemma}\label{lem:admissible-gradient}
 Let $\Omega$ be a bounded circular sector and $g\in\Ccz(\Omega)$. Then, for sufficiently small $\varepsilon>0$, there exist vector fields $\varphi_\varepsilon\in
C^\infty(\overline\Omega;\mathbb R^2)$ such that
\begin{gather}
\varphi_\varepsilon\cdot\nu=0\quad\text{a.e. on }\partial\Omega,
\qquad
\operatorname{div}\varphi_\varepsilon=-g\text{ in }\Omega,\label{eq:exact-divergence}\\
\varphi_\varepsilon\longrightarrow\nabla\N g
\quad\text{in }W^{1,4/3}(\Omega;\mathbb R^2)
\quad\text{as }\varepsilon\to0.\label{eq:gradient-approximation}
\end{gather}
\end{lemma}
\begin{proof}
	Let $w=\N g$. If $\omega=\pi$, it follows from Lemma~\ref{lem:potential-expansion}
	and interior regularity that $w\in C^\infty(\overline\Omega)$.
	The choice $\varphi_\varepsilon=\nabla w$ satisfies
	\eqref{eq:exact-divergence} and \eqref{eq:gradient-approximation}.
	For $\omega\ne\pi$, let $0<2\rho<R$ be such that
	$B_{2\rho}(0)\cap\operatorname{supp}g=\varnothing$.
	Then $w$ is harmonic on $\Omega\cap B_{2\rho}(0)$, and we may use its
	expansion in Lemma~\ref{lem:potential-expansion} to define
	\[
	h(r,\theta)
	:=
	\sum_{m=1}^\infty
	b_m r^{m\kappa}\sin(m\kappa\theta),
	\qquad 0<r<\rho,
	\]
	using the coefficients in
	\eqref{eq:potential-expansion}.
	By the coefficient bounds in Lemma~\ref{lem:potential-expansion},
	this series and its derivatives converge away from the origin.
	Termwise differentiation yields
	\[
	\nabla^\perp h=\nabla w.
	\]
	Moreover, $h=0$ on both radial sides, since
	$\kappa\omega=\pi$.	
	Let $\chi\in C^\infty([0,\infty))$ satisfy
	$\chi=0$ on $[0,1]$ and $\chi=1$ on $[2,\infty)$.
	For $0<\varepsilon<\rho/2$, set
	\[
	\varphi_\varepsilon
	:=
	\nabla w+
	\nabla^\perp
	\left[
	\left(\chi\left(\frac{r}{\varepsilon}\right)-1\right)
	h
	\right],
	\]
	where the correction is extended by zero outside
	$B_{\rho}(0)$.
	This extension introduces no discontinuity away
	from the vertex, since the correction vanishes
	for $r\geq2\varepsilon$.	
	In $\Omega\cap B_{\rho}(0)$,
	\[
	\varphi_\varepsilon
	=
	\nabla^\perp
	\left[
	\chi\left(\frac{r}{\varepsilon}\right)h
	\right].
	\]
	Hence $\varphi_\varepsilon=0$ for $r\leq\varepsilon$,
	and it is smooth up to the two sides away from
	the origin.
	At all remaining boundary points, $\nabla w$
	admits a smooth extension by
	Lemma~\ref{lem:potential-expansion}.
	Thus
	$\varphi_\varepsilon\in
	C^\infty(\overline\Omega;\mathbb R^2)$.

	Since the divergence of a rotated gradient is zero,
	\[
	\operatorname{div}\varphi_\varepsilon
	=\Delta w=-g
	\quad\text{in }\Omega.
	\]
	On each incident side,
	$\chi(r/\varepsilon)h$ vanishes identically,
	so its tangential derivative is zero and its
	rotated gradient has zero normal component.
	Outside the modified neighborhood,
	$\varphi_\varepsilon=\nabla w$.
	It follows that
	$\varphi_\varepsilon\cdot\nu=0$
	a.e. on $\partial\Omega$, proving
	\eqref{eq:exact-divergence}.	

	It remains to show
	\eqref{eq:gradient-approximation}.
	In the following estimates, $C$ is independent of $x$ and $\varepsilon$.
	The same coefficient estimates used for
	\eqref{eq:potential-corner-estimate} apply to
	the sine series defining $h$, so
	\[
	|D^k h(x)|
	\leq C r^{\kappa-k},
	\qquad k=0,1,2,\quad 0<r<\rho/2.
	\]
	For $2\varepsilon<\rho/2$, the difference $\varphi_\varepsilon-\nabla w$
	vanishes outside
	$\Omega\cap B_{2\varepsilon}(0)$.
	For $r<\varepsilon$, this difference equals
	$-\nabla w=-\nabla^\perp h$.
	On the annulus $\varepsilon<r<2\varepsilon$,
	the first and second derivatives of
	$\chi(r/\varepsilon)$ are bounded by
	$C\varepsilon^{-1}$ and $C\varepsilon^{-2}$,
	respectively.
	Since $r$ and $\varepsilon$ are comparable
	there, it follows from the product rule that
	\[
	|D^\ell(\varphi_\varepsilon-\nabla w)(x)|
	\leq C r^{\kappa-1-\ell},
	\qquad
	\ell=0,1,\quad 0<r<2\varepsilon.
	\]
	Integration in polar coordinates yields, for $\ell=0,1$,
	\[
	\begin{aligned}
	\|D^\ell(\varphi_\varepsilon-\nabla w)
	\|_{L^{4/3}(\Omega\cap B_{2\varepsilon}(0))}
	\leq
	C
	\left(
	\int_0^{2\varepsilon}
	r^{\frac43(\kappa-1-\ell)+1}\,\dd r
	\right)^{3/4}\leq
	C\varepsilon^{\kappa+\frac12-\ell}.
	\end{aligned}
	\]
	Both integrals are finite because $\kappa>1/2$.
	Combining the bounds for $\ell=0,1$, we conclude that
	\[
	\|\varphi_\varepsilon-\nabla w
	\|_{W^{1,4/3}(\Omega)}
	\leq
	C
	\left(
	\varepsilon^{\kappa+\frac12}
	+\varepsilon^{\kappa-\frac12}
	\right)
	\longrightarrow0
	\qquad\text{as }\varepsilon\to0,
	\]
	as asserted in \eqref{eq:gradient-approximation}.
\end{proof}

We now use the approximation \eqref{eq:gradient-approximation}
in the weak momentum equation to express the normalized pressure in terms of the velocity.
\begin{proposition}\label{prop:pressure-identity}\label{prop:static-pressure}
Let $\Omega$ be a bounded circular sector.
Let $(u,p)$ be a weak solution of the Euler equations
\eqref{eq:euler} with the pressure normalized by \eqref{eq:pressure-normalization}.
	Assume that
	$u\in L^\infty((0,T)\times\Omega;\mathbb R^2)$.
	Then $p\in L^\infty((0,T);L^4(\Omega))$. For a.e.\ $t\in(0,T)$
	and all $f\in L^{4/3}_0(\Omega)$ and $\psi\in W^{1,1}(\Omega)$, we have
\begin{gather}
 \int_\Omega p(t,x)f(x)\,\dd x
 =\int_\Omega (u(t,x)\otimes u(t,x)):D^2\N f(x)\,\dd x,
 \label{eq:pressure-duality}\\
 \|p(t,\cdot)\|_{L^4(\Omega)}
 \leq C_\Omega\|u(t,\cdot)\|_{L^8(\Omega)}^2,\label{eq:pressure-L4}\\
 \int_\Omega u(t,x)\cdot\nabla\psi(x)\,\dd x=0.\label{eq:time-slice-incompressibility}
\end{gather}
In particular, the normalized pressure is unique for each bounded Euler velocity.
\end{proposition}
\begin{proof}
	For a fixed velocity $u\in L^8(\Omega;\mathbb R^2)$,
	we first construct a zero-mean pressure by duality.
	For every $f\in L^{4/3}(\Omega)$, set $\overline f:=\frac1{|\Omega|}
	\int_\Omega f\,\dd x$ and
	\[
	\Lambda(f):=
	\int_\Omega(u\otimes u):
	D^2\N(f-\overline f)\,\dd x.
	\]
	Since $f-\overline f\in L_0^{4/3}(\Omega)$,
	the potential $\N(f-\overline f)$ is well defined and
	$\|f-\overline f\|_{L^{4/3}(\Omega)}
	\leq2\|f\|_{L^{4/3}(\Omega)}$.
	By H\"older's inequality and
	\eqref{eq:neumann-shift}, one has
	\[
	\begin{aligned}
	|\Lambda(f)|
	&\leq
	\|u\otimes u\|_{L^4(\Omega)}
	\|D^2\N(f-\overline f)\|_{L^{4/3}(\Omega)}\leq
	C_\Omega\|u\|_{L^8(\Omega)}^2
	\|f\|_{L^{4/3}(\Omega)}.
	\end{aligned}
	\]
	Then $\Lambda$ is a bounded linear functional
	on $L^{4/3}(\Omega)$.
	By the duality $(L^{4/3}(\Omega))^*=L^4(\Omega)$,
	there exists $p\in L^4(\Omega)$ such that for every $f\in L^{4/3}(\Omega)$,
	\[
	\Lambda(f)=\int_\Omega p f\,\dd x
	\]
	with
	$\|p\|_{L^4(\Omega)}
	\leq C_\Omega\|u\|_{L^8(\Omega)}^2$.
	Taking $f=1$, we find
	$\int_\Omega p\,\dd x=\Lambda(1)=0$.
	For $f\in L_0^{4/3}(\Omega)$, one has
	$\overline f=0$, so
	\begin{equation}\label{eq:static-pressure-duality}
	\int_\Omega p f\dd x
	=\int_\Omega(u\otimes u):D^2\N f\dd x,\quad
	f\in L_0^{4/3}(\Omega).
	\end{equation}

	To prove uniqueness, let
	$\widetilde p\in L_0^4(\Omega)$ be another
	 function satisfying
	\eqref{eq:static-pressure-duality}.
	For every $f\in L^{4/3}(\Omega)$,
	\[
	\int_\Omega(p-\widetilde p)f\,\dd x
	=
	\int_\Omega(p-\widetilde p)
	(f-\overline f)\,\dd x
	=0.
	\]
	The first equality uses the zero mean of both
	functions, and the second follows by testing
	their defining identities with $f-\overline f$.
	Hence $p=\widetilde p$ a.e. in $\Omega$
	by duality.

	For the weak solution $(u,p)$ and a.e.\ $t$,
	let $q_t$ be the zero-mean function determined by
	\eqref{eq:static-pressure-duality} for the velocity $u(t,\cdot)$.
	It remains to show that $p(t,\cdot)=q_t$ a.e.\ in $\Omega$.

	Let
	$\{\psi_k\}_{k\geq1}\subset C^\infty(\overline\Omega)$
	be a countable family dense in $W^{1,1}(\Omega)$.
	For each $k$, we test
	\eqref{eq:weak-incompressibility} with
	$\eta(t)\psi_k(x)$, where
	$\eta\in C_c^\infty(0,T)$, and obtain
	\[
	\int_0^T\eta(t)
	\left(
	\int_\Omega u(t,x)\cdot\nabla\psi_k(x)\,\dd x
	\right)\dd t=0.
	\]
	Hence the inner integral vanishes for a.e. $t$.
	Since the family is countable, there is a set $E_0\subset(0,T)$
	of full measure on which the inner integral vanishes for every $k$.
	After discarding a further null set, we may also assume that
	for every $t\in E_0$,
	\[
	\|u(t,\cdot)\|_{L^\infty(\Omega)}
	\leq\|u\|_{L^\infty((0,T)\times\Omega)},
	\qquad
	p(t,\cdot)\in L^1(\Omega),
	\qquad
	\int_\Omega p(t,x)\,\dd x=0.
	\]
	For each such $t$, the functional
	$\psi\mapsto\int_\Omega u(t,x)\cdot\nabla\psi(x)\,\dd x$
	is continuous on $W^{1,1}(\Omega)$.
	By density, \eqref{eq:time-slice-incompressibility}
	holds for every $t\in E_0$ and every
	$\psi\in W^{1,1}(\Omega)$.

	For $g\in\Ccz(\Omega)$, let $\varphi_\varepsilon$ be the approximations
	to $\nabla\N g$ from Lemma~\ref{lem:admissible-gradient}.
	We test \eqref{eq:weak-momentum} against $\eta(t)\varphi_\varepsilon(x)$
	for $\eta\in C_c^\infty(0,T)$. By \eqref{eq:exact-divergence},
	the identity reads
	\[
	\int_0^T\int_\Omega
	\Bigl[
	\eta'(t)u(t,x)\cdot\varphi_\varepsilon(x)
	+\eta(t)\bigl(
	(u(t,x)\otimes u(t,x)):\nabla\varphi_\varepsilon(x)
	-p(t,x)g(x)
	\bigr)
	\Bigr]\dd x\dd t=0.
	\]
	Since $\Omega$ is bounded,
	it also follows from \eqref{eq:gradient-approximation} that
	$\varphi_\varepsilon$ converges to $\nabla\N g$
	in $W^{1,1}(\Omega;\mathbb R^2)$.
	As $u$ is bounded and the pressure term is independent of
	$\varepsilon$, we may let $\varepsilon\to0$ to obtain
	\[
	\int_0^T\int_\Omega
	\Bigl[
	\eta'(t)u(t,x)\cdot\nabla\N g(x)
	+\eta(t)\bigl(
	(u(t,x)\otimes u(t,x)):D^2\N g(x)-p(t,x)g(x)
	\bigr)
	\Bigr]\dd x\dd t=0.
	\]
	Because $\N g\in H^1(\Omega)\subset W^{1,1}(\Omega)$,
	we deduce from \eqref{eq:time-slice-incompressibility} that
	$\int_\Omega u(t,x)\cdot\nabla\N g(x)\,\dd x=0$
	for every $t\in E_0$.
	Hence
	\begin{equation}\label{eq:pressure-duality-time-test}
	\int_0^T\eta(t)
	\int_\Omega
	\Bigl[
	p(t,x)g(x)
	-(u(t,x)\otimes u(t,x)):D^2\N g(x)
	\Bigr]\dd x\dd t=0
	\end{equation}
	for every $\eta\in C_c^\infty(0,T)$ and every
	 $g\in\Ccz(\Omega)$.
	To choose a single set of times for all $g$, we first take a
	countable family $\{g_k\}_{k\ge1}$ dense in $\Ccz(\Omega)$
	in the uniform norm. Such a family exists by the separability
	of $C(\overline\Omega)$. We use the uniform norm since at this
	stage we only know that $p(t,\cdot)\in L^1(\Omega)$ for a.e.\ $t$.
	For each $k$, it follows from
	\eqref{eq:pressure-duality-time-test} that
	\[
	\int_\Omega p(t,x)g_k(x)\,\dd x
	=
	\int_\Omega
	(u(t,x)\otimes u(t,x)):D^2\N g_k(x)\,\dd x
	\]
	for a.e. $t$.
	Outside the union of these countably many null sets, the equality
	holds for every $k$. Let $E$ denote the remaining full-measure subset of $E_0$.

	For $t\in E$, we have $u(t,\cdot)\in L^8(\Omega;\mathbb R^2)$.
	Testing \eqref{eq:static-pressure-duality} for $q_t$ with $g_k$, we find
	\[
	\int_\Omega
	\bigl(p(t,x)-q_t(x)\bigr)g_k(x)\,\dd x=0
	\qquad\text{for every }k.
	\]
For any $g\in\Ccz(\Omega)$, we can choose a sequence
$\{g_{k_n}\}_{n\geq1}$ from $\{g_k\}_{k\geq1}$
such that
$\|g_{k_n}-g\|_{L^\infty(\Omega)}\to0$ as $n\to\infty$.
Since both pressures belong to $L^1(\Omega)$,
	\[
	\begin{aligned}
	&\left|
	\int_\Omega
	\bigl(p(t,x)-q_t(x)\bigr)
	\bigl(g_{k_n}(x)-g(x)\bigr)\,\dd x
	\right|\leq
	\|p(t,\cdot)-q_t\|_{L^1(\Omega)}
	\|g_{k_n}-g\|_{L^\infty(\Omega)}
	\rightarrow0.
	\end{aligned}
	\]
It follows that
	\begin{equation}\label{eq:pressure-difference-zero-mean-tests}
	\int_\Omega
	\bigl(p(t,x)-q_t(x)\bigr)g(x)\,\dd x=0.
	\end{equation}	
	For every $h\in C_c^\infty(\Omega)$ and $i=1,2$,
	one has $\partial_i h\in\Ccz(\Omega)$.
	Taking $g=\partial_i h$ in
	\eqref{eq:pressure-difference-zero-mean-tests},
	we obtain
	\[
	\nabla\bigl(p(t,\cdot)-q_t\bigr)=0
	\quad\text{in }\mathcal D'(\Omega).
	\]
	Since $\Omega$ is connected,
	$p(t,\cdot)-q_t$ is constant
	a.e. in $\Omega$.
	Both pressures have zero mean, so this constant vanishes.
	Therefore,
	\[
	p(t,\cdot)=q_t
	\quad\text{a.e. in }\Omega,
	\qquad t\in E.
	\]
	For every $t\in E$, the identity \eqref{eq:pressure-duality} for all
	$f\in L_0^{4/3}(\Omega)$ and the bound \eqref{eq:pressure-L4}
	now follow from the defining relation and estimate for $q_t$.
	Since
	\[
	\|u(t,\cdot)\|_{L^8(\Omega)}^2
	\leq|\Omega|^{1/4}
	\|u(t,\cdot)\|_{L^\infty(\Omega)}^2,
	\]
	we conclude from the boundedness of $u$ on $(0,T)\times\Omega$
	that $p\in L^\infty((0,T);L^4(\Omega))$.
	Moreover, \eqref{eq:time-slice-incompressibility}
	holds on $E$ because $E\subset E_0$.

	Finally, any two normalized weak Euler pressures
	associated with the same bounded velocity agree
	with $q_t$ for a.e. $t$ and hence
	agree a.e. on $(0,T)\times\Omega$.
\end{proof}

We next derive the weak pressure equation at a fixed time and show
that a continuous Euler velocity vanishes at every genuine vertex.
Under the hypotheses of Proposition~\ref{prop:pressure-identity},
let $E\subset(0,T)$ be a set of full measure on which
\eqref{eq:pressure-duality}--\eqref{eq:time-slice-incompressibility} hold.
If $\psi\in C^\infty(\overline\Omega)$ satisfies
$\partial_\nu\psi=0$ a.e.\ on $\partial\Omega$, then
$\int_\Omega\Delta\psi\dd x=\int_{\partial\Omega}\partial_\nu\psi\dd S=0$
by the divergence theorem. By integration by parts and uniqueness in
\eqref{eq:variational-neumann},
$\N(-\Delta\psi)=\psi-|\Omega|^{-1}\int_\Omega\psi\dd x$.
For every $t\in E$, we deduce from \eqref{eq:pressure-duality} that
	\begin{equation}\label{eq:transposed-pressure-equation}
	\int_\Omega p(t,x)(-\Delta\psi(x))\,\dd x
	=
	\int_\Omega
	(u(t,x)\otimes u(t,x)):D^2\psi(x)\,\dd x.
	\end{equation}
	For $\psi\in C_c^\infty(\Omega)$, this is precisely
	\begin{equation*}
	-\Delta p(t,\cdot)
	=
	\sum_{i,j=1}^2
	\partial_i\partial_j
	\bigl(u_i(t,\cdot)u_j(t,\cdot)\bigr)
	\quad\text{in }\mathcal D'(\Omega).
	\end{equation*}

The homogeneous Neumann condition in
\eqref{eq:transposed-pressure-equation} applies to the test function
$\psi$. For smooth Euler solutions, the pressure satisfies
$\partial_\nu p=-(u\cdot\nabla u)\cdot\nu$ on each open smooth
boundary piece. Identity~\eqref{eq:transposed-pressure-equation}
expresses the pressure equation and its boundary condition in weak form.

For a bounded vector field $u$ on $\Omega$, incompressibility
and impermeability take the weak form
\begin{equation}\label{eq:static-incompressibility}
\int_\Omega u\cdot\nabla\psi\dd x=0,
\qquad \psi\in W^{1,1}(\Omega).
\end{equation}
It follows from \eqref{eq:static-incompressibility} with
$\psi\in C_c^\infty(\Omega)$ that $\operatorname{div}u=0$ in $\Omega$.
For $\psi\in C^\infty(\overline\Omega)$, Green's formula then
identifies the left-hand side of \eqref{eq:static-incompressibility}
with the normal trace of $u$ acting on the trace of $\psi$.
Thus $u$ has zero normal trace. If $u$ is continuous on
$\overline\Omega$, its normal component vanishes on each open
smooth boundary piece by continuity.

Conversely, if $u$ is continuous on $\overline\Omega$,
divergence-free in the sense of distributions and tangent to
each open smooth boundary piece, Green's formula yields
\eqref{eq:static-incompressibility} for smooth test functions.
Since $u$ is bounded, the identity extends to every
$\psi\in W^{1,1}(\Omega)$ by density.

\begin{lemma}\label{lem:velocity-at-vertices}
Let $\Omega$ be a bounded circular sector and suppose that
$u\in C^{0,\alpha}(\overline\Omega;\mathbb R^2)$, with $0<\alpha<1$,
is tangent to each open smooth boundary piece. For every $v\in\mathcal V$
and $x\in\overline\Omega$,
\begin{equation}\label{eq:velocity-corner-decay}
u(v)=0,\qquad
|u(x)|\leq [u]_{C^{0,\alpha}(\overline\Omega)}|x-v|^\alpha.
\end{equation}
\end{lemma}
\begin{proof}
By continuity and tangency, $u(v)$ is orthogonal to the limiting
outward unit normals along both boundary pieces incident at $v$.
Since the interior angle at $v$ differs from $\pi$, these normals are
linearly independent. Hence $u(v)=0$, and the H\"older estimate follows
from $|u(x)|=|u(x)-u(v)|$.
\end{proof}

Since $|x-v|\le d_\Omega$ for all $x\in\overline\Omega$ and
$v\in\mathcal V$, we also deduce from \eqref{eq:velocity-corner-decay} that
\begin{equation}\label{eq:global-velocity-bound}
 \|u\|_{L^\infty(\Omega)}
 \leq d_\Omega^\alpha [u]_{C^{0,\alpha}(\overline\Omega)}.
\end{equation}

For a weak Euler solution as in Proposition~\ref{prop:pressure-identity}
with $u\in L^\infty((0,T);C^{0,\alpha}(\overline\Omega;\mathbb R^2))$,
we restrict $E$ to the times at which $u(t,\cdot)\in C^{0,\alpha}(\overline\Omega;\mathbb R^2)$.
We still denote this full-measure set by $E$.
For each $t\in E$, the velocity $u(t,\cdot)$ satisfies
\eqref{eq:static-incompressibility} by \eqref{eq:time-slice-incompressibility}
and is therefore tangent to each open smooth boundary piece. Thus
\eqref{eq:velocity-corner-decay} holds at every genuine vertex.

\subsection{Pressure differences and estimates}\label{sec:representation}\label{subsec:boundary-matrix}\label{subsec:local-estimates}

Throughout this subsection, we assume $d_\Omega=1$.
Here and in Subsection~\ref{subsec:corner-pressure}, for a fixed
velocity $u\in L^8(\Omega;\mathbb R^2)$ we denote by $p$ the unique
function in $L^4_0(\Omega)$ satisfying
\[
 \int_\Omega pf\,\dd x
 =\int_\Omega (u\otimes u):D^2\N f\,\dd x
 \quad\text{for every } f\in L^{4/3}_0(\Omega).
\]
For a bounded Euler velocity $u$, the pressure associated with
$u(t,\cdot)$ in this way agrees with the normalized Euler pressure
for a.e.\ $t\in(0,T)$ by Proposition~\ref{prop:pressure-identity}.

For $0<\alpha<1$, we derive a representation formula for pressure
differences and study its limit as one point approaches a vertex.
For $0<\alpha<1/2$, we further establish H\"older estimates for
the pressure up to the boundary.

The representation formula involves a boundary term containing
the integral of $\nu\otimes\nabla_yG$ over $\partial\Omega$.
We first express this integral in terms of the vertex values of $G$
and an integral over the circular arc.
With $\partial\Omega$ oriented counterclockwise, let $\tau$ denote
the unit tangent on each open smooth boundary piece.
For $v\in\mathcal V$, set
\[
B:=\nu\otimes\tau,\qquad
A_v:=B(v^-)-B(v^+),
\]
where $B(v^-)$ is the incoming limit and $B(v^+)$ the outgoing limit.
 By symmetry and Proposition~\ref{prop:vertex-kernel}, for $x\in\Omega$ we have
\[
 G(x,v):=\lim_{\Omega\ni y\to v}G(x,y)=G(v,x).
\]

\begin{proposition}\label{prop:boundary-matrix}
Let $\Omega$ be a bounded circular sector of diameter one. For $x\in\Omega$, the integral
	\begin{equation}\label{eq:pressure-boundary-matrix}
	\BM_{ij}(x):=
	\int_{\partial\Omega}
	\nu_i(y)\partial_{y_j}G(x,y)\dd S_y,
	\qquad i,j\in\{1,2\},
	\end{equation}
	converges absolutely and defines a smooth,
	symmetric, trace-free matrix on $\Omega$ satisfying
	\begin{equation}\label{eq:boundary-matrix-decomposition}
	\BM(x)=
	\sum_{v\in\mathcal V}A_vG(x,v)
	-\int_{\Gamma_R}
	(\partial_\tau B)(y)G(x,y)\dd S_y,
	\end{equation}
	where $\partial_\tau$ denotes
	differentiation with respect to oriented arc length.
	
	The straight radial sides have $\partial_\tau B=0$, while
	\begin{equation}\label{eq:arc-tensor-derivative}
	\partial_\tau B
	=\frac1R
	\bigl(\tau\otimes\tau-\nu\otimes\nu\bigr)
	\quad\text{on }\Gamma_R.
	\end{equation}
\end{proposition}
\begin{proof}
	For fixed $x\in\Omega$ and $v\in\mathcal V$, let $\rho>0$ be small
	enough that $\bar B_{\rho}(v)$ contains neither $x$ nor any other vertex.
	By \eqref{eq:green-mixed-derivative-estimate}
	and \eqref{eq:sector-green-weight},
	\begin{equation}\label{eq:boundary-green-gradient-bound}
	|\nabla_yG(x,y)|
	 \leq C\bigl(1+|y-v|^{\kappa(v)-1}\bigr)
	\end{equation}
	for $y\in\partial\Omega\cap B_{\rho}(v)$
	with $y\ne v$.
	Since $\kappa(v)>0$, the bound in
	\eqref{eq:boundary-green-gradient-bound}
	is integrable along the incident boundary pieces.
	Away from the vertices, $\nabla_yG(x,\cdot)$
	is continuous on the boundary.
	Thus \eqref{eq:pressure-boundary-matrix}
	converges absolutely.

	When $\omega=\pi$, we treat the open diameter as one boundary
	piece, with endpoints $v_-$ and $v_+$, so the origin contributes no vertex term.
	Let $\Gamma$ be an open smooth boundary piece,
	with initial endpoint $a$ and terminal endpoint
	$b$ in the counterclockwise orientation.
	Since $\nabla_yG(x,y)\cdot\nu(y)=0$ on $\Gamma$, we have
	$\nabla_yG(x,y)=\tau(y)\partial_\tau G(x,y)$.
	Integration by parts along $\Gamma$ yields
	\begin{equation}\label{eq:boundary-piece-integration}
	\int_\Gamma\nu\otimes\nabla_yG(x,y)\dd S_y
	=
	B(b^-)G(x,b)-B(a^+)G(x,a)
	-\int_\Gamma(\partial_\tau B)(y)G(x,y)\dd S_y.
	\end{equation}
	To justify the endpoint terms, we first integrate
	over a closed subarc of $\Gamma$ and then let its
	endpoints approach $a$ and $b$.
	The integral on the left converges by
	\eqref{eq:boundary-green-gradient-bound},
	while the endpoint values of $G$ exist by
	Proposition~\ref{prop:vertex-kernel} and symmetry.
	The last integral converges because
	$\partial_\tau B$ is bounded and $G(x,\cdot)$
	is continuous along the closure of $\Gamma$.

	At each vertex $v$, the endpoint contributions
	from the incoming and outgoing pieces sum to
	\[
	\bigl(B(v^-)-B(v^+)\bigr)G(x,v)=A_vG(x,v).
	\]
	The decomposition \eqref{eq:boundary-matrix-decomposition}
	follows by summing \eqref{eq:boundary-piece-integration}
	over the boundary pieces.

	On each straight edge, $\nu$ and $\tau$ are
	constant, so $\partial_\tau B=0$.
	On the circular arc $\Gamma_R$,
	$\partial_\tau\nu=\tau/R$ and
	$\partial_\tau\tau=-\nu/R$.
	The identity \eqref{eq:arc-tensor-derivative} follows from
	the product rule applied to $B=\nu\otimes\tau$.

	To check symmetry and the trace condition, we write $\tau=(\tau_1,\tau_2)$.
	With the counterclockwise orientation we have $\nu=(\tau_2,-\tau_1)$,
	so
	\begin{equation}\label{eq:boundary-tensor-algebra}
	\operatorname{tr}B=0,
	\qquad
	B-B^{\mathsf T}
	=
	\begin{pmatrix}
	0&1\\
	-1&0
	\end{pmatrix}.
	\end{equation}
	The jumps of both expressions in \eqref{eq:boundary-tensor-algebra}
	vanish at $v$, so $A_v$ is symmetric and trace free.
	The same holds for $\partial_\tau B$ by differentiation of
	\eqref{eq:boundary-tensor-algebra} along $\Gamma$, and hence
	for $\BM$ by \eqref{eq:boundary-matrix-decomposition}.

	For $x$ in a compact subset of $\Omega$,
	it follows from \eqref{eq:four-image-formula}
	that all derivatives of $G(x,y)$
	with respect to $x$ are uniformly bounded for $y\in\partial\Omega$.
	Here $\Phi$ is smooth in the interior, and the four moduli in
	\eqref{eq:sector-log-moduli} are bounded away from zero.
	Differentiation under the boundary integrals in
	\eqref{eq:boundary-matrix-decomposition}
	is therefore valid to every order,
	so $\BM$ is smooth in $\Omega$.
\end{proof}
We now estimate $\BM$ near the vertices by separating
the logarithmic contribution in
\eqref{eq:boundary-matrix-decomposition}.

\begin{proposition}\label{prop:boundary-matrix-expansion}
Let $\Omega$ be a bounded circular sector of diameter one. There is a radius $\rho>0$, depending only on $\Omega$, for which the
	following estimates hold. If $\omega\ne\pi$, then
	\begin{equation}\label{eq:boundary-matrix-vertex-expansion}
	\BM(x)
	=-\frac{A_0}{\omega}\log|x|
	+\mathcal H_0(x),
	\qquad x\in\Omega\cap B_\rho(0),
	\end{equation}
	where $\mathcal H_0$ extends continuously to
	$\overline\Omega\cap\bar B_\rho(0)$ and satisfies
	\begin{equation}\label{eq:boundary-matrix-remainder-estimate}
	|\mathcal H_0(x)|\leq C_\Omega,
	\qquad
	|\nabla\mathcal H_0(x)|
	\leq C_\Omega\bigl(1+|x|^{\kappa-1}\bigr).
	\end{equation}
	If $\omega=\pi$, $\BM$ extends smoothly across the diameter
	near the origin, with $|\nabla\BM(x)|\leq C_\Omega$ for $|x|<R/2$.
	At each outer vertex $v\in\{v_+,v_-\}$,
	\begin{equation}\label{eq:outer-boundary-matrix-expansion}
	\BM(x)=-\frac{2A_v}{\pi}\log|x-v|+\mathcal H_v(x),
	\qquad x\in\Omega\cap B_\rho(v),
	\end{equation}
	where $\mathcal H_v$ extends continuously to
	$\overline\Omega\cap\bar B_\rho(v)$.
	For $x,z$ in this set,
	\begin{equation}\label{eq:outer-matrix-remainder}
	|\mathcal H_v(x)-\mathcal H_v(z)|
	\leq C_\Omega |x-z|.
	\end{equation}
For $0<r_*<R$, the map
$x\mapsto\int_{\Gamma_R}(\partial_\tau B)(y)G(x,y)\,\dd S_y$
extends to a Lipschitz function on $\overline\Omega\cap\{|x|\ge r_*\}$
with Lipschitz constant $C_{\Omega,r_*}$.
	
	In particular, for every $v\in\mathcal V$,
	\begin{equation}\label{eq:matrix-log-bound}
	|\BM(x)|
	\leq C_\Omega\bigl(1+|\log|x-v||\bigr),
	\qquad x\in\Omega\cap B_{\rho}(v).
	\end{equation}
\end{proposition}
\begin{proof}
	We first consider the case $\omega\ne\pi$.
	By symmetry and \eqref{eq:sector-origin-kernel},
	the contribution $A_0G(x,0)$ in
	\eqref{eq:boundary-matrix-decomposition}
	equals $-A_0\omega^{-1}\log|x|$ plus a smooth
	function of $x$.
	For $x\in\Omega$ with $|x|\leq R/2$ and
	$y\in\overline{\Gamma_R}$,
	\[
	|\Phi(x)|\leq2^{-\kappa},
	\qquad |\Phi(y)|=1.
	\]
	Thus the four moduli in \eqref{eq:sector-log-moduli}
	lie between $1-2^{-\kappa}$ and $2$.
	It follows from \eqref{eq:four-image-formula} and
	$|D\Phi(x)|\leq C_\Omega|x|^{\kappa-1}$ that
	\begin{equation}\label{eq:sector-arc-kernel-near-origin}
	|G(x,y)|\leq C_\Omega,
	\qquad
	|\nabla_xG(x,y)|
	\leq C_\Omega\bigl(1+|x|^{\kappa-1}\bigr),
	\end{equation}
	uniformly for $y\in\overline{\Gamma_R}$.
	Moreover, \eqref{eq:four-image-formula}
	extends continuously to $\Phi(x)=0$,
	uniformly for $y\in\overline{\Gamma_R}$.

	Both outer vertices lie on $\overline{\Gamma_R}$, so
	\eqref{eq:sector-arc-kernel-near-origin} applies to their contributions
	and to the arc integral in \eqref{eq:boundary-matrix-decomposition}.
	As $\partial_\tau B$ is bounded by \eqref{eq:arc-tensor-derivative},
	all three terms extend continuously to the origin, with gradients
	bounded by $C_\Omega(1+|x|^{\kappa-1})$. Together with the smooth
	remainder of $A_0G(x,0)$, this proves
	\eqref{eq:boundary-matrix-vertex-expansion}
	and \eqref{eq:boundary-matrix-remainder-estimate}.
	When $\omega=\pi$, $\Phi(z)=z/R$ and
	\eqref{eq:boundary-matrix-decomposition} contains only
	the two outer vertex terms and the circular-arc integral.
	For $|x|<R/2$ and $y\in\overline{\Gamma_R}$, the four moduli
	in \eqref{eq:sector-log-moduli} are bounded away from zero. The kernels extend smoothly in $x$ across the
	diameter, and their derivatives are bounded uniformly in $y$.
	We may therefore differentiate under the arc integral
	to obtain the asserted smooth extension and gradient bound for $\BM$.

	For $y=R(\cos\phi,\sin\phi)$ on the circular arc, we can write
	\eqref{eq:four-image-formula} as
	\begin{equation}\label{eq:sector-arc-kernel}
	G(x,y)={}
	\frac1\omega
	\left(\frac{|x|^2}{2R^2}-\frac14\right) -\frac1\pi\log|\Phi(x)-e^{i\kappa\phi}| -\frac1\pi\log|\Phi(x)-e^{-i\kappa\phi}|.
	\end{equation}
	With the substitutions $\vartheta=\kappa\phi$ and $\vartheta=-\kappa\phi$,
	we combine the logarithmic terms in
	$\int_{\Gamma_R}(\partial_\tau B)(y)G(x,y)\dd S_y$
	into $-I(\Phi(x))/\pi$, where
	\[
	I(\xi):=\int_{\partial\D} b(w)\log|\xi-w|\dd S_w,\qquad
	b(e^{i\vartheta}):=\frac R\kappa(\partial_\tau B)
		(Re^{i|\vartheta|/\kappa}),\quad -\pi\leq\vartheta\leq\pi.
	\]
	By \eqref{eq:arc-tensor-derivative}, $b$ is smooth on each closed
	semicircle and its values agree at both endpoints. Hence $b$ is
	Lipschitz on $\partial\D$. For $|\xi|<1$, we integrate the power series
	for $\log|1-\xi\overline w|$ term by term to obtain
	$\int_{\partial\D}\log|\xi-w|\dd S_w=0$.
	For such a $\xi$, let $w_0\in\partial\D$ be a nearest point.
	Since the logarithmic kernel has zero average, we may subtract
	$b(w_0)$ from $b(w)$ after differentiating under the integral.
	As $|w-w_0|\leq2|w-\xi|$, it follows that
	\[
	\nabla I(\xi)=\int_{\partial\D}
	(b(w)-b(w_0))\nabla_\xi\log|\xi-w|\dd S_w,\qquad
	|\nabla I(\xi)|\leq4\pi[b]_{C^{0,1}(\partial\D)} .
	\]
	Since $\D$ is convex, $I$ extends to a Lipschitz function on
	$\overline\D$. For $|x|,|z|\geq r_*>0$, it follows from
	\eqref{eq:sector-power-map-bounds} that
	$|\Phi(x)-\Phi(z)|\leq C_{\Omega,r_*}|x-z|$.
	The quadratic term in \eqref{eq:sector-arc-kernel} also has bounded
	gradient. Thus
	\begin{equation}\label{eq:arc-matrix-modulus}
	\left|
	\int_{\Gamma_R}
	(\partial_\tau B)(y)
	\bigl(G(x,y)-G(z,y)\bigr)\dd S_y
	\right|
	\leq C_{\Omega,r_*}|x-z|.
	\end{equation}
	By continuity, \eqref{eq:arc-matrix-modulus} holds on
	$\overline\Omega\cap\{|x|\geq r_*\}$.

	At either outer vertex $v\in\{v_+,v_-\}$, the chosen branch of $\Phi$
	extends holomorphically to a ball that does not meet the origin, with
	\begin{equation*}
	\Phi'(z)=\kappa R^{-\kappa}z^{\kappa-1},
	\qquad |\Phi'(v)|=\kappa/R>0.
	\end{equation*}
	The quotient $(\Phi(x)-\Phi(v))/(x-v)$ extends
	holomorphically to $x=v$, with value $\Phi'(v)$.
	On a smaller ball this quotient is nonzero. Hence
	\begin{equation}\label{eq:outer-distance-factorization}
	\log|\Phi(x)-\Phi(v)|-\log|x-v|
	=\log\left|\frac{\Phi(x)-\Phi(v)}{x-v}\right|
	\end{equation}
	extends smoothly to $x=v$, with value $\log(\kappa/R)$.
	From \eqref{eq:sector-outer-kernels}, we can now express $G(v,x)$ as
	$-(2/\pi)\log|x-v|$ plus a smooth function
	near $v$.
	The Green functions associated with the other
	genuine vertices are also smooth there,
	by \eqref{eq:sector-outer-kernels} and, when $\omega\ne\pi$,
	\eqref{eq:sector-origin-kernel}.
	Substitution into \eqref{eq:boundary-matrix-decomposition}
	yields \eqref{eq:outer-boundary-matrix-expansion}.
	The remainder satisfies \eqref{eq:outer-matrix-remainder}
	because it consists of these smooth terms and the arc integral
	estimated in \eqref{eq:arc-matrix-modulus}.

	Since the remainders in \eqref{eq:outer-boundary-matrix-expansion}
	and, when $\omega\ne\pi$, in \eqref{eq:boundary-matrix-vertex-expansion}
	are bounded, we also have \eqref{eq:matrix-log-bound}.
\end{proof}

We now test \eqref{eq:static-pressure-duality} with a difference of
mollifiers to express pressure differences in terms of velocity
increments and the boundary matrix \eqref{eq:pressure-boundary-matrix}.

\begin{lemma}\label{lem:regularized-pressure-difference}
Let $\Omega$ be a bounded circular sector of diameter one.
Suppose that $0<\alpha<1$ and that
$u\in C^{0,\alpha}(\overline\Omega;\mathbb R^2)$ is divergence-free
in the sense of distributions and tangent to each open smooth
boundary piece.
For distinct $x,z\in\Omega$, fix a nonnegative
$\eta\in C_c^\infty(B_1(0))$ with $\int_{\mathbb R^2}\eta\dd y=1$
and choose $\varepsilon$ such that
\[
 0<\varepsilon<\tfrac14\min\{\dist(x,\partial\Omega),\dist(z,\partial\Omega),|x-z|\}.
\]
Define the mollified data and their Neumann potential by
\begin{equation}\label{eq:pressure-difference-mollifiers}
	f_\varepsilon(y):=\varepsilon^{-2}
	\bigl[\eta((y-x)/\varepsilon)-\eta((y-z)/\varepsilon)\bigr],
	\qquad w_\varepsilon:=\N f_\varepsilon .
\end{equation}
	Then
	\begin{equation}\label{eq:regularized-pressure-difference}
	\begin{aligned}
	\int_\Omega p(y)f_\varepsilon(y)\dd y
	={}&
	\int_\Omega
	\bigl(u_i(y)-u_i(x)\bigr)
	\bigl(u_j(y)-u_j(z)\bigr)
	\partial_{ij}w_\varepsilon(y)\dd y\\
	&-u_i(x)u_j(z)
	\int_\Omega f_\varepsilon(\xi)\BM_{ij}(\xi)\dd \xi.
	\end{aligned}
	\end{equation}
All these integrals converge absolutely.
\end{lemma}
\begin{proof}
	Both mollifiers in \eqref{eq:pressure-difference-mollifiers}
	have unit mass and are compactly supported in $\Omega$.
	Their difference $f_\varepsilon$ therefore has zero mean and
	belongs to $\Ccz(\Omega)$.
	It follows from \eqref{eq:neumann-shift} that
	$w_\varepsilon\in W^{2,4/3}(\Omega)$.
	In particular,
	$\partial_iw_\varepsilon\in W^{1,1}(\Omega)$
	for $i=1,2$.
	Thus $\partial_iw_\varepsilon$ is an admissible test function
	in \eqref{eq:static-incompressibility}, and we find
	\begin{equation}\label{eq:cross-cancellations}
	\sum_{j=1}^2
	\int_\Omega
	u_j(y)\partial_{ij}w_\varepsilon(y)\dd y=0,
	\qquad i=1,2.
	\end{equation}
	By symmetry of the Hessian, the sum over $i$
	also vanishes
	for each fixed $j$.
	Since $\operatorname{supp}f_\varepsilon$
	is a compact subset of $\Omega$,
	the Green function has no pole near the boundary
	when its first variable belongs to this support.
	We may therefore differentiate \eqref{eq:kernel-neumann-inverse}
	up to each open boundary piece. By symmetry of $G$,
	\begin{equation}\label{eq:regularized-potential-boundary-gradient}
	\partial_jw_\varepsilon(y)
	=
	\int_\Omega
	f_\varepsilon(\xi)\partial_{y_j}G(\xi,y)\dd \xi,
	\qquad y\in\partial\Omega\setminus\mathcal V.
	\end{equation}
	Near each $v\in\mathcal V$, we use
	\eqref{eq:green-mixed-derivative-estimate} to bound $|\nabla_yG(\xi,y)|$ by
	$C_{\Omega,\varepsilon}(1+|y-v|^{\kappa(v)-1})$,
	uniformly for $\xi\in\operatorname{supp}f_\varepsilon$.
	This bound is integrable along the boundary
	because $\kappa(v)>0$.
	Thus the boundary integral of
	\eqref{eq:regularized-potential-boundary-gradient}
	is absolutely convergent, and Fubini's theorem
	applies.

	For $i,j\in\{1,2\}$, the first equality below follows from the
	Sobolev divergence theorem and the second from
	\eqref{eq:regularized-potential-boundary-gradient} and
	\eqref{eq:pressure-boundary-matrix}.
	\begin{equation}\label{eq:mean-hessian}
	\int_\Omega\partial_{ij}w_\varepsilon(y)\dd y
	=
	\int_{\partial\Omega}
	\nu_i(y)\partial_jw_\varepsilon(y)\dd S_y
	=
	\int_\Omega
	f_\varepsilon(\xi)\BM_{ij}(\xi)\dd \xi.
	\end{equation}
	When we expand
	$\bigl(u_i(y)-u_i(x)\bigr)\bigl(u_j(y)-u_j(z)\bigr)$
	in the volume integral of \eqref{eq:regularized-pressure-difference},
	the two terms linear in $u(y)$ vanish by \eqref{eq:cross-cancellations}.
	The term containing $u_i(y)u_j(y)$ equals
	$\int_\Omega p(y)f_\varepsilon(y)\dd y$
	by \eqref{eq:static-pressure-duality},
	while by \eqref{eq:mean-hessian} the constant term contributes
	\[
	u_i(x)u_j(z)
	\int_\Omega f_\varepsilon(\xi)\BM_{ij}(\xi)\dd \xi.
	\]
	Subtracting this last term from the volume integral yields
	\eqref{eq:regularized-pressure-difference}.

	The volume integral is absolutely convergent
	because $u$ is bounded and
	$D^2w_\varepsilon\in L^{4/3}(\Omega)$.
	The other two integrals are finite since
	$p\in L^4(\Omega)$,
	$f_\varepsilon$ is smooth with compact support,
	and $\BM$ is smooth in $\Omega$.
\end{proof}

We next let $\varepsilon\to0$ in \eqref{eq:regularized-pressure-difference}
to obtain a pointwise formula for pressure differences.
Throughout the pressure estimates, we write
\[
 H:=[u]_{C^{0,\alpha}(\overline\Omega)},\qquad
 H(t):=[u(t,\cdot)]_{C^{0,\alpha}(\overline\Omega)}.
\]
We omit $t$ when it is fixed.

\begin{proposition}\label{prop:pressure-difference}
Let $\Omega$ be a bounded circular sector of diameter one.
Suppose that $0<\alpha<1$ and that
$u\in C^{0,\alpha}(\overline\Omega;\mathbb R^2)$ is divergence-free
in the sense of distributions and tangent to each open smooth
boundary piece.
Then $p$ admits a continuous representative in $\Omega$ satisfying
	\begin{equation}\label{eq:renormalized-pressure}
	\begin{aligned}
	p(x)-p(z)
	={}&
	\int_\Omega
	\bigl(u_i(y)-u_i(x)\bigr)
	\bigl(u_j(y)-u_j(z)\bigr)
	\partial_{y_i y_j}
	\bigl(G(x,y)-G(z,y)\bigr)\dd y\\
	&-u_i(x)u_j(z)
	\bigl(\BM_{ij}(x)-\BM_{ij}(z)\bigr)
	\end{aligned}
	\end{equation}
	for all distinct $x,z\in\Omega$.
The volume integral converges absolutely.
\end{proposition}
\begin{proof}
	For distinct $x,z\in\Omega$, let $f_\varepsilon$ and $w_\varepsilon$
	be as in Lemma~\ref{lem:regularized-pressure-difference}.
	We choose $r_0>0$ so that $\bar B_{2r_0}(x)$ and $\bar B_{2r_0}(z)$
	are disjoint compact subsets of $\Omega$ and restrict to
	$0<\varepsilon<r_0$.
	For $r_0$ sufficiently small, the function
	\begin{equation}\label{eq:local-fundamental}
	(\xi,y)\longmapsto G(\xi,y)+\frac1{2\pi}\log|\xi-y|
	\end{equation}
	extends smoothly across the diagonal when $\xi$ and $y$
	belong to the same ball.
	To verify joint smoothness, we use the identity
	\[
	\frac{\Phi(\xi)-\Phi(y)}{\xi-y}
	=\int_0^1\Phi'(y+\lambda(\xi-y))\dd\lambda,\qquad \xi\ne y.
	\]
	The segment from $y$ to $\xi$ stays in the chosen ball,
	so the quotient extends holomorphically across the diagonal
	with value $\Phi'(y)\ne0$. The singular term in
	\eqref{eq:four-image-formula} then takes the form
	\[
	-\frac1{2\pi}\log|\Phi(\xi)-\Phi(y)|
	=-\frac1{2\pi}\log|\xi-y|
	-\frac1{2\pi}\log\left|\frac{\Phi(\xi)-\Phi(y)}{\xi-y}\right|.
	\]
	For $r_0$ sufficiently small, the second term on the right
	is jointly smooth in either ball.
	The other three moduli in \eqref{eq:sector-log-moduli} are positive near
	an interior pair with $\xi=y$, and their logarithms are jointly smooth there.
	This proves the asserted smoothness of \eqref{eq:local-fundamental}.

	By \eqref{eq:kernel-neumann-inverse}
	and \eqref{eq:local-fundamental},
	\begin{equation}\label{eq:mollified-hessian}
	|D^2w_\varepsilon(y)|
	\leq C
	\left(
	1+(|y-x|+\varepsilon)^{-2}
	+(|y-z|+\varepsilon)^{-2}
	\right)
	\end{equation}
	for $y\in B_{r_0}(x)\cup B_{r_0}(z)$, uniformly in $\varepsilon$.
	Indeed, for the mollifier centered at $x$,
	if $|y-x|\geq2\varepsilon$, then
	$|y-\xi|\geq|y-x|/2$ for $\xi\in B_\varepsilon(x)$.
	We may then differentiate $\log|y-\xi|$ twice in $y$ under the
	integral to bound the Hessian by $C|y-x|^{-2}$.
	If $|y-x|<2\varepsilon$, the change of variables
	$\xi=x+\varepsilon b$ reduces these second derivatives
	to $\varepsilon^{-2}$ times the Hessian of
	the smooth convolution of $\eta$ with
	$-(2\pi)^{-1}\log|\cdot|$,
	evaluated in $B_2(0)$.
	The bound in this case is therefore $C\varepsilon^{-2}$.
	The same argument at $z$, with $\xi=z+\varepsilon b$ when
	$|y-z|<2\varepsilon$, yields $C(|y-z|+\varepsilon)^{-2}$.
	The smooth remainder
	\eqref{eq:local-fundamental} and the contributions
	from the mollifier centered at the other point have
	bounded second derivatives on each of the chosen balls.
	This completes the proof of \eqref{eq:mollified-hessian}.

	For $0<\delta<r_0$ and $y\in B_\delta(x)$, H\"older continuity
	implies $|u(y)-u(x)|\leq H|y-x|^\alpha$, while
	$|u(y)-u(z)|\leq2\|u\|_{L^\infty(\Omega)}$.
	Since $B_{r_0}(x)$ is separated from $z$, radial integration of
	the bound in \eqref{eq:mollified-hessian} about $x$ yields
	\begin{equation}\label{eq:regularized-pressure-local-tail}
	\int_{B_\delta(x)}
	|u(y)-u(x)|\,|u(y)-u(z)|\,|D^2w_\varepsilon(y)|\dd y
	\leq C
	\left(
	\delta^{\alpha+2}
	+\int_0^\delta
	\frac{r^{\alpha+1}}{(r+\varepsilon)^2}\dd r
	\right)
	\leq C\delta^\alpha.
	\end{equation}
	The last inequality uses
	$r^{\alpha+1}(r+\varepsilon)^{-2}
	\leq r^{\alpha-1}$ and $\alpha>0$.
	On $B_\delta(z)$ the same bound follows from
	\eqref{eq:mollified-hessian} with the roles of $x$ and $z$
	interchanged.
	For each fixed $y\in\Omega\setminus\{x,z\}$, the supports of
	both mollifiers are separated from $y$ once
	$\varepsilon<\tfrac12\min\{|y-x|,|y-z|\}$.
	By symmetry of $G$, we may differentiate \eqref{eq:kernel-neumann-inverse}
	with respect to $y$ to obtain
	\begin{equation}\label{eq:regularized-hessian-away-poles}
	D^2w_\varepsilon(y)
	=
	\int_\Omega
	f_\varepsilon(\xi)D_y^2G(\xi,y)\dd \xi
	\xrightarrow{\varepsilon\to0}
	D_y^2\bigl(G(x,y)-G(z,y)\bigr).
	\end{equation}
	The convergence follows from continuity of
	$D_y^2G(\xi,y)$ in $\xi$ near $x$ and $z$.

	For fixed $0<\delta<r_0$, suppose that $\varepsilon<\delta/2$.
	For $y\in\Omega\setminus(B_\delta(x)\cup B_\delta(z))$
	and $\xi$ in the support of either mollifier,
	$|\xi-y|\geq\delta/2$.
	Since each mollifier is nonnegative with integral one,
	we deduce from the second derivative estimate in
	Proposition~\ref{prop:green-derivative-estimates} that
	\begin{equation}\label{eq:regularized-hessian-corner-majorant}
	|D^2w_\varepsilon(y)|
	\leq C
	\begin{cases}
	1+|y|^{\kappa-2}, & \omega\ne\pi,\quad\kappa<2,\\
	1, & \text{otherwise},
	\end{cases}
	\end{equation}
	uniformly in $\varepsilon$.
	The function on the right of
	\eqref{eq:regularized-hessian-corner-majorant}
	is integrable over $\Omega$, because
	$\int_0^1 r^{\kappa-1}\dd r<\infty$.
	Since $u$ is bounded, dominated convergence applies to the volume
	integral in \eqref{eq:regularized-pressure-difference} over
	$\Omega\setminus(B_\delta(x)\cup B_\delta(z))$ as $\varepsilon\to0$.

	On the two balls, Fatou's lemma applied to
	\eqref{eq:regularized-hessian-away-poles} with the bound
	\eqref{eq:regularized-pressure-local-tail} yields
	\[
	\int_{B_\delta(x)\cup B_\delta(z)}
	|u(y)-u(x)|\,|u(y)-u(z)|\,
	|D_y^2(G(x,y)-G(z,y))|\dd y
	\le C\delta^\alpha.
	\]
	In view of \eqref{eq:regularized-hessian-corner-majorant},
	the volume integral in \eqref{eq:renormalized-pressure} thus converges
	absolutely. On the two balls, the difference between the volume
	integrals in \eqref{eq:regularized-pressure-difference} and
	\eqref{eq:renormalized-pressure} is at most $C\delta^\alpha$,
	uniformly in $\varepsilon$. Convergence on all of $\Omega$ follows
	by first letting $\varepsilon\to0$ and then $\delta\to0$.
	Since $\BM$ is continuous in $\Omega$,
	\[
	\int_\Omega f_\varepsilon(\xi)\BM_{ij}(\xi)\dd \xi
	\xrightarrow{\varepsilon\to0}
	\BM_{ij}(x)-\BM_{ij}(z).
	\]
	Thus the difference of the two pressure averages on the left of
	\eqref{eq:regularized-pressure-difference} has a finite limit for
	all distinct $x,z\in\Omega$. If $z$ is a Lebesgue point of $p$,
	the average at $z$ converges to $p(z)$. It follows that the average
	at every $x\ne z$ also has a finite limit. We may
	therefore define
	\begin{equation}\label{eq:pressure-continuous-representative}
	\widetilde p(x):=
	\lim_{\varepsilon\to0}
	\int_\Omega
	p(y)\varepsilon^{-2}
	\eta((y-x)/\varepsilon)\dd y,
	\qquad x\in\Omega.
	\end{equation}
	The left-hand side of \eqref{eq:regularized-pressure-difference}
	thus tends to $\widetilde p(x)-\widetilde p(z)$ for all distinct $x,z\in\Omega$.
	In view of the limits on the right, \eqref{eq:renormalized-pressure}
	holds for $\widetilde p$.

	To prove continuity at $x_0\in\Omega$, we choose
	$z\in\Omega\setminus\{x_0\}$ and
	restrict $x$ to a small closed ball about $x_0$
	contained in $\Omega$ and separated from $z$.
	The local estimates leading to
	\eqref{eq:regularized-pressure-local-tail}
	then have constants independent of $x$,
	because the smooth remainders of the form
	\eqref{eq:local-fundamental}
	have uniformly bounded second derivatives
	on these fixed interior neighborhoods.	
	For sufficiently small $\delta>0$ and
	$|x-x_0|<\delta/2$,
	we have $B_\delta(x_0)\subset B_{2\delta}(x)$. Hence the limiting
	form of \eqref{eq:regularized-pressure-local-tail} yields
	\begin{equation}\label{eq:pressure-continuity-pole-tails}
	\begin{aligned}
	&\int_{B_\delta(x_0)\cup B_\delta(z)}
	|u(y)-u(x)|\,|u(y)-u(z)|\times
	\left|D_y^2\bigl(G(x,y)-G(z,y)\bigr)\right|
	\dd y
	\leq C\delta^\alpha.
	\end{aligned}
	\end{equation}
	In particular, \eqref{eq:pressure-continuity-pole-tails} holds
	for $x=x_0$.

	On $\Omega\setminus
	(B_\delta(x_0)\cup B_\delta(z))$,
	the integrand in \eqref{eq:renormalized-pressure}
	converges pointwise as $x\to x_0$.
	Moreover, by \eqref{eq:green-mixed-derivative-estimate},
	its absolute value is bounded by the integrable
	function on the right-hand side of
	\eqref{eq:regularized-hessian-corner-majorant},
	with a constant independent of $x$ for fixed $\delta$.
	Dominated convergence therefore applies
	on this fixed region.
	The boundary matrix term in
	\eqref{eq:renormalized-pressure}
	also converges, since $u$ and $\BM$
	are continuous in $\Omega$.	
	Thus, when we compare $\widetilde p(x)-\widetilde p(z)$ with
	$\widetilde p(x_0)-\widetilde p(z)$, only the integrals over the
	two balls remain to be estimated. By \eqref{eq:pressure-continuity-pole-tails},
	\[
	\limsup_{x\to x_0}
	|\widetilde p(x)-\widetilde p(x_0)|
	\leq C\delta^\alpha.
	\]
	Since $\delta$ is arbitrary, $\widetilde p$ is continuous at $x_0$.
	By \eqref{eq:pressure-continuous-representative}, $\widetilde p(x)=p(x)$
	at every Lebesgue point of $p$, so we henceforth write $p$ for $\widetilde p$.
\end{proof}

We next study \eqref{eq:renormalized-pressure} as $z$ approaches
a vertex. For the integral over $\Omega$, we first prove
$L^1$ convergence of the integrand $Q_z$ defined below.

\begin{lemma}\label{lem:vertex-pole-uniform-integrability}
Let $\Omega$ be a bounded circular sector of diameter one and suppose that
$u\in C^{0,\alpha}(\overline\Omega;\mathbb R^2)$ for some $0<\alpha<1$.
Fix $x\in\Omega$ and $b\in\mathcal V$.
For $z\in(\Omega\cup\{b\})\setminus\{x\}$, we define
	\begin{equation}\label{eq:interior-moving-pole-integrand}
	Q_z(y):=
	\bigl(u_i(y)-u_i(x)\bigr)
	\bigl(u_j(y)-u_j(z)\bigr)
	\partial_{y_i y_j}
	\bigl(G(x,y)-G(z,y)\bigr),
	\end{equation}
	for $y\in\Omega\setminus\{x,z\}$.
	Then $Q_z\to Q_b$ in $L^1(\Omega)$ as $\Omega\ni z\to b$.
\end{lemma}
\begin{proof}
	We choose $\rho_0>0$ sufficiently small that
	$\bar B_{4\rho_0}(x)\subset\Omega$,
	the balls of radius $4\rho_0$ centered at $x$, $b$,
	and the other vertices are pairwise disjoint,
	and $\rho_0<1/4$.
	The constants below are independent of $z$ and $0<\delta<\rho_0$
	and are uniform in $b$ since $\mathcal V$ is finite.
	In \eqref{eq:interior-moving-pole-integrand},
	we estimate separately the contributions of
	$D_y^2G(x,y)$ and $D_y^2G(z,y)$.

	Let $0<\delta<\rho_0$ and
	$z\in\Omega\cap B_{\delta/2}(b)$.
	For $y\in\Omega\cap B_\delta(b)$,
	\[
	|u(y)-u(x)|\leq2\|u\|_{L^\infty(\Omega)},
	\qquad
	|u(y)-u(z)|\leq H|y-z|^\alpha.
	\]
	Since $B_\delta(b)\subset B_{3\delta/2}(z)$,
	we can apply \eqref{eq:green-mixed-derivative-estimate}
	and \eqref{eq:pole-integral} to obtain
	\begin{equation}\label{eq:moving-kernel-weighted-integral}
	\begin{aligned}
	&\int_{\Omega\cap B_\delta(b)}
	|u(y)-u(x)|\,|u(y)-u(z)|
	|D_y^2G(z,y)|\dd y\\
	&
	\leq C
	\int_{\Omega\cap B_{3\delta/2}(z)}
	|y-z|^{\alpha-2}\W_2(y,|y-z|)\dd y
	\leq C\delta^\alpha.
	\end{aligned}
	\end{equation}	
	For the contribution of $D_y^2G(x,y)$,
	we have $B_\delta(b)\subset B_{3\delta/2}(z)$ and hence
	$|u(y)-u(z)|\leq C H\delta^\alpha$.
	By Lemma~\ref{lem:other-corner-hessian}, the integral of
	$|D_y^2G(x,y)|$ over $\Omega\cap B_\delta(b)$
	is bounded uniformly in $\delta$.
	Consequently,
	\[
	\int_{\Omega\cap B_\delta(b)}
	|u(y)-u(x)|\,|u(y)-u(z)|
	|D_y^2G(x,y)|\dd y
	\leq C\delta^\alpha.
	\]
	Combining this with \eqref{eq:moving-kernel-weighted-integral},
	we find that for $0<\delta<\rho_0$
	\[
	\sup_{z\in\Omega\cap B_{\delta/2}(b)}
	\int_{\Omega\cap B_\delta(b)}|Q_z(y)|\dd y
	\leq C\delta^\alpha.
	\]

	For $y\in B_{\rho_0}(x)$ and
	$z\in\Omega\cap B_{\rho_0}(b)$,
	the point $y$ remains separated from $z$
	and from every vertex.
	By \eqref{eq:green-mixed-derivative-estimate},
	$|D_y^2G(z,y)|$ is therefore uniformly bounded,
	whereas $|D_y^2G(x,y)|\leq C|y-x|^{-2}$.
	Since $|u(y)-u(x)|\leq H|y-x|^\alpha$,
	it follows from \eqref{eq:interior-moving-pole-integrand} that
	\begin{equation}\label{eq:fixed-pole-integrand-bound}
	|Q_z(y)|\leq C|y-x|^{\alpha-2},
	\qquad 0<|y-x|<\rho_0.
	\end{equation}
	Radial integration of \eqref{eq:fixed-pole-integrand-bound}
	over $B_\delta(x)$ yields
	\[
	\sup_{z\in\Omega\cap B_{\rho_0}(b)}
	\int_{B_\delta(x)}|Q_z(y)|\dd y
	\leq C\delta^\alpha.
	\]

	For any remaining vertex $v\ne b$, the distances of $x$ and
	$z\in\Omega\cap B_{\rho_0}(b)$ from $v$ are bounded below by $2\rho_0$.
	Since the velocity increments are bounded, we can apply
	\eqref{eq:other-corner-integral} to each pole to obtain, uniformly in $z$,
	\[
	\int_{\Omega\cap B_\delta(v)}|Q_z(y)|\dd y
	\leq C\int_{\Omega\cap B_\delta(v)}
	\bigl(|D_y^2G(x,y)|+|D_y^2G(z,y)|\bigr)\dd y
	\leq C\delta^{\min\{\kappa(v),2\}}.
	\]

	For fixed $0<\delta<\rho_0$, it follows from
	Proposition~\ref{prop:vertex-kernel} that
	$D_y^2G(z,y)\to D_y^2G(b,y)$ as $z\in\Omega$ tends to $b$,
	uniformly in $y$ on the compact set
	\[
	\overline\Omega\setminus
	\biggl(B_\delta(x)\cup\bigcup_{v\in\mathcal V}B_\delta(v)\biggr).
	\]
	Since $u(z)\to u(b)$, we also have uniform convergence of
	$Q_z$ to $Q_b$ on this set.

	By Fatou's lemma, the bound near $b$ persists in the limit, so
	\[
	\int_{\Omega\cap B_\delta(b)}|Q_b(y)|\dd y
	\leq\liminf_{z\to b}
	\int_{\Omega\cap B_\delta(b)}|Q_z(y)|\dd y
	\leq C\delta^\alpha.
	\]
	The same argument at $x$ and at each $v\ne b$ yields
	\[
	\int_{B_\delta(x)}|Q_b(y)|\dd y\leq C\delta^\alpha,
	\qquad
	\int_{\Omega\cap B_\delta(v)}|Q_b(y)|\dd y
	\leq C\delta^{\min\{\kappa(v),2\}}.
	\]
	In particular, $Q_b\in L^1(\Omega)$.
	By uniform convergence outside the balls, it remains to bound the
	integrals of $|Q_z|$ and $|Q_b|$ over the excluded balls.
	Summing the preceding estimates, we find
	\[
	\limsup_{z\to b}
	\|Q_z-Q_b\|_{L^1(\Omega)}
	\leq C
	\bigg(
	\delta^\alpha
	+\sum_{\substack{v\in\mathcal V\\v\ne b}}
	\delta^{\min\{\kappa(v),2\}}
	\bigg).
	\]
	Since all exponents on the right are positive, the $L^1$ convergence
	follows on letting $\delta\to0$.
\end{proof}

If $u$ is also tangent to each open smooth boundary piece,
then $u$ vanishes at every vertex by Lemma~\ref{lem:velocity-at-vertices}.
In view of \eqref{eq:velocity-corner-decay} and \eqref{eq:matrix-log-bound},
the boundary term in \eqref{eq:renormalized-pressure} therefore
tends to zero as $z$ approaches a vertex.

\begin{proposition}\label{prop:vertex-pressure}
Let $\Omega$ be a bounded circular sector of diameter one.
Suppose that $0<\alpha<1$ and that
$u\in C^{0,\alpha}(\overline\Omega;\mathbb R^2)$ is divergence-free
in the sense of distributions and tangent to each open smooth
boundary piece.
For the continuous representative of $p$ in $\Omega$, the limit
$p(v):=\lim_{\Omega\ni z\to v}p(z)$ exists at every $v\in\mathcal V$.
Moreover, for every $x\in\Omega$ and $v\in\mathcal V$,
	\begin{equation}\label{eq:vertex-renormalized-pressure}
	p(x)-p(v)
	=
	\int_\Omega
	\bigl(u_i(y)-u_i(x)\bigr)u_j(y)
	\partial_{y_i y_j}
	\bigl(G(x,y)-G(v,y)\bigr)\dd y.
	\end{equation}
	The integral is absolutely convergent.
\end{proposition}

\begin{proof}
	For fixed $x\in\Omega$ and $v\in\mathcal V$, we pass to the limit
	as $z\to v$ in \eqref{eq:renormalized-pressure} of
	Proposition~\ref{prop:pressure-difference}.
	Since $u(v)=0$ by \eqref{eq:velocity-corner-decay}, it follows
	from Lemma~\ref{lem:vertex-pole-uniform-integrability} that the
	volume integral in \eqref{eq:renormalized-pressure} tends to the
	absolutely convergent integral
	in \eqref{eq:vertex-renormalized-pressure}.
	For the boundary matrix term, we deduce from
	\eqref{eq:velocity-corner-decay} and \eqref{eq:matrix-log-bound} that
	\[
	\left|
	u_i(x)u_j(z)
	\bigl(\BM_{ij}(x)-\BM_{ij}(z)\bigr)
	\right|
	\leq C|z-v|^\alpha
	\bigl(1+|\log|z-v||\bigr)
	\longrightarrow 0.
	\]
	Thus $p(z)$ has a finite limit $p(v)$ and \eqref{eq:vertex-renormalized-pressure} follows.
\end{proof}

To prove continuity up to the boundary, we first compare
$p(x)$ with its value at a vertex using
\eqref{eq:vertex-renormalized-pressure}. We then apply
\eqref{eq:renormalized-pressure} to pairs of nearby interior points.

For estimates at a fixed vertex $v$ we write
\[
 r:=|x-v|,\qquad s:=|y-v|,\qquad \lambda(v):=\min\{1,\kappa(v)\}.
\]
Thus $\lambda(0)=\min\{1,\kappa\}$ when $\omega\ne\pi$,
and $\lambda(v_\pm)=1$.

Let $0<r_0<1/16$ be small enough that the balls $B_{4r_0}(v)$,
$v\in\mathcal V$, are disjoint and lie within the chosen corner
neighborhoods. At either outer vertex $v_\pm$ the ball must also
avoid the other radial side.
The neighborhoods and $r_0$ depend only on $\Omega$.
In \eqref{eq:vertex-renormalized-pressure} we need a bound for
$D_y^2(G(x,y)-G(v,y))$ when $|y-v|\geq2|x-v|$.

\begin{lemma}\label{lem:vertex-difference}
Let $\Omega$ be a bounded circular sector of diameter one
and fix a vertex $v\in\mathcal V$.
There is $r_0>0$, depending only on $\Omega$, such that
for $x,y\in\Omega$ with  $r<r_0$ and $s\ge2r$,
	\begin{equation}\label{eq:vertex-far-kernel}
	|D_y^2(G(x,y)-G(v,y))|
	\leq C_\Omega r^{\lambda(v)}s^{-2-\lambda(v)}
	\W_2(y,s).
	\end{equation}
\end{lemma}

\begin{proof}
	We parametrize the segment from $v$ to $x$ by
	$\xi(\rho):=v+\rho(x-v)/r$, where $0<\rho\leq r$.
	If $v=0$, this segment lies in the sector and hence in $\Omega$.
	If $v\in\{v_+,v_-\}$,
	$\Omega$ agrees locally with the intersection of the disk
	and the half-plane determined by the incident radial side.
	This intersection is convex, so the segment also lies
	in $\Omega$ in that case.
		Since $\rho\leq r\leq s/2$,
	\begin{equation}\label{eq:vertex-segment-distance}
	\frac{s}{2}\leq |y-\xi(\rho)|\leq\frac{3s}{2}.
	\end{equation}
	The distance from $\xi(\rho)$ to every vertex other than
	$v$ is bounded below independently of $\rho$.
	Since $|\xi(\rho)-v|=\rho$ and $s\leq1$, the weight in
	\eqref{eq:sector-green-weight} satisfies
	\begin{equation}\label{eq:vertex-segment-weight}
	\W_1(\xi(\rho),s)\leq
	\begin{cases}
	C_\Omega, & \kappa(v)\geq1,\\
	C_\Omega\bigl(1+(s/\rho)^{1-\kappa(v)}\bigr),
	& \kappa(v)<1.
	\end{cases}
	\end{equation}

	For $0<\varepsilon<r$, integration along $\xi$ yields
	\begin{equation}\label{eq:vertex-truncated-segment}
	D_y^2G(x,y)-D_y^2G(\xi(\varepsilon),y)
	=
	\int_\varepsilon^r
	\frac{x-v}{r}\cdot
	\nabla_xD_y^2G(\xi(\rho),y)\dd \rho.
	\end{equation}
	Since $|y-\xi(\rho)|\leq 3s/2$ by \eqref{eq:vertex-segment-distance},
	it follows from \eqref{eq:sector-green-weight} that
	$\W_m(z,|y-\xi(\rho)|)\leq (3/2)^m\W_m(z,s)$ for $m=1,2$ and $z\in\Omega$.
	We can therefore apply \eqref{eq:green-mixed-derivative-estimate}
	to bound the integrand in
	\eqref{eq:vertex-truncated-segment} by
	$C_\Omega s^{-3}\W_1(\xi(\rho),s)\W_2(y,s)$.
	This bound is integrable in $\rho$ near zero by
	\eqref{eq:vertex-segment-weight}, since $\kappa(v)>0$.
	For fixed $x,y$, Proposition~\ref{prop:vertex-kernel} ensures that
	$D_y^2G(\xi(\varepsilon),y)\to D_y^2G(v,y)$ as $\varepsilon\to0$.
	Passing to the limit in \eqref{eq:vertex-truncated-segment},
	we conclude that
	\begin{equation}\label{eq:vertex-segment-integral}
	|D_y^2(G(x,y)-G(v,y))|
	\leq C_\Omega s^{-3}\W_2(y,s)
	\int_0^r\W_1(\xi(\rho),s)\dd \rho.
	\end{equation}

	If $\kappa(v)\geq1$, the integral in
	\eqref{eq:vertex-segment-integral} is at most
	$C_\Omega r$ by \eqref{eq:vertex-segment-weight}.
	If $\kappa(v)<1$, we integrate
	\eqref{eq:vertex-segment-weight} and use $r\leq s$
	to obtain
	\[
	\int_0^r\W_1(\xi(\rho),s)\dd \rho
	\leq C_\Omega
	\bigl(r+s^{1-\kappa(v)}r^{\kappa(v)}\bigr)
	\leq C_\Omega s^{1-\kappa(v)}r^{\kappa(v)}.
	\]
	In either case, \eqref{eq:vertex-far-kernel} follows by substitution
	into \eqref{eq:vertex-segment-integral}.
\end{proof}

With \eqref{eq:vertex-far-kernel} we can now estimate the contribution
from $s\geq 2r$ in \eqref{eq:vertex-renormalized-pressure}.

\begin{proposition}\label{prop:vertex-rate}
Let $\Omega$ be a bounded circular sector of diameter one.
Suppose that $0<\alpha<1/2$ and that
$u\in C^{0,\alpha}(\overline\Omega;\mathbb R^2)$ is divergence-free
in the sense of distributions and tangent to each open smooth
boundary piece.
There exists $r_0>0$, depending only on $\Omega$, such that
for every $v\in\mathcal V$ and $x\in\Omega$ with $r<r_0$,
	\begin{equation}\label{eq:vertex-rate}
	|p(x)-p(v)|
	\leq C_{\Omega,\alpha}[u]_{C^{0,\alpha}(\overline\Omega)}^2
	\begin{cases}
	r^{2\alpha}, & 2\alpha<\kappa(v),\\
	r^{2\alpha}(1+|\log r|), & 2\alpha=\kappa(v),\\
	r^{\kappa(v)}, & 2\alpha>\kappa(v).
	\end{cases}
	\end{equation}
	Since $\kappa(v_\pm)=2$, the last two cases can occur only at the origin.
\end{proposition}

\begin{proof}
	For $v\in\mathcal V$ and $x\in\Omega$ with $r<r_0$,
	we estimate the integral in
	\eqref{eq:vertex-renormalized-pressure}
	separately over $\Omega\cap B_{2r}(v)$
	and $\Omega\setminus B_{2r}(v)$.

	For $s<2r$, it follows from \eqref{eq:velocity-corner-decay}
	and the H\"older continuity of $u$ that
	\begin{equation}\label{eq:vertex-near-velocity-bounds}
	|u(y)|\leq Hs^\alpha,
	\qquad
	|u(y)-u(x)|\leq H|y-x|^\alpha,
	\qquad
	|y-x|<3r.
	\end{equation}
	For the pole at $x$, we bound the Hessian by
	\eqref{eq:green-mixed-derivative-estimate} and apply
	\eqref{eq:pole-integral} to conclude that
	\begin{equation}\label{eq:vertex-near-interior-pole}
	\begin{aligned}
	&\int_{\Omega\cap B_{2r}(v)}
	|u(y)-u(x)|\,|u(y)|\,|D_y^2G(x,y)|\dd y\\
	&\leq C_\Omega H^2r^\alpha
	\int_{\Omega\cap B_{3r}(x)}
	|y-x|^{\alpha-2}\W_2(y,|y-x|)\dd y
	\leq C_{\Omega,\alpha}H^2r^{2\alpha}.
	\end{aligned}
	\end{equation}
		For the kernel with pole $v$,
	we deduce from \eqref{eq:vertex-green-derivatives} that
	$|D_y^2G(v,y)|\leq C_\Omega s^{-2}$ when $s<2r$.
	Indeed, the weight $\W_2(y,s)$ is bounded there
	by \eqref{eq:sector-green-weight},
	since $|y-v|=s$ and this neighborhood
	is separated from the other vertices.
	Using \eqref{eq:vertex-near-velocity-bounds} and integrating
	in polar coordinates about $v$, we find
	\begin{equation}\label{eq:vertex-near-vertex-pole}
	\int_{\Omega\cap B_{2r}(v)}
	|u(y)-u(x)|\,|u(y)|\,|D_y^2G(v,y)|\dd y \leq C_\Omega H^2r^\alpha
	\int_0^{2r}s^{\alpha-1}\dd s
	\leq C_{\Omega,\alpha}H^2r^{2\alpha}.
	\end{equation}
	By \eqref{eq:vertex-near-interior-pole}
	and \eqref{eq:vertex-near-vertex-pole},
	the integral over
	$\Omega\cap B_{2r}(v)$ is bounded by
	$C_{\Omega,\alpha}H^2r^{2\alpha}$.

	For $s\geq2r$, we use the fact that $u$ vanishes at $v$ to obtain
	\begin{equation}\label{eq:vertex-far-velocity-product}
	|u(y)-u(x)|\,|u(y)|
	\leq H^2(s^\alpha+r^\alpha)s^\alpha
	\leq C_\alpha H^2s^{2\alpha}.
	\end{equation}
	Combining \eqref{eq:vertex-far-velocity-product}
	with \eqref{eq:vertex-far-kernel}, we find
	\begin{equation}\label{eq:vertex-far-pressure-integral}
	\begin{aligned}
	&\int_{\Omega\setminus B_{2r}(v)}
	|u(y)-u(x)|\,|u(y)|
	\,|D_y^2(G(x,y)-G(v,y))|\dd y\\
	&\leq C_{\Omega,\alpha}H^2r^{\lambda(v)}
	\int_{\Omega\setminus B_{2r}(v)}
	s^{2\alpha-2-\lambda(v)}\W_2(y,s)\dd y.
	\end{aligned}
	\end{equation}
	Since $s\leq1$ and $2+\lambda(v)-2\alpha>0$,
	we can apply \eqref{eq:hardy-integral} with center $v$, lower radius $2r$,
	and exponent $2+\lambda(v)-2\alpha$ to bound
	the right-hand side of \eqref{eq:vertex-far-pressure-integral} by
	\[
	C_{\Omega,\alpha}H^2r^{\lambda(v)}
	\left(1+\int_{2r}^1s^{2\alpha-\lambda(v)-1}\dd s\right).
	\]
	Combining the estimates over $\Omega\cap B_{2r}(v)$ and
	$\Omega\setminus B_{2r}(v)$, we deduce from
	\eqref{eq:vertex-renormalized-pressure} that
	\begin{equation}\label{eq:vertex-radial-integral}
	|p(x)-p(v)|
	\leq C_{\Omega,\alpha}H^2
	\left[
	r^{2\alpha}
	+r^{\lambda(v)}
	\left(1+\int_{2r}^1s^{2\alpha-\lambda(v)-1}\dd s\right)
	\right].
	\end{equation}

	In \eqref{eq:vertex-radial-integral},
	\[
	\int_{2r}^1s^{2\alpha-\lambda(v)-1}\dd s
	=
	\begin{cases}
	\dfrac{1-(2r)^{2\alpha-\lambda(v)}}{2\alpha-\lambda(v)},
	 & 2\alpha\ne\lambda(v),\\[4pt]
	\log(1/(2r)), & 2\alpha=\lambda(v).
	\end{cases}
	\]
	For $2\alpha<\lambda(v)$ the integral is bounded by
	$C_{\Omega,\alpha}r^{2\alpha-\lambda(v)}$, and for
	$2\alpha>\lambda(v)$ it is bounded by $C_{\Omega,\alpha}$.
	Finally, when $\kappa(v)\geq1$,
	$\lambda(v)=1>2\alpha$, so only the first case occurs.
	When $\kappa(v)<1$, $\lambda(v)=\kappa(v)$.
	This proves \eqref{eq:vertex-rate} in all three cases.
\end{proof}

For distinct $x,z\in\Omega$, set
\[
 \rho:=|x-z|,\qquad a:=\min\{\dist(x,\mathcal V),\dist(z,\mathcal V)\}.
\]
When $\rho$ is small compared with $a$, we first estimate the boundary matrix term in
\eqref{eq:renormalized-pressure}.

\begin{lemma}\label{lem:pressure-boundary-correction}
Let $\Omega$ be a bounded circular sector of diameter one.
Suppose that $u\in C^{0,\alpha}(\overline\Omega;\mathbb R^2)$,
where $0<\alpha<1/2$, and that $u(v)=0$ for every $v\in\mathcal V$.

There exists $c_0\in(0,1)$, depending only on $\Omega$,
	such that for $x,z\in\Omega$,
	\begin{equation}\label{eq:pressure-boundary-correction}
	|u_i(x)u_j(z)(\BM_{ij}(x)-\BM_{ij}(z))|
	\leq C_{\Omega,\alpha}H^2\rho^{2\alpha},
	\qquad 0<\rho\leq c_0a.
	\end{equation}
\end{lemma}

\begin{proof}
	Let $v$ be a vertex whose distance to one of
	$x,z$ equals $a$.
	Its distance to the other point is at most $a+\rho$.
	Since $u(v)=0$ and $\rho\leq a$,
	\begin{equation}\label{eq:close-velocity-product}
	|u(x)|\,|u(z)|
	\leq H^2a^\alpha(a+\rho)^\alpha
	\leq C_\alpha H^2a^{2\alpha}.
	\end{equation}
	For every $y\in\Omega$, $|u(y)|\leq H|y-v|^\alpha\leq H$
	since $d_\Omega=1$. Thus $|u(x)|\,|u(z)|\leq H^2$.

	We choose $c_0$ small enough that
	Lemma~\ref{lem:pole-curves} applies whenever
	$\rho\leq c_0a$.
	The curve $\gamma$ joins $x$ to $z$
	inside $\Omega$ and has length at most $C_\Omega\rho$.
	By \eqref{eq:pole-curve-geometry},
	$|\xi-x|\leq C_\Omega\rho$ for $\xi\in\gamma$.
	After decreasing $c_0$ if necessary,
	\begin{equation}\label{eq:boundary-curve-vertex-distance}
	|\xi-v|
	\geq |x-v|-|\xi-x|
	\geq a/2,
	\qquad \xi\in\gamma,\quad v\in\mathcal V.
	\end{equation}

	If $\min\{|x|,|z|\}<R/4$, we take $c_0$
	small enough that $\gamma$ lies in $B_{R/2}(0)$.
	For $\omega\ne\pi$, we deduce from \eqref{eq:sector-origin-kernel} that
	$\nabla_\xi G(\xi,0)=\omega^{-1}(R^{-2}-|\xi|^{-2})\xi$.
	For $|\xi|<R/2$, we can use \eqref{eq:sector-arc-kernel-near-origin}
	to bound the gradients of the two outer vertex terms and the arc integral
	by $C_\Omega(1+|\xi|^{\kappa-1})$. It follows from
	\eqref{eq:boundary-matrix-decomposition} that
	$|\nabla\BM(\xi)|\leq C_\Omega(1+|\xi|^{-1})$ throughout this region.
	In this case $0\in\mathcal V$, so by
	\eqref{eq:boundary-curve-vertex-distance}
	we have $|\xi|\geq a/2$ on $\gamma$.
	For $\omega=\pi$, we know from Proposition~\ref{prop:boundary-matrix-expansion} that
	$|\nabla\BM(\xi)|\leq C_\Omega$.
	Since $a\leq1$, both bounds are at most $C_\Omega/a$.
	Integration along $\gamma$ now yields
	\begin{equation*}
	|\BM(x)-\BM(z)|\leq C_\Omega\rho/a.
	\end{equation*}
	Combining this inequality with \eqref{eq:close-velocity-product},
	we bound the boundary matrix term by
	\begin{equation}\label{eq:boundary-power-comparison}
	C_{\Omega,\alpha}H^2\rho a^{2\alpha-1}
	=
	C_{\Omega,\alpha}H^2\rho^{2\alpha}
	(\rho/a)^{1-2\alpha}
	\leq C_{\Omega,\alpha}H^2\rho^{2\alpha}.
	\end{equation}

	It remains to consider $|x|,|z|\geq R/4$.
	On this annular region, the boundary matrix satisfies
	\begin{equation}\label{eq:sector-annular-matrix}
	\left|\BM(x)-\BM(z)+\frac{2}{\pi}
	\sum_{v\in\{v_+,v_-\}}A_v\log\frac{|x-v|}{|z-v|}\right|
	\leq C_\Omega\rho.
	\end{equation}
	To prove this estimate, we use
	\eqref{eq:boundary-matrix-decomposition}
	and \eqref{eq:sector-outer-kernels}.
	For each outer vertex $v$, it follows from
	\eqref{eq:outer-distance-factorization} that
	$\log|\Phi(x)-\Phi(v)|-\log|x-v|$
	extends smoothly across $v$.
	Away from $v$, both distances are positive on the annular region.
	Thus subtracting
	$-(2/\pi)\log|x-v|$ from $G(v,x)$
	leaves a smooth function on the annular region.
	The origin contribution, present when $\omega\ne\pi$,
	is also smooth there.
	With the Lipschitz bound \eqref{eq:arc-matrix-modulus} for the
	circular-arc integral, we now obtain \eqref{eq:sector-annular-matrix}.
	For each $v\in\{v_+,v_-\}$,
	\[
	\bigl|\log|x-v|-\log|z-v|\bigr|
	\leq
	\frac{\bigl||x-v|-|z-v|\bigr|}
	{\min\{|x-v|,|z-v|\}}
	\leq\frac{\rho}{a}.
	\]
	By \eqref{eq:close-velocity-product}, the logarithmic terms in
	\eqref{eq:sector-annular-matrix} contribute at most
	$C_{\Omega,\alpha}H^2\rho a^{2\alpha-1}$, while the remainder contributes
	at most $C_\Omega H^2\rho$ since $\|u\|_{L^\infty(\Omega)}\leq H$.
	Both are bounded by $C_{\Omega,\alpha}H^2\rho^{2\alpha}$ by
	\eqref{eq:boundary-power-comparison} and $0<\rho\leq1$.
\end{proof}

To estimate pressure differences when the separation of the two
points is small compared with their distances to the vertices,
we set
\[
 \lambda:=\min_{v\in\mathcal V}\lambda(v)=\min\{1,\kappa\}.
\]
The following estimate remains uniform as the points approach
an open boundary piece.

\begin{proposition}\label{prop:close-pairs}
Let $\Omega$ be a bounded circular sector of diameter one.
Suppose that $0<\alpha<1/2$ and that
$u\in C^{0,\alpha}(\overline\Omega;\mathbb R^2)$ is divergence-free
in the sense of distributions and tangent to each open smooth
boundary piece.
	There exists $c_0\in(0,1/4)$, depending only on $\Omega$,
	such that, for $x,z\in\Omega$ with $0<\rho\leq c_0a$,
	\begin{equation}\label{eq:close-pairs}
	|p(x)-p(z)|
	\leq C_{\Omega,\alpha}[u]_{C^{0,\alpha}(\overline\Omega)}^2
	\left[
	\rho^{2\alpha}
	+\rho a^{\lambda-1}
	\left(1+\int_{a/2}^1s^{2\alpha-\lambda-1}\dd s\right)
	\right].
	\end{equation}
	If both points lie in $B_{r_0}(v)$ for some $v\in\mathcal V$, with
	$r_0>0$ sufficiently small depending only on $\Omega$, then
	$a=\min\{|x-v|,|z-v|\}$. At either outer vertex,
the same estimate holds with $\lambda=1$.
\end{proposition}

\begin{proof}
	With $L_\Omega$ as in Proposition~\ref{prop:green-pole-difference},
	we choose $c_0$ so that $2c_0$ does not exceed
	the constant in
	Lemma~\ref{lem:pressure-boundary-correction}
	and $2L_\Omega c_0\leq1/4$.
	We prove \eqref{eq:close-pairs} under the slightly weaker
	restriction $\rho\leq2c_0a$, which still ensures
	$L_\Omega\rho\leq a/4$.

	Near the two poles, we estimate the Hessians separately, using
	the corresponding velocity increments to weaken their singularities.
	Away from both poles, we exploit the difference of the Hessians
	to gain a factor of $\rho$.

	In the part of the volume integral in \eqref{eq:renormalized-pressure}
	where $|y-\overline x|<L_\Omega\rho$, both $|y-x|$ and $|y-z|$ are
	less than $(L_\Omega+1)\rho$.
	For the pole at $x$, we use H\"older continuity of $u$ to bound
	the two increments by $H|y-x|^\alpha$ and $C_\Omega H\rho^\alpha$,
	respectively. It follows from \eqref{eq:green-mixed-derivative-estimate}
	and \eqref{eq:pole-integral} that
	\begin{equation}\label{eq:close-near-pole-integral}
	\begin{aligned}
	&\int_{\Omega\cap B_{L_\Omega\rho}(\overline x)}
	|u(y)-u(x)|\,|u(y)-u(z)|\,|D_y^2G(x,y)|\dd y\\
	&\leq C_{\Omega,\alpha}H^2\rho^\alpha
	\int_{\Omega\cap B_{(L_\Omega+1)\rho}(x)}
	|y-x|^{\alpha-2}\W_2(y,|y-x|)\dd y
	\leq C_{\Omega,\alpha}H^2\rho^{2\alpha}.
	\end{aligned}
	\end{equation}
	The same bound holds for the pole at $z$ by
	\eqref{eq:pole-integral} with center $z$.
	Thus, by the triangle inequality,
	the volume integral over $\Omega\cap B_{L_\Omega\rho}(\overline x)$
	is bounded by $C_{\Omega,\alpha}H^2\rho^{2\alpha}$.

	For $|y-\overline x|\geq L_\Omega\rho$, both $|y-x|$ and $|y-z|$
	are bounded by $2|y-\overline x|$, so
	$|u(y)-u(x)|\,|u(y)-u(z)|
	\leq C_\alpha H^2|y-\overline x|^{2\alpha}$.
	By \eqref{eq:pole-difference-minimum-bound}
	with $\ell=2$,
	\begin{equation}\label{eq:close-far-integrand}
	\begin{aligned}
	&|u(y)-u(x)|\,|u(y)-u(z)|
	\,|D_y^2(G(x,y)-G(z,y))|\\
	&\leq C_{\Omega,\alpha}H^2\rho
	|y-\overline x|^{-3+2\alpha}\W_2(y,|y-\overline x|)
	\bigl[\W_1(x,|y-\overline x|)+\W_1(z,|y-\overline x|)\bigr].
	\end{aligned}
	\end{equation}	
	On $L_\Omega\rho\leq |y-\overline x|\leq a/2$, every $v\in\mathcal V$ satisfies
	\begin{equation}\label{eq:close-intermediate-vertex-distance}
	|y-v|
	\geq |x-v|-|x-\overline x|-|y-\overline x|
	\geq a-\rho/2-a/2
	\geq a/3.
	\end{equation}
	Since $|x-v|,|z-v|\geq a$, we deduce from
	\eqref{eq:sector-green-weight} and
	\eqref{eq:close-intermediate-vertex-distance} that all three weights in
	\eqref{eq:close-far-integrand} are bounded on this region.
	Integrating in polar coordinates about $\overline x$, we find
	\begin{equation}\label{eq:close-intermediate-integral}
	\begin{aligned}
	&\int_{\Omega\cap\{L_\Omega\rho\leq |y-\overline x|\leq a/2\}}
	|u(y)-u(x)|\,|u(y)-u(z)|
	\,|D_y^2(G(x,y)-G(z,y))|\dd y\\
	&\leq C_{\Omega,\alpha}H^2\rho
	\int_{L_\Omega\rho}^{a/2}s^{2\alpha-2}\dd s
	\leq C_{\Omega,\alpha}H^2\rho^{2\alpha},
	\end{aligned}
	\end{equation}
	where the last inequality uses $2\alpha<1$.	
	For $|y-\overline x|\geq a/2$, we deduce from \eqref{eq:sector-green-weight}
	and the definition of $\lambda$ that
	\begin{equation}\label{eq:close-outer-pole-weights}
	\W_1(x,|y-\overline x|)+\W_1(z,|y-\overline x|)
	\leq C_\Omega(|y-\overline x|/a)^{1-\lambda}.
	\end{equation}
	If $\kappa\geq1$, both weights equal one and $\lambda=1$.
	If $\kappa<1$, only the origin contributes to these weights,
	$\lambda=\kappa$, and $|x|,|z|\geq a$. Thus
	\[
	\bigg(\frac{|y-\overline x|}{|x|}\bigg)^{1-\kappa}
	+\bigg(\frac{|y-\overline x|}{|z|}\bigg)^{1-\kappa}
	\leq 2(|y-\overline x|/a)^{1-\kappa}.
	\]
	Since $|y-\overline x|/a\geq1/2$, the constant terms in the weights
	are bounded by $C_\Omega(|y-\overline x|/a)^{1-\kappa}$ as well.

	By \eqref{eq:close-outer-pole-weights},
	the integrand in \eqref{eq:close-far-integrand}
	is bounded by
	$C_{\Omega,\alpha}H^2\rho a^{\lambda-1}
	|y-\overline x|^{2\alpha-2-\lambda}\W_2(y,|y-\overline x|)$.
	Moreover,
	$|y-\overline x|\leq(|y-x|+|y-z|)/2\leq1$.
	Applying \eqref{eq:hardy-integral}
	with center $\overline x$, lower radius $a/2$,
	and exponent $2+\lambda-2\alpha>0$, we obtain
	\begin{equation}\label{eq:close-outer-integral}
	\begin{aligned}
	&\int_{\Omega\cap\{|y-\overline x|\geq a/2\}}
	|u(y)-u(x)|\,|u(y)-u(z)|
	\,|D_y^2(G(x,y)-G(z,y))|\dd y\\
	&\leq C_{\Omega,\alpha}H^2
	\rho a^{\lambda-1}
	\bigg(1+\int_{a/2}^1s^{2\alpha-\lambda-1}\dd s\bigg).
	\end{aligned}
	\end{equation}
	The boundary matrix term satisfies
	\begin{equation}\label{eq:boundary-close}
	|u_i(x)u_j(z)(\BM_{ij}(x)-\BM_{ij}(z))|
	\leq C_{\Omega,\alpha}H^2\rho^{2\alpha}
	\end{equation}
	by Lemma~\ref{lem:pressure-boundary-correction}.
	We insert \eqref{eq:close-near-pole-integral},
	\eqref{eq:close-intermediate-integral},
	\eqref{eq:close-outer-integral}, and
	\eqref{eq:boundary-close}
	into \eqref{eq:renormalized-pressure}
	to conclude \eqref{eq:close-pairs}.

	If $r_0$ is sufficiently small and $x,z\in\Omega\cap B_{r_0}(v)$,
	then $v$ is the nearest vertex to both points and $a=\min\{|x-v|,|z-v|\}$.
	At the origin the exponent is already $\min\{1,\kappa\}$.
	Near either outer vertex both poles stay away from the origin, so
	$\W_1(x,|y-\overline x|)+\W_1(z,|y-\overline x|)\leq C_\Omega$ in
	\eqref{eq:close-outer-pole-weights}. With this bound in
	\eqref{eq:close-far-integrand}, the estimate \eqref{eq:close-outer-integral}
	holds with $\lambda=1$, as required for the local estimate.
\end{proof}

We next combine \eqref{eq:vertex-rate} and \eqref{eq:close-pairs}
to prove that $p$ extends to a H\"older continuous function on
$\overline\Omega$.

\begin{proposition}\label{prop:preliminary-continuity}
Let $\Omega$ be a bounded circular sector of diameter one.
Suppose that $0<\alpha<1/2$ and that
$u\in C^{0,\alpha}(\overline\Omega;\mathbb R^2)$ is divergence-free
in the sense of distributions and tangent to each open smooth
boundary piece.
The pressure $p$ extends uniquely to a function in
	$C^{0,\alpha}(\overline\Omega)$, with
	\begin{equation}\label{eq:preliminary-continuity}
	\|p\|_{L^\infty(\Omega)}
	+[p]_{C^{0,\alpha}(\overline\Omega)}
	\leq C_{\Omega,\alpha}[u]_{C^{0,\alpha}(\overline\Omega)}^2.
	\end{equation}
There are $r_0>0$ and $0<c_0<1/4$, depending only on $\Omega$,
with the following properties. For $v\in\mathcal V$ and
$x\in\overline\Omega$ with  $0<r<r_0$,
\[
 |p(x)-p(v)|\le C_{\Omega,\alpha}[u]_{C^{0,\alpha}(\overline\Omega)}^2
 r^{\min\{2\alpha,\kappa(v)\}}
 \begin{cases}
 1,&2\alpha\ne\kappa(v),\\
 1+|\log r|,&2\alpha=\kappa(v).
 \end{cases}
\]
 For $x,z\in\overline\Omega$ with $0<\rho\le c_0a$,
\[
 |p(x)-p(z)|\le C_{\Omega,\alpha}[u]_{C^{0,\alpha}(\overline\Omega)}^2
 \left[\rho^{2\alpha}+\rho a^{\lambda-1}
 \left(1+\int_{a/2}^1s^{2\alpha-\lambda-1}\,\dd s\right)\right].
\]
One may take $\lambda=1$ if both points lie in $B_{r_0}(v)$
at either outer vertex $v$.
\end{proposition}

\begin{proof}
	Let $r_0$ be the smaller of the radii in Propositions~\ref{prop:vertex-rate}
	and~\ref{prop:close-pairs}, and let $c_0$ be the constant in the latter proposition.
	Since $\kappa(v)>1/2>\alpha$ for every $v\in\mathcal V$,
	we deduce from each of the three cases in \eqref{eq:vertex-rate} that
	\begin{equation}\label{eq:preliminary-vertex-estimate}
	|p(x)-p(v)|
	\leq C_{\Omega,\alpha}H^2|x-v|^\alpha,
	\qquad x\in\Omega\cap B_{r_0}(v).
	\end{equation}
	In the logarithmic case, this follows from the
	boundedness of $r^\alpha(1+|\log r|)$
	for $0<r\leq1$.

	Let $x,z\in\Omega$ be distinct. Since $\lambda=\min\{1,\kappa\}>\alpha$,
	we can use $s^{2\alpha}\leq s^\alpha$ for $0<s\leq1$ to obtain
	\begin{equation}\label{eq:preliminary-radial-comparison}
	1+\int_{a/2}^1s^{2\alpha-\lambda-1}\dd s
	\leq 1+\int_{a/2}^1s^{\alpha-\lambda-1}\dd s
	\leq C_{\Omega,\alpha}a^{\alpha-\lambda}.
	\end{equation}
	If $\rho\leq c_0a$, we substitute
	\eqref{eq:preliminary-radial-comparison}
	into \eqref{eq:close-pairs} to find
	\[
	|p(x)-p(z)|
	\leq C_{\Omega,\alpha}H^2
	\bigl(\rho^{2\alpha}+\rho a^{\alpha-1}\bigr)
	\leq C_{\Omega,\alpha}H^2\rho^\alpha,
	\]
	where the last inequality uses $\rho\leq a$
	and $\rho\leq1$.

	If $\rho>c_0a$, let $v$ be a vertex
	whose distance to one of $x,z$ equals $a$.
	Both points then lie within distance
	$(1+c_0^{-1})\rho$ of $v$.
	For $\rho_0>0$ sufficiently small, depending only on $\Omega$,
	we have $(1+c_0^{-1})\rho_0<r_0$. Hence if $\rho<\rho_0$,
	both points lie in $B_{r_0}(v)$, and by
	\eqref{eq:preliminary-vertex-estimate},
	\[
	|p(x)-p(z)|
	\leq |p(x)-p(v)|+|p(z)-p(v)|
	\leq C_{\Omega,\alpha}H^2\rho^\alpha.
	\]
	Thus in both cases we have
	\begin{equation}\label{eq:preliminary-small-pairs}
	|p(x)-p(z)|
	\leq C_{\Omega,\alpha}H^2|x-z|^\alpha,
	\qquad x,z\in\Omega,\quad 0<|x-z|<\rho_0.
	\end{equation}

	To control pressure differences at larger distances,
	we first bound $p$ uniformly.
	The function
	$x\mapsto|\Omega\cap B_{\rho_0/2}(x)|$
	is continuous and positive on the compact set
	$\overline\Omega$.
	Hence
	\[
	\inf_{x\in\overline\Omega}
	|\Omega\cap B_{\rho_0/2}(x)|>0.
	\]
	For fixed $x\in\Omega$, we average
	\eqref{eq:preliminary-small-pairs}
	over $z\in\Omega\cap B_{\rho_0/2}(x)$
	and apply H\"older's inequality to obtain
	\begin{equation}\label{eq:preliminary-pressure-supremum}
	|p(x)|
	\leq |\Omega\cap B_{\rho_0/2}(x)|^{-1/4}\|p\|_{L^4(\Omega)}
	+C_{\Omega,\alpha}H^2
	\leq C_{\Omega,\alpha}H^2.
	\end{equation}
	Here $\|p\|_{L^4(\Omega)}\le C_\Omega\|u\|_{L^8(\Omega)}^2$ by the estimate
	preceding \eqref{eq:static-pressure-duality}, and $\|u\|_{L^\infty(\Omega)}\le H$
	by \eqref{eq:global-velocity-bound}.

	For $|x-z|\geq\rho_0$, we deduce from
	\eqref{eq:preliminary-pressure-supremum} that
	\[
	|p(x)-p(z)|
	\leq 2\|p\|_{L^\infty(\Omega)}
	\leq C_{\Omega,\alpha}H^2|x-z|^\alpha.
	\]
	Together with \eqref{eq:preliminary-small-pairs}, this proves
	a uniform H\"older bound in $\Omega$. By density, $p$ extends
	uniquely to $\overline\Omega$, and \eqref{eq:preliminary-continuity}
	holds for the extension.

	To extend \eqref{eq:vertex-rate} to boundary points, we keep $v$ fixed and let $x_n\in\Omega$
	tend to $x$. In \eqref{eq:close-pairs}, we take $x_n,z_n\in\Omega$ tending to
	$x,z$, respectively. The pressure and the distance functions are continuous on $\overline\Omega$.
	For a pair satisfying $\rho=c_0a$,
	the approximating pairs satisfy
	$|x_n-z_n|<2c_0\min\{\dist(x_n,\mathcal V),\dist(z_n,\mathcal V)\}$
	for all sufficiently large $n$.
	We proved the estimate under this weaker restriction in
	Proposition~\ref{prop:close-pairs}, so the limiting estimate
	also holds in the equality case.
\end{proof}

\subsection{Corner expansion and cancellation}\label{subsec:corner-pressure}\label{subsec:sector-proof}\label{sec:global-proof}

We now complete the proof of Theorem~\ref{thm:main} for circular
sectors. For $0<\alpha\leq1/2$, we first establish the estimates
on sectors of diameter one and then return to arbitrary diameters
by dilation.

For $0<\alpha<1/2$, the estimates of the preceding subsection
leave open the case $\kappa\leq2\alpha$ at the origin.
We therefore identify the coefficient of the first nonconstant
Neumann mode in the Green function and estimate the remainder.
It suffices to separate the term of degree $\kappa$, since
$n\kappa\geq2\kappa>1>2\alpha$ for $n\geq2$.
For $\kappa<2\alpha$, it follows from the momentum equation that
the corresponding pressure coefficient vanishes. At $\kappa=2\alpha$,
we bound the truncated coefficient uniformly in the cutoff radius.

At $\alpha=1/2$, we establish the Zygmund estimate using a linear
bound for pressure differences at the vertices. For $1/2<\alpha<1$,
we take into account all nonconstant corner modes of degree at
most $2\alpha$.

We begin with the expansion at the origin when $\omega\ne\pi$.
Let $0<r_0<R$ be sufficiently small and set
\[
 r:=|x|,\qquad s:=|y|,\qquad S(x):=r^\kappa\cos(\kappa\theta)
 \quad(x=re^{i\theta}),\qquad S(0)=0.
\]
For $y\in\Omega$, the first angular coefficient is defined by
\begin{equation}\label{eq:corner-kernel}
K(y):=
\frac{2}{\omega\ell^{\kappa}}
\int_0^{\omega}
G(\ell(\cos\theta,\sin\theta),y)
\cos(\kappa\theta)\dd\theta,
\end{equation}
where $0<\ell<\min\{r_0,|y|\}$.
We show that $K(y)$ is independent of the radius $\ell$ and estimate
the remainder $G(x,y)-G(0,y)-S(x)K(y)$.

\begin{lemma}\label{lem:first-green-coefficient}
Let $\Omega$ be a bounded circular sector of diameter one with
$\omega\ne\pi$, and fix $0<r_0<R$ sufficiently small depending only on $\Omega$.
For each $y\in\Omega$, $K(y)$ is independent of $\ell$ for $0<\ell<\min\{r_0,|y|\}$.
Moreover,
	\begin{equation}\label{eq:corner-kernel-hessian}
	|D_y^2K(y)|
	\leq C_\Omega s^{-\kappa-2}\W_2(y,s).
	\end{equation}
	For distinct $x,y\in\Omega$, we define the remainder by
\begin{equation}\label{eq:corner-green-remainder}
	\mathcal R(x,y)
	:=G(x,y)-G(0,y)-S(x)K(y).
	\end{equation}
	For $x,y\in\Omega$ with
	$r\leq r_0/4$ and $s\geq8r$,
	\begin{align}
	|D_y^2\mathcal R(x,y)|
	&\leq C_\Omega
	r^{2\kappa}s^{-2\kappa-2}\W_2(y,s),
	\label{eq:corner-remainder-hessian}\\
	|D_xD_y^2\mathcal R(x,y)|
	&\leq C_\Omega
	r^{2\kappa-1}s^{-2\kappa-2}\W_2(y,s).
	\label{eq:corner-remainder-mixed}
	\end{align}
\end{lemma}

\begin{proof}
	Fix $y\in\Omega$ and $0<b<\min\{s,r_0\}$. By symmetry and
	\eqref{eq:green-definition}, the function
	$G(x,y)-|x|^2/(4|\Omega|)$ satisfies the homogeneous Neumann
	identity in $\Omega\cap B_b(0)$ for tests vanishing near $|x|=b$.
	Indeed, the pole lies outside the ball, and the quadratic term
	cancels the constant source and has zero normal derivative on
	both rays. Since the function belongs to $H^1(\Omega\cap B_b(0))$
	by \eqref{con:pole}, Lemma~\ref{lem:potential-expansion} applies.
	As $b$ is arbitrary, we obtain the expansion
	\begin{equation}\label{eq:green-pole-corner-series}
	G(r(\cos\theta,\sin\theta),y)
	=
	G(0,y)+\frac{r^2}{4|\Omega|}
	+\sum_{n=1}^\infty
	b_n(y)r^{n\kappa}\cos(n\kappa\theta).
	\end{equation}
	Here $0<r<\min\{s,r_0\}$, and the constant
	coefficient is $G(0,y)$ by
	Proposition~\ref{prop:vertex-kernel}.
	To isolate $b_n(y)$, we multiply \eqref{eq:green-pole-corner-series}
	at $r=\ell$ by $\cos(n\kappa\theta)$ and integrate in $\theta$ to obtain
	\begin{equation}\label{eq:green-angular-coefficient}
	b_n(y)
	=
	\frac{2}{\omega\ell^{n\kappa}}
	\int_0^{\omega}
	G(\ell(\cos\theta,\sin\theta),y)
	\cos(n\kappa\theta)\dd\theta,
	\qquad n\geq1.
	\end{equation}
	The constant and quadratic terms have zero projection,
	and orthogonality removes every term except the $n$th.
	Thus $K=b_1$ is independent of $\ell$. In polar coordinates $y=(s,\phi)$,
	the first mode in \eqref{eq:green-series} has coefficient
	\begin{equation}\label{eq:sector-first-coefficient-explicit}
	K(y)=\frac1\pi\left(s^{-\kappa}+\frac{s^\kappa}{R^{2\kappa}}\right)
	\cos(\kappa\phi).
	\end{equation}

	For the given $y$, let $\ell=\min\{s/4,r_0/2\}$.
	We keep this radius fixed when differentiating
	\eqref{eq:green-angular-coefficient} in a neighborhood of $y$.
	For $0\leq\theta\leq\omega$,
	\[
	\frac{3s}{4}
	\leq |\ell (\cos\theta,\sin\theta)-y|
	\leq \frac{5s}{4}.
	\]
	Thus the integration arc is separated from $y$,
	and differentiation under the angular integral is valid.
	It follows from \eqref{eq:green-mixed-derivative-estimate}
	with two derivatives in $y$ that
	\begin{equation}\label{eq:green-angular-coefficient-bound}
	|D_y^2b_n(y)|
	\leq C_\Omega \ell^{-n\kappa}s^{-2}\W_2(y,s),
	\qquad n\geq1.
	\end{equation}
	Since $s\leq1$ and $r_0$ is fixed,
	$\ell\geq c_\Omega s$ for some $c_\Omega>0$.
	For $n=1$, \eqref{eq:green-angular-coefficient-bound} implies
	\eqref{eq:corner-kernel-hessian}.

	To justify the expansion after differentiation in $y$, we again
	fix $0<b<\min\{s,r_0\}$. For $\psi\in C^\infty(\overline\Omega)$
	supported in $B_b(0)$, the right-hand side of
	\eqref{eq:green-definition} in the $x$-variable is independent
	of the pole in a neighborhood of $y$. By
	\eqref{eq:green-mixed-derivative-estimate}, the $y$-derivatives
	of $\nabla_x G$ up to order two are bounded there by
	$C(1+|x|^{\kappa-1})$ for $x\in\Omega\cap B_b(0)$.
	We may thus differentiate twice under the integral sign to obtain
	\[
	 \int_{\Omega\cap B_b(0)}
	 \nabla_x\partial_{y_i y_j}G(x,y)\cdot\nabla\psi(x)\,\dd x=0,
	 \qquad i,j=1,2.
	\]
	Since $D_y^2G(\cdot,y)$ is bounded on this sector and
	$\int_0^b r^{2\kappa-1}\dd r<\infty$, each component belongs
	to $H^1(\Omega\cap B_b(0))$. The identity extends by density
	to all $H^1$ test functions vanishing near $|x|=b$.
	We can therefore apply Lemma~\ref{lem:potential-expansion} to
	each component. The constant term is $D_y^2G(0,y)$ by
	Proposition~\ref{prop:vertex-kernel}, and the other coefficients
	are $D_y^2b_n(y)$ by differentiation of
	\eqref{eq:green-angular-coefficient} on the fixed circle.
	The quadratic term $r^2/(4|\Omega|)$ in \eqref{eq:green-pole-corner-series}
	is independent of $y$. Thus by \eqref{eq:corner-green-remainder},
	\begin{equation}\label{eq:corner-remainder-derivative-series}
	D_y^2\mathcal R(x,y)
	=
	\sum_{n=2}^\infty
	D_y^2b_n(y)r^{n\kappa}\cos(n\kappa\theta).
	\end{equation}

	Since $s\geq8r$ and $r\leq r_0/4$, we have $r\leq \ell/2$.
	In this range,
	\begin{equation}\label{eq:higher-angular-series}
	\sum_{n=2}^\infty(r/\ell)^{n\kappa}
	\leq C_\Omega(r/\ell)^{2\kappa},
	\qquad
	\sum_{n=2}^\infty n(r/\ell)^{n\kappa}
	\leq C_\Omega(r/\ell)^{2\kappa}.
	\end{equation}
	Moreover, the Cartesian gradient of
	$r^{n\kappa}\cos(n\kappa\theta)$
	has magnitude $n\kappa r^{n\kappa-1}$.
	By \eqref{eq:green-angular-coefficient-bound}
	and \eqref{eq:higher-angular-series}, the series in
	\eqref{eq:corner-remainder-derivative-series}
	and its termwise $x$ derivative converge uniformly on
	$\varepsilon\leq r\leq \ell/2$,
	$0\leq\theta\leq\omega$,
	for every $0<\varepsilon<\ell/2$.
	We may therefore differentiate the series term by term
	and conclude that
	\begin{equation}\label{eq:angular-remainder-sums}
	|D_y^2\mathcal R(x,y)|
	\leq C_\Omega s^{-2}\W_2(y,s)(r/\ell)^{2\kappa},\quad |D_xD_y^2\mathcal R(x,y)|
	\leq C_\Omega r^{-1}s^{-2}\W_2(y,s)(r/\ell)^{2\kappa}.
	\end{equation}
	Since $\ell\geq c_\Omega s$, we deduce from \eqref{eq:angular-remainder-sums}
	both \eqref{eq:corner-remainder-hessian} and \eqref{eq:corner-remainder-mixed}.
\end{proof}

Suppose now that $\kappa<2\alpha<1$. The origin is then a
reentrant vertex, and \eqref{eq:vertex-rate} yields only the
exponent $\kappa$ there. The decay of $u$ at the origin allows
us to integrate the bound \eqref{eq:corner-kernel-hessian}
against $|u|^2$ and thus estimate the coefficient of $S$ in
the pressure expansion.

\begin{lemma}\label{lem:corner-coefficient-bounds}
Let $\Omega$ be a bounded circular sector of diameter one.
Suppose that $\kappa<2\alpha<1$ and that
$u\in C^{0,\alpha}(\overline\Omega;\mathbb R^2)$ satisfies $u(0)=0$.
The integral
	\begin{equation}\label{eq:corner-coefficient}
	c:=\int_\Omega
	(u(y)\otimes u(y)):D_y^2K(y)\dd y
	\end{equation}
	is absolutely convergent.
	For $0<\ell\leq R$,
	\begin{equation}\label{eq:strict-coefficient-tail}
	|c|\leq C_{\Omega,\alpha}H^2,
	\qquad
	\int_{\Omega\cap B_\ell(0)}
	|u(y)|^2|D_y^2K(y)|\dd y
	\leq C_{\Omega,\alpha}H^2\ell^{2\alpha-\kappa}.
	\end{equation}
	Outside $B_\ell(0)$ we have
\begin{equation}\label{eq:coefficient-far-tails}
	\int_{\Omega\setminus B_\ell(0)}
	|u(y)|\,|D_y^2K(y)|\dd y
	\leq C_{\Omega,\alpha}H\ell^{\alpha-\kappa},\qquad \int_{\Omega\setminus B_\ell(0)}
	|D_y^2K(y)|\dd y
	\leq C_\Omega \ell^{-\kappa}.
	\end{equation}
\end{lemma}

\begin{proof}
	Since $\kappa<1$ and $\kappa(v_\pm)=2$,
	$\mathcal V_2=\{0\}$ in \eqref{eq:sector-green-weight}. Hence
	$\W_2(y,s)=1+(s/|y|)^{2-\kappa}=2$ throughout $\Omega$.
	By \eqref{eq:corner-kernel-hessian}, $|D_y^2K(y)|\leq C_\Omega s^{-\kappa-2}$.
	Since $u(0)=0$, we have $|u(y)|=|u(y)-u(0)|\leq Hs^\alpha$.
	Integrating these powers of $s$ in polar coordinates, we obtain
	\begin{align*}
	\int_{\Omega\cap B_\ell(0)} |u|^2 |D_y^2K|\dd y
	&\leq C_\Omega H^2\int_0^\ell s^{2\alpha-\kappa-1}\dd s
	\leq C_{\Omega,\alpha}H^2\ell^{2\alpha-\kappa},\\
	\int_{\Omega\setminus B_\ell(0)} |u|\, |D_y^2K|\dd y
	&\leq C_\Omega H\int_\ell^R s^{\alpha-\kappa-1}\dd s
	\leq C_{\Omega,\alpha}H\ell^{\alpha-\kappa},\\
	\int_{\Omega\setminus B_\ell(0)} |D_y^2K|\dd y
	&\leq C_\Omega\int_\ell^R s^{-\kappa-1}\dd s\leq C_\Omega \ell^{-\kappa}.
	\end{align*}
	Here $\alpha<\kappa<2\alpha$. With $\ell=R$ in the first inequality,
	we deduce both absolute convergence of \eqref{eq:corner-coefficient}
	and the stated bound for $c$.
\end{proof}

After subtracting the corner term $cS$, we establish the double
H\"older regularity of the remainder near the origin.

\begin{proposition}\label{prop:strict-corner-remainder}
 Let $\Omega$ be a bounded circular sector of diameter one.
Suppose that $\kappa<2\alpha<1$ and that
$u\in C^{0,\alpha}(\overline\Omega;\mathbb R^2)$ is divergence-free
in the sense of distributions and tangent to each open smooth
boundary piece.
 There exists $r_1>0$, depending only on $\Omega$, such that
	\begin{equation}\label{eq:strict-corner-remainder}
	[p-cS]_{C^{0,2\alpha}(\overline\Omega\cap\bar B_{r_1}(0))}
	\leq C_{\Omega,\alpha}[u]_{C^{0,\alpha}(\overline\Omega)}^2.
	\end{equation}
	In particular,
	\begin{equation}\label{eq:strict-radial-remainder}
	|p(x)-p(0)-cS(x)|
	\leq C_{\Omega,\alpha}[u]_{C^{0,\alpha}(\overline\Omega)}^2|x|^{2\alpha},
	\qquad x\in\overline\Omega\cap\bar B_{r_1}(0).
	\end{equation}
\end{proposition}

\begin{proof}
	By \eqref{eq:static-incompressibility} and Lemma~\ref{lem:velocity-at-vertices},
	$u(0)=0$, so Lemma~\ref{lem:corner-coefficient-bounds} applies.
	We first compare the pressure at an interior point
	with its value at the origin.
	For $0<r_1<r_0/33$ and $0<\delta\le r_1$, set $N_\delta:=\Omega\cap B_{32\delta}(0)$
	and $F_\delta:=\Omega\setminus N_\delta$.
	For $x\in\Omega\cap B_{r_1}(0)$, we use the expansion
	$G(x,y)-G(0,y)=S(x)K(y)+\mathcal R(x,y)$ only on $F_r$.
	Indeed, separating the term $S(x)K(y)$ also on $N_r$ would
	leave a term with just one factor of $u(y)$ against $D_y^2K(y)$.
	The corresponding radial bound involves
	$\int_0^{32r}s^{\alpha-\kappa-1}\dd s$, which diverges since
	$\alpha<\kappa$. We therefore retain the full kernel difference
	on $N_r$ in \eqref{eq:vertex-renormalized-pressure}.
	On $F_r$ we expand the velocity increment in the term containing
	$K$. After subtracting $cS(x)$ with $c$ as in
	\eqref{eq:corner-coefficient}, we obtain
	\begin{equation}\label{eq:strict-radial-decomposition}
	\begin{aligned}
	p(x)-p(0)-cS(x)
	={}&
	\int_{N_r}(u_i(y)-u_i(x))u_j(y)
	\partial_{y_i y_j}(G(x,y)-G(0,y))\dd y\\
	&+\int_{F_r}(u_i(y)-u_i(x))u_j(y)
	\partial_{y_i y_j}\mathcal R(x,y)\dd y\\
	&-S(x)u_i(x)
	\int_{F_r}u_j(y)\partial_{y_i y_j}K(y)\dd y\\
	&-S(x)\int_{N_r}
	(u(y)\otimes u(y)):D_y^2K(y)\dd y.
	\end{aligned}
	\end{equation}

	For the first integral in
	\eqref{eq:strict-radial-decomposition},
	we estimate the two Hessians separately.
	On $N_r$,
	$|u(y)|\leq C_\alpha Hr^\alpha$
	and $|y-x|<33r$.
	It follows from \eqref{eq:green-mixed-derivative-estimate}
	and \eqref{eq:pole-integral} that
	\begin{equation}\label{eq:strict-radial-near-interior}
	\begin{aligned}
	&\int_{N_r}
	|u(y)-u(x)|\,|u(y)|\,|D_y^2G(x,y)|\dd y\\
	&\leq C_{\Omega,\alpha}H^2r^\alpha
	\int_{\Omega\cap B_{33r}(x)}
	|y-x|^{\alpha-2}\W_2(y,|y-x|)\dd y
	\leq C_{\Omega,\alpha}H^2r^{2\alpha}.
	\end{aligned}
	\end{equation}
	As in the proof of Lemma~\ref{lem:corner-coefficient-bounds},
	$\W_2(y,s)=2$.
	Hence $|D_y^2G(0,y)|\leq C_\Omega s^{-2}$ by
	\eqref{eq:vertex-green-derivatives}.
	Using $|u(y)|\leq Hs^\alpha$ and
	$|u(y)-u(x)|\leq C_\alpha Hr^\alpha$, we obtain
	\begin{equation}\label{eq:strict-radial-near-vertex}
	\int_{N_r}
	|u(y)-u(x)|\,|u(y)|\,|D_y^2G(0,y)|\dd y
	\leq C_{\Omega,\alpha}H^2r^\alpha
	\int_0^{32r}s^{\alpha-1}\dd s
	\leq C_{\Omega,\alpha}H^2r^{2\alpha}.
	\end{equation}	
	\begingroup\postdisplaypenalty=10000
	On $F_r$, the velocity product is bounded by
	$C_\alpha H^2s^{2\alpha}$.
	By \eqref{eq:corner-remainder-hessian}
	and \eqref{eq:hardy-integral}
	with exponent $2\kappa+2-2\alpha$,
	\begin{equation}\label{eq:strict-radial-far-remainder}
	\thinmuskip=2mu \medmuskip=2mu \thickmuskip=3mu
	\int_{F_r}
	|u(y)-u(x)|\,|u(y)|\,|D_y^2\mathcal R(x,y)|\dd y
	\leq C_{\Omega,\alpha}H^2r^{2\kappa}
	\left(1+\int_{32r}^1s^{2\alpha-2\kappa-1}\dd s\right)
	\leq C_{\Omega,\alpha}H^2r^{2\alpha},
	\end{equation}
	since $\kappa>\alpha$.\endgroup

	For the last two integrals in
	\eqref{eq:strict-radial-decomposition},
	we combine $|S(x)|\leq r^\kappa$,
	$|u(x)|\leq Hr^\alpha$,
	and Lemma~\ref{lem:corner-coefficient-bounds}.
	Applying \eqref{eq:coefficient-far-tails} and
	\eqref{eq:strict-coefficient-tail} to the respective integrals, we find
	\begin{equation}\label{eq:strict-radial-coefficient-errors}
	\begin{aligned}
	|S(x)|\,|u(x)|
	\int_{F_r}|u(y)|\,|D_y^2K(y)|\dd y
	&\leq C_{\Omega,\alpha}H^2
	r^{\kappa+\alpha}r^{\alpha-\kappa}
	=C_{\Omega,\alpha}H^2r^{2\alpha},\\
	|S(x)|\int_{N_r}|u(y)|^2|D_y^2K(y)|\dd y
	&\leq C_{\Omega,\alpha}H^2
	r^\kappa r^{2\alpha-\kappa}
	=C_{\Omega,\alpha}H^2r^{2\alpha}.
	\end{aligned}
	\end{equation}
	For interior points, \eqref{eq:strict-radial-remainder} now follows
	from \eqref{eq:strict-radial-decomposition} and the bounds
	\eqref{eq:strict-radial-near-interior}--\eqref{eq:strict-radial-coefficient-errors}.

	We now compare distinct
	$x,z\in\Omega\cap B_{r_1}(0)$.
	Since the origin is the nearest vertex to both points, $a=\min\{|x|,|z|\}$
	in the notation of Subsection~\ref{subsec:local-estimates}.
	We first consider the case $\rho\leq c_0a$, where $c_0>0$
	is small enough that $L_\Omega\rho\leq a/4$
	and Lemma~\ref{lem:pressure-boundary-correction}
	applies.
	Both radii belong to $[a,(1+c_0)a]$.
	We join $x$ to $z$ by the radial segment and circular arc
	constructed near the origin in the proof of
	Lemma~\ref{lem:pole-curves}.
	By \eqref{eq:pole-curve-segment-lengths}, their total length
	is at most $C_\Omega\rho$, and every point $\xi$ of this curve
	satisfies $a\leq|\xi|\leq(1+c_0)a$.
	Since $|\nabla S(\xi)|=\kappa|\xi|^{\kappa-1}$,
	we integrate along the path to obtain
	\begin{equation}\label{eq:corner-harmonic-increment}
	|S(x)-S(z)|\leq C_\Omega\rho a^{\kappa-1}.
	\end{equation}

	Let $T(y)=(u(y)-u(x))\otimes(u(y)-u(z))$.
	We split the volume integral in
	\eqref{eq:renormalized-pressure}
	over $N_a$ and $F_a$.
	On $F_a$, we use \eqref{eq:corner-green-remainder}
	and expand $T$ in the term containing $K$.
	By \eqref{eq:corner-coefficient},
	\begin{equation}\label{eq:strict-pair-decomposition}
	\begin{aligned}
	&\int_{F_a}T(y):D_y^2(G(x,y)-G(z,y))\dd y
	-c\bigl(S(x)-S(z)\bigr)\\
	&=
	\int_{F_a}T(y):
	D_y^2(\mathcal R(x,y)-\mathcal R(z,y))\dd y\\
	&\quad+\bigl(S(x)-S(z)\bigr)\int_{F_a}
	\bigl[-u(x)\otimes u(y)-u(y)\otimes u(z)
	+u(x)\otimes u(z)\bigr]:D_y^2K(y)\dd y\\
	&\quad-\bigl(S(x)-S(z)\bigr)\int_{N_a}
	(u(y)\otimes u(y)):D_y^2K(y)\dd y.
	\end{aligned}
	\end{equation}

	We now estimate the volume integral in \eqref{eq:renormalized-pressure} over $N_a$.
	On $|y-\overline x|<L_\Omega\rho$, both $|y-x|$ and $|y-z|$ are less than
	$(L_\Omega+1)\rho$.
	Thus
	\[
	|u(y)-u(x)|\leq H|y-x|^\alpha,
	\qquad |u(y)-u(z)|\leq C_\Omega H\rho^\alpha.
	\]
	The bound \eqref{eq:close-near-pole-integral} follows from
	\eqref{eq:pole-integral} for the Hessian with pole $x$ and,
	by symmetry, for the Hessian with pole $z$.
	The sum of the two contributions is at most $C_{\Omega,\alpha}H^2\rho^{2\alpha}$.
	On $L_\Omega\rho\leq |y-\overline x|\leq a/2$,
	\[
	 |y|\geq|x|-|x-\overline x|-|y-\overline x|
	 \geq a/2-\rho/2\geq a/3,
	\]
	as in \eqref{eq:close-intermediate-vertex-distance}, after choosing
	$c_0\leq1/3$. Since $|x|,|z|\geq a$ and
	$\mathcal V_1=\mathcal V_2=\{0\}$, all three weights in
	\eqref{eq:close-far-integrand} are bounded.
	As in \eqref{eq:close-intermediate-integral}, we integrate radially
	to obtain the bound $C_{\Omega,\alpha}H^2\rho^{2\alpha}$ on this region.

	The remaining part of $N_a$ satisfies
	$a/2\leq |y-\overline x|\leq34a$.
	The pole weights $\W_1(x,|y-\overline x|)$ and $\W_1(z,|y-\overline x|)$
	are bounded there because $|y-\overline x|/a\leq 34$
	and $v_+$ and $v_-$ are separated from $x,z$.
	Using \eqref{eq:close-far-integrand}
	and \eqref{eq:weight-mass}
	with center $\overline x$, we obtain
	\[
	\int_{N_a\cap\{|y-\overline x|\geq a/2\}}
	|T(y)|\,|D_y^2(G(x,y)-G(z,y))|\dd y
	\leq C_{\Omega,\alpha}H^2
	\rho a^{2\alpha-3}a^2.
	\]
	Since $\rho\leq a$ and $2\alpha<1$,
	\begin{equation}\label{eq:strict-pair-power-comparison}
	\rho a^{2\alpha-1}
	=\rho^{2\alpha}(\rho/a)^{1-2\alpha}
	\leq\rho^{2\alpha}.
	\end{equation}
	Summing over the three regions, we find
	\begin{equation}\label{eq:strict-pair-near-integral}
	\left|
	\int_{N_a}T(y):D_y^2(G(x,y)-G(z,y))\dd y
	\right|
	\leq C_{\Omega,\alpha}H^2\rho^{2\alpha}.
	\end{equation}

	If $y\in F_a$, every point $\xi$ of the curve joining $x$ to $z$ satisfies
	$a\leq|\xi|\leq(1+c_0)a$ and
	$s\geq 32a\geq8|\xi|$.
	We integrate \eqref{eq:corner-remainder-mixed}
	along this curve and find
	\begin{equation}\label{eq:corner-remainder-pole-increment}
	|D_y^2(\mathcal R(x,y)-\mathcal R(z,y))|
	\leq C_\Omega\rho a^{2\kappa-1}
	s^{-2\kappa-2}\W_2(y,s).
	\end{equation}
	Since $|T(y)|\leq C_\alpha H^2s^{2\alpha}$ on $F_a$, it follows from
	\eqref{eq:corner-remainder-pole-increment} and \eqref{eq:hardy-integral} that
	\begin{equation}\label{eq:strict-pair-far-remainder}
	\begin{aligned}
	\int_{F_a}|T(y)|
	\,|D_y^2(\mathcal R(x,y)-\mathcal R(z,y))|\dd y
	&\leq C_{\Omega,\alpha}H^2
	\rho a^{2\kappa-1}
	\left(1+\int_{32a}^1s^{2\alpha-2\kappa-1}\dd s\right)\\
	&\leq C_{\Omega,\alpha}H^2\rho a^{2\alpha-1}.
	\end{aligned}
	\end{equation}

	For the second integral on the right-hand side of
	\eqref{eq:strict-pair-decomposition},
	we combine \eqref{eq:corner-harmonic-increment},
	$|u(x)|+|u(z)|\leq C_\alpha Ha^\alpha$,
	and \eqref{eq:coefficient-far-tails}.
	The terms containing one factor of $u(y)$ and those containing none satisfy
	\begin{equation}\label{eq:strict-pair-far-coefficients}
	\begin{aligned}
	|S(x)-S(z)|\bigl(|u(x)|+|u(z)|\bigr)
	\int_{F_a}|u(y)|\,|D_y^2K(y)|\dd y
	&\leq C_{\Omega,\alpha}H^2\rho a^{2\alpha-1},\\
	|S(x)-S(z)|\,|u(x)|\,|u(z)|
	\int_{F_a}|D_y^2K(y)|\dd y
	&\leq C_{\Omega,\alpha}H^2\rho a^{2\alpha-1}.
	\end{aligned}
	\end{equation}
	For the last integral in
	\eqref{eq:strict-pair-decomposition},
	we deduce from \eqref{eq:strict-coefficient-tail} that
	\begin{equation}\label{eq:strict-pair-near-coefficient}
	|S(x)-S(z)|
	\int_{N_a}|u(y)|^2|D_y^2K(y)|\dd y
	\leq C_{\Omega,\alpha}H^2
	\rho a^{\kappa-1}a^{2\alpha-\kappa}
	=C_{\Omega,\alpha}H^2\rho a^{2\alpha-1}.
	\end{equation}
	Using \eqref{eq:strict-pair-power-comparison} in
	\eqref{eq:strict-pair-far-remainder}--%
	\eqref{eq:strict-pair-near-coefficient},
	we bound the right-hand side of
	\eqref{eq:strict-pair-decomposition}
	by $C_{\Omega,\alpha}H^2\rho^{2\alpha}$.
	Combining this bound with
	\eqref{eq:strict-pair-near-integral}
	and \eqref{eq:pressure-boundary-correction}
	in \eqref{eq:renormalized-pressure}, we obtain
	\begin{equation}\label{eq:strict-close-pair-remainder}
	|(p-cS)(x)-(p-cS)(z)|
	\leq C_{\Omega,\alpha}H^2\rho^{2\alpha},
	\qquad \rho\leq c_0a.
	\end{equation}

	If $\rho>c_0a$, both $|x|$ and $|z|$
	are at most $(1+c_0^{-1})\rho$.
	By \eqref{eq:strict-radial-remainder}
	at $x$ and $z$,
	\[
	|(p-cS)(x)-(p-cS)(z)|
	\leq |p(x)-p(0)-cS(x)|
	+|p(z)-p(0)-cS(z)|
	\leq C_{\Omega,\alpha}H^2\rho^{2\alpha}.
	\]
	Combining the last bound with \eqref{eq:strict-close-pair-remainder} for close pairs,
	we obtain the required seminorm estimate for all interior points.
	Since $p$ is continuous by Proposition~\ref{prop:preliminary-continuity}
	and $S$ is continuous with $S(0)=0$, both estimates extend to
	$\overline\Omega\cap\bar B_{r_1}(0)$.
\end{proof}

The spatial regularity of the velocity, together with
incompressibility and impermeability, does not suffice to ensure
that $c=0$. Indeed, the coefficient can be nonzero even for a smooth
divergence-free velocity compactly supported in $\Omega$.

\begin{proposition}\label{prop:static-corner-obstruction}
Let $\Omega$ be a bounded circular sector of diameter one with
$\kappa<2\alpha<1$. There is a divergence-free
$u\in C_c^\infty(\Omega;\mathbb R^2)$ for which $c\ne0$.
The pressure $p$ determined by duality does not belong to
$C^{0,2\alpha}(\overline\Omega)$.
\end{proposition}

\begin{proof}
By \eqref{eq:sector-first-coefficient-explicit}, $K$ is harmonic in
$\Omega$ and unbounded as $s\to0$ along $\phi=\omega/3$, so it is not affine.
Hence there is $y_0\in\Omega$ at which $D^2K(y_0)\ne0$.
Since this Hessian is symmetric and trace free, we can choose a
positively oriented orthonormal basis $(e,f)$ such that
\[
e^{\mathsf T}D^2K(y_0)e=\lambda>0,
\qquad f^{\mathsf T}D^2K(y_0)f=-\lambda,
\qquad e^{\mathsf T}D^2K(y_0)f=0.
\]
Let $\chi\in C_c^\infty((-1,1))$ be real and nonzero,
and set $\psi(z_1,z_2):=\chi(z_1)\chi(2z_2)$.
For sufficiently small $\delta>0$, we define
\[
\psi_\delta(y)=\delta\,
\psi\left(\frac{e\cdot(y-y_0)}\delta,
          \frac{f\cdot(y-y_0)}\delta\right),
\qquad
u_\delta=\nabla^\perp\psi_\delta.
\]
Then $u_\delta$ is smooth, compactly supported in $\Omega$,
and divergence free, so it satisfies
\eqref{eq:static-incompressibility}.
For $y=y_0+\delta(z_1e+z_2f)$, we have
$u_\delta(y)=e\partial_2\psi(z)-f\partial_1\psi(z)$, where $z=(z_1,z_2)$.
Let $c_\delta$ denote the corresponding coefficient in \eqref{eq:corner-coefficient}.
Substituting $w=2z_2$, we find
$\|\partial_2\psi\|_{L^2(\mathbb R^2)}^2
=4\|\partial_1\psi\|_{L^2(\mathbb R^2)}^2$.
Since $D^2K$ is continuous and $\nabla\psi$ has fixed compact support,
we may pass to the limit under the integral sign and obtain
\begin{equation*}
\lim_{\delta\to0}\delta^{-2}c_\delta
=\lambda\int_{\mathbb R^2}
\bigl(|\partial_2\psi|^2-|\partial_1\psi|^2\bigr)\dd z =\frac32\lambda
\|\chi\|_{L^2(\mathbb R)}^2
\|\chi'\|_{L^2(\mathbb R)}^2>0.
\end{equation*}
We fix a sufficiently small $\delta$ and put $u=u_\delta$,
so that $c=c_\delta>0$.
By \eqref{eq:strict-radial-remainder},
\[
p(r(\cos(\omega/3),\sin(\omega/3)))-p(0)
=\frac c2 r^\kappa+O(r^{2\alpha})
\qquad\text{as }r\to0.
\]
Since $\kappa<2\alpha$, the quotient of this pressure difference
by $r^{2\alpha}$ is unbounded as $r\to0$. Thus $p\notin C^{0,2\alpha}(\overline\Omega)$.
\end{proof}

For Euler flows, however, we can use the weak momentum equation
to prove that the coefficient vanishes whenever $\kappa<2\alpha<1$.
In this range, we denote by $c(t)$ the integral in
\eqref{eq:corner-coefficient} with $u=u(t,\cdot)$.
Throughout the time-dependent estimates we write
\[
 U:=\|u\|_{L^\infty((0,T);C^{0,\alpha}(\overline\Omega;\mathbb R^2))}
   =\operatorname*{ess\,sup}_{0<t<T}\|u(t,\cdot)\|_{C^{0,\alpha}(\overline\Omega)}.
\]

\begin{proposition}\label{prop:euler-cancellation}
Let $\Omega$ be a bounded circular sector.
Let $(u,p)$ be a weak solution of the Euler equations
\eqref{eq:euler} with the pressure normalized by \eqref{eq:pressure-normalization}.
Assume that
$u\in L^\infty((0,T);C^{0,\alpha}(\overline\Omega;\mathbb R^2))$
for some $0<\alpha<1/2$. If $\kappa<2\alpha$, then $c(t)=0$ for a.e.\ $t\in(0,T)$.
\end{proposition}

\begin{proof}

	Suppose $\kappa<2\alpha$. We first reduce to $d_\Omega=1$.
For $\widehat\Omega=d_\Omega^{-1}\Omega$, the fields
$(\widehat u,\widehat p)(\tau,\xi)=(u,p)(d_\Omega\tau,d_\Omega\xi)$
satisfy the same weak equations on $(0,T/d_\Omega)\times\widehat\Omega$,
since both first derivatives acquire the same factor under dilation.
The pressure still has zero spatial mean. By uniqueness of the normalized Neumann
kernel, $\widehat G(\xi,\eta)=G(d_\Omega\xi,d_\Omega\eta)$.
Changing variables in \eqref{eq:corner-kernel} and \eqref{eq:corner-coefficient},
we obtain
\[
 \widehat K(\eta)=d_\Omega^\kappa K(d_\Omega\eta),\qquad
 \widehat c(\tau)=d_\Omega^\kappa c(d_\Omega\tau).
\]
We now work on the sector of diameter one. Whenever we drop the hats
after rescaling, $T$ and $U$ denote the rescaled time horizon and velocity norm, respectively.

By Proposition~\ref{prop:pressure-identity}, there is a set
	$E\subset(0,T)$ of full measure on which \eqref{eq:pressure-duality}
	and \eqref{eq:time-slice-incompressibility} hold. We may assume that
	$\|u(t,\cdot)\|_{C^{0,\alpha}(\overline\Omega)}\leq U$
	for every $t\in E$. At each such time,
	\eqref{eq:time-slice-incompressibility} is precisely
	\eqref{eq:static-incompressibility} for $u(t,\cdot)$. By
	Lemma~\ref{lem:velocity-at-vertices}, $|u(t,x)|\leq U|x|^\alpha$.
	We can therefore apply Proposition~\ref{prop:strict-corner-remainder}
	to write
	\begin{equation}\label{eq:euler-local-expansion}
	|p(t,x)-p(t,0)-c(t)S(x)|\leq C_{\Omega,\alpha}U^2|x|^{2\alpha}
	\end{equation}
	for $x\in\Omega\cap B_{r_1}(0)$, where the radius $r_1$ in
	Proposition~\ref{prop:strict-corner-remainder} is independent of $t$.
	By \eqref{eq:corner-coefficient}, $c$ is measurable, and by
	Lemma~\ref{lem:corner-coefficient-bounds}, $|c(t)|\le C_{\Omega,\alpha}U^2$.
	After assigning zero on $(0,T)\setminus E$,
	we therefore have $c\in L^\infty(0,T)$.
	The vertex value $p(t,0)$ is also measurable.
	For each $t\in E$, we have by continuity at the vertex
	\[
	p(t,0)=
	\lim_{n\to\infty}
	\frac{1}{|\Omega\cap B_{1/n}(0)|}
	\int_{\Omega\cap B_{1/n}(0)}p(t,x)\dd x.
	\]
	Each average is measurable, and the limit is bounded by
	$C_{\Omega,\alpha}U^2$ by \eqref{eq:preliminary-continuity}.
	Hence the remainder in \eqref{eq:euler-local-expansion} is measurable.

\begingroup

On the infinite sector $\Sigma=\{r>0,\ 0<\theta<\omega\}$ we fix a
nonnegative, nonzero $\chi\in C_c^\infty((1,2))$. For $\lambda=n\kappa$,
$n=1,2,\ldots$, we use the angular test field
\begin{equation}\label{eq:angular-test}
 V_\lambda(r,\theta)=\frac{r}{\lambda}\chi(r)\sin(\lambda\theta)e_\theta,
 \qquad \operatorname{div}V_\lambda=\chi(r)\cos(\lambda\theta),
\end{equation}
where $e_\theta=(-\sin\theta,\cos\theta)$. Since $\lambda\omega=n\pi$,
$V_\lambda$ vanishes on both rays. The radial cutoff excludes the origin,
so the field extends smoothly to a neighborhood of the closed sector.
Its divergence has zero integral over $\Sigma$. For each integer $m\ge1$,
we find by orthogonality that
\begin{equation}\label{eq:euler-detecting-test}
 \int_\Sigma r^{m\kappa}\cos(m\kappa\theta)\operatorname{div}V_\lambda\,\dd x
 =\mathbf1_{\{m=n\}}J_\lambda,\qquad
 J_\lambda:=\frac{\omega}{2}\int_1^2\chi(r)r^{1+\lambda}\dd r>0 .
\end{equation}
\endgroup

\begingroup

Only the first mode has degree below $2\alpha$. For $\eta\in C_c^\infty(0,T)$ and
$0<\varepsilon<r_1/2$, we take
\[
 \varphi_\varepsilon(t,x)=\eta(t)V_\kappa(x/\varepsilon).
\]
The field vanishes on the rays and is supported away from the arc,
so it is admissible in \eqref{eq:weak-momentum}.
The constant $p(t,0)$ drops out of the pressure pairing.
Since $S(\varepsilon\xi)=\varepsilon^\kappa S(\xi)$, we deduce
from \eqref{eq:euler-detecting-test} and \eqref{eq:euler-local-expansion}
with $x=\varepsilon\xi$, $1<|\xi|<2$, that for $t\in E$,
\begin{equation}\label{eq:euler-pressure-scaling}
 \left|\int_\Omega p(t,x)\operatorname{div}_x[V_\kappa(x/\varepsilon)]\dd x
       -\varepsilon^{1+\kappa} J_\kappa c(t)\right|
 \le C U^2\varepsilon^{1+2\alpha}.
\end{equation}
\endgroup

\begingroup

The spatial support has area $O(\varepsilon^2)$ and
$|u(t,x)|\le U(2\varepsilon)^\alpha$ there. Since the spatial derivative of
the rescaled field contributes $\varepsilon^{-1}$,
\begin{equation}\label{eq:euler-other-term-bounds}
 \begin{aligned}
 \left|\int_0^T\!\!\int_\Omega u\cdot\partial_t\varphi_\varepsilon\dd x\dd t\right|
   &\le C U\|\eta'\|_{L^1(0,T)}\varepsilon^{2+\alpha},\\
 \left|\int_0^T\!\!\int_\Omega (u\otimes u):\nabla\varphi_\varepsilon\dd x\dd t\right|
   &\le C U^2\|\eta\|_{L^1(0,T)}\varepsilon^{1+2\alpha}.
 \end{aligned}
\end{equation}
Inserting these bounds and \eqref{eq:euler-pressure-scaling} into
\eqref{eq:weak-momentum} and dividing by $\varepsilon^{1+\kappa}$, we obtain
\[
 J_\kappa\left|\int_0^T\eta(t)c(t)\dd t\right|
 \le C U\|\eta'\|_{L^1(0,T)}\varepsilon^{1+\alpha-\kappa}
    +C U^2\|\eta\|_{L^1(0,T)}\varepsilon^{2\alpha-\kappa}.
\]
\endgroup
Both exponents are positive because
	$\kappa<2\alpha<1$.
	Letting $\varepsilon\to0$ and using $J_\kappa>0$
	from \eqref{eq:euler-detecting-test}, we conclude that
	\[
	\int_0^T\eta(t)c(t)\dd t=0,
	\qquad \eta\in C_c^\infty(0,T).
	\]
	Since $c\in L^\infty(0,T)$, it follows that $c(t)=0$ for a.e.\ $t\in(0,T)$.
\end{proof}

\begingroup

When $\kappa=2\alpha<1$, the spatial H\"older bound alone no
longer guarantees absolute convergence of the integral in
\eqref{eq:corner-coefficient}. On each dyadic annulus the integral
of the absolute value is bounded independently of the radius.
To avoid summing these bounds over all scales, we truncate the
integral at a positive radius and use the momentum equation to
estimate the signed sum.

\begin{proposition}\label{prop:sector-resonance}
Let $\Omega$ be a bounded circular sector of diameter one with $\kappa=2\alpha<1$.
Let $(u,p)$ be a weak solution of the Euler equations
\eqref{eq:euler} with the pressure normalized by \eqref{eq:pressure-normalization}. Assume that
$u\in L^\infty((0,T);C^{0,\alpha}(\overline\Omega;\mathbb R^2))$.
There is a radius $r_1>0$, depending only on $\Omega$ and $\alpha$,
such that for a.e.\ $t\in(0,T)$,
\[
 [p(t,\cdot)]_{C^{0,2\alpha}(\overline\Omega\cap\overline B_{r_1}(0))}
 \le C,
\]
where $C$ depends only on $\Omega$, $\alpha$, $T$ and $U$.
\end{proposition}

\endgroup
\begin{proof}
We may assume $U>0$, since $p=0$ by the pressure identity if $U=0$.
In the estimates below, $C$ depends only on $\Omega$ and $\alpha$.
Let $r_1>0$ satisfy $256r_1<r_0$, so that the preceding local estimates apply in
$B_{4r_1}(0)$. Set
\[
 c_d(t):=\int_{\Omega\setminus B_d(0)}
 (u\otimes u)(t,y):D_y^2K(y)\dd y,\qquad d>0.
\]
By Propositions~\ref{prop:pressure-identity} and~\ref{prop:preliminary-continuity}
there is a full-measure set $E\subset(0,T)$ on which $H(t)\le U$,
$u(t,0)=0$ and the pressure has a continuous representative satisfying
the pressure identity. The values of this representative are measurable
in time by approximation with spatial averages.

For fixed $t\in E$, we first expand the pressure using the truncated
coefficient $c_d$ and suppress the time variable. Near the origin,
$|u(y)|\le Hs^\alpha$ and $|D_y^2K(y)|\le Cs^{-\kappa-2}$.
It follows by polar integration that
\begin{equation}\label{eq:res-scale}
 |c_d-c_e|\le CH^2|\log(d/e)|,\qquad 0<d,e\le 128r_1 .
\end{equation}
We claim that for $x,z\in\overline\Omega\cap\overline B_{4r_1}(0)$,
with $a=\min\{|x|,|z|\}$,
\begin{alignat}{2}
 |p(x)-p(0)-c_rS(x)|&\le CH^2 r^\kappa, &\qquad& r>0,\label{eq:res-radial}\\
 |p(x)-p(z)-c_a(S(x)-S(z))|&\le CH^2\rho^\kappa,
 &\qquad& 0<\rho\le c_0a.\label{eq:res-pair}
\end{alignat}
We first prove both estimates for interior points, decreasing $c_0$ if necessary.
For $0<d\le4r_1$, we split the integrals at $s=32d$.
On the outer region, it follows from \eqref{eq:corner-kernel-hessian}
that for $m=0,1$,
\begin{equation}\label{eq:res-tails}
 \int_{\Omega\setminus B_{32d}(0)}
 |u(y)|^m|D_y^2K(y)|\dd y
 \le C H^m\left(1+\int_{32d}^1 s^{m\alpha-\kappa-1}\dd s\right)
 \le C H^m d^{m\alpha-\kappa}.
\end{equation}
The factor $|u|^0$ is understood as one.

For the estimate at the origin, we start from
\eqref{eq:vertex-renormalized-pressure} and split the integral at
$s=32r$. Only on $s\ge32r$ do we separate the term $S(x)K(y)$.
The part involving $u(y)\otimes u(y)$ is exactly $c_{32r}S(x)$.
After subtracting it, we obtain the first three integrals on the
right of \eqref{eq:strict-radial-decomposition}. No integral
involving $D_y^2K$ over $s<32r$ occurs.
The part with $s<32r$ is bounded by $CH^2r^\kappa$ by the estimates in
\eqref{eq:strict-radial-near-interior} and \eqref{eq:strict-radial-near-vertex},
which use only the vanishing of $u$ at the vertex and the pole bounds.
For the two integrals with $s\ge32r$, we deduce from
\eqref{eq:corner-remainder-hessian} and \eqref{eq:res-tails} the bound
\[
 CH^2\left[r^{2\kappa}\left(1+\int_{32r}^1s^{-\kappa-1}\dd s\right)
       +r^{\kappa+\alpha}r^{\alpha-\kappa}\right]\le CH^2r^\kappa.
\]
By \eqref{eq:res-scale}, replacing $c_{32r}$ by $c_r$ costs at most
$CH^2r^\kappa$, which proves \eqref{eq:res-radial}.

For $0<\rho\le c_0a$, we likewise split the volume integral in
\eqref{eq:renormalized-pressure} at $s=32a$. On $s\ge32a$ we
extract $c_{32a}(S(x)-S(z))$, leaving the first two integrals
on the right of \eqref{eq:strict-pair-decomposition}.
The proof of \eqref{eq:strict-pair-near-integral} applies
unchanged since $2\alpha<1$, and the boundary contribution is bounded
by \eqref{eq:pressure-boundary-correction}. To estimate the two remaining
integrals in the far region, we combine the remainder bound
\eqref{eq:corner-remainder-pole-increment} and the increment bound
\eqref{eq:corner-harmonic-increment} with \eqref{eq:res-tails}. We obtain
\[
 CH^2\rho\left[
 a^{2\kappa-1}\left(1+\int_{32a}^1s^{-\kappa-1}\dd s\right)
 +a^{\kappa-1}\big(a^\alpha a^{\alpha-\kappa}
                      +a^{2\alpha}a^{-\kappa}\big)\right]
 \le CH^2\rho a^{\kappa-1}\le CH^2\rho^\kappa .
\]
By \eqref{eq:res-scale} the change to $c_a$ costs at most
$CH^2\rho a^{\kappa-1}$, which completes the proof of \eqref{eq:res-pair}.
Both estimates extend to boundary points by continuity, reducing $c_0$
once more. Here the continuity of $d\mapsto c_d$ on $(0,4r_1]$ follows from
\eqref{eq:res-scale}.

To bound the time integral of $c_d$, we return to the weak momentum equation.
After discarding a null set from $E$, for every $t,b\in E$ and
every smooth vector field $X$ on $\overline\Omega$ tangent to the boundary we have
\begin{equation}\label{eq:res-momentum}
 \int_\Omega (u(b,x)-u(t,x))\cdot X(x)\dd x
 =\int_t^b\!\int_\Omega
    \big((u\otimes u):\nabla X+p\operatorname{div}X\big)\dd x\dd\tau .
\end{equation}
For each $X$ the pairing with $u$ has an absolutely continuous
representative by the weak momentum equation and the uniform pressure
bound in \eqref{eq:preliminary-continuity}. A countable dense family
of such fields in the $C^1(\overline\Omega)$ norm suffices to choose
one set $E$ for all $X$.

For $0<d\le r_1$ we take $X(x)=V_\kappa(x/d)$ from \eqref{eq:angular-test}.
This field vanishes on both rays. On its support $d<|x|<2d$.
Since $\int_\Omega\operatorname{div}X\dd x=0$,
we deduce from \eqref{eq:res-radial}, \eqref{eq:res-scale} and the homogeneity of $S$ that
\[
 \int_\Omega p(\tau,x)\operatorname{div}X(x)\dd x
 =
 d^{1+\kappa}\big(J_\kappa c_d(\tau)+O(U^2)\big),\qquad J_\kappa>0 .
\]
The convective term at each time is bounded by $CU^2d^{1+\kappa}$,
while the left-hand side of \eqref{eq:res-momentum} is bounded by
$CUd^{2+\alpha}$. Thus
\begin{equation}\label{eq:res-primitive}
 \left|\int_t^b c_d(\tau)\dd\tau\right|
 \le C\big(Ud^{1-\alpha}+U^2|b-t|\big).
\end{equation}

To compare $c_d(t)$ with its average over a short time interval,
we fix $t\in E$ and choose
\[
 0<d\le d_*:=\min\{r_1,(TU/2)^{1/(1-\alpha)}\}.
\]
We can now choose a one-sided interval $I\subset(0,T)$ with endpoint $t$
and length $|I|=d^{1-\alpha}/U\le T/2$.
The two terms in \eqref{eq:res-primitive} are then equal when $|b-t|=|I|$.
For $b\in I\cap E$ and
$\ell=2^j d<r_1$, $j\ge0$, we claim that
\begin{equation}\label{eq:res-integrated-pressure}
 \left|\int_t^b\big(p(\tau,w)-p(\tau,0)\big)\dd\tau\right|
 \le CU^2|I|\,\ell^\kappa(1+j),
 \qquad \ell/2\le |w|\le3\ell .
\end{equation}
Indeed, we can replace $c_{|w|}$ in \eqref{eq:res-radial} by $c_d$ at a cost
of at most $CU^2(1+j)$ in the coefficient by \eqref{eq:res-scale}.
By \eqref{eq:res-primitive}, the time integral of $c_d$ is bounded
by $CU^2|I|$. This proves \eqref{eq:res-integrated-pressure}.

For $\ell\le|y|<2\ell$ and $0<\delta\le1$, we use the interior cone
condition to find a disk of radius $c\delta\ell$ in
$\Omega\cap B_{\delta\ell/2}(y)$, with $c>0$ independent of $y$.
Let $\eta$ be a smooth probability density supported in this disk
with $\|\nabla\eta\|_{L^1(\Omega)}\le C/(\delta\ell)$.
For $X=\eta e_i$ in \eqref{eq:res-momentum}, where $e_i$ is the $i$th coordinate vector, the pressure term is
unchanged if we subtract $p(\tau,0)$, since $\int_\Omega\partial_i\eta\dd w=0$.
To apply \eqref{eq:res-integrated-pressure}, we integrate in time
before taking absolute values. Indeed,
on the support of $\eta$ we have $\ell/2\le |w|\le3\ell$, so
\[
\begin{aligned}
 \left|\int_t^b\!\int_\Omega
 p(\tau,w)\partial_i\eta(w)\dd w\dd\tau\right|
 &=\left|\int_\Omega \partial_i\eta(w)
 \left(\int_t^b\big(p(\tau,w)-p(\tau,0)\big)\dd\tau\right)\dd w\right|\\
 &\le CU^2|I|\,\ell^\kappa(1+j)\|\nabla\eta\|_{L^1(\Omega)}
 \le CU^2|I|\,\ell^{\kappa-1}(1+j)/\delta .
\end{aligned}
\]
On the same disk $|u(\tau,w)|^2\le CU^2\ell^\kappa$, so the convection
term is bounded by $CU^2|I|\,\ell^{\kappa-1}/\delta$. Replacing the
spatial averages of the velocity at times $t$ and $b$ by the
corresponding values at $y$ costs at most $CU(\delta\ell)^\alpha$.
We conclude that
\begin{align*}
 |u(b,y)-u(t,y)|
 &\le CU(\delta\ell)^\alpha
       +CU^2|I|\,\ell^{\kappa-1}(1+j)/\delta\\
 &\le CU\ell^\alpha
 \left(\delta^\alpha+(1+j)2^{-j(1-\alpha)}/\delta\right).
\end{align*}
Since both velocities are bounded by $CU\ell^\alpha$, the choice
$\delta=2^{-j(1-\alpha)/2}$ yields
\[
 |(u\otimes u)(b,y)-(u\otimes u)(t,y)|\le CU^2\ell^\kappa(1+j)2^{-j\alpha(1-\alpha)/2}.
\]
The integral of $|D_y^2K|$ on this annulus is at most $C\ell^{-\kappa}$.
On $|y|\ge r_1$ it is bounded by a fixed constant. Consequently
\[
 |c_d(b)-c_d(t)|\le CU^2\left(1+\sum_{j\ge0}(1+j)2^{-j\alpha(1-\alpha)/2}\right)
 \le CU^2 .
\]
For $b\in I\cap E$ with $|b-t|\ge |I|/2$, we integrate the bound on
$|c_d(\tau)-c_d(t)|$ between $t$ and $b$. It follows from
\eqref{eq:res-primitive} that
\[
 |b-t|\,|c_d(t)|
 \le\left|\int_t^b c_d(\tau)\dd\tau\right|+CU^2|b-t|
 \le CU^2|I| .
\]

Thus $|c_d(t)|\le CU^2$ for $0<d\le d_*$. For
$d_*<d\le r_1$, we compare with $c_{d_*}(t)$ in \eqref{eq:res-scale}
to bound $|c_d(t)|$ by $CU^2(1+\log(r_1/d_*))$.

With this uniform bound on $c_d(t)$, we can now estimate pressure differences.
When $0<\rho\le c_0a$, we use \eqref{eq:res-pair} and
$|S(x)-S(z)|\le C\rho a^{\kappa-1}\le C\rho^\kappa$.
For $\rho>c_0a$, both radii are at most $(1+c_0^{-1})\rho$,
so we compare each value to $p(t,0)$ by \eqref{eq:res-radial}.
In either case, for $x,z\in\overline\Omega\cap\overline B_{r_1}(0)$,
\[
 |p(t,x)-p(t,z)|\le CU^2\big(1+\log(r_1/d_*)\big)|x-z|^{2\alpha}.
\]
The constant has the asserted dependence.
\end{proof}

The comparison of $c_d(t)$ with its time average depends on the degree
$2\alpha$ of the mode, and the annular errors are summable for
every $0<\alpha<1$. We shall use the same argument for modes
of degree $n\kappa=2\alpha$ when $1/2<\alpha<1$.

For $0<\alpha<1/2$, we combine the estimates near and away from
the vertices. At the origin we use the cancellation $c(t)=0$ if
$\kappa<2\alpha$ and the uniform bound on the truncated coefficient
if $\kappa=2\alpha$.

\begin{proof}[Proof of Theorem~\ref{thm:main} for circular sectors when $0<\alpha<1/2$]
	We first assume that $d_\Omega=1$.
	By Proposition~\ref{prop:pressure-identity}, the pressure identity
	\eqref{eq:pressure-duality} and the incompressibility condition
	\eqref{eq:time-slice-incompressibility} hold on a full-measure set
	$E\subset(0,T)$. We may assume that $u(t,\cdot)$ is
	$\alpha$-H\"older continuous for every $t\in E$.
	It then vanishes at every $v\in\mathcal V$ by Lemma~\ref{lem:velocity-at-vertices}.
	If $\kappa<2\alpha$, we further restrict $E$ so that $c(t)=0$
	by Proposition~\ref{prop:euler-cancellation}.
	If $\kappa=2\alpha$, we restrict $E$ to the full-measure
	set in Proposition~\ref{prop:sector-resonance}.

	We fix $t\in E$ and omit the time variable in the spatial estimates.
	By Proposition~\ref{prop:preliminary-continuity}, $p\in C(\overline\Omega)$.

	We begin at the origin in the case $\omega\ne\pi$.
	For distinct interior points $x,z$ in a sufficiently small
	neighborhood of the origin we have $a=\min\{|x|,|z|\}$.
	If $\kappa<2\alpha$, the local $C^{0,2\alpha}$ estimate for $p$
	follows from \eqref{eq:strict-corner-remainder} since $c(t)=0$.
	For $\kappa>2\alpha$, we have $\lambda(0)=\min\{1,\kappa\}>2\alpha$.
	If $\rho\leq c_0a$,
	\[
	1+\int_{a/2}^1s^{2\alpha-\lambda(0)-1}\dd s
	\leq C_{\Omega,\alpha}a^{2\alpha-\lambda(0)}.
	\]
	Inserting this bound into the local version of \eqref{eq:close-pairs}, we find
	\begin{equation}\label{eq:noncritical-local-pressure}
	|p(x)-p(z)|
	\leq C_{\Omega,\alpha}H^2
	\bigl(\rho^{2\alpha}+\rho a^{2\alpha-1}\bigr)
	\leq C_{\Omega,\alpha}H^2\rho^{2\alpha},
	\end{equation}
	since
	$\rho a^{2\alpha-1}
	=\rho^{2\alpha}(\rho/a)^{1-2\alpha}
	\leq\rho^{2\alpha}$.
	If $\rho>c_0a$, both distances to the origin
	are at most $(1+c_0^{-1})\rho$.
	We compare $p(x)$ and $p(z)$ with $p(0)$
	and apply \eqref{eq:vertex-rate}
	to deduce
	\eqref{eq:noncritical-local-pressure}
	for these pairs as well.

	When $\kappa=2\alpha$, the full local $C^{0,2\alpha}$ estimate
	follows from Proposition~\ref{prop:sector-resonance} with a bound
	depending on $\Omega,\alpha,T,U$.
    To retain an estimate in terms of $H$ at the fixed time $t$, we return to
    the local version of \eqref{eq:close-pairs}. For $\rho\leq c_0a$, we find
	\begin{equation}\label{eq:critical-local-pressure}
	|p(x)-p(z)|
	\leq C_{\Omega,\alpha}H^2
	\bigl[\rho^{2\alpha}
	+\rho a^{2\alpha-1}(1+\log(2/a))\bigr] \leq C_{\Omega,\alpha}H^2
	\rho^{2\alpha}(1+|\log\rho|).
	\end{equation}
	Indeed, since $\rho\leq a$, we can bound the power
	as in \eqref{eq:noncritical-local-pressure},
	and $\log(2/a)\leq\log(2/\rho)$.
	For $\rho>c_0a$, both distances to the origin are at most
	$(1+c_0^{-1})\rho$. Whenever $0<r\leq(1+c_0^{-1})\rho$,
	\begin{equation}\label{eq:critical-radius-comparison}
	r^{2\alpha}(1+|\log r|)
	\leq \rho^{2\alpha}(1+|\log\rho|)
	(r/\rho)^{2\alpha}(1+|\log(r/\rho)|)
	\leq C_{\Omega,\alpha}\rho^{2\alpha}(1+|\log\rho|),
	\end{equation}
	since $0<r/\rho\leq1+c_0^{-1}$ and $(r/\rho)^{2\alpha}|\log(r/\rho)|\to0$
	as $r/\rho\to0$.
	From \eqref{eq:vertex-rate} at $x$ and $z$
	and \eqref{eq:critical-radius-comparison},
	both $|p(x)-p(0)|$ and $|p(z)-p(0)|$
	are bounded by $C_{\Omega,\alpha}H^2
	\rho^{2\alpha}(1+|\log\rho|)$.
	Thus \eqref{eq:critical-local-pressure} holds for the remaining pairs
	by the triangle inequality.

	At either outer vertex $v\in\{v_+,v_-\}$, the interior
	angle is $\pi/2$ and the corner exponent is $2$.
	Thus the local estimate \eqref{eq:close-pairs} holds with
	$\lambda(v)=1>2\alpha$.
	Here $a=\min\{|x-v|,|z-v|\}$. For $\rho\leq c_0a$, the radial integral is bounded by $C_{\Omega,\alpha}a^{2\alpha-1}$.
	As in \eqref{eq:noncritical-local-pressure}, the contribution is
	at most $C_{\Omega,\alpha}H^2\rho^{2\alpha}$.
	When $\rho>c_0a$, both distances to $v$ are at most
	$(1+c_0^{-1})\rho$. By \eqref{eq:vertex-rate} with exponent
	$2>2\alpha$, we obtain the same bound by comparison with $p(v)$.

	Away from the vertices, the minimum distance
	of the two points to $\mathcal V$
	has a fixed positive lower bound.
	For sufficiently close pairs,
	we deduce from \eqref{eq:close-pairs} that
	\[
	|p(x)-p(z)|
	\leq C_{\Omega,\alpha}H^2
	\bigl(\rho^{2\alpha}+\rho\bigr)
	\leq C_{\Omega,\alpha}H^2\rho^{2\alpha}.
	\]
	This estimate applies in neighborhoods of interior
	points and open boundary pieces. When $\omega=\pi$,
	$\mathcal V=\{v_+,v_-\}$, so it also applies near the origin.
	By continuity of $p$, all the local estimates
	extend to points in $\overline\Omega$.

	By compactness, we can cover $\overline\Omega$ by finitely many
	relatively open vertex neighborhoods and sets separated from $\mathcal V$.
	Near the origin, if $\omega\ne\pi$, the local estimate follows from
	\eqref{eq:strict-corner-remainder} with $c(t)=0$ when $\kappa<2\alpha$,
	from \eqref{eq:noncritical-local-pressure} when $\kappa>2\alpha$,
	and from \eqref{eq:critical-local-pressure} when $\kappa=2\alpha$.
	Each set away from the vertices can be chosen small enough for the
	local estimate to hold for every pair of points in it.

	Let $\delta_0\in(0,1)$ be smaller than
	a Lebesgue number of this cover.
	Every pair with $|x-z|<\delta_0$
	then belongs to a common neighborhood.
	If $\kappa\ne2\alpha$, all these pairs obey the
	$C^{0,2\alpha}$ estimate.
	If $\kappa=2\alpha$, every local estimate
	is bounded by
	$C_{\Omega,\alpha}H^2
	\rho^{2\alpha}(1+|\log\rho|)$.	
	For $\rho\geq\delta_0$,
	we instead use \eqref{eq:preliminary-continuity} to obtain
	\[
	|p(x)-p(z)|
	\leq 2\|p\|_{L^\infty(\Omega)}
	\leq C_{\Omega,\alpha}H^2
	\leq C_{\Omega,\alpha}\delta_0^{-2\alpha}
	H^2\rho^{2\alpha}.
	\]
	Since $\delta_0$ depends only on the fixed domain
	and $\alpha$, we have proved the estimate on $\overline\Omega$
	for diameter one.
	The logarithmically corrected estimate follows
	in the critical case because
	$1+|\log\rho|\geq1$.

    On the same cover we may use the bound of
    Proposition~\ref{prop:sector-resonance} at a resonant origin.
    The other neighborhoods already have the full exponent.
    Combining the local bounds with \eqref{eq:preliminary-continuity}
    for the remaining pairs, we obtain
    \[
      \|p(t,\cdot)\|_{C^{0,2\alpha}(\overline\Omega)}
      \le C(\Omega,\alpha,T,U),
      \qquad \kappa=2\alpha.
    \]	

	For a sector of arbitrary diameter, we set
	\begin{equation}\label{eq:euler-rescaling}
	\widehat\Omega:=d_\Omega^{-1}\Omega,\qquad
	\widehat T:=d_\Omega^{-1}T,\qquad
	(\widehat u,\widehat p)(\widehat t,\xi):=(u,p)(d_\Omega\widehat t,d_\Omega\xi).
	\end{equation}
	The sector $\widehat\Omega$ has diameter one and the same corner angles as $\Omega$.
	For any smooth test field $\widehat\varphi$ on $(0,\widehat T)\times
	\overline{\widehat\Omega}$ with compact support in time and tangent to
	$\partial\widehat\Omega$, the field
	$\varphi(t,x)=\widehat\varphi(t/d_\Omega,x/d_\Omega)$
	is an admissible test in \eqref{eq:weak-momentum}, since dilation
	preserves the normal direction.
	Under $(t,x)=(d_\Omega\widehat t,d_\Omega\xi)$, each first derivative
	of $\varphi$ contributes $d_\Omega^{-1}$ and
	$\dd x\dd t=d_\Omega^3\dd\xi\dd\widehat t$.
	After division by $d_\Omega^2$, the weak momentum equation
	\eqref{eq:weak-momentum} holds for the rescaled pair
	$(\widehat u,\widehat p)$. For a scalar test $\widehat\psi$ on the
	rescaled sector, we substitute
	$\psi(t,x)=\widehat\psi(t/d_\Omega,x/d_\Omega)$
	into \eqref{eq:weak-incompressibility} and divide by the same factor
	$d_\Omega^2$ to obtain the corresponding identity for $\widehat u$.
	The integrability in Definition~\ref{def:weak-euler} is preserved
	under \eqref{eq:euler-rescaling}, and for a.e.\ $\widehat t\in(0,\widehat T)$,
	\[
	\int_{\widehat\Omega}\widehat p(\widehat t,\xi)\dd\xi
	=d_\Omega^{-2}\int_\Omega p(d_\Omega\widehat t,x)\dd x=0.
	\]
	Thus $(\widehat u,\widehat p)$ is a normalized weak Euler solution on the
	unit-diameter sector. For $\widehat t=t/d_\Omega$ and
	$u(t,\cdot)\in C^{0,\gamma}(\overline\Omega)$, $0<\gamma<1$, we have
	\begin{equation}\label{eq:holder-rescaling}
	[\widehat u(\widehat t,\cdot)]_{C^{0,\gamma}(\overline{\widehat\Omega})}
	=d_\Omega^\gamma [u(t,\cdot)]_{C^{0,\gamma}(\overline\Omega)}.
	\end{equation}
	For $\xi=x/d_\Omega$ and $\zeta=z/d_\Omega$, we have
	$|\xi-\zeta|=|x-z|/d_\Omega$. In the unit-diameter estimate the factor
	$d_\Omega^{-2\alpha}$ from $|\xi-\zeta|^{2\alpha}$ cancels the factor
	$d_\Omega^{2\alpha}$ from the squared velocity seminorm in \eqref{eq:holder-rescaling}.
	In the resonant case the logarithmic factor becomes
	$1+\log(d_\Omega/|x-z|)$. Thus, for a.e.\ $t\in(0,T)$ and all distinct
    $x,z\in\overline\Omega$, we obtain
    \begin{equation}\label{eq:main-pressure-estimate}
    \begin{aligned}
    |p(t,x)-p(t,z)|\le C_{\Omega,\alpha}
    \|u(t,\cdot)\|_{C^{0,\alpha}(\overline\Omega)}^2 |x-z|^{2\alpha}
    \begin{cases}
     1,&\kappa_j\ne2\alpha\text{ for every }j,\\[1mm]
     1+\log\displaystyle\frac{d_\Omega}{|x-z|},
       &\kappa_j=2\alpha\text{ for some }j.
    \end{cases}
    \end{aligned}
    \end{equation}
	If $\widehat E\subset(0,\widehat T)$ is the full-measure set on which the
	estimate holds for all distinct $\xi,\zeta\in\overline{\widehat\Omega}$,
	then $E=\{d_\Omega\widehat t:\widehat t\in\widehat E\}$ has full measure in
	$(0,T)$ and the estimate holds for all distinct $x,z\in\overline\Omega$
	at every $t\in E$.
    The bound in \eqref{eq:main-pressure-estimate} uses only the velocity at time $t$.
    For the full norm estimate at resonance, the time interval
    now has length $\widehat T=T/d_\Omega$. By \eqref{eq:holder-rescaling}
    the velocity norm on this interval is at most
    $\max\{1,d_\Omega^\alpha\}U$. We may use this upper bound throughout
    Proposition~\ref{prop:sector-resonance}. The pressure supremum is
    unchanged and its seminorm scales by $d_\Omega^{2\alpha}$.
    We have thus verified the asserted dependence of the constant. In the
    nonresonant case the norm bound follows directly from
    \eqref{eq:main-pressure-estimate} and the zero mean of the pressure.
    In both cases, the pointwise estimate at each vertex follows
    by taking $z=v_j$ in the definition of the $2\alpha$-H\"older seminorm.
\end{proof}

At the endpoint $\alpha=1/2$, we first estimate the pressure difference
when one of the two points is a vertex.

\begin{lemma}\label{lem:endpoint-vertex}
Let $\Omega$ be a bounded circular sector.
Let $(u,p)$ be a weak solution of the Euler equations
\eqref{eq:euler} with the pressure normalized by \eqref{eq:pressure-normalization}. Assume that
$u\in L^\infty((0,T);C^{0,1/2}(\overline\Omega;\mathbb R^2))$.
There exist $r_1>0$ and $C>0$, depending only on $\Omega$, such that,
for a.e.\ $t\in(0,T)$, every $v\in\mathcal V$ and every
$x\in\overline\Omega\cap B_{r_1}(v)$ satisfy
\[
 |p(t,x)-p(t,v)|\le C[u(t,\cdot)]_{C^{0,1/2}(\overline\Omega)}^2|x-v|.
\]
\end{lemma}

\begin{proof}
By \eqref{eq:euler-rescaling} and \eqref{eq:holder-rescaling},
the product $[u(t,\cdot)]_{C^{0,1/2}(\overline\Omega)}^2|x-v|$
is invariant under this dilation. We may therefore assume $d_\Omega=1$.
Let $0<\sigma<1/2$ depend only on $\Omega$, with
$\kappa<2\sigma$ if $\omega>\pi$.
For a.e.\ $t$, the velocity $u(t,\cdot)$ is $1/2$-H\"older continuous
and \eqref{eq:pressure-duality}--\eqref{eq:time-slice-incompressibility}
hold by Proposition~\ref{prop:pressure-identity}.
By Proposition~\ref{prop:vertex-pressure}, the vertex formula
\eqref{eq:vertex-renormalized-pressure} holds at these times.
Since $C^{0,1/2}(\overline\Omega)\subset C^{0,\sigma}(\overline\Omega)$,
we also have $p(t,\cdot)\in C(\overline\Omega)$ by Proposition~\ref{prop:preliminary-continuity}.
If $\omega>\pi$, we apply Proposition~\ref{prop:euler-cancellation} with exponent $\sigma$
to conclude that $c(t)=0$ outside a further null set. The integral defining $c(t)$ in
\eqref{eq:corner-coefficient} is independent of the H\"older exponent.
We fix such a $t$ and omit the time variable. For each $v\in\mathcal V$,
we measure both radii from that vertex. By Lemma~\ref{lem:velocity-at-vertices},
$u(v)=0$ and $|u(y)|\le Hs^{1/2}$.
We choose $A\ge8$ sufficiently large, depending only on $\Omega$, and $0<r_1<r_0/4$
so small that $B_{Ar_1}(v)$ meets only the two incident boundary pieces
and contains no other vertex.
On $s<Ar$, we have $|u(y)|\le CHr^{1/2}$ and $|y-x|<(A+1)r$.
For the term with pole $x$ in \eqref{eq:vertex-renormalized-pressure},
we use $|u(y)-u(x)|\le H|y-x|^{1/2}$ together with
\eqref{eq:green-mixed-derivative-estimate} and \eqref{eq:pole-integral}
to bound the integral by $CH^2r^{1/2}((A+1)r)^{1/2}\le CH^2r$.
For the term with pole $v$, we have by \eqref{eq:vertex-green-derivatives}
$|D_y^2G(v,y)|\le Cs^{-2}$ in this neighborhood. Since
$|u(y)-u(x)|\le CHr^{1/2}$ and $|u(y)|\le Hs^{1/2}$, we can integrate in polar
coordinates to bound this term by $CH^2r^{1/2}\int_0^{Ar}s^{-1/2}\dd s\le CH^2r$.

At a convex vertex $v$, we claim that for $s\ge Ar$,
\[
 |D_y^2(G(x,y)-G(v,y))|\le C(r/s)^{\kappa(v)}s^{-2}\W_2(y,s).
\]
If $v=0$ and $\omega<\pi$, we use \eqref{eq:corner-green-remainder} with
$|S(x)|\le r^\kappa$. By \eqref{eq:corner-kernel-hessian}
and \eqref{eq:corner-remainder-hessian},
\[
 |D_y^2(G(x,y)-G(0,y))|
 \le C_\Omega s^{-2}\W_2(y,s)
 \bigl((r/s)^\kappa+(r/s)^{2\kappa}\bigr)
 \le C_\Omega (r/s)^\kappa s^{-2}\W_2(y,s).
\]
At either outer vertex $v$, the coordinates $\xi=(\log(|x|/R),\arg x-\arg v)$,
with a local choice of argument, take the two sides to the axes of a quadrant.
By symmetry and \eqref{eq:green-definition}, $\Delta_xG(x,y)=1/|\Omega|$ away
from $y$ and $\partial_{\nu_x}G=0$ on both open sides. Thus $D_y^2G(\cdot,y)$
is harmonic there with zero normal derivative. In these conformal coordinates,
its even reflection $h$ across both axes is harmonic on $0<|\xi|<c_\Omega s$.
By \eqref{eq:green-mixed-derivative-estimate}, $|h|\le C_\Omega s^{-2}\W_2(y,s)$
there, so the singularity at the origin is removable. By evenness in each coordinate,
$\nabla h(0)=0$. Since $|\xi|\le C_\Omega r$, we have $|\xi|\le c_\Omega s/2$
for $s\ge Ar$ with $A$ sufficiently large. By Taylor's formula and the
interior Hessian estimate,
\[
 |h(\xi)-h(0)|\le C_\Omega |\xi|^2s^{-2}\sup_{|\zeta|<c_\Omega s}|h(\zeta)|
 \le C_\Omega(r/s)^2s^{-2}\W_2(y,s),
\]
as claimed since $\kappa(v)=2$. On $s\ge Ar$, $|u(y)-u(x)|\,|u(y)|\le CH^2s$.
As $\kappa(v)>1$, we can apply \eqref{eq:hardy-integral} to bound this contribution by
\[
 CH^2r^{\kappa(v)}\left(1+\int_{Ar}^1s^{-\kappa(v)}\dd s\right)\le CH^2r.
\]

It remains to consider the origin when $1/2<\kappa<1$.
The choice $\kappa<2\sigma<1$ allowed us to conclude that $c=0$.
To estimate the remainder, we use the full $1/2$-H\"older regularity of $u$.
Indeed, the decomposition \eqref{eq:strict-radial-decomposition}
remains valid with the splitting radius $Ar$, since the integral
defining $c$ near the origin is now bounded in absolute value by
$CH^2\int_0^{Ar}s^{-\kappa}\dd s<\infty$.
By \eqref{eq:corner-remainder-hessian} and \eqref{eq:hardy-integral},
the integral involving $D_y^2\mathcal R$ over $s\ge Ar$ is bounded by
$CH^2r^{2\kappa}(1+\int_{Ar}^1s^{-2\kappa}\dd s)\le CH^2r$ since $2\kappa>1$. The two integrals involving
$D_y^2K$ in \eqref{eq:strict-radial-decomposition} are over $s\ge Ar$
and $s<Ar$, respectively. By \eqref{eq:corner-kernel-hessian} and
\eqref{eq:hardy-integral}, their total contribution is bounded by
\[
 CH^2\left[r^{\kappa+1/2}\left(1+\int_{Ar}^1s^{-\kappa-1/2}\dd s\right)
 +r^\kappa\int_0^{Ar}s^{-\kappa}\dd s\right]\le CH^2r .
\]
We conclude that $|p(x)-p(0)-cS(x)|\leq C_\Omega H^2r$.
Since $c=0$ at the chosen time, the desired estimate follows at the origin.
The estimate extends to the boundary by continuity.
\end{proof}

At $\alpha=1/2$, the linear estimate at each vertex controls
second differences when $|h|$ is comparable to or larger
than the distance from $x$ to the vertex. For smaller $|h|$, we establish
a local Zygmund estimate on rescaled annuli.

\begin{proof}[Proof of Theorem~\ref{thm:main} for circular sectors when $\alpha=1/2$]
We first assume that $d_\Omega=1$.
By Proposition~\ref{prop:pressure-identity}, the pressure identity
\eqref{eq:pressure-duality} and the incompressibility condition
\eqref{eq:time-slice-incompressibility} hold for a.e.\ $t$.
Let $t$ be such a time at which $u(t,\cdot)$ is $1/2$-H\"older continuous
and the vertex estimate in Lemma~\ref{lem:endpoint-vertex} holds.
We suppress the time variable. By \eqref{eq:global-velocity-bound},
$\|u\|_{L^\infty(\Omega)}\le H$. The bound
$\|p\|_{L^\infty(\Omega)}\le C_\Omega H^2$ follows from
Proposition~\ref{prop:preliminary-continuity} with exponent $1/8$.

We first consider the case $\omega\ne\pi$. Let the triple $x,x+h,x-h$
lie in $\overline\Omega\cap B_{r_1/4}(0)$, with $r_1$ smaller if necessary.
Set $r:=|x|$. If $|h|\ge c_\Omega r$, all three
points have distance at most $(1+c_\Omega^{-1})|h|$ from the origin.
Subtracting $p(0)$ at each point and applying
Lemma~\ref{lem:endpoint-vertex}, we bound the second difference by $C_\Omega H^2|h|$.
For the choice of $c_\Omega>0$ below and
$|h|<c_\Omega r$, we prove the same estimate,
\begin{equation}\label{eq:sector-endpoint-annulus}
 |p(x+h)+p(x-h)-2p(x)|\le C_\Omega H^2 |h|.
\end{equation}
To work at unit scale, we set $U_r(y):=r^{-1/2}u(ry)$ and $P_r(y):=(p(ry)-p(0))/r$.
On the annular sector $A=\{y:1/2<|y|<2,\ 0<\arg y<\omega\}$,
where the angle is measured from $\Gamma_0$, we deduce from $u(0)=0$
and Lemma~\ref{lem:endpoint-vertex} that
$\|U_r\|_{C^{0,1/2}(\overline A)}\le C H$ and
$\|P_r\|_{L^\infty(A)}\le C_\Omega H^2$.
For every smooth scalar test $\phi$ on $\overline A$ supported away
from the circular arcs and satisfying $\partial_\nu\phi=0$ on the rays,
$\int_A\Delta\phi\dd y=0$. Testing \eqref{eq:transposed-pressure-equation}
with $\phi(x/r)$ and setting $x=ry$, we find
\[
 \int_A P_r(-\Delta\phi)\dd y=\int_A(U_r\otimes U_r):D^2\phi\dd y.
\]

We cover the unit arc $|y|=1$, $0\le\theta\le\omega$, by finitely many
balls $B_\rho(a)$ whose doubled balls lie in $1/2<|y|<2$.
Each $B_{2\rho}(a)$ can be chosen to lie inside the sector or
to be centered on one ray and meet no other side. By compactness,
we may take $c_\Omega>0$ small enough that $x/r$ and $(x\pm h)/r$
belong to a common $B_\rho(a)$ whenever $|h|<c_\Omega r$. In a ball meeting a ray, we extend $P_r$ evenly and extend
$U_r$ by reflecting its tangential component evenly and its normal
component oddly. Tangency preserves the $C^{0,1/2}$ bound and the
extended field is divergence free. The extended pressure equation
holds on the doubled ball because the sum of a scalar test and its reflection
has zero normal derivative on the ray.
On $B_{2\rho}(a)$ we choose a stream function $\psi$ for $U_r$ with $\psi(a)=0$.
Let $\chi\in C_c^\infty(B_{2\rho}(a))$ be equal to one on $B_{3\rho/2}(a)$.
The field $V=\nabla^\perp(\chi\psi)$ agrees with $U_r$ on $B_{3\rho/2}(a)$,
is divergence free on $\mathbb R^2$, and satisfies $\|V\|_{C^{0,1/2}(\mathbb R^2)}\le C_\Omega H$.
For the plane and the disk we use the endpoint pressure estimates of
De Rosa, Latocca and Stefani~\cite[Theorems~3.2 and~1.1]{DLS2024}
(see Lemma~\ref{app:lem:plane-disk-pressure}).
On $\mathbb R^2$, the solution $q$ of
$-\Delta q=\operatorname{div}\operatorname{div}(V\otimes V)$
that vanishes at infinity satisfies $\|q\|_{C_*^1(\mathbb R^2)}\le C\|V\|_{C^{0,1/2}(\mathbb R^2)}^2$.
Since $V=U_r$ on $B_{3\rho/2}(a)$, $P_r-q$ is harmonic there.
By the triangle inequality and the bounds for $P_r$ and $q$,
$\|P_r-q\|_{L^\infty(B_{3\rho/2}(a))}\le C_\Omega H^2$.
Applying the interior Hessian estimate, we obtain
$\|D^2(P_r-q)\|_{L^\infty(B_\rho(a))}\le C_\Omega H^2$,
where the constant may depend on the fixed finite cover. Combining the Zygmund
estimate for $q$ with the Hessian bound for $P_r-q$, we find
\[
 |p(x+h)+p(x-h)-2p(x)|
 \le r C_\Omega H^2\left(\frac{|h|}{r}+\frac{|h|^2}{r^2}\right)
 \le C_\Omega H^2|h|,
\]
as required in \eqref{eq:sector-endpoint-annulus}. On a fixed ball away from the
vertices, we can apply the stream function cutoff and the estimate for the harmonic
difference directly to $u,p$. We thus obtain the second difference
bound in the interior and, after reflection, along an open straight
side, including the origin when $\omega=\pi$.

It remains to treat the circular arc. Near $v_+$ or $v_-$, we first
extend $p$ evenly across the incident radius and reflect the tangential
and normal velocity components evenly and oddly, respectively. The arc then extends
through the endpoint along $\partial B_R(0)$. This reflection preserves
the disk, so the sum of a scalar Neumann test and its reflection still
has zero normal derivative on the arc. On a fixed neighborhood
of any point of the extended arc, we choose a stream function $\psi$ of
the velocity with $\psi=0$ on the arc. Let $\chi$ be a smooth cutoff supported
in this neighborhood and equal to one near the point.
Then $V=\nabla^\perp(\chi\psi)$, extended by zero to the rest of $B_R(0)$,
is tangent to the entire circle and satisfies
$\|V\|_{C^{0,1/2}(\overline{B_R(0)})}\le C_\Omega H$. By the disk estimate in
Lemma~\ref{app:lem:plane-disk-pressure}, the zero-mean pressure $q$ of $V$ satisfies
$\|q\|_{C_*^1(\overline{B_R(0)})}\le C_\Omega H^2$.
Where $\chi=1$, the local pressure identities for $p$ and $q$ coincide
for scalar tests with zero normal derivative on the arc. In the coordinates
$(\rho,\theta)=(\log(|x|/R),\arg x)$, let $B$ be a small disk centered
on the line $\rho=0$ such that $\chi=1$ on $B\cap\{\rho<0\}$.
We extend $p-q$ evenly across $\rho=0$. For every
$\phi\in C_c^\infty(B)$, the sum $\phi(\rho,\theta)+\phi(-\rho,\theta)$
has zero $\rho$-derivative on $\rho=0$. The Jacobian cancels the conformal
factor in the Laplacian, so we obtain by subtracting the two pressure identities
\[
 \int_B (p-q)\,\Delta\phi\,\dd\rho\,\dd\theta
 =\int_{B\cap\{\rho<0\}} (p-q)\,
   \Delta\bigl(\phi(\rho,\theta)+\phi(-\rho,\theta)\bigr)\,\dd\rho\,\dd\theta=0.
\]
Thus the even extension of $p-q$ is harmonic in $B$ and bounded by $C_\Omega H^2$.
By interior harmonic estimates and the smooth change of coordinates,
the Hessian of $p-q$ in the original variables is bounded by $C_\Omega H^2$
on a smaller neighborhood. Together with the estimate for $q$, this
proves the second difference bound up to the arc and its endpoints.

A finite number of these neighborhoods cover $\overline\Omega$,
so the bound holds for every sufficiently small $|h|$. For the remaining triples
it follows from $\|p\|_{L^\infty(\Omega)}\le C_\Omega H^2$.
For an arbitrary diameter, we apply the result for diameter one to
$\widehat u,\widehat p$ in \eqref{eq:euler-rescaling}.
At $\widehat t=t/d_\Omega$, the second difference at $x/d_\Omega$
with increment $h/d_\Omega$ agrees with that at $x$ with increment $h$.
Thus
$[\widehat p(\widehat t,\cdot)]_{C_*^1(\overline{\widehat\Omega})}
=d_\Omega[p(t,\cdot)]_{C_*^1(\overline\Omega)}$, and the supremum norm
of the pressure is unchanged. By \eqref{eq:holder-rescaling},
$[\widehat u(\widehat t,\cdot)]_{C^{0,1/2}(\overline{\widehat\Omega})}^2
=d_\Omega[u(t,\cdot)]_{C^{0,1/2}(\overline\Omega)}^2$.
At time $t$ the two parts of the ordinary norm therefore satisfy
\[
 \|p\|_{L^\infty(\Omega)}
 \le C_{\widehat\Omega}d_\Omega [u]_{C^{0,1/2}(\overline\Omega)}^2,
 \qquad
 [p]_{C_*^1(\overline\Omega)}
 \le C_{\widehat\Omega}[u]_{C^{0,1/2}(\overline\Omega)}^2 .
\]
Adding these bounds, we obtain the estimate with $C_\Omega=C_{\widehat\Omega}(1+d_\Omega)$.
To extend the pointwise estimate in Lemma~\ref{lem:endpoint-vertex}
to the whole of $\overline\Omega$, we use
\[
 |p(t,x)-p(t,v)|\le 2r_1^{-1}\|p(t,\cdot)\|_{L^\infty(\Omega)}|x-v|
 \qquad\text{if } |x-v|\ge r_1 .\qedhere
\]
\end{proof}

For $1/2<\alpha<1$, we work on the sector at its original radius.
When the origin is a genuine vertex, we first establish the
$C^{1,2\alpha-1}$ regularity of the pressure near the origin.
Since the velocity vanishes at both endpoints of the arc, we have
$\|u(t,\cdot)\|_{L^\infty(\Omega)}\le d_\Omega^\alpha H(t)$
for a.e.\ $t\in(0,T)$.

For the expansion in Lemma~\ref{lem:super-sector-expansion} and its applications,
we use polar coordinates $(r,\theta)$ centered at $v$, with $\theta=0$ on the
first ray. For $\lambda>0$, $r_0>0$ and integers $j\ge0$, set
\[
 S_\lambda(x):=r^\lambda\cos(\lambda\theta),\qquad
 r_j:=2^{-j}r_0,\qquad
 A_j^*:=\{x\in\Omega:r_j/2<|x-v|<4r_j\}.
\]

\begin{lemma}\label{lem:super-local-regularity}
Let $\Omega$ be a bounded circular sector with $\omega\ne\pi$ and fix $0<r_0<R/32$.
Let $(u,p)$ be a weak solution of the Euler equations
\eqref{eq:euler} with the pressure normalized by \eqref{eq:pressure-normalization}. Suppose that
$u\in L^\infty((0,T);C^{0,\alpha}(\overline\Omega;\mathbb R^2))$
 for some $1/2<\alpha<1$.
Then for a.e.\ $t\in(0,T)$, $\nabla p(t,0)=0$~and
\[
 \|p(t,\cdot)\|_{C^{1,2\alpha-1}(\overline{\Omega\cap B_{r_0}(0)})}
 \le\begin{cases}
 C(\Omega,\alpha,r_0)H(t)^2,
 & 2\alpha\notin\{\kappa,2\kappa,3\kappa\},\\
 C(\Omega,\alpha,r_0,T,U),
 & 2\alpha\in\{\kappa,2\kappa,3\kappa\}.
 \end{cases}
\]

\end{lemma}

\begin{proof}
Since $[u(t,\cdot)]_{C^{0,1/2}(\overline\Omega)}
\le d_\Omega^{\alpha-1/2}[u(t,\cdot)]_{C^{0,\alpha}(\overline\Omega)}$,
the endpoint estimate on the sector provides a continuous representative
of $p(t,\cdot)$ with $\|p(t,\cdot)\|_{L^\infty(\Omega)}\le C_{\Omega,\alpha}H(t)^2$
for a.e.\ $t$. At such times we use the pressure identity
\eqref{eq:transposed-pressure-equation}.

By Lemma~\ref{lem:super-sector-expansion} with $v=0$, for every $j\ge0$
and $x\in A_j^*$ we have
\[
p(t,x)-p(t,0)
=\sum_{0<n\kappa<2\alpha}c_n(t)S_{n\kappa}(x)+b_j(t)S_{2\alpha}(x)+R_j(t,x).
\]

\begingroup

For the remainder on $A_j^*$, we have
\[
 |R_j|+r_j|\nabla R_j|
 +r_j^{2\alpha}[\nabla R_j]_{C^{0,2\alpha-1}(\overline{A_j^*})}
 \le CH(t)^2 r_j^{2\alpha}.
\] The term $b_jS_{2\alpha}$ occurs only
when $n\kappa=2\alpha$ for a positive integer $n$.

Let $\lambda=n\kappa<2\alpha$. For $\zeta\in C_c^\infty(0,T)$
we use the test field $\zeta(t)V_\lambda(x/r_j)$ in \eqref{eq:weak-momentum},
with $V_\lambda$ as in \eqref{eq:angular-test}.
By \eqref{eq:euler-detecting-test}, the pressure pairing annihilates
the constant and all modes other than $S_\lambda$, including a possible
term $b_jS_{2\alpha}$. Since $S_\lambda(r_j y)=r_j^\lambda S_\lambda(y)$
and $|R_j|\le CU^2r_j^{2\alpha}$ on the support of the test field, we have
\[
 \int_\Omega p(t,x)\operatorname{div}_x[V_\lambda(x/r_j)]\dd x
 =r_j^{1+\lambda}J_\lambda c_n(t)+O(U^2r_j^{1+2\alpha}).
\]
On the same support, $|u(t,x)|\le U(2r_j)^\alpha$.
As in \eqref{eq:euler-other-term-bounds}, the time and convection
terms are bounded by $CU\|\zeta'\|_{L^1(0,T)}r_j^{2+\alpha}$ and
$CU^2\|\zeta\|_{L^1(0,T)}r_j^{1+2\alpha}$, respectively.
After division by $r_j^{1+\lambda}$, one obtains
\[
 J_\lambda\left|\int_0^T \zeta(t)c_n(t)\dd t\right|
 \le C\left(U\|\zeta'\|_{L^1(0,T)}r_j^{1+\alpha-\lambda}
            +U^2\|\zeta\|_{L^1(0,T)}r_j^{2\alpha-\lambda}\right).
\]
The two powers are positive since $\lambda<2\alpha<1+\alpha$.
Letting $j\to\infty$ and using $J_\lambda>0$, we conclude that
$c_n=0$ a.e.\ for each of the finitely many degrees below $2\alpha$.
\endgroup

When $n\kappa=2\alpha$, we test against a truncated negative mode
$r^{-2\alpha}\cos(2\alpha\theta)$ to identify $b_j$, up to a fixed factor and a
bounded error, with a spatial integral of $u\otimes u$. Comparing the
variation of this integral with time averages of $b_j$ on intervals
of length comparable to $r_j^{1-\alpha}$, we obtain
\[
\sup_{j\ge0}\|b_j\|_{L^\infty(0,T)}
\le C(\Omega,\alpha,r_0,T,U).
\]
This is the resonant estimate of Lemma~\ref{lem:super-sector-expansion},
whose hypothesis on the lower coefficients was just verified.

In the expansion of $p(t,x)-p(t,0)$ all terms of degree below $2\alpha$ now
vanish, and $b_j$ is uniformly bounded when the term $b_jS_{2\alpha}$ occurs.
From the estimates for $R_j$ on $A_j^*$ we therefore deduce
$|p(t,x)-p(t,0)|\le C|x|^{2\alpha}$ and
$|\nabla p(t,x)|\le C|x|^{2\alpha-1}$ near the origin. Thus $\nabla p(t,0)=0$.
For two points $x,z$ near the origin with
$|x-z|<\max(|x|,|z|)/4$, both radii belong to one enlarged annulus.
From Lemma~\ref{lem:super-sector-expansion} we can bound
$[\nabla R_j]_{C^{0,2\alpha-1}(\overline{A_j^*})}$ uniformly in $j$.
The corresponding bound for $b_j\nabla S_{2\alpha}$ follows by scaling,
since $\nabla S_{2\alpha}$ is homogeneous of degree $2\alpha-1$.
For $|x-z|\ge\max(|x|,|z|)/4$ we deduce directly from the pointwise gradient bound that
$|\nabla p(t,x)-\nabla p(t,z)|\le C|x-z|^{2\alpha-1}$.
Since there are countably many annuli and finitely many exponents
$n\kappa<2\alpha$, these bounds hold simultaneously for a.e.\ $t\in(0,T)$.
In the absence of a term of degree $2\alpha$, all these estimates
follow from the bounds for $R_j$ and $p(t,0)$ with constant
$C(\Omega,\alpha,r_0)H(t)^2$.
\end{proof}
For $1/2<\alpha<1$, it remains to combine the estimate near the
origin when $\omega\ne\pi$ with local gradient estimates in the
interior, along the straight sides and near the circular arc.

\begin{proof}[Proof of Theorem~\ref{thm:main} for circular sectors when $1/2<\alpha<1$]

The endpoint estimate for the pressure implies that
$\|p(t,\cdot)\|_{L^\infty(\Omega)}\le C_{\Omega,\alpha}H(t)^2$
for a.e.\ $t$. If $\omega\ne\pi$, we take
$r_0=R/64$ in Lemma~\ref{lem:super-local-regularity} at the origin.
We fix a time for which these estimates and the pressure identity hold.

On an interior ball, we localize $u$ by cutting off its stream function.
The pressure $q$ of the localized velocity is bounded in
$C^{1,2\alpha-1}(\mathbb R^2)$ by the whole-space estimate of
Colombo and De Rosa~\cite[Proposition~3.1]{CDR2020}, in the planar
form of De Rosa, Latocca and Stefani~\cite[Eq.~(4.4)]{DLS2023}
(see Lemma~\ref{app:lem:plane-disk-pressure}).
Where the cutoff is identically one, $p-q$ is harmonic.
Interior harmonic estimates therefore control the derivatives of $p-q$
on a smaller ball.
On a ball centered on an open straight side, we reflect $p$ and the
tangential component of $u$ evenly and the normal component of $u$ oddly.
The sum of a test function and its reflection has zero normal derivative
on the side. Hence the pressure identity
holds on the full ball, as in the proof of
Lemma~\ref{lem:super-sector-expansion}, and the interior estimate applies there.
For a sector of opening $\pi$, the origin lies on such a straight side.

At either endpoint of the circular arc, we first extend $p$ evenly across
the incident radius and reflect the tangential and normal components
of $u$ evenly and oddly, respectively. The arc then extends through
the endpoint along $\partial B_R(0)$. Near any point of this arc,
we use the same stream function cutoff as in the proof for $\alpha=1/2$
to construct a velocity $V$ tangent to $\partial B_R(0)$ with
$\|V\|_{C^{0,\alpha}(\overline{B_R(0)})}\le C_{\Omega,\alpha}H(t)$.
By the disk estimate of De Rosa, Latocca and Stefani~\cite[Theorem~1.1(ii)]{DLS2023},
the zero-mean pressure $q$ of $V$ satisfies
\[
\|q\|_{C^{1,2\alpha-1}(\overline{B_R(0)})}
\le C_{\alpha,R}\|V\|_{C^{0,\alpha}(\overline{B_R(0)})}^2 .
\]
Where $V$ agrees with the local velocity, we test the two pressure identities
with $\phi(\rho,\theta)+\phi(-\rho,\theta)$ in the coordinates
$(\rho,\theta)=(\log(|x|/R),\arg x)$. As in the endpoint case,
the even reflection of $p-q$ across $\rho=0$ is harmonic in these
coordinates. By interior estimates and the chain rule for the smooth
inverse map, on a smaller neighborhood $O$ in the original coordinates we have
\[
 \|\nabla(p-q)\|_{L^\infty(O\cap\Omega)}+\|D^2(p-q)\|_{L^\infty(O\cap\Omega)}
 \le C_{\Omega,O}\bigl(\|p\|_{L^\infty(\Omega)}
                    +\|q\|_{L^\infty(B_R(0))}\bigr).
\]

\begingroup

At each arc endpoint $v$, we can also deduce from these local bounds that
$\nabla p(t,v)=0$ for a.e.\ $t$. Indeed, we take a smooth probability
density $\xi$ compactly supported in an interior cone at $v$ in
coordinates centered at $v$. For $\eta\in C_c^\infty(0,T)$ we test
\eqref{eq:weak-momentum} with
$\eta(t)e_i\,\xi((x-v)/r)$ and divide by $r^2$.
Since $u(t,v)=0$, the time and convection terms are
$O(r^\alpha)$ and $O(r^{2\alpha-1})$, respectively.
After spatial integration by parts the pressure term converges to
$-\int_0^T\eta(t)\partial_i p(t,v)\dd t$ by the uniform local
gradient bound. The claim follows for both components.
For $x$ near $v$, the segment from $v$ to $x$ lies in the local
intersection of the closed disk and a closed half-plane.
Integration of the gradient bound along this segment yields
$|p(t,x)-p(t,v)|\le C_{\Omega,\alpha}H(t)^2|x-v|^{2\alpha}$.

The interior, straight-side and arc estimates all have right-hand
side $C_{\Omega,\alpha}H(t)^2$ on a fixed finite cover away from
the origin. Combining them with Lemma~\ref{lem:super-local-regularity}
when $\omega\ne\pi$, we obtain the $C^{1,2\alpha-1}$ bound
in Theorem~\ref{thm:main}. Indeed, the arc endpoints have exponent
$2>2\alpha$. At the origin, $n\kappa=2\alpha$ is possible only
for $n=1,2,3$, since $\kappa>1/2$ and $2\alpha<2$.
For each genuine vertex $v$, the local estimate for
$|p(t,x)-p(t,v)|$ extends to all $x\in\overline\Omega$ by the
supremum bound for $p$ outside a fixed neighborhood of $v$.
\endgroup
\end{proof}

\section{Polygonal domains}\label{sec:polygons}

Throughout this section, $\Omega$ is the interior of a simple polygon.
We merge consecutive collinear edges, removing their common
vertex of interior angle $\pi$ without changing $\Omega$.
For the remaining vertices we use the notation of Definition~\ref{def, angles},
so that $\kappa_j>1/2$ for every $j$.
We first construct the normalized Neumann Green function on $\Omega$
by pulling back the Green function on the unit disk and correcting
its mean in both variables. We then derive the pressure identity
and estimate the pressure near each vertex to prove
Theorem~\ref{thm:main} for polygons.

We retain the notation of Section~\ref{sec:sectors} for Cartesian
derivatives. We order the vertices counterclockwise and write the open edges,
their oriented unit tangents and outward unit normals as follows.
\[
 v_{N+1}:=v_1,\qquad \Gamma_j:=(v_j,v_{j+1}),\qquad
 \tau_j:=\frac{v_{j+1}-v_j}{|v_{j+1}-v_j|},\qquad
 \nu_j:=((\tau_j)_2,-(\tau_j)_1).
\]
In the left panel of Figure~\ref{fig:polygon-geometry}, we illustrate the
orientation of the edges on a polygon with a reentrant vertex.
The right panel shows the local polar coordinates $(r,\theta_j)$ at a vertex $v_j$.
Dashed curves mark the vertex~neighborhoods.

\PolygonFigure

\noindent
In these coordinates,
\begin{equation}\label{poly:eq:local-polar-coordinates}
x=v_j+r e_j(\theta_j),
\qquad 0<\theta_j<\omega_j,
\end{equation}
where $e_j(\theta_j)$ is obtained by rotating $\tau_j$
counterclockwise through $\theta_j$. Thus $e_j(0)=\tau_j$ and
$e_j(\omega_j)=-\tau_{j-1}$, with $\tau_0:=\tau_N$.
A translation and rotation identify a sufficiently small
neighborhood of $v_j$ in $\Omega$ with a circular sector
centered at the origin and having opening angle $\omega_j$.

On a polygon, the tangency condition in Definition~\ref{def:weak-euler}
for the momentum test field reads
$\varphi\cdot\nu_j=0$ on each open edge $\Gamma_j$.
As in \eqref{eq:pressure-normalization}, we normalize
the pressure to have zero mean for a.e.\ $t\in(0,T)$.

\subsection{The Neumann Green function}\label{subsec:polygon-green}\label{subsec:polygon-kernel-estimates}

We seek a kernel satisfying \eqref{con:pole}--\eqref{eq:green-definition}
on the polygon $\Omega$. To this end we map $\Omega$ conformally
onto the unit disk $\D$.
We identify a complex number $z=z_1+iz_2$ with the vector
$(z_1,z_2)\in\mathbb R^2$ when taking Cartesian derivatives or Euclidean scalar products. Thus
\begin{equation*}
|1-z\overline w|^2=1-2z\cdot w+|z|^2|w|^2.
\end{equation*}

A prime denotes a complex derivative.
By the Riemann mapping theorem, we may choose a conformal
bijection $\mathcal F:\Omega\to\D$ since $\Omega$ is bounded and
simply connected.
As $\partial\Omega$ is a simple closed curve, the
Carath\'eodory--Osgood theorem
(Lemma~\ref{app:lem:conformal-extension}) applies to $\mathcal F^{-1}$ (see also~\cite[Section~1.1]{DriscollTrefethen2002}).
Thus $\mathcal F$ extends to a homeomorphism
$\overline\Omega\to\overline\D$. A disk automorphism allows us to impose
the normalization
\[
 \mathcal F(v_1)=1,\qquad \mathcal F(v_2)=e^{2\pi i/3},\qquad
 \mathcal F(v_3)=e^{4\pi i/3}.
\]
This determines $\mathcal F$ uniquely for the prescribed ordering of the polygon,
so constants involving this map may be included in $C_\Omega$.

Near $v_j$, we use the local complex coordinate
\[
 z=re^{i\theta_j},\qquad x=v_j+\tau_j z,\qquad 0<\theta_j<\omega_j,
\]
where we identify $\tau_j$ with a complex number. For simplicity, we write
$\mathcal F(z)$ for $\mathcal F(v_j+\tau_j z)$ in this coordinate.
To construct the Green function, we need the local form of $\mathcal F$
at each vertex, bounds on its derivatives and an estimate for
$|\mathcal F(z)-\mathcal F(w)|$ near that vertex.
\begin{lemma}\label{lem:conformal-corners}
Let $\Omega$ be the interior of a simple polygon and let
$\mathcal F:\Omega\to\D$ be a conformal bijection.
In the local coordinate $z$ at each vertex $v_j$, we have
	\begin{equation}\label{eq:conformal-local-form}
	\mathcal F(z)=h_j(z^{\kappa_j}),
	\end{equation}
	where $h_j$ is holomorphic near the origin and satisfies
	$h_j(0)=\mathcal F(v_j)$  and $h_j'(0)\ne0$.	
	In a sufficiently small corner neighborhood,
	\begin{equation}\label{eq:conformal-derivatives}
	|D^m\mathcal F(z)|\leq C_j|z|^{\kappa_j-m},
	\qquad m=1,2,3.
	\end{equation}
	For distinct $z,w$ in the same neighborhood,
	\begin{equation}\label{eq:conformal-distortion}
	C_j^{-1}|z-w|(|z|+|w|)^{\kappa_j-1}
	\leq
	|\mathcal F(z)-\mathcal F(w)| \leq C_j|z-w|(|z|+|w|)^{\kappa_j-1},
	\qquad C_j\geq1.
	\end{equation}
All constants depend only on $\Omega$ and the fixed map $\mathcal F$.
	Moreover, $\mathcal F$ extends holomorphically across
	every open edge, with nonzero derivative there.
\end{lemma}
\begin{proof}
In the local coordinate at $v_j$, the map $\xi=z^{\kappa_j}$ sends
a sufficiently small corner neighborhood onto an upper half-disk. Set
\begin{equation}\label{eq:conformal-reflection-map}
h_j(\xi):=\mathcal F(\xi^{1/\kappa_j}),\qquad 0<\arg\xi<\pi.
\end{equation}
Since $\mathcal F$ extends homeomorphically to the boundary, $h_j$
extends continuously to the diameter and maps it injectively into
$\partial\D$, with $h_j(0)=\mathcal F(v_j)$.
Compose $h_j$ with a M\"obius map taking $\D$ onto the upper half-plane
and $\mathcal F(v_j)$ to zero. On a sufficiently small half-disk,
the composition is continuous and real-valued on the diameter,
so Schwarz reflection extends it holomorphically across the diameter.
Its restrictions to the upper half-disk, the lower half-disk and
the diameter are injective, with images in the upper half-plane,
the lower half-plane and the real axis, respectively.
Thus the extension is injective.
Composing with the inverse M\"obius map gives a holomorphic, injective
extension of $h_j$ near the origin. Hence $h_j'(0)\ne0$, and
\eqref{eq:conformal-local-form} follows from \eqref{eq:conformal-reflection-map}.

At an interior point of an edge the polygon is locally a half-disk.
The same reflection argument, now without the power map, extends
$\mathcal F$ holomorphically across the edge. The extension is again
locally injective and hence has nonzero derivative.

Since $h_j$ is holomorphic near the origin, its first
three derivatives are bounded on a smaller disk.
In the chain rule applied to
\eqref{eq:conformal-local-form}, each term involving
the $a$th derivative of $h_j$ contains $a$
derivatives of $z^{\kappa_j}$ whose orders sum to $m$
and is therefore bounded by $C_j|z|^{a\kappa_j-m}$,
with a constant depending on the derivative bounds for $h_j$.
After shrinking the corner neighborhood so that
$0<|z|\leq1$, we obtain
\[
|D^m\mathcal F(z)|
\leq C_j\sum_{a=1}^{m}|z|^{a\kappa_j-m}
\leq C_j|z|^{\kappa_j-m},
\qquad m=1,2,3,
\]
as asserted in \eqref{eq:conformal-derivatives}.

It remains to compare distances under $\mathcal F$. Since
$h_j'(0)\ne0$, we can choose $\rho>0$ such that
$h_j$ is holomorphic on $B_\rho(0)$ and
$|h_j'(\xi)-h_j'(0)|\leq |h_j'(0)|/2$.
For any two points $\xi,\eta$ in this disk, we integrate
$h_j'-h_j'(0)$ along the segment joining them to obtain
\begin{equation}\label{eq:conformal-h-distance}
\frac{|h_j'(0)|}{2}|\xi-\eta|
\leq |h_j(\xi)-h_j(\eta)|
\leq \frac{3|h_j'(0)|}{2}|\xi-\eta|.
\end{equation}
We may reduce $\rho$ to ensure that
\eqref{eq:conformal-local-form} holds for
$|z|<\rho^{1/\kappa_j}$ in the local sector.
For distinct points $z,w$ in the local sector
sufficiently close to the origin, both $z^{\kappa_j}$
and $w^{\kappa_j}$ belong to $B_\rho(0)$.
By \eqref{eq:conformal-local-form} and \eqref{eq:conformal-h-distance},
$|\mathcal F(z)-\mathcal F(w)|$ is therefore comparable to
$|z^{\kappa_j}-w^{\kappa_j}|$. The desired comparison
\eqref{eq:conformal-distortion} now follows from the power-map estimate
\eqref{eq:power-map-distortion} with $\kappa=\kappa_j$ and $\omega=\omega_j$.
\end{proof}

For the normalized disk kernel we use the formula of
Kolokolnikov et al.~\cite[Eq.~(4.3a)]{KTW2005} (see Lemma~\ref{app:lem:disk-kernel}).
For each $z\in\D$, $\int_{\D}G_{\D}(z,w)\dd w=0$ and
\begin{equation}\label{eq:disk-green-weak}
\int_{\D}\nabla_wG_{\D}(z,w)\cdot\nabla\psi(w)\dd w
=\psi(z)-\frac1\pi\int_{\D}\psi(w)\dd w,
\qquad \psi\in C^\infty(\overline\D).
\end{equation}
We write the formula in complex coordinates to estimate its derivatives.

\begin{lemma}\label{lem:disk-neumann}
	For distinct $z,w\in\D$, the normalized Neumann Green function on the unit disk $\D$
has the form
	\begin{equation}\label{eq:disk-neumann}
	G_{\D}(z,w)
	=-\frac1{2\pi}
	\bigl(\log|z-w|+\log|1-z\overline w|\bigr)
	+\frac{|z|^2+|w|^2}{4\pi}-\frac3{8\pi}.
	\end{equation}
	For nonnegative integers $m,n$ with $1\leq m+n\leq3$,
	there exists a constant $C_{m,n}>0$ such that
	\begin{equation}\label{eq:disk-derivatives}
	|D_z^mD_w^nG_{\D}(z,w)|
	\leq C_{m,n}|z-w|^{-m-n},
	\qquad z,w\in\D,\quad z\ne w.
	\end{equation}
\end{lemma}

\begin{proof}
For $z\ne0$, we use the identity $\bigl|\,|z|w-z/|z|\,\bigr|=|1-z\overline w|$
to deduce \eqref{eq:disk-neumann} from Lemma~\ref{app:lem:disk-kernel}. The value at $z=0$
follows by continuity for $w\ne0$.
The two logarithmic terms satisfy \eqref{eq:disk-pole-log-derivatives}
and \eqref{eq:disk-reflected-log-derivatives}. Since $|z-w|\leq2$, the
bounded derivatives of the polynomial part satisfy the same estimate.
We conclude that \eqref{eq:disk-derivatives} holds.
\end{proof}

For the kernel estimates below, we assume that $d_\Omega=1$.
For $m=0,1,2,3$, the weights in \eqref{eq:sector-green-weight}
take the following form on a polygon.
\begin{equation}\label{poly:eq:green-corner-weight}
\W_m(x,\delta)=1+\sum_{\kappa_j<m}
\left(\frac{\delta}{|x-v_j|}\right)^{m-\kappa_j},
\qquad x\in\overline\Omega\setminus\mathcal V,\quad \delta>0.
\end{equation}
In particular, $\W_0=1$.
For the pullback of the disk kernel, set
\begin{equation}\label{eq:pullback-kernel}
G_0(x,y):=G_{\D}(\mathcal F(x),\mathcal F(y)),
\qquad x,y\in\Omega,\quad x\ne y.
\end{equation}
From the derivative bounds for $G_{\D}$ and the corner estimates for $\mathcal F$
we deduce corresponding bounds for $G_0$. 

\begin{lemma}\label{lem:pullback-estimates}
Let $\Omega$ be the interior of a simple polygon of diameter one.
There exists a constant $C_{\Omega,\mathcal F}>0$ such that, for all
distinct $x,y\in\Omega$,
	\begin{equation}\label{eq:pullback-zero}
	|G_0(x,y)|
    \leq C_{\Omega,\mathcal F}\bigl(1+\bigl|\log |x-y|\bigr|\bigr),
	\end{equation}
	and, for nonnegative integers $m,n$
	with $1\leq m+n\leq3$,
	\begin{equation}\label{eq:pullback-derivatives}
	|D_x^mD_y^nG_0(x,y)|
	\leq C_{\Omega,\mathcal F}
	|x-y|^{-m-n}\W_m(x,|x-y|)\W_n(y,|x-y|).
	\end{equation}
\end{lemma}
\begin{proof}
	We first prove \eqref{eq:pullback-derivatives}
	for $x,y\in\Omega$ in a sufficiently small neighborhood of $v_j$ where
	\eqref{eq:conformal-derivatives} and \eqref{eq:conformal-distortion} hold.
	Let $r:=|x-v_j|$ and $s:=|y-v_j|$.

	In the chain rule for $D_x^mD_y^nG_0(x,y)$,
	we denote by $k,\ell$ the derivative orders of $G_{\D}$
	in its first and second variables.
	Here $1\leq k\leq m$ if $m>0$, and $k=0$ otherwise.
	The analogous bounds hold for $\ell,n$.
	By \eqref{eq:conformal-derivatives},
	the $k$ derivatives of $\mathcal F$ at $x$,
	whose orders sum to $m$, contribute a factor
	at most $Cr^{k\kappa_j-m}$.
	The corresponding factor at $y$ is at most
	$Cs^{\ell\kappa_j-n}$.
	By \eqref{eq:disk-derivatives}, we can therefore bound
	each term obtained by differentiating $G_0$ by
	\begin{equation}\label{eq:pullback-chain-term}
	C\frac{r^{k\kappa_j-m}s^{\ell\kappa_j-n}}
	{|\mathcal F(x)-\mathcal F(y)|^{k+\ell}}.
	\end{equation}
	If $m=0$ or $n=0$, the corresponding factor in the numerator is one.
	By \eqref{eq:conformal-distortion}, the denominator in
	\eqref{eq:pullback-chain-term} is bounded below by a constant times
	$|x-y|^{k+\ell}(r+s)^{(\kappa_j-1)(k+\ell)}$.
	We can now argue as in \eqref{eq:chain-rule-scaled-term}.
	If $|x-y|<(r+s)/4$, then $|r-s|\leq |x-y|$ implies that both $r$ and $s$
	are comparable to $r+s$, so each term is bounded by $C|x-y|^{-m-n}$.
	If $|x-y|\geq(r+s)/4$, then $|x-y|\leq r+s\leq4|x-y|$. In this case
	the factors $(r/|x-y|)^{k\kappa_j-m}$ and $(s/|x-y|)^{\ell\kappa_j-n}$
	are bounded by $C\W_m(x,|x-y|)$ and $C\W_n(y,|x-y|)$, respectively,
	by \eqref{poly:eq:green-corner-weight}.
	Summation in either case proves \eqref{eq:pullback-derivatives}.

	We cover $\overline\Omega$
	with finitely many vertex, interior, and straight-edge neighborhoods.
	In each vertex neighborhood, the estimate just obtained
	from \eqref{eq:pullback-chain-term} applies.
	In the others, $\mathcal F$ is bi-Lipschitz
	and has bounded derivatives through order three,
	provided the neighborhoods are small enough
	(see Lemma~\ref{lem:conformal-corners}).
	There exists $\delta_\Omega>0$ such that every pair
	with $|x-y|<\delta_\Omega$ lies in a common neighborhood.
	For pairs in an interior or edge neighborhood,
	we deduce from the chain rule and \eqref{eq:disk-derivatives} that
	$|D_x^mD_y^nG_0(x,y)|\leq C|x-y|^{-m-n}$.
	Since $\W_m,\W_n\geq1$, this completes
	\eqref{eq:pullback-derivatives}
	for $|x-y|<\delta_\Omega$.

	For $|x-y|\geq\delta_\Omega$, the image distance
	$|\mathcal F(x)-\mathcal F(y)|$ has a positive lower
	bound, since $\mathcal F$ is a homeomorphism of the closures.
	Hence the derivatives of $G_{\D}$ appearing
	in the chain rule are uniformly bounded.
	Combining the local estimate \eqref{eq:conformal-derivatives}
	with the uniform bounds on the derivatives of $\mathcal F$
	in the interior and edge neighborhoods, we find
	\[
	|D^m\mathcal F(x)|
	\leq C
	\bigg(
	1+\sum_{\kappa_j<m}
	|x-v_j|^{\kappa_j-m}
	\bigg),
	\qquad 1\leq m\leq3.
	\]
For $a_1,\ldots,a_k\geq1$ with $a_1+\cdots+a_k=m$,
it follows from \eqref{eq:conformal-derivatives} that
$\prod_{i=1}^k|D^{a_i}\mathcal F(x)|\leq C|x-v_j|^{k\kappa_j-m}$
near $v_j$. Since $k\kappa_j-m\geq\kappa_j-m$ and
$\delta_\Omega\leq |x-y|\leq1$, we obtain throughout $\Omega$
\[
\prod_{i=1}^k|D^{a_i}\mathcal F(x)|
\leq C\bigg(1+\sum_{\kappa_j<m}|x-v_j|^{\kappa_j-m}\bigg)
\leq C_{\Omega,\mathcal F}\W_m(x,|x-y|).
\]
With the analogous bound at $y$, it follows by the chain rule that
\[
 |D_x^mD_y^nG_0(x,y)|\leq C\W_m(x,|x-y|)\W_n(y,|x-y|).
\]
Since $|x-y|\leq1$, we conclude that the same bound suffices for \eqref{eq:pullback-derivatives}.

	To prove \eqref{eq:pullback-zero}, we first consider $x,y\in\Omega$ in the same neighborhood of $v_j$.
	By \eqref{eq:conformal-distortion},
	\[
	|\mathcal F(x)-\mathcal F(y)|\geq c|x-y|(r+s)^{\kappa_j-1}
	\geq C_j^{-1}|x-y|^{\max\{1,\kappa_j\}},
	\]
	since $|x-y|\leq r+s\leq2$. In an interior or edge neighborhood,
	we have by the bi-Lipschitz property $|\mathcal F(x)-\mathcal F(y)|\geq c|x-y|$.
	For $|x-y|\geq\delta_\Omega$, the image distance has a positive lower bound.
	By \eqref{eq:disk-factor-comparison},
	$|\mathcal F(x)-\mathcal F(y)|\leq
	|1-\mathcal F(x)\overline{\mathcal F}(y)|\leq2$.
	Thus both logarithms in \eqref{eq:disk-neumann} have absolute
    value at most $C\bigl(1+\bigl|\log |x-y|\bigr|\bigr)$.
	The quadratic and constant terms are bounded on
	$\D\times\D$, so \eqref{eq:pullback-zero} follows.
\end{proof}

The change of variables $w=\mathcal F(y)$ in \eqref{eq:disk-green-weak}
introduces the density $|\mathcal F'(y)|^2/\pi$ in the mean term, whereas
\eqref{eq:green-definition} requires $1/|\Omega|$.
To correct the density while preserving symmetry and imposing zero mean,
we define
\begin{equation}\label{eq:normalization-functions}
A(x):=\frac1{|\Omega|}\int_\Omega G_0(x,z)\dd z,
\qquad
\overline A:=\frac1{|\Omega|}\int_\Omega A(z)\dd z,
\end{equation}
and set
\begin{equation}\label{eq:polygon-normalized-green}
G(x,y):=G_0(x,y)-A(x)-A(y)+\overline A.
\end{equation}
These integrals converge absolutely by
\eqref{eq:pullback-zero}.
We verify that $G$ satisfies the pole condition \eqref{con:pole},
the normalization \eqref{eq:nor} and the Neumann identity \eqref{eq:green-definition}.

\begin{proposition}\label{prop:polygon-green-existence}
Let $\Omega$ be the interior of a simple polygon.
The kernel $G$ is symmetric and is the unique mean-zero Neumann Green function on $\Omega$.
\end{proposition}
\begin{proof}	
	We first assume that $d_\Omega=1$ and fix $x\in\Omega$ and
	$\psi\in C^\infty(\overline\Omega)$. The function
	$\eta:=\psi\circ\mathcal F^{-1}$ is bounded and smooth in $\D$,
	but need not be smooth up to the images of the vertices.
	By conformality, the substitution $w=\mathcal F(y)$ preserves
	the Dirichlet integral, so
	\[
	\int_{\D}|\nabla\eta(w)|^2\dd w
	=\int_\Omega|\nabla\psi(y)|^2\dd y<\infty.
	\]
	Thus $\eta\in H^1(\D)$. Approximation in $H^1(\D)$ alone
	does not control the value at $\mathcal F(x)$, and
	$\nabla_wG_{\D}(\mathcal F(x),\cdot)$ is not square integrable
	near this pole. We therefore keep $\eta$ unchanged there.
	For $\varepsilon>0$ such that
	$\overline{B_{2\varepsilon}(\mathcal F(x))}\subset\D$,
	we take $\widetilde\eta_q\in C^\infty(\overline\D)$
	converging to $\eta$ in $H^1(\D)$ as $q\to\infty$, and choose
	$\chi\in C_c^\infty(B_{2\varepsilon}(\mathcal F(x)))$
	equal to one on $B_\varepsilon(\mathcal F(x))$.
	We set
	\[
	\eta_q:=\chi\eta+(1-\chi)\widetilde\eta_q.
	\]
	Then $\eta_q\in C^\infty(\overline\D)$ and
	$\eta_q-\eta=(1-\chi)(\widetilde\eta_q-\eta)$, so
\begin{equation}\label{eq:pullback-test-approximation}
	\eta_q=\eta
	\quad\text{on }B_\varepsilon(\mathcal F(x)),
	\qquad
	\eta_q\xrightarrow{q\to\infty}\eta
	\quad\text{in }H^1(\D).
	\end{equation}
	By \eqref{eq:pullback-test-approximation} and \eqref{eq:disk-derivatives},
	\[
	\left|\int_{\D}\nabla_wG_{\D}(\mathcal F(x),w)\cdot\nabla(\eta_q-\eta)(w)\dd w\right|
	\leq \|\nabla_wG_{\D}(\mathcal F(x),\cdot)\|_{L^2(\D\setminus B_\varepsilon(\mathcal F(x)))}
	\|\nabla(\eta_q-\eta)\|_{L^2(\D)}\to0.
	\]
	Also $\int_{\D}\eta_q\dd w\to\int_{\D}\eta\dd w$ and
	$\eta_q(\mathcal F(x))=\psi(x)$.
	Consequently \eqref{eq:disk-green-weak} holds with pole
	$\mathcal F(x)$ and test function $\eta$. On returning to the
	variable $y$ via $w=\mathcal F(y)$, we obtain
	\begin{equation}\label{eq:pullback-weak}
	\int_\Omega\nabla_yG_0(x,y)\cdot\nabla\psi(y)\dd y
	=\psi(x)-\frac1\pi\int_\Omega |\mathcal F'(y)|^2\psi(y)\dd y.
	\end{equation}

	We next show that $A\in H^1(\Omega)$
	and derive its variational equation.
	It follows from \eqref{eq:pullback-zero} that
	$A\in L^\infty(\Omega)$, since the integral of
	$1+\bigl|\log |x-y|\bigr|$ over $y\in\Omega$
	is bounded uniformly in $x$.
	The estimate \eqref{eq:pullback-derivatives} for
	$m=1$ and $n=0$ reads
	\begin{equation}\label{eq:pullback-first-derivative-bound}
	|\nabla_xG_0(x,y)|
	\leq C\bigg(
	|x-y|^{-1}
	+\sum_{\kappa_j<1}
	|x-v_j|^{\kappa_j-1}|x-y|^{-\kappa_j}
	\bigg).
	\end{equation}
	The integrals of $|x-y|^{-1}$ and $|x-y|^{-\kappa_j}$
	with respect to $y$ are bounded uniformly in $x$,
	because their exponents are less than two.
	The factors $|x-v_j|^{\kappa_j-1}$ are integrable
	in $x$, so
	$\nabla_xG_0\in L^1(\Omega\times\Omega)$.

For fixed $y\in\Omega$, $\phi\in C_c^\infty(\Omega)$ and $i=1,2$,
we integrate $G_0(x,y)\partial_i\phi(x)$ by parts on
$\Omega\setminus\overline{B_\varepsilon(y)}$, where
$0<\varepsilon<\operatorname{dist}(y,\partial\Omega)$.
Only the inner boundary contributes, and by \eqref{eq:pullback-zero}
\[
\left|
\int_{\partial B_\varepsilon(y)}
G_0(x,y)\phi(x)(\nu(x))_i\dd S_x
\right|
\leq C\varepsilon(1+|\log\varepsilon|)
\xrightarrow{\varepsilon\to0}0,
\]
where $(\nu)_i$ is the $i$th component of the outward unit
normal to $\Omega\setminus\overline{B_\varepsilon(y)}$.
Both $G_0(\cdot,y)\partial_i\phi$ and $\partial_{x_i}G_0(\cdot,y)\phi$
are integrable by \eqref{eq:pullback-zero} and
\eqref{eq:pullback-first-derivative-bound}. Hence in the limit
$\varepsilon\to0$ we obtain
\begin{equation}\label{eq:pullback-integration-by-parts}
\int_\Omega G_0(x,y)\partial_i\phi(x)\dd x
=-\int_\Omega\partial_{x_i}G_0(x,y)\phi(x)\dd x.
\end{equation}
We average \eqref{eq:pullback-integration-by-parts} in $y$ and
apply Fubini's theorem to identify the weak gradient of $A$.
By \eqref{eq:pullback-first-derivative-bound}, for a.e.\ $x\in\Omega$ we have
\begin{equation}\label{eq:area-average-gradient}
\nabla A(x)
=\frac1{|\Omega|}\int_\Omega\nabla_xG_0(x,y)\dd y,
\qquad
|\nabla A(x)|
\leq C\bigg(
1+\sum_{\kappa_j<1}|x-v_j|^{\kappa_j-1}
\bigg).
\end{equation}
Since $\int_0^1 r^{2\kappa_j-1}\dd r<\infty$ for $\kappa_j>0$,
each $|x-v_j|^{\kappa_j-1}$ belongs to $L^2(\Omega)$.
Thus $\nabla A\in L^2(\Omega)$, and since $A$ is bounded we have $A\in H^1(\Omega)$.

By symmetry, $\nabla_yG_0$ is also integrable on $\Omega\times\Omega$.
We may therefore average \eqref{eq:pullback-weak} in $x$.
It follows from \eqref{eq:area-average-gradient} and the symmetry of $G_0$ that
	\begin{equation}\label{eq:average-weak}
	\int_\Omega\nabla A(y)\cdot\nabla\psi(y)\dd y
	=\frac1{|\Omega|}\int_\Omega\psi(y)\dd y
	-\frac1\pi\int_\Omega |\mathcal F'(y)|^2\psi(y)\dd y.
	\end{equation}
When we subtract \eqref{eq:average-weak} from \eqref{eq:pullback-weak},
the terms involving $|\mathcal F'|^2/\pi$ cancel. Thus
$G_0(x,y)-A(y)$ satisfies \eqref{eq:green-definition}.
The further correction $-A(x)+\overline A$ is independent of $y$
and restores symmetry. By \eqref{eq:normalization-functions} we also have
	\[
	\int_\Omega G(x,y)\dd y
	=|\Omega|A(x)-|\Omega|A(x)
	-|\Omega|\overline A+|\Omega|\overline A=0,
	\]
	as required in \eqref{eq:nor}.	
	To verify \eqref{con:pole}, we note that
	$(\mathcal F(y)-\mathcal F(x))/(y-x)$
	extends holomorphically across $y=x$
	with nonzero value $\mathcal F'(x)$.
	Also,
	$1-\mathcal F(x)\overline{\mathcal F}(y)$
	is nonzero near $y=x$.
	By \eqref{eq:disk-neumann},
	$G_0(x,y)+(2\pi)^{-1}\log|x-y|$
	therefore extends smoothly across $y=x$.

	Outside a fixed neighborhood of $x$, we deduce from
	\eqref{eq:pullback-first-derivative-bound} with the variables interchanged that
	\[
	|\nabla_yG_0(x,y)|
	\leq C\bigg(
	1+\sum_{\kappa_j<1}
	|y-v_j|^{\kappa_j-1}
	\bigg).
	\]
	The right-hand side is square integrable
	by the radial calculation used for
	\eqref{eq:area-average-gradient},
	while $\nabla_y\log|x-y|$ is bounded
	outside that neighborhood.
	By \eqref{eq:pullback-zero}, $G_0(x,\cdot)$ is also square integrable.
	Consequently,
	$G_0(x,\cdot)+(2\pi)^{-1}\log|x-\cdot|
	\in H^1(\Omega)$.
	Since $A\in H^1(\Omega)$, we deduce from
	\eqref{eq:polygon-normalized-green} that \eqref{con:pole} holds.
Since $\Omega$ is a connected Lipschitz domain, uniqueness follows
as in the proof of Lemma~\ref{lem:green-uniqueness} under
\eqref{con:pole}--\eqref{eq:green-definition}.
For a polygon of arbitrary diameter, let $\widehat G$ denote the normalized
kernel on $\widehat\Omega=d_\Omega^{-1}\Omega$. Changing variables in
\eqref{eq:nor} and \eqref{eq:green-definition}, we find
$G(x,y)=\widehat G(x/d_\Omega,y/d_\Omega)$, since the logarithm in
\eqref{con:pole} changes only by an additive constant.
\end{proof}

The Hessian of the logarithmic term in $G_0$ has a nonintegrable
singularity of order $|x-y|^{-2}$ at the pole. To estimate the higher
derivatives of $A$ without differentiating twice under the integral
in \eqref{eq:normalization-functions}, we fix a pole away from the
vertices and compare $G$ with $G_0$ near each vertex.

\begin{lemma}\label{lem:average-corner-derivatives}
Let $\Omega$ be the interior of a simple polygon of diameter one.
The function $A$ extends continuously to $\overline\Omega$, is smooth in $\Omega$
and up to each open edge, and satisfies
\begin{equation}\label{eq:average-derivatives}
|D^mA(x)|\leq C_{\Omega,\mathcal F}
\bigg(1+\sum_{\kappa_j<m}|x-v_j|^{\kappa_j-m}\bigg),
\qquad m=1,2,3.
\end{equation}
\end{lemma}

\begin{proof}
For $b\in\overline\Omega$, we define $G_0(b,y)$ by \eqref{eq:pullback-kernel}
using the continuous extension of $\mathcal F$. By the disk formula
\eqref{eq:disk-neumann}, $G_0(x,y)\to G_0(b,y)$ for $y\ne b$ as
$x\to b$. For $|x-b|<\varepsilon<1/4$, we integrate the logarithmic bound
\eqref{eq:pullback-zero} in polar coordinates to obtain
\[
 \int_{\Omega\cap B_{2\varepsilon}(b)}
 \bigl(|G_0(x,y)|+|G_0(b,y)|\bigr)\dd y
 \le C_{\Omega,\mathcal F}\varepsilon^2(1+|\log\varepsilon|).
\]
On $\Omega\setminus B_{2\varepsilon}(b)$ the kernels are bounded uniformly
for $|x-b|<\varepsilon$. We first let $x\to b$ there by dominated convergence,
then let $\varepsilon\to0$ in the ball estimate to obtain
$G_0(x,\cdot)\to G_0(b,\cdot)$ in $L^1(\Omega)$.
Hence $A$ extends continuously to $b$ by \eqref{eq:normalization-functions}.

	To estimate the derivatives of $A$ near each vertex,
	we fix an interior point $\widetilde x\in\Omega$ and choose $\rho>0$ so that the closed balls $\bar B_{2\rho}(v_j)$ are disjoint,
	none contains $\widetilde x$, and each $\Omega\cap B_{2\rho}(v_j)$ is the sector
	between the incident edges.
	Since the logarithmic pole is outside this region,
	it follows from \eqref{con:pole} that
	$G(\widetilde x,\cdot)$ belongs to
	$H^1(\Omega\cap B_{2\rho}(v_j))$.
	Taking test functions supported in $B_{2\rho}(v_j)$
	in \eqref{eq:green-definition}, we find that
	$\Delta_yG(\widetilde x,\cdot)=|\Omega|^{-1}$
	there, with $\partial_\nu G(\widetilde x,\cdot)=0$
	on both incident edges in the variational sense.
	Since $|y-v_j|^2/(4|\Omega|)$ has the same Laplacian and zero normal
	derivative on both edges,
	\[
	G(\widetilde x,y)-\frac{|y-v_j|^2}{4|\Omega|}
	\]
	is an $H^1$ harmonic function satisfying
	the zero Neumann condition on both edges.
By Lemma~\ref{lem:potential-expansion} in the coordinates
\eqref{poly:eq:local-polar-coordinates}, the harmonic difference satisfies
\eqref{eq:potential-corner-estimate} on the smaller sector.
After restoring the quadratic term, we obtain
\begin{equation}\label{eq:fixed-pole-corner-derivatives}
	|D_y^\ell G(\widetilde x,y)|
	\leq
	\begin{cases}
	C(1+|y-v_j|^{\kappa_j-\ell}),& \kappa_j<\ell,\\
	C,& \kappa_j\geq\ell,
	\end{cases}
	\qquad \ell=1,2,3,
	\end{equation}
	for $y\in\Omega\cap B_{\rho}(v_j)$.
Since $|\widetilde x-y|$ is bounded away from zero
on $\Omega\cap B_{\rho}(v_j)$
and this neighborhood is separated from the other vertices,
we may apply \eqref{eq:pullback-derivatives}
with $x=\widetilde x$, $m=0$, and $n=\ell$
to deduce \eqref{eq:fixed-pole-corner-derivatives}
with $G$ replaced by $G_0$.
From \eqref{eq:polygon-normalized-green}, we express $A(y)$ as
	\begin{equation}\label{eq:area-average-recovery}
	A(y)
	=G_0(\widetilde x,y)-G(\widetilde x,y)
	-A(\widetilde x)+\overline A.
	\end{equation}
	With the derivative bounds for $G_0(\widetilde x,\cdot)$ and
	$G(\widetilde x,\cdot)$ in hand, we differentiate
	\eqref{eq:area-average-recovery} to obtain
	\eqref{eq:average-derivatives}
	near each vertex.

     Finally, by \eqref{eq:average-weak}, $\Delta A=|\mathcal F'|^2/\pi-|\Omega|^{-1}$
     in $\Omega$, so $A$ is smooth there by interior elliptic regularity.
     Near every interior point of an edge,
     $|\mathcal F'|^2$ is also smooth, since $\mathcal F$ extends
     holomorphically across the edge by
     Lemma~\ref{lem:conformal-corners}.
     Since $\partial_\nu A=0$ in the variational
     sense of \eqref{eq:average-weak}, we conclude by boundary
     elliptic regularity that $A$ is smooth up to the open edge.
     On the compact set
     $\overline\Omega\setminus\bigcup_j B_{\rho}(v_j)$,
     the first three derivatives of $A$ are therefore bounded.
     Together with the estimates near each vertex from
     \eqref{eq:area-average-recovery}, this proves \eqref{eq:average-derivatives}
     throughout the polygon.
\end{proof}

We next estimate the derivatives of the normalized Green function
constructed in \eqref{eq:polygon-normalized-green}.
By Proposition~\ref{prop:polygon-green-existence}, the kernel is independent
of the conformal map. With the normalization at $v_1,v_2,v_3$
fixed at the start of the subsection, the bound depends only on $\Omega$,
since there are only finitely many choices of the first vertex.

\begin{proposition}\label{poly:prop:green-estimates}
Let $\Omega$ be the interior of a simple polygon of diameter one.
There exists a constant $C_\Omega>0$ such that, for all distinct $x,y\in\Omega$,
\begin{equation}\label{poly:eq:green-zero-order-estimate}
|G(x,y)|\leq C_\Omega\bigl(1+\bigl|\log |x-y|\bigr|\bigr),
\end{equation}
and, for nonnegative integers $m,n$ with $1\leq m+n\leq3$,
\begin{equation}\label{poly:eq:green-mixed-derivative-estimate}
|D_x^m D_y^n G(x,y)|
\leq C_\Omega |x-y|^{-m-n}\W_m(x,|x-y|)\W_n(y,|x-y|).
\end{equation}
Both estimates hold for distinct
$x,y\in\overline\Omega\setminus\mathcal V$
by continuity up to the open edges.

\end{proposition}

\begin{proof}
By \eqref{eq:polygon-normalized-green},
\eqref{eq:pullback-zero} and the boundedness of $A$,
\[
|G(x,y)|
\leq |G_0(x,y)|+|A(x)|+|A(y)|+|\overline A|
\leq C_\Omega\bigl(1+\bigl|\log |x-y|\bigr|\bigr),
\]
as required in \eqref{poly:eq:green-zero-order-estimate}.
If $m,n\geq1$, the mixed derivatives in
\eqref{eq:polygon-normalized-green} satisfy
\[
D_x^m D_y^n G(x,y)=D_x^m D_y^n G_0(x,y),
\]
since the mixed derivatives of $A(x)$, $A(y)$,
and $\overline A$ vanish.
Hence \eqref{poly:eq:green-mixed-derivative-estimate}
follows from \eqref{eq:pullback-derivatives}.
If $m\geq1$ and $n=0$, we obtain from \eqref{eq:polygon-normalized-green}
\[
D_x^m G(x,y)=D_x^m G_0(x,y)-D^m A(x).
\]
By \eqref{eq:pullback-derivatives} and \eqref{eq:average-derivatives},
\[
|D_x^m G(x,y)|
\leq C_\Omega |x-y|^{-m}\W_m(x,|x-y|)
+C_\Omega\bigg(
1+\sum_{\kappa_j<m}|x-v_j|^{\kappa_j-m}
\bigg).
\]
Since $|x-y|\leq1$ and $\kappa_j>0$,
we have by \eqref{poly:eq:green-corner-weight}
\begin{equation}\label{eq:polygon-correction-weight-bound}
 \medmuskip=2mu \thickmuskip=4mu
1+\sum_{\kappa_j<m}|x-v_j|^{\kappa_j-m}
\leq |x-y|^{-m}\bigg(
1+\sum_{\kappa_j<m}
\bigg(\frac{|x-y|}{|x-v_j|}\bigg)^{m-\kappa_j}
\bigg)
=|x-y|^{-m}\W_m(x,|x-y|).
\end{equation}
It follows from \eqref{eq:polygon-correction-weight-bound} that
\[
|D_x^m G(x,y)|
\leq C_\Omega |x-y|^{-m}\W_m(x,|x-y|).
\]
Since $\W_0(y,|x-y|)=1$, we have proved
\eqref{poly:eq:green-mixed-derivative-estimate}
when $n=0$.
The case $m=0$ follows by symmetry.

By Lemmas~\ref{lem:conformal-corners} and~\ref{lem:average-corner-derivatives},
the kernel in \eqref{eq:polygon-normalized-green} and its derivatives
are continuous up to the open edges away from $x=y$.
Both estimates therefore extend, by limits from within $\Omega$,
to distinct $x,y\in\overline\Omega\setminus\mathcal V$.
\end{proof}

In Proposition~\ref{poly:prop:green-estimates} we obtained estimates up to the open edges.
We now determine the limits of $D_y^\ell G(x,\cdot)$, $\ell=0,1,2$,
as the pole $x$ tends to a vertex.

\begin{proposition}\label{poly:prop:vertex-kernel}
Let $\Omega$ be the interior of a simple polygon of diameter one. For each genuine vertex $v_j$, there is a function $G(v_j,\cdot)$ such that
for every compact $K\subset\overline\Omega\setminus\mathcal V$,
\[
 \lim_{\substack{x\to v_j\\x\in\Omega}}\sup_{y\in K}
 \bigl|D_y^\ell G(x,y)-D_y^\ell G(v_j,y)\bigr|=0,\qquad \ell=0,1,2.
\]
More explicitly,
	\begin{equation}\label{eq:polygon-vertex-kernel-formula}
	G(v_j,y)
	=-\frac1\pi\log|\mathcal F(v_j)-\mathcal F(y)|
	+\frac{1+|\mathcal F(y)|^2}{4\pi}-\frac3{8\pi}
	-A(v_j)-A(y)+\overline A.
	\end{equation}
Moreover, $\int_\Omega G(v_j,y)\dd y=0$, and
\begin{equation}\label{poly:eq:vertex-logarithm}
G(v_j,y)=-\frac1{\omega_j}\log|y-v_j|+O(1),
\qquad y\to v_j,\quad y\in\Omega.
\end{equation}
There exists $C_\Omega>0$ such that, for $\ell=1,2$,
\begin{equation}\label{poly:eq:vertex-green-derivatives}
|D_y^\ell G(v_j,y)|
\leq C_\Omega|y-v_j|^{-\ell}\W_\ell(y,|y-v_j|),
\qquad y\in\Omega.
\end{equation}
\end{proposition}

\begin{proof}
	Since $|\mathcal F(v_j)|=1$,
	$|1-\mathcal F(v_j)\overline{\mathcal F}(y)|
	=|\mathcal F(v_j)-\mathcal F(y)|$.
	As $x\to v_j$ in $\Omega$, we have $\mathcal F(x)\to\mathcal F(v_j)$
	and $A(x)\to A(v_j)$ by Lemma~\ref{lem:average-corner-derivatives}.
	For fixed $y\in\Omega$, we substitute \eqref{eq:disk-neumann}
	and \eqref{eq:pullback-kernel} into \eqref{eq:polygon-normalized-green}
	and pass to the limit to obtain \eqref{eq:polygon-vertex-kernel-formula}.

Let $K\subset\overline\Omega\setminus\mathcal V$ be compact.
	For a polygon, $\mathcal F$ is smooth on a neighborhood
	of $K$ by Lemma~\ref{lem:conformal-corners}.
	As $x\to v_j$, the two moduli inside the logarithms
	of $G_{\D}(\mathcal F(x),\mathcal F(y))$
	in \eqref{eq:disk-neumann}
	remain bounded away from zero uniformly for $y\in K$.
	Hence for $\ell=0,1,2$,
	\[
	 D_y^\ell G_{\D}(\mathcal F(x),\mathcal F(y))
	 \xrightarrow{x\to v_j} D_y^\ell G_{\D}(\mathcal F(v_j),\mathcal F(y))
	 \quad\text{uniformly for }y\in K.
	\]
	Indeed, after applying $D_y^\ell$ to \eqref{eq:disk-neumann}, both
	logarithmic terms and the polynomial term are continuous in
	$(\mathcal F(x),y)$ near $\{\mathcal F(v_j)\}\times K$.
	In \eqref{eq:polygon-normalized-green},
	$A(y)$ is independent of $x$, while
	$A(x)\to A(v_j)$.
	Thus $D_y^\ell G(x,\cdot)$ converges uniformly
	to $D_y^\ell G(v_j,\cdot)$ on $K$
	for $\ell=0,1,2$.

As in the proof of \eqref{eq:vertex-kernel-L1-convergence}, the logarithmic
bound \eqref{poly:eq:green-zero-order-estimate} ensures that
$G(x,\cdot)\to G(v_j,\cdot)$ in $L^1(\Omega)$ as $x\to v_j$.
Thus the zero-mean normalization passes to $G(v_j,\cdot)$.

	At a polygon vertex, it follows from \eqref{eq:conformal-local-form}
	and \eqref{eq:conformal-h-distance} that
	\[
	C_j^{-1}|y-v_j|^{\kappa_j}
	\leq |\mathcal F(v_j)-\mathcal F(y)|
	\leq C_j|y-v_j|^{\kappa_j},
	\qquad C_j\geq1.
	\]
	The other terms in
	\eqref{eq:polygon-vertex-kernel-formula}
	are bounded near $v_j$.
	Since $\kappa_j/\pi=1/\omega_j$,
	the logarithm in that formula has the asymptotic
	behavior stated in \eqref{poly:eq:vertex-logarithm}.

Letting $x\to v_j$ in \eqref{poly:eq:green-mixed-derivative-estimate}
with $m=0$ and $n=\ell$, we obtain \eqref{poly:eq:vertex-green-derivatives}
by the convergence just proved and continuity of $\W_\ell(y,\cdot)$.
\end{proof}

As in Proposition~\ref{prop:green-pole-difference}, we estimate
$G(x_1,y)-G(x_2,y)$ by integrating derivatives of $G$ along a curve
joining the poles in $\Omega$.

\begin{lemma}\label{poly:lem:pole-difference}

Let $\Omega$ be the interior of a simple polygon of diameter one. There are constants $C_\Omega>0$ and $L_\Omega\geq4$ such that for
distinct $x_1,x_2\in\Omega$, $y\in\Omega\setminus\{x_1,x_2\}$ with
$|y-\overline x|\geq L_\Omega\rho$ and $\ell=0,1,2$,
\begin{equation}\label{poly:eq:pole-difference-minimum-bound}
 \thinmuskip=2.5mu \medmuskip=2mu \thickmuskip=3mu
 \bigl|D_y^\ell\bigl(G(x_1,y)-G(x_2,y)\bigr)\bigr|
 \leq C_\Omega |y-\overline x|^{-\ell}\W_\ell(y,|y-\overline x|)
 \min\left\{1,\frac{\rho}{|y-\overline x|}
 \sum_{i=1}^2\W_1(x_i,|y-\overline x|)\right\}.
\end{equation}
\end{lemma}
\begin{proof}
We can cover $\overline\Omega$ by finitely many interior disks,
half-disks along the edges and sectors at the vertices so that the
cover persists when all radii are halved. Any two sufficiently close
points then lie in a common smaller neighborhood. In a disk or half-disk away from
the vertices we join them by a segment. In a sector at $v_j$ we use the
radial segment and circular arc from the proof of Lemma~\ref{lem:pole-curves}.
In either case the curve $\gamma\subset\Omega$ has length at most
$C_\Omega\rho$, so $|z-\overline x|\leq C_\Omega\rho$ along $\gamma$.

For a reentrant vertex $v_j$, the estimate for the integral of
$(\delta/|z-v_j|)^{1-\kappa_j}$ along the segment and arc in the proof
of Lemma~\ref{lem:pole-curves} requires only $4\rho\leq\delta$,
even if $\delta$ exceeds the radius of the sector. All other terms
in $\W_1$ are bounded there for $\delta\leq1$, and their integrals
are at most $C_\Omega\rho$. Away from reentrant vertices the same
bound holds for the entire weight. Consequently,
\begin{equation}\label{poly:eq:pole-curve-weighted}
\int_\gamma\W_1(z,\delta)\dd s_z
\leq C_\Omega\min\{\delta,\rho[\W_1(x_1,\delta)+\W_1(x_2,\delta)]\},
\qquad 4\rho\leq \delta\leq1.
\end{equation}

Since $|y-\overline x|\leq (|y-x_1|+|y-x_2|)/2\leq1$, we may choose $L_\Omega$ so that
whenever $|y-\overline x|\geq L_\Omega\rho$, the poles lie in a common smaller
neighborhood and $|z-\overline x|\leq |y-\overline x|/2$ on $\gamma$.
Thus $|y-\overline x|/2\leq |y-z|\leq 3|y-\overline x|/2$ along $\gamma$.
By \eqref{poly:eq:green-mixed-derivative-estimate}, the integral of
$\nabla_zD_y^\ell G(z,y)$ along $\gamma$ satisfies
\eqref{eq:pole-difference-curve-integral} as in
Proposition~\ref{prop:green-pole-difference}. We conclude from
\eqref{poly:eq:pole-curve-weighted} with $\delta=|y-\overline x|$ that
\eqref{poly:eq:pole-difference-minimum-bound} holds.
\end{proof}

We also need the integral of the Hessian near a vertex separated
from the pole, and integral bounds for the corner weights.

\begin{lemma}\label{poly:lem:kernel-integrals}\label{poly:prop:kernel-consequences}
Let $\Omega$ be the interior of a simple polygon of diameter one. For every genuine vertex $v_k$ and $\delta>0$, there exist
$\varepsilon_0=\varepsilon_0(\Omega,\delta)>0$ and $C_{\Omega,\delta}>0$ such that
\begin{equation}\label{poly:eq:other-corner-integral}
\int_{\Omega\cap B_\varepsilon(v_k)}|D_y^2G(x,y)|\dd y
\leq C_{\Omega,\delta}\varepsilon^{\min\{\kappa_k,2\}},
\end{equation}
whenever $0<\varepsilon<\varepsilon_0$, $x\in\Omega$, and
$|x-v_k|\geq\delta$.
The estimate also holds for a vertex pole $x=v_j$ with
$|v_j-v_k|\geq\delta$.
For $x_0\in\mathbb R^2$, $0<r\le1$, $0<a<1$ and $b>0$ we have
\begin{align}
 \int_{\Omega\cap B_r(x_0)}\W_2(y,|y-x_0|)\,\dd y
 &\le C_\Omega r^2,\label{poly:eq:weight-mass}\\
 \int_{\Omega\cap\{a\le|y-x_0|\le1\}}|y-x_0|^{-b}\W_2(y,|y-x_0|)\,\dd y
 &\le C_{\Omega,b}\left(1+\int_a^1s^{1-b}\,\dd s\right).
 \label{poly:eq:hardy-integral}
\end{align}
In particular, for $0<\alpha<1$, $x\in\Omega$, and $0<r\leq1$,
\begin{equation}\label{poly:eq:pole-integral}
\int_{\Omega\cap B_r(x)}
|y-x|^{\alpha-2}\W_2(y,|y-x|)\dd y
\leq C_{\Omega,\alpha}r^\alpha.
\end{equation}
\end{lemma}
\begin{proof}
We choose $\varepsilon_0<\min\{1,\delta/2\}$ so that $B_{\varepsilon_0}(v_k)$
stays a positive distance from every other vertex. For an interior pole we use
\eqref{poly:eq:green-mixed-derivative-estimate}, and for a vertex pole we use
\eqref{poly:eq:vertex-green-derivatives}. In either case
\eqref{eq:other-corner-pointwise} holds with $a=v_k$ and
$\kappa(a)=\kappa_k$. We deduce \eqref{poly:eq:other-corner-integral}
by radial integration as in Lemma~\ref{lem:other-corner-hessian}.

For $x_0\in\mathbb R^2$, $0<r\le1$ and $\kappa_j<2$, we deduce from
the Hardy--Littlewood rearrangement inequality~\cite[Theorem~3.4]{LiebLoss2001},
as in \eqref{eq:single-corner-weight-integral}, that
\[
 \int_{B_r(x_0)}|y-v_j|^{\kappa_j-2}\dd y\leq\frac{2\pi}{\kappa_j}r^{\kappa_j}.
\]
After multiplication by $r^{2-\kappa_j}$ and summation over the vertices in
\eqref{poly:eq:green-corner-weight}, this proves \eqref{poly:eq:weight-mass}.
The estimates \eqref{poly:eq:pole-integral} and \eqref{poly:eq:hardy-integral}
follow by integration by parts as in the proof of Lemma~\ref{lem:weight-integrals}.
\end{proof}

\subsection{The pressure identity}\label{poly:subsec:duality}\label{poly:subsec:pressure-identity}\label{poly:subsec:neumann}

We now allow arbitrary $d_\Omega>0$ and derive the pressure identity
on $\Omega$ by approximating the gradients of Neumann potentials
near each vertex. We use the notation of Subsection~\ref{subsec:duality},
with the polygonal Green function in \eqref{eq:kernel-neumann-inverse}.

\begin{lemma}\label{poly:lem:neumann-inverse}
Let $\Omega$ be the interior of a simple polygon.
For $f\in L^{4/3}_0(\Omega)$, $\N f$ is the unique mean-zero
function in $H^1(\Omega)$ satisfying
\[
 \int_\Omega \nabla\N f\cdot\nabla\psi\,\dd x
 =\int_\Omega f\psi\,\dd x,\qquad \psi\in H^1(\Omega).
\]
Moreover,
\begin{equation}\label{poly:eq:neumann-shift}
\|\N f\|_{W^{2,4/3}(\Omega)}
\leq C_\Omega\|f\|_{L^{4/3}(\Omega)}.
\end{equation}
In particular, $-\Delta\N f=f$ in $\mathcal D'(\Omega)$ and
$\nabla\N f\cdot\nu=0$ a.e. on $\partial\Omega$,
where the boundary value is the Sobolev trace of $\nabla\N f$.
\end{lemma}

\begin{proof}
Since $\Omega$ is a bounded connected Lipschitz domain, we can apply
the Lax--Milgram argument in Lemma~\ref{lem:neumann-inverse} to obtain a unique zero-mean
$w\in H^1(\Omega)$ satisfying
\[
\int_\Omega\nabla w\cdot\nabla\psi\,\dd x=\int_\Omega f\psi\,\dd x,
\qquad \psi\in H^1(\Omega).
\]
For a fixed vertex $v_j$, we choose
$\rho>0$ so that $\Omega_j:=\Omega\cap B_{2\rho}(v_j)$ is a circular sector.
Let $\chi\in C_c^\infty(B_{2\rho}(v_j))$ be radial about $v_j$ and
equal to one on $B_\rho(v_j)$. For every $\psi\in H^1(\Omega_j)$,
$\chi\psi$ extends by zero to an $H^1(\Omega)$ test function since
$\chi$ vanishes near the circular arc. Thus $\chi w$ satisfies the
homogeneous Neumann condition on the arc as well as on the straight
sides, where $\partial_\nu\chi=0$. As in \eqref{eq:localized-neumann},
we test the variational identity for $w$ with $\chi\psi$ to obtain
the Neumann equation for $\chi w$ on $\Omega_j$ with right-hand side
\[
 \chi f-2\nabla\chi\cdot\nabla w-(\Delta\chi)w\in L^{4/3}(\Omega_j).
\]
Taking $\psi=1$ shows that this right-hand side has zero mean.
We can therefore apply Lemma~\ref{lem:neumann-inverse} with $\omega=\omega_j$
to $\chi w$ minus its mean on $\Omega_j$. Since $\chi=1$ on $B_\rho(v_j)$,
we obtain $w\in W^{2,4/3}(\Omega\cap B_\rho(v_j))$.

By even reflection across the open edges, interior elliptic regularity and a
finite covering, we conclude that $w\in W^{2,4/3}(\Omega)$.
In particular, $w\in W^{1,4}(\Omega)$, while
$G(x,\cdot)\in W^{1,4/3}(\Omega)$ for each $x\in\Omega$.
As in the proof of Lemma~\ref{lem:neumann-inverse}, we may therefore
test \eqref{eq:green-definition} with $w$ and the variational identity
for $w$ with $G(x,\cdot)$ by density. Since $w$ has zero mean,
\[
 w(x)=\int_\Omega\nabla_y G(x,y)\cdot\nabla w(y)\,\dd y
     =\int_\Omega G(x,y)f(y)\,\dd y=\N f(x).
\]
The closed graph argument in the same lemma proves
\eqref{poly:eq:neumann-shift}, and Green's formula identifies the
normal trace of $\nabla w$ as zero on each open edge.
\end{proof}

We use the preceding estimate to determine the pressure from the
velocity by duality.

\begin{proposition}\label{poly:prop:pressure-identity}\label{poly:prop:static-pressure}
Let $\Omega$ be the interior of a simple polygon
and let $(u,p)$ be a weak solution of the Euler equations
\eqref{eq:euler} with the pressure normalized by \eqref{eq:pressure-normalization}.
Assume that $u\in L^\infty((0,T)\times\Omega;\mathbb R^2)$.
Then $p\in L^\infty((0,T);L^4(\Omega))$, and for a.e.\ $t\in(0,T)$
and all $f\in L^{4/3}_0(\Omega)$ and $\psi\in W^{1,1}(\Omega)$,
\begin{gather}
 \int_\Omega p(t,x)f(x)\,\dd x
 =\int_\Omega (u(t,x)\otimes u(t,x)):D^2\N f(x)\,\dd x,
 \label{poly:eq:pressure-duality}\\
 \|p(t,\cdot)\|_{L^4(\Omega)}
 \leq C_\Omega\|u(t,\cdot)\|_{L^8(\Omega)}^2,\label{poly:eq:pressure-L4}\\
 \int_\Omega u(t,x)\cdot\nabla\psi(x)\,\dd x=0.\label{poly:eq:time-slice-incompressibility}
\end{gather}
In particular, two normalized weak Euler pressures
associated with the same bounded velocity agree
a.e. on $(0,T)\times\Omega$.
\end{proposition}

\begin{proof}
For a fixed velocity $u\in L^8(\Omega;\mathbb R^2)$,
we use \eqref{poly:eq:neumann-shift} to repeat the duality construction
in the proof of Proposition~\ref{prop:pressure-identity}.
We thus obtain a unique $q\in L^4_0(\Omega)$ satisfying
\begin{equation}\label{poly:eq:static-pressure-duality}
\int_\Omega q f\dd x
=\int_\Omega(u\otimes u):D^2\N f\dd x,
\qquad f\in L_0^{4/3}(\Omega),
\end{equation}
with $\|q\|_{L^4(\Omega)}\leq C_\Omega\|u\|_{L^8(\Omega)}^2$.

For the Euler velocity, we choose $\{\psi_k\}_{k\ge1}\subset C^\infty(\overline\Omega)$
dense in $W^{1,1}(\Omega)$. For each $k$, it follows from
\eqref{eq:weak-incompressibility} with $\eta(t)\psi_k(x)$,
$\eta\in C_c^\infty(0,T)$, that \eqref{poly:eq:time-slice-incompressibility}
holds with $\psi=\psi_k$ for a.e.\ $t\in(0,T)$. On the intersection
of these full-measure sets, the identity extends by density to every
$\psi\in W^{1,1}(\Omega)$ whenever $u(t,\cdot)\in L^\infty(\Omega)$.

For fixed $g\in\Ccz(\Omega)$, we choose $\rho>0$ so that the balls
$B_{2\rho}(v_j)$ are disjoint and each
$\Omega\cap B_{2\rho}(v_j)$ is a sector disjoint from $\operatorname{supp}g$.
There $\N g$ is harmonic with zero normal derivative on both edges. In the
coordinates \eqref{poly:eq:local-polar-coordinates}, the local expansion
\eqref{eq:potential-expansion} therefore holds with $a=(\N g)(v_j)$ and
$\kappa=\kappa_j$. As in the proof of Lemma~\ref{lem:admissible-gradient},
the corresponding sine series defines a stream function $h$ for
$0<r<\rho$ with $\nabla^\perp h=\nabla\N g$ and $h=0$ on both edges.
Let $\chi$ be a smooth cutoff equal to zero on $[0,1]$ and one on $[2,\infty)$.
For $0<2\varepsilon<\rho$, we replace $\nabla\N g$ in each of these sectors by
$\nabla^\perp(\chi(r/\varepsilon)h)$.
The replacement vanishes for $r\le\varepsilon$, agrees with $\nabla\N g$
for $2\varepsilon\le r<\rho$ and is tangent to both edges.
Since the sectors are disjoint and $\N g$ is smooth up to the open edges
by even reflection, we obtain a smooth tangent field $\varphi_\varepsilon$
on $\overline\Omega$. Each correction is divergence-free, so
$\operatorname{div}\varphi_\varepsilon=-g$ throughout $\Omega$.
In particular, the pressure term is unchanged throughout the approximation.
From the estimates in the proof of Lemma~\ref{lem:admissible-gradient} we deduce
\[
\|\varphi_\varepsilon-\nabla\N g\|_{W^{1,4/3}(\Omega)}
\leq C\sum_{j=1}^N
\bigl(\varepsilon^{\kappa_j+1/2}+\varepsilon^{\kappa_j-1/2}\bigr)
\xrightarrow{\varepsilon\to0} 0
\]
since every $\kappa_j>1/2$.

In the weak momentum equation \eqref{eq:weak-momentum} with test field
$\eta(t)\varphi_\varepsilon(x)$, $\eta\in C_c^\infty(0,T)$, the time derivative
term tends to zero by boundedness of $u$ and \eqref{poly:eq:time-slice-incompressibility}.
Indeed,
\[
 \lim_{\varepsilon\to0}\int_0^T\!\int_\Omega
 \eta'(t)u\cdot\varphi_\varepsilon\dd x\dd t
 =\int_0^T\eta'(t)\left(\int_\Omega u\cdot\nabla\N g\dd x\right)\dd t=0.
\]
Since $\nabla\varphi_\varepsilon\to D^2\N g$ in $L^{4/3}(\Omega)$ and
$\operatorname{div}\varphi_\varepsilon=-g$, we obtain
\eqref{eq:pressure-duality-time-test}. As in Proposition~\ref{prop:pressure-identity},
we first take $g$ in a countable subset of $\Ccz(\Omega)$ dense in the
uniform norm. Outside a single null set in time, $p(t,\cdot)$ and
the function $q$ in \eqref{poly:eq:static-pressure-duality} for $u(t,\cdot)$
then agree against every such $g$. Since both functions are in $L^1(\Omega)$,
the equality extends to all $g\in\Ccz(\Omega)$. Their difference is therefore
constant and, by the zero-mean normalization, vanishes. This proves
\eqref{poly:eq:pressure-duality} and \eqref{poly:eq:pressure-L4},
with a uniform bound in time since $u$ is bounded.
\end{proof}

Let $(u,p)$ satisfy the hypotheses of
Proposition~\ref{poly:prop:pressure-identity}, and fix a full-measure set $E\subset(0,T)$
on which \eqref{poly:eq:pressure-duality}--\eqref{poly:eq:time-slice-incompressibility} hold.
For every smooth $\psi$ on $\overline\Omega$ with $\partial_\nu\psi=0$
on the open edges, $-\Delta\psi$ has zero mean and $\N(-\Delta\psi)$
differs from $\psi$ by a constant. Thus \eqref{poly:eq:pressure-duality}
with $f=-\Delta\psi$ implies \eqref{eq:transposed-pressure-equation}
for every $t\in E$.

For a continuous field $u$ on $\overline\Omega$, the identity
\eqref{eq:static-incompressibility} is equivalent to
$\operatorname{div}u=0$ in distributions and $u\cdot\nu_j=0$ on
each open edge $\Gamma_j$, by Green's formula and density.
If $u\in C^{0,\alpha}(\overline\Omega;\mathbb R^2)$, $0<\alpha<1$,
satisfies this identity, then $u(v_j)$ is tangent to both incident
edges by continuity. Since $\omega_j\ne\pi$, the two tangent lines
are distinct. Hence $u(v_j)=0$ and
$|u(x)|\le [u]_{C^{0,\alpha}(\overline\Omega)}|x-v_j|^\alpha$,
as in \eqref{eq:velocity-corner-decay}.

For a weak Euler solution as in Proposition~\ref{poly:prop:pressure-identity}
with $u\in L^\infty((0,T);C^{0,\alpha}(\overline\Omega;\mathbb R^2))$,
we restrict $E$ to times at which $u(t,\cdot)\in C^{0,\alpha}(\overline\Omega;\mathbb R^2)$
and retain the notation $E$. From \eqref{poly:eq:time-slice-incompressibility}
we then deduce \eqref{eq:velocity-corner-decay} for $u(t,\cdot)$
at every vertex and every $t\in E$.

\subsection{Pressure differences and estimates}\label{poly:subsec:pressure}\label{poly:subsec:local-estimates}

Throughout this subsection, we assume $d_\Omega=1$.
For fixed $u\in L^8(\Omega;\mathbb R^2)$, we write $p$ for the unique
$q\in L^4_0(\Omega)$ satisfying \eqref{poly:eq:static-pressure-duality}.
For a bounded Euler velocity $u$, the pressure associated with $u(t,\cdot)$
in this way agrees with the normalized Euler pressure for a.e.\ $t\in(0,T)$
by Proposition~\ref{poly:prop:pressure-identity}.

We retain the notation of Subsection~\ref{subsec:boundary-matrix} for $B$,
its jumps $A_v$ and the boundary matrix $\BM$ in \eqref{eq:pressure-boundary-matrix}.
Since $B$ is constant on each edge, only its jumps contribute to $\BM$.

\begin{proposition}\label{poly:prop:boundary-matrix}
\label{poly:prop:boundary-matrix-expansion}
Let $\Omega$ be the interior of a simple polygon of diameter one.
For $x\in\Omega$ the integral defining $\BM(x)$ converges absolutely.
The matrix $\BM$ is smooth, symmetric and trace-free, and satisfies
\begin{equation}\label{poly:eq:boundary-matrix-decomposition}
 \BM(x)=\sum_{v\in\mathcal V}A_vG(x,v).
\end{equation}
There is $r_0>0$, depending only on $\Omega$, such that at every vertex $v_j$,
\begin{equation}\label{poly:eq:boundary-matrix-vertex-expansion}
 \BM(x)=-\frac{A_{v_j}}{\omega_j}\log|x-v_j|+\mathcal H_j(x),
 \qquad x\in\Omega\cap B_{r_0}(v_j),
\end{equation}
where $\mathcal H_j$ extends continuously to
$\overline\Omega\cap\bar B_{r_0}(v_j)$ and
\begin{equation}\label{poly:eq:boundary-matrix-remainder-estimate}
 |\mathcal H_j(x)|\leq C_\Omega,\qquad
 |\nabla\mathcal H_j(x)|
 \leq C_\Omega(1+|x-v_j|^{\kappa_j-1}).
\end{equation}
In particular,
\begin{equation}\label{poly:eq:matrix-log-bound}
 |\BM(x)|\leq C_\Omega(1+|\log|x-v_j||),
 \qquad x\in\Omega\cap B_{r_0}(v_j).
\end{equation}
\end{proposition}
\begin{proof}
For fixed $x\in\Omega$, it follows from
\eqref{poly:eq:green-mixed-derivative-estimate} that
$|\nabla_yG(x,y)|\leq C(1+|y-v_j|^{\kappa_j-1})$
near each vertex. This bound is integrable along both incident edges.
By symmetry, the endpoint values are those of Proposition~\ref{poly:prop:vertex-kernel}.
Since $\partial_\tau B=0$ on each edge, we sum the integration by parts formula
\eqref{eq:boundary-piece-integration} over all edges to obtain
\eqref{poly:eq:boundary-matrix-decomposition}. Each jump $A_v$ is symmetric
and trace free by \eqref{eq:boundary-tensor-algebra}.

The jumps $A_{v_j}$ telescope around the
boundary, so $\sum_{j=1}^N A_{v_j}=0$. In \eqref{eq:polygon-vertex-kernel-formula}
the terms $|\mathcal F(x)|^2/(4\pi)$ and $-A(x)$ are independent of the vertex.
Thus the vertex-independent terms cancel in \eqref{poly:eq:boundary-matrix-decomposition}.
The terms depending only on $v_j$ also cancel when we subtract
the values of $\BM$ at $x$ and $z$, so
\begin{equation}\label{poly:eq:matrix-log-difference}
 \BM(x)-\BM(z)
 =-\frac1\pi\sum_{j=1}^N A_{v_j}
 \log\frac{|\mathcal F(x)-\mathcal F(v_j)|}{|\mathcal F(z)-\mathcal F(v_j)|},
 \qquad x,z\in\Omega.
\end{equation}
For fixed $z\in\Omega$, the right-hand side is smooth in $x$ up to the
open edges. Near $v_j$, we use the local coordinate $\zeta$ for $x$ in
\eqref{eq:conformal-local-form}. Since $h_j'(0)\ne0$,
\[
 \log|\mathcal F(x)-\mathcal F(v_j)|=\kappa_j\log|x-v_j|
 +\log\left|\frac{h_j(\zeta^{\kappa_j})-h_j(0)}{\zeta^{\kappa_j}}\right|.
\]
The quotient $[h_j(w)-h_j(0)]/w$ is holomorphic and nonzero near $w=0$.
The last logarithm therefore extends continuously to $v_j$ and its
gradient is bounded by $C_\Omega|x-v_j|^{\kappa_j-1}$. For $k\ne j$,
$|\mathcal F(x)-\mathcal F(v_k)|$ is bounded below near $v_j$, so
by \eqref{eq:conformal-derivatives} we have the same gradient bound for
$\log|\mathcal F(x)-\mathcal F(v_k)|$.
Since $\kappa_j/\pi=1/\omega_j$, we conclude from \eqref{poly:eq:matrix-log-difference}
that \eqref{poly:eq:boundary-matrix-vertex-expansion}--\eqref{poly:eq:matrix-log-bound} hold.
\end{proof}

With $\rho$ and $a$ as in Subsection~\ref{subsec:local-estimates}, we use
the logarithmic expansion \eqref{poly:eq:boundary-matrix-vertex-expansion}
to bound the boundary term in the pressure difference formula.

\begin{corollary}\label{poly:lem:pressure-boundary-correction}
Let $\Omega$ be the interior of a simple polygon of diameter one.
Suppose that $u\in C^{0,\alpha}(\overline\Omega;\mathbb R^2)$
for some $0<\alpha<1/2$ and that $u(v)=0$ for every $v\in\mathcal V$.
There is $c_0\in(0,1)$, depending only on $\Omega$, such that
\begin{equation}\label{poly:eq:pressure-boundary-correction}
 |u_i(x)u_j(z)(\BM_{ij}(x)-\BM_{ij}(z))|
 \leq C_{\Omega,\alpha}H^2\rho^{2\alpha}
\end{equation}
for $x,z\in\Omega$ with $0<\rho\leq c_0a$.
\end{corollary}
\begin{proof}
The curve $\gamma$ joining $x$ to $z$ in the proof of Lemma~\ref{poly:lem:pole-difference}
has length at most $C_\Omega\rho$. For $0<\rho\leq c_0a$ with $c_0$ sufficiently small,
\[
 \dist(\xi,\mathcal V)\ge a-\operatorname{length}(\gamma)
 \ge a-C_\Omega\rho\ge a/2,\qquad \xi\in\gamma .
\]
Near the vertices, \eqref{poly:eq:boundary-matrix-vertex-expansion}--\eqref{poly:eq:boundary-matrix-remainder-estimate}
give $|\nabla\BM(\xi)|\le C_\Omega/a$ on $\gamma$.
Elsewhere, \eqref{poly:eq:matrix-log-difference} and Lemma~\ref{lem:conformal-corners}
give $|\nabla\BM|\le C_\Omega\le C_\Omega/a$ up to the open edges. Hence
$|\BM(x)-\BM(z)|\le C_\Omega\rho/a$.
A vertex at distance $a$ from one of the two points lies within
distance $a+\rho$ of the other. Since $u$ vanishes at that vertex,
$|u(x)|\,|u(z)|\le H^2a^\alpha(a+\rho)^\alpha\le C H^2a^{2\alpha}$.
We conclude from $\rho a^{2\alpha-1}=\rho^{2\alpha}(\rho/a)^{1-2\alpha}
\le \rho^{2\alpha}$ that \eqref{poly:eq:pressure-boundary-correction} holds.
\end{proof}

We next derive the formula for pressure differences and pass to the
limit as one of the two points approaches a vertex.

\begin{proposition}\label{poly:prop:pressure-difference}
\label{poly:prop:vertex-pressure}
Let $\Omega$ be the interior of a simple polygon of diameter one.
Suppose that $u\in C^{0,\alpha}(\overline\Omega;\mathbb R^2)$,
$0<\alpha<1$, is divergence-free in the sense of distributions
and tangent to each open side.
Then $p$ has a continuous representative in $\Omega$ satisfying,
for distinct $x,z\in\Omega$,
\begin{equation}\label{poly:eq:renormalized-pressure}
\begin{aligned}
 p(x)-p(z)
 ={}&\int_\Omega
 (u_i(y)-u_i(x))(u_j(y)-u_j(z))
 \partial_{y_i y_j}(G(x,y)-G(z,y))\dd y\\
 &-u_i(x)u_j(z)(\BM_{ij}(x)-\BM_{ij}(z)).
\end{aligned}
\end{equation}
At every vertex $v_k$, the finite limit
$p(v_k):=\lim_{z\to v_k,\ z\in\Omega}p(z)$ exists.
For every $x\in\Omega$,
\begin{equation}\label{poly:eq:vertex-renormalized-pressure}
 p(x)-p(v_k)
 =\int_\Omega (u_i(y)-u_i(x))u_j(y)
 \partial_{y_i y_j}(G(x,y)-G(v_k,y))\dd y.
\end{equation}
Both volume integrals converge absolutely.
\end{proposition}
\begin{proof}
For distinct $x,z\in\Omega$, let $f_\varepsilon$ and $w_\varepsilon$ be as in
\eqref{eq:pressure-difference-mollifiers}. In the duality identity for
$p$ with $f=f_\varepsilon$, each $\partial_iw_\varepsilon$
belongs to $W^{1,1}(\Omega)$ by \eqref{poly:eq:neumann-shift}. As in Lemma~\ref{lem:regularized-pressure-difference},
we may therefore use $\partial_iw_\varepsilon$ in
\eqref{eq:static-incompressibility} to cancel the two cross terms
when we subtract $u(x)$ and $u(z)$ from the respective velocity factors.
The coefficient of $u_i(x)u_j(z)$ can be written as a boundary integral.
By the divergence theorem,
\[
 \int_\Omega\partial_{ij}w_\varepsilon\,\dd y
 =\int_{\partial\Omega}(\nu)_i\partial_jw_\varepsilon\,\dd S
 =\int_\Omega f_\varepsilon(a)\BM_{ij}(a)\,\dd a.
\]
For the last equality, the poles in the support of $f_\varepsilon$ stay away
from the boundary, so we may differentiate the kernel representation of
$w_\varepsilon$ on the open edges. The gradient bound in the proof of
Proposition~\ref{poly:prop:boundary-matrix} is integrable along the edges
uniformly in these poles, and Fubini's theorem applies.
Thus \eqref{eq:regularized-pressure-difference} holds on the polygon.

On either of two disjoint interior balls around $x$ and $z$, the function
\[
 (a,y)\longmapsto G(a,y)+\frac1{2\pi}\log|a-y|
\]
extends smoothly across $a=y$.
This follows from \eqref{eq:disk-neumann} and
\eqref{eq:polygon-normalized-green}, because
\[
 \frac{\mathcal F(a)-\mathcal F(y)}{a-y}
\]
extends across $a=y$ with nonzero value $\mathcal F'(y)$,
while $1-\mathcal F(a)\overline{\mathcal F}(y)$ is nonzero.
The function $A$ is smooth in $\Omega$.
Thus the mollified Hessian bound \eqref{eq:mollified-hessian} holds near both
interior poles. At each vertex $v_j$, we use \eqref{poly:eq:other-corner-integral}
to bound the integral of either mollified Hessian over $\Omega\cap B_\delta(v_j)$
by $C\delta^{\min\{2,\kappa_j\}}$ for mollifier radii $\varepsilon<\delta/4$.
For fixed small $\delta>0$, we exclude the $\delta$-balls around $x,z$ and the vertices.
On the remaining set,
the mollified Hessians converge uniformly to $D_y^2G(x,y)$ and $D_y^2G(z,y)$
as $\varepsilon\to0$, up to the open edges by reflection.
Letting $\delta\to0$ as in Proposition~\ref{prop:pressure-difference},
we obtain \eqref{poly:eq:renormalized-pressure} at Lebesgue points of $p$.
The integral in \eqref{poly:eq:renormalized-pressure} converges absolutely.
By the continuity argument in Proposition~\ref{prop:pressure-difference}, $p$ extends
continuously from its Lebesgue points to $\Omega$, and
\eqref{poly:eq:renormalized-pressure} holds for all distinct $x,z\in\Omega$.

We now fix $x\in\Omega$ and a vertex $v_k$. By Proposition~\ref{poly:prop:vertex-kernel},
$D_y^2G(z,y)\to D_y^2G(v_k,y)$ as $z\to v_k$, uniformly on compact sets
away from $x$ and the vertices.
For $|z-v_k|<\delta/2$, $B_\delta(v_k)\subset B_{3\delta/2}(z)$.
By \eqref{poly:eq:green-mixed-derivative-estimate} and the polygonal
integral estimate \eqref{poly:eq:pole-integral} in Lemma~\ref{poly:lem:kernel-integrals},
\[
 \int_{\Omega\cap B_\delta(v_k)}
 |u(y)-u(z)|\,|D_y^2G(z,y)|\dd y
 \le C_{\Omega,\alpha}[u]_{C^{0,\alpha}(\overline\Omega)}\delta^\alpha .
\]
Since the fixed pole $x$ is separated from $v_k$, we use \eqref{poly:eq:other-corner-integral}
to bound the $L^1(\Omega\cap B_\delta(v_k))$ norm of the term containing
$D_y^2G(x,y)$ by $C\delta^{\min\{2,\kappa_k\}}$. At $x$ we use
\eqref{eq:fixed-pole-integrand-bound}, and at each remaining vertex we
use \eqref{poly:eq:other-corner-integral} for both poles. Letting $z\to v_k$
and then $\delta\to0$, as in Lemma~\ref{lem:vertex-pole-uniform-integrability},
we obtain convergence in $L^1(\Omega)$ of the integrand in
\eqref{poly:eq:renormalized-pressure}.
Since $u(v_k)=0$ by \eqref{eq:velocity-corner-decay}, the limit is the
integrand in \eqref{poly:eq:vertex-renormalized-pressure}.
By \eqref{poly:eq:matrix-log-bound} and $|u(z)|\le H|z-v_k|^\alpha$,
the absolute value of the boundary term is bounded by
$C|z-v_k|^\alpha(1+|\log|z-v_k||)$, which tends to zero.
We have therefore established the existence of $p(v_k)$ and \eqref{poly:eq:vertex-renormalized-pressure}.
\end{proof}

We now estimate $p$ near each vertex and extend it to the open edges.
For a fixed vertex $v_k$, write
\[
 r:=|x-v_k|,\qquad s:=|y-v_k|,\qquad
 \lambda:=\min_{1\le j\le N}\lambda(v_j),
\]
where $\lambda(v_j)=\min\{1,\kappa_j\}$ as in Subsection~\ref{subsec:local-estimates}.

\begin{proposition}\label{poly:prop:local-estimates}
\label{poly:prop:vertex-rate}\label{poly:prop:close-pairs}
\label{poly:prop:preliminary-continuity}
Let $\Omega$ be the interior of a simple polygon of diameter one.
Suppose that $u\in C^{0,\alpha}(\overline\Omega;\mathbb R^2)$,
$0<\alpha<1/2$, is divergence-free in the sense of distributions
and tangent to each open side.
Then $p$ extends uniquely to a continuous function on $\overline\Omega$.
For some $r_0>0$ depending only on $\Omega$, the estimate
\begin{equation}\label{poly:eq:vertex-rate}
 |p(x)-p(v_k)|\leq C_{\Omega,\alpha}H^2
 \begin{cases}
 r^{2\alpha},&2\alpha<\kappa_k,\\
 r^{2\alpha}(1+|\log r|),&2\alpha=\kappa_k,\\
 r^{\kappa_k},&2\alpha>\kappa_k
 \end{cases}
\end{equation}
holds for every $v_k$ and $x\in\overline\Omega$ with $0<r<r_0$.
There is $c_0\in(0,1/4)$
depending only on $\Omega$ such that for $x,z\in\overline\Omega$ with $0<\rho\leq c_0a$,
\begin{equation}\label{poly:eq:close-pairs}
 |p(x)-p(z)|\leq C_{\Omega,\alpha}H^2
 \left[\rho^{2\alpha}+\rho a^{\lambda-1}
 \left(1+\int_{a/2}^1s^{2\alpha-\lambda-1}\dd s\right)\right].
\end{equation}
If both points lie in $\bar B_{r_0}(v_k)$, this bound
also holds with $\lambda(v_k)$ in place of $\lambda$.
Moreover,
\begin{equation}\label{poly:eq:preliminary-continuity}
 \|p\|_{L^\infty(\Omega)}+[p]_{C^{0,\alpha}(\overline\Omega)}
 \leq C_{\Omega,\alpha}H^2.
\end{equation}
\end{proposition}
\begin{proof}
We first consider interior points. The segment joining a vertex
$v_k$ to a nearby point $x$ lies in the local straight sector.
Using the polygonal kernel estimate
\eqref{poly:eq:green-mixed-derivative-estimate} and the endpoint
limit in Proposition~\ref{poly:prop:vertex-kernel}, we can therefore
integrate along this segment as in
Lemma~\ref{lem:vertex-difference}. For $s\geq2r$, this yields
\[
 |D_y^2(G(x,y)-G(v_k,y))|
 \leq C_\Omega r^{\lambda(v_k)}s^{-2-\lambda(v_k)}\W_2(y,s).
\]
As in Proposition~\ref{prop:vertex-rate}, we split the integral in
\eqref{poly:eq:vertex-renormalized-pressure} at $s=2r$.
For $s<2r$ we use \eqref{poly:eq:pole-integral} at $x$ and
\eqref{poly:eq:vertex-green-derivatives} at $v_k$ to bound the contribution
by $C_{\Omega,\alpha}H^2r^{2\alpha}$. For $s\geq2r$,
$|u(y)-u(x)|\,|u(y)|\leq C H^2s^{2\alpha}$ since $u(v_k)=0$.
From the displayed kernel bound and \eqref{poly:eq:hardy-integral}
we obtain the far-field bound
\[
 C_{\Omega,\alpha}H^2 r^{\lambda(v_k)}
 \left(1+\int_{2r}^1s^{2\alpha-\lambda(v_k)-1}\,\dd s\right).
\]
When $\kappa_k=2\alpha$, the integral equals $\log(1/(2r))$.
Since $2\alpha<1$ and $\lambda(v_k)=\min\{1,\kappa_k\}$,
integration of the power in the other two cases proves
\eqref{poly:eq:vertex-rate}.

For close pairs, we choose $c_0>0$ so that
$2L_\Omega c_0\leq1/4$, with $L_\Omega$ from
Lemma~\ref{poly:lem:pole-difference}, and $2c_0$ does not exceed the
constant in Corollary~\ref{poly:lem:pressure-boundary-correction}.
For $\rho\leq2c_0a$, we split the volume integral in
\eqref{poly:eq:renormalized-pressure} into three regions about the midpoint
$\overline x$, as in the proof of Proposition~\ref{prop:close-pairs}.
For $|y-\overline x|<L_\Omega\rho$, we estimate the two Hessians
separately by \eqref{poly:eq:green-mixed-derivative-estimate}
and use \eqref{poly:eq:pole-integral} at each pole.
For $L_\Omega\rho\leq |y-\overline x|<a/2$, the distance from $y$ to every
vertex is at least $a/3$. All the weights in
\eqref{poly:eq:pole-difference-minimum-bound} are then bounded.
The contribution from each of these regions is at most
$C_{\Omega,\alpha}H^2\rho^{2\alpha}$, as in
\eqref{eq:close-near-pole-integral} and \eqref{eq:close-intermediate-integral}.

For $|y-\overline x|\ge a/2$, several reentrant vertices may contribute
to the pole weights. Since $|x-v_j|,|z-v_j|\ge a$ for every $j$,
$\kappa_j\ge\lambda$ and $|y-\overline x|/a\ge1/2$, we have
\[
 \W_1(x,|y-\overline x|)+\W_1(z,|y-\overline x|)
 \le C_\Omega(|y-\overline x|/a)^{1-\lambda}.
\]
With this bound in \eqref{poly:eq:pole-difference-minimum-bound} for
$\ell=2$, we apply \eqref{poly:eq:hardy-integral} with center $\overline x$
and exponent $2+\lambda-2\alpha$ to obtain the outer integral estimate
\eqref{eq:close-outer-integral}. Together with the boundary estimate in
Corollary~\ref{poly:lem:pressure-boundary-correction}, this proves
\eqref{poly:eq:close-pairs}.
If $r_0$ is sufficiently small and $x,z\in\bar B_{r_0}(v_k)$,
all other vertices stay a fixed positive distance from both poles. Their contributions to the pole weights
are bounded since $|y-\overline x|\leq1$, so the same argument applies
with $\lambda(v_k)$ in place of $\lambda$.

Finally, $\lambda>\alpha$ since each $\kappa_k>1/2$.
On a polygon of diameter one, $\|u\|_{L^\infty(\Omega)}\le H$ by
\eqref{eq:velocity-corner-decay}, so the duality bound for
\eqref{poly:eq:static-pressure-duality} yields
$\|p\|_{L^4(\Omega)}\le C_\Omega H^2$.
For fixed $\delta>0$, $\inf_{x\in\overline\Omega}|\Omega\cap B_\delta(x)|>0$.
As in Proposition~\ref{prop:preliminary-continuity}, we combine \eqref{poly:eq:vertex-rate}
and \eqref{poly:eq:close-pairs} to deduce \eqref{eq:preliminary-small-pairs}
for all sufficiently close distinct points $x,z\in\Omega$. Averaging as in
\eqref{eq:preliminary-pressure-supremum}, we obtain \eqref{poly:eq:preliminary-continuity}.
By continuity, \eqref{poly:eq:vertex-rate} extends to $x\in\overline\Omega$.
For \eqref{poly:eq:close-pairs}, we take $x_n,z_n\in\Omega$ tending to $x,z$
with $0<\rho\leq c_0a$. Since $|x_n-z_n|\to\rho$ and
$\min\{\dist(x_n,\mathcal V),\dist(z_n,\mathcal V)\}\to a>0$,
we have $|x_n-z_n|<2c_0\min\{\dist(x_n,\mathcal V),\dist(z_n,\mathcal V)\}$
for all sufficiently large $n$, even when $\rho=c_0a$. Since we proved
\eqref{poly:eq:close-pairs} in $\Omega$ for $\rho\leq2c_0a$, we may apply it
to $x_n,z_n$ and pass to the limit.
\end{proof}

\subsection{Corner expansion and cancellation}\label{poly:subsec:corner-pressure}\label{subsec:polygon-proof}

We first consider $0<\alpha<1/2$ on a polygon of diameter one,
retaining the notation of Subsection~\ref{poly:subsec:pressure}
for the pressure associated with a fixed velocity.
At a vertex with $\kappa_j<2\alpha$, the estimate
\eqref{poly:eq:vertex-rate} yields only the exponent $\kappa_j$.
In this case we separate the first nonconstant corner term and use
the weak momentum equation to show that its coefficient vanishes.
When $\kappa_j=2\alpha$, we truncate the integral defining the
coefficient and bound it uniformly by time averaging.
The cases $\alpha=1/2$ and $1/2<\alpha<1$ are treated separately
at the end of this subsection.

After decreasing $r_0$ in Proposition~\ref{poly:prop:local-estimates}
if necessary, we may assume that the balls $B_{r_0}(v_j)$ are disjoint
and each $\Omega\cap B_{r_0}(v_j)$ is a sector. In the local coordinates
\eqref{poly:eq:local-polar-coordinates} at a fixed vertex $v_j$, let
\[
 r:=|x-v_j|,\quad s:=|y-v_j|,\quad
 S_j(x):=r^{\kappa_j}\cos(\kappa_j\theta_j),\quad S_j(v_j):=0,
\]
and define the first angular coefficient by
\begin{equation}\label{poly:eq:corner-kernel}
 K_j(y):=\frac{2}{\omega_j\ell^{\kappa_j}}
 \int_0^{\omega_j}G(v_j+\ell e_j(\theta),y)
 \cos(\kappa_j\theta)\dd\theta,
 \quad 0<\ell<\min\{r_0,|y-v_j|\}.
\end{equation}
For fixed $y\in\Omega$ and $0<r<\min\{r_0,s\}$, the function
$G(x,y)-|x-v_j|^2/(4|\Omega|)$ is harmonic, has finite Dirichlet
energy near $v_j$, and has zero normal derivative on the two sides.
Thus the cosine expansion \eqref{eq:green-pole-corner-series} applies
in these coordinates, with constant term $G(v_j,y)$ by
Proposition~\ref{poly:prop:vertex-kernel}. Its first nonconstant
coefficient is $K_j(y)$ by \eqref{eq:green-angular-coefficient}, independently of $\ell$.
We write
\[
 \mathcal R(x,y):=G(x,y)-G(v_j,y)-S_j(x)K_j(y).
\]
For each $y$, we choose $\ell=\min\{s/4,r_0/2\}$ and keep this radius fixed
when differentiating the angular integrals in a neighborhood of $y$.
Since the integration arc stays at least $3s/4$ away from $y$,
\eqref{eq:green-angular-coefficient-bound} with $\kappa=\kappa_j$
follows from \eqref{poly:eq:green-mixed-derivative-estimate}.

For fixed $0<b<\min\{r_0,s\}$ and $0<r<b$, it follows from
\eqref{poly:eq:green-mixed-derivative-estimate} that
\[
 |\nabla_xD_y^2G(x,y)|\le C(1+r^{\kappa_j-1}).
\]
Since $\int_0^b r^{2\kappa_j-1}\dd r<\infty$, the Hessian
$D_y^2G(\cdot,y)$ has finite Dirichlet energy in $\Omega\cap B_b(v_j)$.
The bound is locally uniform in $y$ since $|x-y|\ge s-b>0$ for $r<b$.
We may therefore differentiate the local weak identity twice in $y$.
Each component of $D_y^2G(\cdot,y)$ is harmonic with homogeneous
Neumann data on the two sides. Thus Lemma~\ref{lem:potential-expansion} applies.
Since the quadratic term $r^2/(4|\Omega|)$ is independent of $y$,
only the angular modes of degree $n\kappa_j$ with $n\ge2$ remain
in the expansion of $D_y^2\mathcal R$. For $r\le r_0/4$ and
$s\ge8r$, we have $r/\ell\le1/2$ and $\ell\ge c_\Omega s$.
As in \eqref{eq:angular-remainder-sums}, we sum the series for
$D_y^2\mathcal R$ and its $x$ derivatives to obtain
\begin{equation}\label{poly:eq:corner-kernel-estimates}
\begin{aligned}
 |D_y^2K_j(y)|&\leq C_\Omega s^{-\kappa_j-2}\W_2(y,s),\\
 |D_y^2\mathcal R(x,y)|
 &\leq C_\Omega r^{2\kappa_j}s^{-2\kappa_j-2}\W_2(y,s),\\
 |D_xD_y^2\mathcal R(x,y)|
 &\leq C_\Omega r^{2\kappa_j-1}s^{-2\kappa_j-2}\W_2(y,s).
\end{aligned}
\end{equation}
The bound for $D_y^2 K_j$ holds for all $y\in\Omega$.

At each vertex with $\kappa_j<2\alpha$, we now show that the
pressure has double H\"older regularity after subtraction of the
first angular mode.

\begin{proposition}\label{poly:prop:strict-corner-remainder}
Let $\Omega$ be the interior of a simple polygon of diameter one.
Suppose that $u\in C^{0,\alpha}(\overline\Omega;\mathbb R^2)$,
$0<\alpha<1/2$, is divergence-free in the sense of distributions
and tangent to each open side.
For each vertex $v_j$ with $\kappa_j<2\alpha$, the integral
\begin{equation}\label{poly:eq:corner-coefficient}
 c_j:=\int_\Omega(u(y)\otimes u(y)):D_y^2K_j(y)\dd y
\end{equation}
converges absolutely, with $|c_j|\leq C_{\Omega,\alpha}H^2$.
For some $r_1>0$, depending only on $\Omega$,
\begin{equation}\label{poly:eq:strict-corner-remainder}
 [p-c_jS_j]_{C^{0,2\alpha}(\overline\Omega\cap\bar B_{r_1}(v_j))}
 \leq C_{\Omega,\alpha}H^2.
\end{equation}
In particular,
\begin{equation}\label{poly:eq:strict-radial-remainder}
 |p(x)-p(v_j)-c_jS_j(x)|
 \leq C_{\Omega,\alpha}H^2|x-v_j|^{2\alpha},
 \qquad x\in\overline\Omega\cap\bar B_{r_1}(v_j).
\end{equation}
\end{proposition}
\begin{proof}
Near $v_j$ the weight $\W_2(y,s)$ is bounded and $|u(y)|\le Hs^\alpha$.
It follows from \eqref{poly:eq:corner-kernel-estimates} that
$|u(y)|^2|D_y^2K_j(y)|\leq C_\Omega H^2s^{2\alpha-\kappa_j-2}$.
Since $2\alpha>\kappa_j$, integration in polar coordinates yields
\begin{equation}\label{poly:eq:corner-coefficient-near}
 \int_{\Omega\cap B_r(v_j)}|u(y)|^2|D_y^2K_j(y)|\dd y
 \leq C_{\Omega,\alpha}H^2r^{2\alpha-\kappa_j}.
\end{equation}
Away from $v_j$, the singularities at the other vertices are
integrable by Lemma~\ref{poly:lem:kernel-integrals}. This proves
absolute convergence of \eqref{poly:eq:corner-coefficient} and
the bound on $c_j$. Since $\alpha<\kappa_j$, we also have, as in
Lemma~\ref{lem:corner-coefficient-bounds},
\begin{equation}\label{poly:eq:corner-coefficient-tails}
\int_{\Omega\setminus B_r(v_j)}|u(y)|\,|D_y^2K_j(y)|\dd y
 \leq C_{\Omega,\alpha}Hr^{\alpha-\kappa_j},\qquad \int_{\Omega\setminus B_r(v_j)}|D_y^2K_j(y)|\dd y
 \leq C_\Omega r^{-\kappa_j}.
\end{equation}

We first compare $p(x)$ with $p(v_j)$ for $0<r\le r_1$, where
$32r_1<r_0/4$. In \eqref{poly:eq:vertex-renormalized-pressure}
we separate $S_j(x)K_j(y)$ from the kernel difference only for
$s\ge32r$. Near $v_j$ this separation would leave a term with
only one factor of $u(y)$ against $D_y^2K_j(y)$, for which the
radial bound involves the divergent integral
$\int_0^{32r}s^{\alpha-\kappa_j-1}\dd s$.

After subtracting $c_jS_j(x)$ we have the decomposition
\eqref{eq:strict-radial-decomposition} in local coordinates.
For $s<32r$ we retain the velocity difference and apply
\eqref{poly:eq:pole-integral} and \eqref{poly:eq:vertex-green-derivatives}
to the two poles. For $s\ge32r$ we estimate the integral containing
$D_y^2\mathcal R$ by \eqref{poly:eq:corner-kernel-estimates} and
\eqref{poly:eq:hardy-integral}. For the two terms containing $D_y^2K_j$ we use
\eqref{poly:eq:corner-coefficient-near} on $s<32r$ and
\eqref{poly:eq:corner-coefficient-tails} on $s\ge32r$.
As in the proof of Proposition~\ref{prop:strict-corner-remainder},
each contribution is at most $C_{\Omega,\alpha}H^2r^{2\alpha}$,
which proves \eqref{poly:eq:strict-radial-remainder}.

It remains to compare the remainder at two points whose separation
is small relative to their distances from $v_j$. For
$x,z\in\Omega\cap B_{r_1}(v_j)$, the nearest vertex is $v_j$, so
$a=\min\{|x-v_j|,|z-v_j|\}$. Suppose first that $\rho\le c_0a$.
The radial segment and circular arc joining $x$ to $z$ lie in the
local sector. From the last estimate in \eqref{poly:eq:corner-kernel-estimates}
along this path we obtain \eqref{eq:corner-remainder-pole-increment}
with $\kappa=\kappa_j$.

As in \eqref{eq:strict-pair-decomposition}, we separate the first mode
in \eqref{poly:eq:renormalized-pressure} only for $s\ge32a$.
On $s<32a$ and $|y-\overline x|<a/2$, the estimates near the poles in
the proof of Proposition~\ref{poly:prop:local-estimates} bound the integral
of the full kernel difference against the velocity increments by
$C_{\Omega,\alpha}H^2\rho^{2\alpha}$.
On the remaining part of $s<32a$, we have $a/2\le |y-\overline x|\le34a$,
so both pole weights are bounded. By \eqref{poly:eq:pole-difference-minimum-bound}
and \eqref{poly:eq:weight-mass}, the contribution of this region is at most
$C_{\Omega,\alpha}H^2\rho a^{2\alpha-1}\le C_{\Omega,\alpha}H^2\rho^{2\alpha}$.
On $s\ge32a$, we deduce from \eqref{poly:eq:hardy-integral} that the
integral involving the difference of the remainders is bounded by
\[
 C_{\Omega,\alpha}H^2\rho a^{2\kappa_j-1}
 \left(1+\int_{32a}^1s^{2\alpha-2\kappa_j-1}\dd s\right)
 \le C_{\Omega,\alpha}H^2\rho a^{2\alpha-1}.
\]
For the terms containing $D_y^2K_j$, we combine
$|S_j(x)-S_j(z)|\le C_\Omega\rho a^{\kappa_j-1}$ with
\eqref{poly:eq:corner-coefficient-near} on $s<32a$ and
\eqref{poly:eq:corner-coefficient-tails} on $s\ge32a$ to obtain the
same bound. Since $\rho a^{2\alpha-1}\le\rho^{2\alpha}$, it follows
from these estimates and the boundary estimate
\eqref{poly:eq:pressure-boundary-correction} that
\[
 |(p-c_jS_j)(x)-(p-c_jS_j)(z)|\le C_{\Omega,\alpha}H^2\rho^{2\alpha}.
\]
If $\rho>c_0a$, both radii are at most $(1+c_0^{-1})\rho$, so we obtain
the same bound by comparing both values with $p(v_j)$ in
\eqref{poly:eq:strict-radial-remainder}. The estimate extends to
boundary pairs by continuity.
\end{proof}

We next use the weak momentum equation to determine $c_j$ at each vertex
with $\kappa_j<2\alpha$.
The formulas for $K_j$ and $c_j$ in \eqref{poly:eq:corner-kernel}
and \eqref{poly:eq:corner-coefficient} make sense for any diameter.
Indeed, the defining integral for $c_j$ converges by the same local
integrability argument after dilation to diameter one.
We write $c_j(t)$ for the coefficient associated with $u(t,\cdot)$.

\begin{proposition}\label{poly:prop:euler-cancellation}
Let $\Omega$ be the interior of a simple polygon
and let $(u,p)$ be a weak solution of the Euler equations
\eqref{eq:euler} with the pressure normalized by \eqref{eq:pressure-normalization}. Assume that
$u\in L^\infty((0,T);C^{0,\alpha}(\overline\Omega;\mathbb R^2))$
for $0<\alpha<1/2$.
For a.e.\ $t\in(0,T)$, $c_j(t)=0$ at every vertex $v_j$ with $\kappa_j<2\alpha$.
\end{proposition}
\begin{proof}
Let $v_j$ be a vertex with $\kappa_j<2\alpha$.
Under the dilation \eqref{eq:euler-rescaling},
$\widehat G(\xi,\eta)=G(d_\Omega\xi,d_\Omega\eta)$.
At the vertex $v_j/d_\Omega$, we deduce from \eqref{poly:eq:corner-kernel}
and \eqref{poly:eq:corner-coefficient} that
\[
 \widehat K_j(\eta)=d_\Omega^{\kappa_j}K_j(d_\Omega\eta),\qquad
 \widehat c_j(\tau)=d_\Omega^{\kappa_j}c_j(d_\Omega\tau).
\]
It therefore suffices to consider $d_\Omega=1$. After a translation
and a rotation, we may assume that $v_j$ is the origin and that
the incident sides lie along $\theta=0$ and $\theta=\omega_j$.

Let $E$ be the full-measure set from Subsection~\ref{poly:subsec:duality}
restricted to times at which $\|u(t,\cdot)\|_{C^{0,\alpha}(\overline\Omega)}\le U$.
For each $t\in E$, tangency on the incident edges implies $u(t,0)=0$.
By Proposition~\ref{poly:prop:pressure-identity} we may apply
\eqref{poly:eq:strict-radial-remainder} to the Euler pressure and obtain
\begin{equation}\label{poly:eq:euler-local-expansion}
 |p(t,x)-p(t,0)-c_j(t)S_j(x)|\leq C_{\Omega,\alpha}U^2|x|^{2\alpha}
\end{equation}
for $t\in E$ and $x\in\Omega\cap B_{r_1}(0)$, where
$r_1$ is the radius in Proposition~\ref{poly:prop:strict-corner-remainder}
and is independent of $t$.
The coefficient defined by \eqref{poly:eq:corner-coefficient} is
measurable and satisfies $|c_j(t)|\leq C_{\Omega,\alpha}U^2$.
By continuity, $p(t,0)$ is the limit of the spatial averages of
$p(t,\cdot)$ over $\Omega\cap B_{1/n}(0)$ as $n\to\infty$. It is
therefore measurable in $t$ and bounded by
\eqref{poly:eq:preliminary-continuity}.

For $\eta\in C_c^\infty(0,T)$ and $0<\varepsilon<r_1/2$, the field
$\eta(t)V_{\kappa_j}(x/\varepsilon)$ vanishes on both incident edges
and is supported away from all the others. In the pressure pairing
the constant $p(t,0)$ drops out, and by \eqref{eq:euler-detecting-test}
the first mode contributes
\[
 \varepsilon^{1+\kappa_j}J_{\kappa_j}\int_0^T\eta(t)c_j(t)\dd t .
\]
After division of \eqref{eq:weak-momentum} by $\varepsilon^{1+\kappa_j}$,
the time derivative term is $O(\varepsilon^{1+\alpha-\kappa_j})$
by $|u(t,x)|\le U|x|^\alpha$. The convective term and the pressure
remainder in \eqref{poly:eq:euler-local-expansion} are both
$O(\varepsilon^{2\alpha-\kappa_j})$, as in
\eqref{eq:euler-pressure-scaling}--\eqref{eq:euler-other-term-bounds}.
Both powers are positive since $\kappa_j<2\alpha<1$. In the limit
$\varepsilon\to0$, one obtains
\[
 J_{\kappa_j}\int_0^T\eta(t)c_j(t)\dd t=0,
 \qquad \eta\in C_c^\infty(0,T).
\]
Since $J_{\kappa_j}>0$, we conclude that $c_j=0$ a.e.
There are only finitely many vertices with $\kappa_j<2\alpha$,
so the conclusion holds simultaneously at all of them.
\end{proof}

When $\kappa_j=2\alpha$, the radial majorant for the integral in
\eqref{poly:eq:corner-coefficient} is proportional to $s^{-1}$ near $v_j$.
We truncate the integral at a positive radius and use time averaging
to bound the truncated coefficient uniformly in this radius.

\begin{proposition}\label{prop:polygon-resonance}
Let $\Omega$ be the interior of a simple polygon of diameter one
and let $(u,p)$ be a weak solution of the Euler equations
\eqref{eq:euler} with the pressure normalized by \eqref{eq:pressure-normalization}. Assume that
$u\in L^\infty((0,T);C^{0,\alpha}(\overline\Omega;\mathbb R^2))$,
where $0<\alpha<1/2$. If $\kappa_j=2\alpha$, then for a.e.\ $t\in(0,T)$,
\[
 [p(t,\cdot)]_{C^{0,2\alpha}(\overline\Omega\cap\overline B_{r_1}(v_j))}
 \le C .
\]
Here $r_1>0$ depends only on $\Omega$ and $\alpha$, and $C$ depends
only on $\Omega$, $\alpha$, $T$ and $U$.
\end{proposition}
\begin{proof}
Since $U=0$ implies $p=0$ by the pressure identity, we may assume $U>0$.
Fix a vertex $v_j$ with $\kappa_j=2\alpha$ and choose $0<r_1<r_0/256$.
For $x,z\in\overline\Omega\cap\overline B_{4r_1}(v_j)$, the nearest vertex
to both points is $v_j$, so $a=\min\{|x-v_j|,|z-v_j|\}$.
The truncated coefficient at $v_j$ is
\[
 c_{j,d}(t):=\int_{\Omega\setminus B_d(v_j)}
 (u\otimes u)(t,y):D_y^2K_j(y)\dd y,\qquad d>0.
\]
By Propositions~\ref{poly:prop:pressure-identity} and
\ref{poly:prop:local-estimates}, for a.e.\ $t$ the Euler pressure
has a continuous representative on $\overline\Omega$. Restricting
$E$ to such times with $H(t)\le U$,
we have $u(t,v_j)=0$ for every $t\in E$ by tangency.

Fix $t\in E$. For $s<r_0$ the weight $\W_2(y,s)$ is bounded, since the other vertices
stay a fixed distance away. On $s\ge r_0$ its singularities are bounded
by a constant times $1+\sum_{\kappa_k<2}|y-v_k|^{\kappa_k-2}$, which is
integrable. It thus follows from \eqref{poly:eq:corner-kernel-estimates} that
\begin{alignat*}{2}
 |c_{j,d}(t)-c_{j,e}(t)|&\le CH^2|\log(d/e)|, &\qquad& 0<d,e\le128r_1,\\
 \int_{\Omega\setminus B_{32d}(v_j)}|u(t,y)|^m|D_y^2K_j(y)|\dd y
 &\le CH^m d^{m\alpha-\kappa_j}, &\qquad& 0<d\le4r_1,\ m=0,1,
\end{alignat*}
with $C=C_{\Omega,\alpha}$.

In \eqref{poly:eq:vertex-renormalized-pressure} we separate the region
$s\ge32r$ and subtract $c_{j,32r}(t)S_j(x)$. For close pairs we use
\eqref{poly:eq:renormalized-pressure}, split at $s=32a$ and subtract
$c_{j,32a}(t)(S_j(x)-S_j(z))$. The near integrals are bounded by
$CH^2r^{2\alpha}$ and $CH^2\rho^{2\alpha}$, respectively, by
\eqref{poly:eq:pole-integral}, \eqref{poly:eq:vertex-green-derivatives}
and the near-region estimates in the proof of
Proposition~\ref{poly:prop:strict-corner-remainder}.
The boundary term satisfies \eqref{poly:eq:pressure-boundary-correction}.

We estimate the far integrals separately according to whether they
contain $D_y^2\mathcal R$ or $D_y^2K_j$. In the two-point estimate,
we integrate the mixed derivative of $\mathcal R$ along the radial
segment and circular arc used in Proposition~\ref{poly:prop:strict-corner-remainder}.
The path has length at most $C_\Omega\rho$, and each point $\xi$ on it
satisfies $a\le|\xi-v_j|\le a+\rho$. Since $2\alpha=\kappa_j$, we
deduce from the last two estimates in \eqref{poly:eq:corner-kernel-estimates}
and from \eqref{poly:eq:hardy-integral} that the remainder terms in the
vertex and two-point estimates are bounded, respectively, by
\[
\begin{aligned}
 CH^2 r^{2\kappa_j}
 \left(1+\int_{32r}^1 s^{-\kappa_j-1}\dd s\right)
 &\le CH^2 r^{\kappa_j},\\
 CH^2\rho a^{2\kappa_j-1}
 \left(1+\int_{32a}^1 s^{-\kappa_j-1}\dd s\right)
 &\le CH^2\rho a^{\kappa_j-1}.
\end{aligned}
\]
After subtracting the contributions of the truncated corner modes,
we are left with terms involving $D_y^2K_j$ and at most one factor of $u(y)$. In the vertex estimate,
the tail bound above with $m=1$ gives
$CH^2 r^{\kappa_j+\alpha}r^{\alpha-\kappa_j}=CH^2r^{\kappa_j}$.
For close pairs, we combine $|S_j(x)-S_j(z)|\le C_\Omega\rho a^{\kappa_j-1}$
and $|u(x)|+|u(z)|\le CHa^\alpha$ with the tail bounds for $m=1$ and $m=0$
to obtain
\[
 CH^2\rho a^{\kappa_j-1}
 \bigl(a^\alpha a^{\alpha-\kappa_j}+a^{2\alpha}a^{-\kappa_j}\bigr)
 \le CH^2\rho a^{\kappa_j-1}\le CH^2\rho^{\kappa_j}.
\]
By the logarithmic bound on $|c_{j,d}(t)-c_{j,e}(t)|$, we may
replace the cutoffs $32r$ and $32a$ by $r$ and $a$, respectively.
Suppressing the time variable, we obtain
\begin{alignat*}{2}
 |p(x)-p(v_j)-c_{j,r}S_j(x)|&\le CH^2r^{\kappa_j}, &\qquad& r>0,\\
 |p(x)-p(z)-c_{j,a}(S_j(x)-S_j(z))|&\le CH^2\rho^{\kappa_j},
 &\qquad& 0<\rho\le c_0a,
\end{alignat*}
in $\overline\Omega\cap\overline B_{4r_1}(v_j)$. The logarithmic
bound also ensures continuity of $d\mapsto c_{j,d}(t)$ for $d>0$
in this range, so both estimates extend to boundary points by
continuity, after decreasing $c_0$ if necessary.

We next estimate the time integral of $c_{j,d}$ using the momentum equation.
By the density argument used to derive \eqref{eq:res-momentum}, we may
discard a single null set from $E$ so that the identity holds for all
$t,b\in E$ and every smooth tangent test field. In the local coordinates centered
at $v_j$, the field $V_{\kappa_j}(\cdot/d)$ from \eqref{eq:angular-test},
with $0<d\le r_1$, vanishes on both incident edges and
is supported where $d<r<2d$. On this annulus we may replace $c_{j,r}$
by $c_{j,d}$ in the radial estimate at a cost of at most $CU^2d^{\kappa_j}$
in the pressure. Thus the pressure pairing at time $\tau$ is
$d^{1+\kappa_j}(J_{\kappa_j}c_{j,d}(\tau)+O(U^2))$.
With $|u(\tau,x)|\le Ur^\alpha$, the argument in \eqref{eq:res-primitive} yields
\[
 \left|\int_t^b c_{j,d}(\tau)\dd\tau\right|
 \le C\bigl(Ud^{1-\alpha}+U^2|b-t|\bigr).
\]

To compare $c_{j,d}(t)$ with its time average, we first assume
$d^{1-\alpha}\le UT/2$ and choose a one-sided interval $I\subset(0,T)$
with endpoint $t$ and length $|I|=d^{1-\alpha}/U\le T/2$. For $b\in I\cap E$ and
$\ell=2^m d<r_1$, $m\ge0$, we use the radial estimate at points
$w$ with $\ell/2\le |w-v_j|\le3\ell$. In this range
$|c_{j,|w-v_j|}(\tau)-c_{j,d}(\tau)|\le CU^2(1+m)$.
It follows from the bound on the time integral of $c_{j,d}$ that
\[
 \left|\int_t^b\bigl(p(\tau,w)-p(\tau,v_j)\bigr)\dd\tau\right|
 \le CU^2|I|\,\ell^{\kappa_j}(1+m).
\]
For $\ell\le |y-v_j|<2\ell$, we compare the velocity at $y$ with
its average over a disk of radius $c_\Omega 2^{-m(1-\alpha)/2}\ell$
contained in $\Omega\cap B_{2^{-m(1-\alpha)/2-1}\ell}(y)$, as in
the proof of Proposition~\ref{prop:sector-resonance}.
Throughout this disk, $\ell/2\le |w-v_j|\le3\ell$.
Hence we can apply the preceding bound
in \eqref{eq:res-momentum} by integrating the pressure difference in
time before taking absolute values. The same calculation as on the sector yields
\[
 |(u\otimes u)(b,y)-(u\otimes u)(t,y)|
 \le CU^2\ell^{2\alpha}(1+m)2^{-m\alpha(1-\alpha)/2}.
\]
By \eqref{poly:eq:corner-kernel-estimates}, the integral of $|D_y^2K_j|$
over this annulus is at most $C_\Omega\ell^{-\kappa_j}$.
Since $\kappa_j=2\alpha$, the powers of $\ell$ cancel and the remaining
factor is summable in $m$. Outside $B_{r_1}(v_j)$ the kernel Hessian
is integrable even at the other vertices. Consequently,
\[
 |c_{j,d}(b)-c_{j,d}(t)|
 \le CU^2\left(1+\sum_{m\ge0}(1+m)2^{-m\alpha(1-\alpha)/2}\right)
 \le CU^2 .
\]
For $b\in I\cap E$ with $|b-t|\ge |I|/2$, comparison with the average
between $t$ and $b$ now yields
\[
 |c_{j,d}(t)|\le
 \frac1{|b-t|}\left|\int_t^b c_{j,d}(\tau)\dd\tau\right|+CU^2
 \le CU^2 .
\]
For larger $d\le r_1$ we compare the cutoff with
$(TU/2)^{1/(1-\alpha)}$ by the logarithmic bound above. Thus
$|c_{j,d}(t)|\le C(\Omega,\alpha,T,U)$ uniformly for $0<d\le r_1$.
For $\rho\le c_0a$ we use the two-point estimate above and
$|S_j(x)-S_j(z)|\le C_\Omega\rho a^{\kappa_j-1}\le C_\Omega\rho^{\kappa_j}$.
For $\rho>c_0a$, both points lie within $(1+c_0^{-1})\rho$ of $v_j$,
so the radial estimate applies at $x$ and $z$.
This proves the asserted estimate. Since there are only finitely many
vertices, a single radius and a common full-measure set suffice.
\end{proof}

To prove Theorem~\ref{thm:main} for $0<\alpha<1/2$, we combine
the estimates away from the vertices with the local bounds obtained
by cancellation when $\kappa_j<2\alpha$ and by time averaging
when $\kappa_j=2\alpha$.
\begin{proof}[Proof of Theorem~\ref{thm:main} for polygons when $0<\alpha<1/2$]
Suppose first that $d_\Omega=1$. By Propositions~\ref{poly:prop:euler-cancellation}
and~\ref{prop:polygon-resonance}, we may restrict the full-measure set
$E$ of Subsection~\ref{poly:subsec:duality} so that $c_j(t)=0$ whenever
$\kappa_j<2\alpha$ and the uniform estimate holds at every resonant
vertex. For fixed $t\in E$, we omit the time variable.
By \eqref{poly:eq:time-slice-incompressibility}, the velocity is
divergence-free and tangent to each open edge. In particular, it
vanishes at every vertex, and $p\in C(\overline\Omega)$ by
Proposition~\ref{poly:prop:local-estimates}.

Our first estimate involves only the velocity at time $t$.
At a vertex with $\kappa_j<2\alpha$, the local $C^{0,2\alpha}$ estimate
follows from \eqref{poly:eq:strict-corner-remainder} and $c_j(t)=0$.
For $\kappa_j\geq2\alpha$, we use polar coordinates centered
at $v_j$ and apply the radial comparisons
\eqref{eq:noncritical-local-pressure}--\eqref{eq:critical-radius-comparison}
with $\kappa=\kappa_j$ to \eqref{poly:eq:vertex-rate} and the local form of
\eqref{poly:eq:close-pairs}.
This proves the local $C^{0,2\alpha}$ estimate when
$\kappa_j>2\alpha$ and yields
\[
 |p(x)-p(z)|\leq C_{\Omega,\alpha}H^2
 |x-z|^{2\alpha}(1+|\log|x-z||)
\]
when $\kappa_j=2\alpha$.
Away from the vertices, $a$ is bounded below, so the global form
of \eqref{poly:eq:close-pairs} suffices for the local $C^{0,2\alpha}$
estimate. As for sectors, we choose a finite cover of $\overline\Omega$
by these neighborhoods. All sufficiently close pairs lie in a common
neighborhood, and for the remaining pairs we use
\eqref{poly:eq:preliminary-continuity}. This proves
\eqref{eq:main-pressure-estimate} for diameter one.

In the absence of resonance, the full norm bound now follows from
the zero mean of $p$. At each resonant vertex, we replace the logarithmic
estimate by the bound in Proposition~\ref{prop:polygon-resonance}.
On the same finite cover we thus obtain
$\|p\|_{C^{0,2\alpha}(\overline\Omega)}\le C(\Omega,\alpha,T,U)$.

For arbitrary $d_\Omega$, we apply \eqref{eq:euler-rescaling} on
$\widehat\Omega=d_\Omega^{-1}\Omega$. As for sectors, the rescaled
duration is $T/d_\Omega$ and the rescaled velocity norm is bounded by
$\max\{1,d_\Omega^\alpha\}U$. By \eqref{eq:holder-rescaling}, the
factor $d_\Omega^{2\alpha}$ in the squared velocity seminorm cancels
$d_\Omega^{-2\alpha}$ in the distance power, and the logarithm at
resonance becomes $\log(d_\Omega/|x-z|)$. This proves both
\eqref{eq:main-pressure-estimate} and the full norm bound on $\Omega$.
The pointwise estimate at each $v_j$ follows from the $2\alpha$-H\"older
seminorm of $p(t,\cdot)$.
\end{proof}

At $\alpha=1/2$, we first show that the pressure varies at most
linearly with the distance to each vertex. This bound controls
the rescaled pressure on the annuli where we apply the local Zygmund estimate.
\begin{proof}[Proof of Theorem~\ref{thm:main} for polygons at $\alpha=1/2$]
Suppose first that $d_\Omega=1$. Since there are only finitely many
reentrant vertices and $\kappa_j<1$ at each of them, there exists
$\sigma\in(0,1/2)$, depending only on $\Omega$, such that
$\kappa_j<2\sigma$ at every reentrant vertex.
As $u\in L^\infty((0,T);C^{0,\sigma}(\overline\Omega;\mathbb R^2))$,
Proposition~\ref{poly:prop:euler-cancellation} applies at exponent
$\sigma$. Hence $c_j(t)=0$ at all reentrant vertices for a.e.\ $t$. The integral \eqref{poly:eq:corner-coefficient}
defining $c_j(t)$ is independent of the H\"older exponent.
At any such time $t$ in the full-measure set $E$ of
Subsection~\ref{poly:subsec:duality} for $\alpha=1/2$, both
\eqref{poly:eq:pressure-duality} and \eqref{poly:eq:time-slice-incompressibility}
hold. Fix such a $t$ and suppress the time variable. By tangency on the two incident
edges, $u(v_j)=0$ at every vertex. Since $d_\Omega=1$, we have
$[u]_{C^{0,\sigma}(\overline\Omega)}\le [u]_{C^{0,1/2}(\overline\Omega)}=H$, so
\eqref{poly:eq:preliminary-continuity} at exponent $\sigma$ yields
$\|p\|_{L^\infty(\Omega)}\le C_\Omega H^2$.

For the vertex estimate we now use the full $1/2$-H\"older regularity of $u$.
Fix a vertex $v_j$ and take $x\in\Omega$ with $8r<r_0$.
On $s<8r$ we retain the full kernel
difference in \eqref{poly:eq:vertex-renormalized-pressure}.
As in Lemma~\ref{lem:endpoint-vertex}, we apply
\eqref{poly:eq:pole-integral} at $x$ and
\eqref{poly:eq:vertex-green-derivatives} at $v_j$ to bound the
contribution of each pole by $C_\Omega H^2r$.

At a convex vertex, we combine \eqref{poly:eq:corner-kernel-estimates} with
$|S_j(x)|\le r^{\kappa_j}$ to obtain, for $s\ge8r$,
\[
 |D_y^2(G(x,y)-G(v_j,y))|
 \le C_\Omega (r/s)^{\kappa_j}s^{-2}\W_2(y,s).
\]
Since $|u(y)-u(x)|\,|u(y)|\le C H^2 s$ and $\kappa_j>1$, we can repeat
the convex-vertex calculation in Lemma~\ref{lem:endpoint-vertex} with the
polygonal integral estimate \eqref{poly:eq:hardy-integral} to bound the
far integral by $C_\Omega H^2r$.

At a reentrant vertex, we subtract the first angular term
$S_j(x)K_j(y)$ from the kernel difference only for $s\ge8r$.
By \eqref{poly:eq:corner-kernel-estimates}, the remainder satisfies the
preceding Hessian bound with exponent $2\kappa_j>1$, so its contribution
is again bounded by $C_\Omega H^2r$.
Since $c_j=0$, the two remaining terms involving $D_y^2K_j$ are
those in the last two lines of \eqref{eq:strict-radial-decomposition},
now with cutoff $8r$.
For the integral over $s\ge8r$ we apply \eqref{poly:eq:hardy-integral},
whereas for $s<8r$ the weight $\W_2(y,s)$ is bounded. By
\eqref{poly:eq:corner-kernel-estimates} their total contribution is at most
\[
 C_\Omega H^2\left[
 r^{\kappa_j+1/2}\left(1+\int_{8r}^1 s^{-\kappa_j-1/2}\dd s\right)
 +r^{\kappa_j}\int_0^{8r}s^{-\kappa_j}\dd s\right]\le C_\Omega H^2r
\]
since $1/2<\kappa_j<1$. Thus at every vertex,
\[
 |p(x)-p(v_j)|\le C_\Omega H^2|x-v_j|.
\]
By continuity this estimate holds up to the two edges. Outside a fixed
neighborhood of $v_j$ we use $|p(x)-p(v_j)|\le 2\|p\|_{L^\infty(\Omega)}$
to obtain the same bound on all of $\overline\Omega$.

For $x,x\pm h$ near $v_j$ with $|h|<c_\Omega|x-v_j|$, the proof of
\eqref{eq:sector-endpoint-annulus} applies after translating $v_j$ to the
origin. Indeed, the vertex estimate bounds
$r^{-1}(p(v_j+r y)-p(v_j))$ uniformly on $1/2<|y|<2$ in the local sector.
We deduce the rescaled pressure identity from \eqref{poly:eq:pressure-duality}
with tests supported away from the two circular arcs of the annulus.
On a ball centered on an edge, we reflect the pressure and tangential
velocity evenly and the normal velocity oddly. The identity holds on
the full ball since the sum of a scalar test and its reflection has
zero normal derivative on the edge.
Hence $|p(x+h)+p(x-h)-2p(x)|\le C_\Omega H^2|h|$.
If $|h|\ge c_\Omega|x-v_j|$, each of the three points is within
$(1+c_\Omega^{-1})|h|$ of $v_j$, so the same bound follows
directly from the vertex estimate. Away from the vertices, the interior and straight-edge
estimates in the proof of \eqref{eq:sector-endpoint-annulus} apply at
fixed scale. A finite covering argument extends the bound to all
sufficiently small $|h|$. For larger $|h|$, we use
$\|p\|_{L^\infty(\Omega)}\le C_\Omega H^2$.
For arbitrary $d_\Omega$, the supremum norm of $p$ is unchanged under
\eqref{eq:euler-rescaling}, while the pressure second-difference seminorm
and the squared $1/2$-H\"older velocity seminorm both acquire the factor $d_\Omega$.
Undoing the dilation, we obtain
\[
 \|p(t,\cdot)\|_{C_*^1(\overline\Omega)}
 \le C_{\widehat\Omega}(1+d_\Omega)
       [u(t,\cdot)]_{C^{0,1/2}(\overline\Omega)}^2,
 \qquad \widehat\Omega=d_\Omega^{-1}\Omega .
\]
The vertex bound is unchanged since the squared velocity seminorm
and the distance to the vertex scale by reciprocal factors.
\end{proof}

For $1/2<\alpha<1$, we use the angular test fields
from \eqref{eq:angular-test} to eliminate all nonconstant corner modes
of degree below $2\alpha$. We then estimate the pressure gradient
on annuli about each vertex.

\begin{proof}[Proof of Theorem~\ref{thm:main} for polygons when $1/2<\alpha<1$]
By the endpoint estimate just proved and the embedding
$C^{0,\alpha}(\overline\Omega)\subset C^{0,1/2}(\overline\Omega)$, we have
$\|p(t,\cdot)\|_{L^\infty(\Omega)}\le C_{\Omega,\alpha}H(t)^2$ for a.e.\ $t$.
For each vertex $v_k$, we fix $r_0>0$ depending only on the polygon so that
$\Omega\cap B_{32r_0}(v_k)$ is a sector of opening $\omega_k$. By tangency on the two incident edges, we have
$u(t,v_k)=0$ and $|u(t,x)|\le H(t)|x-v_k|^\alpha$. If $\phi$ is smooth,
supported in $B_{32r_0}(v_k)$ and has zero normal derivative on both edges,
then $-\Delta\phi$ has zero mean and $\N(-\Delta\phi)$ differs from $\phi$
by a constant. From the polygonal pressure identity \eqref{poly:eq:pressure-duality}
we therefore deduce
\[
 \int_\Omega p(t,x)(-\Delta\phi(x))\,\dd x
 =\int_\Omega (u(t,x)\otimes u(t,x)):D^2\phi(x)\,\dd x .
\]
In the local coordinates at $v_k$, we use the notation introduced before
Lemma~\ref{lem:super-local-regularity}. By Lemma~\ref{lem:super-sector-expansion},
for a.e.\ $t$, every $\ell\ge0$ and every $x\in A_\ell^*$, we have
\[
 p(t,x)-p(t,v_k)
 =\sum_{0<n\kappa_k<2\alpha}c_{k,n}(t)S_{n\kappa_k}(x)
   +b_\ell(t)S_{2\alpha}(x)+R_\ell(t,x).
\]
The term $b_\ell S_{2\alpha}$ occurs only if $2\alpha=n\kappa_k$ for some integer $n\ge1$.

\begingroup

For $0<\lambda=n\kappa_k<2\alpha$ and $\zeta\in C_c^\infty(0,T)$,
the test field $\zeta(t)V_\lambda(\cdot/r_\ell)$ in these local coordinates
vanishes on both edges and is supported away from all other edges
by \eqref{eq:angular-test}. By orthogonality only the mode $S_\lambda$
and the remainder contribute to the pressure pairing.
As in the proof of Lemma~\ref{lem:super-local-regularity}, we divide
the weak momentum equation by $r_\ell^{1+\lambda}$ to obtain
\[
 J_\lambda\int_0^T\zeta(t)c_{k,n}(t)\dd t
 =O\bigl(r_\ell^{1+\alpha-\lambda}+r_\ell^{2\alpha-\lambda}\bigr).
\]
The right-hand side tends to zero as $\ell\to\infty$ because
$\lambda<2\alpha<1+\alpha$. Since $J_\lambda>0$ by \eqref{eq:euler-detecting-test}
and $\zeta$ is arbitrary, we conclude that $c_{k,n}=0$ a.e.\ for each
$0<n\kappa_k<2\alpha$.
\endgroup

If $2\alpha=n\kappa_k$, we may now apply the last assertion of
Lemma~\ref{lem:super-sector-expansion} since all lower nonconstant
modes vanish. In particular, $b_\ell$ is bounded uniformly in $\ell$. Since $\nabla S_{2\alpha}$ is homogeneous of degree $2\alpha-1$,
its $(2\alpha-1)$-H\"older seminorm on the enlarged annulus is independent of $r_\ell$.
From the expansion and the remainder estimate we therefore deduce
$|p(t,x)-p(t,v_k)|\le C|x-v_k|^{2\alpha}$, $|\nabla p(t,x)|\le C|x-v_k|^{2\alpha-1}$
and a uniform $(2\alpha-1)$-H\"older bound for $\nabla p$ on each enlarged annulus.
Any two points $x,z\in\Omega\cap B_{r_0}(v_k)$ with $|x-z|<\max\{|x-v_k|,|z-v_k|\}/4$ lie in one such annulus.
For all other pairs, the same H\"older estimate follows from
the pointwise bound on the gradient. Thus $\nabla p(t,v_k)=0$ and
$p(t,\cdot)\in C^{1,2\alpha-1}(\overline{\Omega\cap B_{r_0}(v_k)})$,
with a bound of $C(\Omega,\alpha,r_0)H(t)^2$ if $n\kappa_k\ne 2\alpha$
for every $n\ge1$, and $C(\Omega,\alpha,r_0,T,U)$ otherwise.
The polygon has finitely many vertices, so these estimates hold
simultaneously for a.e.\ $t$.

On interior balls, the whole-space estimate in
Lemma~\ref{app:lem:plane-disk-pressure} applies after cutting off the
stream function. The difference between $p$ and the pressure of the
localized velocity is harmonic on a smaller ball, where its derivatives
are controlled by its supremum norm. At an open edge, we reflect
$p$ and the tangential velocity evenly and the normal
velocity oddly to reduce the estimate to the interior case, as in
Subsection~\ref{subsec:sector-proof}. 
\begingroup

On a fixed finite cover away from the vertices the local estimates
are bounded by $C_{\Omega,\alpha}H(t)^2$, since
$\|u(t)\|_{L^\infty(\Omega)}\le d_\Omega^\alpha H(t)$ and $\|p(t)\|_{L^\infty(\Omega)}$
is controlled by the endpoint estimate. Combining these bounds
with those at the vertices, we obtain the $C^{1,2\alpha-1}$ estimate
in Theorem~\ref{thm:main}. Since $\kappa_k>1/2$, only the degrees
$\kappa_k,2\kappa_k,3\kappa_k$ can equal $2\alpha<2$.
For $|x-v_k|\ge r_0$ we have
$|p(t,x)-p(t,v_k)|\le 2r_0^{-2\alpha}\|p(t)\|_{L^\infty(\Omega)} |x-v_k|^{2\alpha}$.
This extends the estimate at $v_k$ to all of $\overline\Omega$.
\endgroup
\end{proof}

\section{Lipschitz domains}\label{sec:lipschitz}
Throughout this section, $\Omega\subset\mathbb R^2$ is a bounded
connected Lipschitz domain. We specify the weak formulation of
the Euler equations and prove Theorem~\ref{lip:thm:main}.
To identify the pressure by duality with Neumann potentials,
we approximate their gradients by smooth vector fields compactly
supported in $\Omega$ while preserving the prescribed divergence.
For $1/2<\alpha<1$, we also average the momentum equation over short
time intervals to estimate spatial pressure differences.

\begin{definition}\label{lip:def:weak-euler}
Let $T>0$. Suppose that $u$ is jointly measurable and
\begin{equation*}
 u\in L^\infty\bigl((0,T);L^2(\Omega;\mathbb R^2)\bigr),
 \qquad
 p\in L^1_{\mathrm{loc}}\bigl((0,T);L^1(\Omega)\bigr).
\end{equation*}
The pair $(u,p)$ is a \textit{weak solution} of the Euler equations
\eqref{eq:euler} if
\begin{equation}\label{lip:momentum}
 \int_0^T\!\int_\Omega
 \left(u\cdot\partial_t\varphi+(u\otimes u):\nabla\varphi
              +p\,\operatorname{div}\varphi\right)\dd x\dd t=0
\end{equation}
for every $\varphi\in C_c^\infty((0,T)\times\Omega;\mathbb R^2)$,
and, for a.e.\ $t\in(0,T)$,
\begin{equation}\label{lip:trace}
 \int_\Omega u(t,x)\cdot\nabla\chi(x)\dd x=0
 \qquad\text{for every }\chi\in C^1(\overline\Omega).
\end{equation}
\end{definition}

In \eqref{lip:momentum} we test the momentum equation only against
fields compactly supported in the interior. The condition
\eqref{lip:trace} expresses both incompressibility and impermeability.
Since $u(t,\cdot)\in L^2(\Omega;\mathbb R^2)$ for a.e.\ $t$,
\eqref{lip:trace} extends by density to every $\chi\in H^1(\Omega)$.

\begin{remark}\label{lip:rem:weak-formulations}
On a circular sector or a simple polygon,
Definitions~\ref{def:weak-euler} and~\ref{lip:def:weak-euler} are equivalent if
$\|u(t,\cdot)\|_{C^{0,\alpha}(\overline\Omega)}\in L^2_{\mathrm{loc}}(0,T)$
for some $0<\alpha<1$.

Under Definition~\ref{def:weak-euler}, the momentum identity
\eqref{lip:momentum} follows by restricting \eqref{eq:weak-momentum}
to interior test fields. To obtain \eqref{lip:trace}, we test
\eqref{eq:weak-incompressibility} with $\eta(t)\zeta(x)$, where
$\eta\in C_c^\infty(0,T)$ and $\zeta$ ranges over a countable subset
of $C^\infty(\overline\Omega)$ dense in $H^1(\Omega)$. Outside a
common null set in time, we then have
$\int_\Omega u(t,x)\cdot\nabla\zeta(x)\dd x=0$ for every such $\zeta$,
and hence for every $\zeta\in H^1(\Omega)$.

Conversely, \eqref{eq:weak-incompressibility} follows from
\eqref{lip:trace} by integration in time. It remains to extend
\eqref{lip:momentum} to test fields tangent to the boundary.
By \eqref{lip:trace} and the continuity of $u(t,\cdot)$, we have
$u(t,\xi)\cdot\nu(\xi)=0$ on each open smooth boundary piece
for a.e.\ $t$.
Let $\varphi$ be a tangent test field in \eqref{eq:weak-momentum},
with time support in a compact interval $I\subset(0,T)$.
At each genuine vertex $v$ the two tangents are distinct, so
$\varphi(t,v)=0$ and $|\varphi(t,x)|\leq C|x-v|$.
We first cut off $\varphi$ on $B_r(v)$ at each such vertex, with cutoff
gradient bounded by $C/r$ on $B_{2r}(v)\setminus B_r(v)$.
For fixed $r$, we use a partition of unity away from the vertices and
cut off the field within distance $\varepsilon$ of each smooth boundary piece.
On the strip where the cutoff varies, we write $x=\xi-s\nu(\xi)$,
with $\xi\in\partial\Omega$ and $\varepsilon<s<2\varepsilon$.
The cutoff gradient is parallel to $\nu(\xi)$, and by tangency we have
\[
 |u(t,x)\cdot\nu(\xi)|\leq [u(t)]_{C^{0,\alpha}(\overline\Omega)}s^\alpha,
 \qquad |\varphi(t,x)\cdot\nu(\xi)|\leq C s.
\]
The derivative of the strip cutoff is bounded by $C/\varepsilon$, and the strip has area
$O(\varepsilon)$. In \eqref{lip:momentum} the convection and pressure
terms from this derivative are therefore bounded, respectively, by
\[
 C_r\varepsilon^\alpha\int_I\|u(t,\cdot)\|_{C^{0,\alpha}(\overline\Omega)}^2\dd t,
 \qquad
 C_r\int_I\!\int_{\{x\in\Omega:\,\dist(x,\partial\Omega)<2\varepsilon\}}|p(t,x)|\dd x\dd t.
\]
Both tend to zero as $\varepsilon\to0$ with $r$ fixed.
For the vertex cutoffs, $|\varphi|/r\leq 2C$ on each annulus, so the
remaining errors are bounded by the integrals of $C(|u|^2+|p|)$ over
these annuli and tend to zero as $r\to0$. The terms in which no derivative
falls on a cutoff converge by dominated convergence. This proves \eqref{eq:weak-momentum}.
\end{remark}

\subsection{\texorpdfstring{Pressure estimates}{Pressure estimates}}\label{lip:sec:linear}

In the proof of Theorem~\ref{lip:thm:main} we need a pressure estimate
both for $u\otimes u$ and for the difference between its values at two
times. We therefore consider a general H\"older continuous tensor
field $F$. To avoid requiring an $L^1$ bound on the Hessian of a
Neumann potential up to the boundary, we smooth $F$ on a scale
comparable to the distance to the boundary,
\[
 \delta(x):=\dist(x,\partial\Omega),\qquad x\in\Omega.
\]
We denote the smooth part by $SF$. Only the remainder $F-SF$,
which vanishes on $\partial\Omega$, is paired with the Hessian.
For $SF$, an integration by parts allows us to work with the
first derivatives of the potential.

\begin{lemma}\label{lip:lem:smoothing}
Let $\Omega\subset\mathbb R^2$ be a bounded connected Lipschitz domain and $0<\alpha<1$.
There is a linear map $F\mapsto SF$ from
$C^{0,\alpha}(\overline\Omega;\mathbb R^{2\times2})$ to
$C^\infty(\Omega;\mathbb R^{2\times2})
\cap C(\overline\Omega;\mathbb R^{2\times2})$
such that $SF=F$ on $\partial\Omega$ and, for every $x\in\Omega$,
\begin{equation}\label{lip:eq:smoothing}
|F(x)-SF(x)|
 \leq C_{\Omega,\alpha}
 [F]_{C^{0,\alpha}(\overline\Omega)}\,\delta(x)^\alpha,\qquad |\nabla SF(x)|
 \leq C_{\Omega,\alpha}
 [F]_{C^{0,\alpha}(\overline\Omega)}\,\delta(x)^{\alpha-1}.
\end{equation}
Moreover,
\begin{equation}\label{lip:eq:smoothing-holder}
 \|SF\|_{C^{0,\alpha}(\overline\Omega)}
 +\|F-SF\|_{C^{0,\alpha}(\overline\Omega)}
 \leq C_{\Omega,\alpha}\|F\|_{C^{0,\alpha}(\overline\Omega)}.
\end{equation}
\end{lemma}
\begin{proof}
Let $\{Q\}$ be a Whitney decomposition of $\Omega$ into squares
with centers $x_Q$, and let $\{\varphi_Q\}$ be a nonnegative smooth
partition of unity subordinate to slightly enlarged squares.
The supports have uniformly bounded overlap, and on
$\operatorname{supp}\varphi_Q$ we have
$|x-x_Q|\leq C\delta(x)$ and
$|\nabla\varphi_Q(x)|\leq C\delta(x)^{-1}$.
Define $SF$ by the locally finite sum
\[
 SF(x):=\sum_Q\varphi_Q(x)F(x_Q),\qquad x\in\Omega.
\]
Since $\sum_Q\varphi_Q=1$ and $\sum_Q\nabla\varphi_Q=0$, we have
\[
 \begin{aligned}
 SF(x)-F(x)&=\sum_Q\varphi_Q(x)\bigl(F(x_Q)-F(x)\bigr),\\
 \partial_k SF(x)&=\sum_Q\partial_k\varphi_Q(x)\bigl(F(x_Q)-F(x)\bigr),
 \qquad k=1,2.
 \end{aligned}
\]
On $\operatorname{supp}\varphi_Q$, H\"older continuity implies
$|F(x_Q)-F(x)|\leq C[F]_{C^{0,\alpha}(\overline\Omega)}\delta(x)^\alpha$.
The estimates in \eqref{lip:eq:smoothing} now follow from the bounds on
$\nabla\varphi_Q$ and the bounded overlap of the supports. In particular, $SF$ extends continuously to $\partial\Omega$
with boundary values $F$.

To prove \eqref{lip:eq:smoothing-holder}, let $x,y\in\Omega$.
If $|x-y|\geq\delta(x)/2$, then $\delta(x)\leq2|x-y|$ and
$\delta(y)\leq\delta(x)+|x-y|\leq3|x-y|$. By the first estimate in
\eqref{lip:eq:smoothing} at both points,
\[
 |SF(x)-SF(y)|
 \leq |SF(x)-F(x)|+|F(x)-F(y)|+|F(y)-SF(y)|
 \leq C_{\Omega,\alpha}[F]_{C^{0,\alpha}(\overline\Omega)}|x-y|^\alpha.
\]
If $|x-y|<\delta(x)/2$, the segment joining $x$ to $y$ lies in
$\Omega$ at distance at least $\delta(x)/2$ from $\partial\Omega$.
Integration of the derivative bound in \eqref{lip:eq:smoothing}
along this segment yields
\[
 |SF(x)-SF(y)|
 \leq C_{\Omega,\alpha}[F]_{C^{0,\alpha}(\overline\Omega)}
       \delta(x)^{\alpha-1}|x-y|
 \leq C_{\Omega,\alpha}[F]_{C^{0,\alpha}(\overline\Omega)}|x-y|^\alpha.
\]
By continuity the same bound holds up to the boundary. Since
$\|SF\|_{L^\infty(\Omega)}\leq\|F\|_{L^\infty(\Omega)}$ by construction,
\eqref{lip:eq:smoothing-holder} follows from the triangle inequality.
\end{proof}

To apply the Neumann Green operator, we need to estimate the source
of the pressure equation in $B^{\alpha-2}_{\infty,\infty}(\mathbb R^2)$.
For a smooth inhomogeneous dyadic decomposition
$\{\Delta_j\}_{j\geq-1}$ and $s\in\mathbb R$, we use the norm
\[
 \|h\|_{B^s_{\infty,\infty}(\mathbb R^2)}
 :=
 \|\Delta_{-1}h\|_{L^\infty(\mathbb R^2)}
 +\sup_{j\geq0}2^{js}\|\Delta_jh\|_{L^\infty(\mathbb R^2)}.
\]
For $0<s<1$, this norm is equivalent to the $C^{0,s}(\mathbb R^2)$ norm.
Each first derivative maps
$B^s_{\infty,\infty}$ continuously into $B^{s-1}_{\infty,\infty}$
for every $s\in\mathbb R$.
We refer to De Rosa, Latocca and Stefani~\cite[Section~2.3]{DLS2024}
and Lemma~\ref{app:lem:besov-estimates} for these facts.

For a tensor field $F$ and an interior smoothing $SF$, we write
\[
 R:=F-SF,\qquad g:=\diver(SF),\qquad g_i=\partial_j(SF)_{ij}.
\]
We denote the indicator of $\Omega$ by $\mathbf1_\Omega$.

\begin{lemma}\label{lip:lem:source}
Let $\Omega\subset\mathbb R^2$ be a bounded connected Lipschitz domain
and $F\in C^{0,\alpha}(\overline\Omega;\mathbb R^{2\times2})$ for some $0<\alpha<1$.
Suppose that $SF\in C^\infty(\Omega)\cap C^{0,\alpha}(\overline\Omega)$
componentwise, $SF=F$ on $\partial\Omega$ and
\[
 \|SF\|_{C^{0,\alpha}(\overline\Omega)}
 +\sup_{x\in\Omega}\delta(x)^{1-\alpha}|\nabla SF(x)|
 \le C_{\Omega,\alpha}\|F\|_{C^{0,\alpha}(\overline\Omega)}.
\]
Then the distribution
\begin{equation}\label{lip:eq:TF}
 T_F:=\partial_i\partial_j(\mathbf1_\Omega R_{ij})
          +\diver(\mathbf1_\Omega g)
\end{equation}
is independent of the choice of $SF$, is supported in $\overline\Omega$
and satisfies $\langle T_F,1\rangle=0$. Moreover,
\begin{equation}\label{lip:eq:source-bound}
 \|T_F\|_{B^{\alpha-2}_{\infty,\infty}(\mathbb R^2)}
 \le C_{\Omega,\alpha}\|F\|_{C^{0,\alpha}(\overline\Omega)}.
\end{equation}
If $F\nu=0$ a.e.\ on $\partial\Omega$, then
$T_F=\partial_i\partial_j(\mathbf1_\Omega F_{ij})$ in $\mathcal D'(\mathbb R^2)$.
\end{lemma}
\begin{proof}
We estimate the two terms in \eqref{lip:eq:TF} separately.
Since $R$ vanishes on $\partial\Omega$, its extension by zero
retains the H\"older regularity of $R$. Indeed, for $x\in\Omega$
and $y\notin\Omega$, comparison with a nearest boundary point yields
\[
 |R(x)|\leq [R]_{C^{0,\alpha}(\overline\Omega)}\delta(x)^\alpha
 \leq C_{\Omega,\alpha}\|F\|_{C^{0,\alpha}(\overline\Omega)}|x-y|^\alpha.
\]
It follows that
$\|\mathbf1_\Omega R\|_{B^\alpha_{\infty,\infty}(\mathbb R^2)}
\leq C_{\Omega,\alpha}\|F\|_{C^{0,\alpha}(\overline\Omega)}$.

For the second term, the bound on $\nabla SF$ implies that
\[
 |g(x)|\le C_{\Omega,\alpha}\|F\|_{C^{0,\alpha}(\overline\Omega)}
              \delta(x)^{\alpha-1}.
\]
To estimate the dyadic blocks of $\mathbf1_\Omega g$, we first show that
\begin{equation}\label{lip:eq:mass}
 \sup_{x\in\mathbb R^2}
 \int_{B_r(x)\cap\Omega}|g(y)|\dd y
 \leq C_{\Omega,\alpha}\|F\|_{C^{0,\alpha}(\overline\Omega)}r^{1+\alpha},
 \qquad r>0.
\end{equation}
For $r$ sufficiently small and $\dist(x,\partial\Omega)<2r$, we
can cover $B_r(x)\cap\Omega$ by a single Lipschitz boundary chart.
In this chart the vertical distance $z$ above the boundary graph
is comparable to $\delta$ and is at most $Cr$. Since the horizontal
projection of the ball has length $2r$, we have
\[
 \int_{B_r(x)\cap\Omega}\delta(y)^{\alpha-1}\dd y
 \leq Cr\int_0^{Cr}z^{\alpha-1}\dd z
 \leq C_{\Omega,\alpha}r^{1+\alpha}.
\]
If $\dist(x,\partial\Omega)\geq2r$, then $\delta\geq r$ on
$B_r(x)\cap\Omega$, so the integral is at most $\pi r^{1+\alpha}$.
A finite cover of $\overline\Omega$ by balls of a fixed small radius
now yields $\|g\|_{L^1(\Omega)}\leq
C_{\Omega,\alpha}\|F\|_{C^{0,\alpha}(\overline\Omega)}$,
which proves \eqref{lip:eq:mass} for larger radii as well.

For $j\geq0$, the kernel of $\Delta_j$ is bounded at $z$ by
$C2^{2j}(1+2^j|z|)^{-4}$. We split the convolution into the ball
$B_{2^{-j}}(x)$ and the surrounding dyadic annuli.
By \eqref{lip:eq:mass} on each scale,
\begin{equation}\label{lip:eq:dyadic-source-bound}
\begin{aligned}
 |\Delta_j(\mathbf1_\Omega g)(x)|
 &\leq C2^{2j}\sum_{k\geq0}2^{-4k}
       \int_{B_{2^{k-j}}(x)\cap\Omega}|g(y)|\dd y\\
 &\leq C_{\Omega,\alpha}\|F\|_{C^{0,\alpha}(\overline\Omega)}
       2^{(1-\alpha)j}
       \sum_{k\geq0}2^{-(3-\alpha)k}\\
 &\leq C_{\Omega,\alpha}\|F\|_{C^{0,\alpha}(\overline\Omega)}
       2^{(1-\alpha)j}.
\end{aligned}
\end{equation}
For the low frequencies, $\|\Delta_{-1}(\mathbf1_\Omega g)\|_{L^\infty(\mathbb R^2)}
\leq C\|g\|_{L^1(\Omega)}$. Hence
\[
 \|\mathbf1_\Omega g\|_{B^{\alpha-1}_{\infty,\infty}(\mathbb R^2)}
 \leq C_{\Omega,\alpha}\|F\|_{C^{0,\alpha}(\overline\Omega)}.
\]
The estimate \eqref{lip:eq:source-bound} follows from \eqref{lip:eq:TF}
by taking two derivatives of $\mathbf1_\Omega R$ and one of
$\mathbf1_\Omega g$ in the respective Besov spaces.

Both terms in \eqref{lip:eq:TF} are supported in $\overline\Omega$
and vanish when paired with a smooth compactly supported function
equal to one near $\overline\Omega$. Thus $\langle T_F,1\rangle=0$.

Since $\delta^{\alpha-1}\in L^1(\Omega)$, we deduce from the gradient bound that
$SF\in W^{1,1}(\Omega;\mathbb R^{2\times2})$ with trace $F$ on $\partial\Omega$.
For every $\phi\in C_c^\infty(\mathbb R^2)$, we integrate by parts in \eqref{lip:eq:TF} to obtain
\[
 \langle T_F,\phi\rangle
 =\int_\Omega R:D^2\phi\dd x-\int_\Omega g\cdot\nabla\phi\dd x
 =\int_\Omega F:D^2\phi\dd x-\int_{\partial\Omega}(F\nu)\cdot\nabla\phi\dd S.
\]
The last expression depends only on $F$ and reduces to
$\langle\partial_i\partial_j(\mathbf1_\Omega F_{ij}),\phi\rangle$
if $F\nu=0$ a.e.\ on $\partial\Omega$.
\end{proof}

For $f\in\Ccz(\Omega)$, the normalized Neumann potential
$\N f\in H^1(\Omega)$ is the mean-zero solution of
\[
 \int_\Omega\nabla\N f\cdot\nabla\psi\dd x
 =\int_\Omega f\psi\dd x,
 \qquad \psi\in H^1(\Omega).
\]
Its existence and uniqueness follow from the Lax--Milgram
theorem and Poincar\'e's inequality.

For any smoothing $SF$ satisfying the assumptions of
Lemma~\ref{lip:lem:source}, we define
\begin{equation}\label{lip:eq:pairing}
 \Lambda(F,f):=\int_\Omega R:D^2\N f\dd x
                  -\int_\Omega g\cdot\nabla\N f\dd x.
\end{equation}

For the H\"older bound below we use the Neumann Green operator
estimate of Mayboroda and Mitrea~\cite[Theorems~3.2 and~4.1]{LipMM2004}.

\begin{proposition}\label{lip:prop:classical}
Let $\Omega\subset\mathbb R^2$ be a bounded connected Lipschitz domain
and $F\in C^{0,\alpha}(\overline\Omega;\mathbb R^{2\times2})$, where $0<\alpha<1$.
For every $f\in\Ccz(\Omega)$, both integrals defining $\Lambda(F,f)$
converge absolutely.
There exists $\varepsilon_\Omega\in(0,1]$ such that whenever
$0<\alpha<(1+\varepsilon_\Omega)/2$, there is a unique mean-zero
$p_F\in C^{0,\alpha}(\overline\Omega)$ satisfying
$\int_\Omega p_F f\dd x=\Lambda(F,f)$ for all $f\in\Ccz(\Omega)$.
Moreover,
\[
 \|p_F\|_{C^{0,\alpha}(\overline\Omega)}
 \leq C_{\Omega,\alpha}\|F\|_{C^{0,\alpha}(\overline\Omega)}.
\]
If $\partial\Omega$ is $C^1$, one may take $\varepsilon_\Omega=1$.
\end{proposition}

\begin{proof}
For fixed $f\in\Ccz(\Omega)$, let $w:=\N f$.
By interior elliptic regularity, $w$ is smooth in $\Omega$
and, since $f$ has compact support, harmonic near the boundary.
To prove absolute convergence in \eqref{lip:eq:pairing}, we first show
that the nontangential maximal function $M(\nabla w)$ belongs
to $L^2(\partial\Omega)$.

Let $v$ be the Newton potential of the zero extension of $f$, so that
$-\Delta v=f$ in $\Omega$. The Neumann datum $-\partial_\nu v$
belongs to $L^2(\partial\Omega)$ by smoothness of $v$, and
\[
 -\int_{\partial\Omega}\partial_\nu v\dd S
 =-\int_\Omega\Delta v\dd x=\int_\Omega f\dd x=0.
\]

By the $L^2$ Neumann estimate recalled by Stefanov and
Verchota~\cite[Section~1.1, part~(2)]{LipSV2000}
(see Lemma~\ref{lip:lem:neumann-maximal}), there exists a harmonic function $h$
with nontangential normal derivative $-\partial_\nu v$ and $M(\nabla h)\in L^2(\partial\Omega)$.

To verify that $h$ and $w-v$ solve the same variational problem,
we first show that $h\in H^1(\Omega)$. In a boundary chart
where $\Omega$ lies above the graph of $\phi$,
the vertical segments from $(s,\phi(s))$ lie in nontangential cones
of fixed aperture. On a smaller chart we may fix $r_0>0$ so that
the points $(s,\phi(s)+r_0)$ lie in a compact subset of $\Omega$.
For $0<r<r_0$ we then have
\[
 |h(s,\phi(s)+r)|\leq |h(s,\phi(s)+r_0)|
                         + r_0 M(\nabla h)(s,\phi(s)).
\]
The same maximal function bounds $|\nabla h(s,\phi(s)+r)|$.
Since $M(\nabla h)\in L^2(\partial\Omega)$, integration over
finitely many such strips shows that $h\in H^1(\Omega)$.

For a smooth test function supported in the chart, we apply
Green's formula above the translated graph $x_2=\phi(x_1)+r$.
The unit normal is unchanged by translation. As $r\to0$, the normal
derivative on the translated graph converges a.e.\ to $-\partial_\nu v$ and is
dominated by $M(\nabla h)$. Thus we can pass to the limit in the
boundary integral by dominated convergence. A partition of unity extends
the identity to smooth functions on $\overline\Omega$. By density and
the trace theorem, it follows that
\[
 \int_\Omega\nabla h\cdot\nabla\psi\dd x
 =-\int_{\partial\Omega}\partial_\nu v\,\operatorname{Tr}\psi\dd S
 =\int_\Omega\nabla(w-v)\cdot\nabla\psi\dd x,
 \qquad \psi\in H^1(\Omega),
\]
where the last equality follows from the definition of $w$ and
Green's formula for $v$. With $\psi=w-v-h$ we conclude that
$\nabla w=\nabla v+\nabla h$. Hence $M(\nabla w)\in L^2(\partial\Omega)$
by \eqref{lip:eq:L2-neumann-maximal}.

For $x=(s,\phi(s)+r)$ in the smaller chart, $\delta(x)$ is
comparable to $r$. By decreasing $r_0$ if necessary, we may assume
that $B_{\delta(x)/2}(x)$ is disjoint from $\operatorname{supp}f$.
This ball lies in a nontangential cone at $(s,\phi(s))$ with a
fixed enlarged aperture. The interior derivative estimate for the
harmonic components of $\nabla w$ therefore yields
\begin{equation}\label{lip:eq:potential-boundary-estimate}
 |\nabla w(s,\phi(s)+r)|
 +r|D^2w(s,\phi(s)+r)|
 \leq C_\Omega M(\nabla w)(s,\phi(s)),
 \qquad 0<r<r_0.
\end{equation}
The decay of $R$ at the boundary offsets the factor $r^{-1}$ in
the estimate for $D^2w$. Indeed, since $R$ vanishes on $\partial\Omega$
and $g=\diver(SF)$, we deduce from the bounds in
Lemma~\ref{lip:lem:source} that
\begin{equation}\label{lip:eq:pairing-boundary-estimate}
 |R:D^2w|+|g\cdot\nabla w|
 \leq C_{\Omega,\alpha}
 \|F\|_{C^{0,\alpha}(\overline\Omega)}
 r^{\alpha-1}M(\nabla w)(s,\phi(s)).
\end{equation}
The maximal function for this aperture belongs to
$L^2(\partial\Omega)\subset L^1(\partial\Omega)$, and $r^{\alpha-1}$
is integrable at zero for every $\alpha>0$. Since finitely many charts cover
the boundary and $w$ is smooth in the interior, both integrals
in \eqref{lip:eq:pairing} converge absolutely.

We next construct $p_F$ and prove its H\"older bound.
Let $\varepsilon_\Omega$ be as in Lemma~\ref{lip:lem:neumann-green-bound}
and suppose that $0<\alpha<(1+\varepsilon_\Omega)/2$.
To apply the Neumann estimate to smooth data while retaining the
bound in \eqref{lip:eq:pairing-boundary-estimate}, we regularize
$R$ and $g$ separately.
We choose smooth cutoffs $0\leq\chi_\varepsilon\leq1$ that vanish for
$\delta\leq2\varepsilon$, equal one for
$\delta\geq4\varepsilon$, and satisfy
$|\nabla\chi_\varepsilon|\leq C_\Omega\varepsilon^{-1}$.
After extending the products by zero, we set
\[
 R_\varepsilon:=\rho_\varepsilon*(\chi_\varepsilon R),
 \qquad
 g_\varepsilon:=\rho_\varepsilon*(\chi_\varepsilon g),
\]
where $\rho_\varepsilon$ is a nonnegative smooth mollifier
of integral one supported in $B_{\varepsilon/2}$.
Both fields are smooth and compactly supported in $\Omega$, so
\[
 T_\varepsilon:=\partial_i\partial_j(R_\varepsilon)_{ij}
                     +\diver g_\varepsilon\in\Ccz(\Omega).
\]
As $\varepsilon\to0$, the regularizations converge to $R$ and $g$,
respectively, locally uniformly in $\Omega$ and in $L^1(\mathbb R^2)$
after zero extension. In particular, $T_\varepsilon\to T_F$
in $\mathcal D'(\mathbb R^2)$.

The H\"older bound for $\chi_\varepsilon R$ is uniform in $\varepsilon$. For $x,y\in\Omega$ with
$\chi_\varepsilon(x)\ne\chi_\varepsilon(y)$, we may assume that
$\delta(x)<4\varepsilon$. Then $\delta(y)\leq4\varepsilon+|x-y|$.
Since $R$ vanishes on the boundary, we have
\[
 \begin{aligned}
 |\chi_\varepsilon(x)-\chi_\varepsilon(y)|\,|R(y)|
 &\leq C_{\Omega,\alpha}\|F\|_{C^{0,\alpha}(\overline\Omega)}
 \min\{1,|x-y|/\varepsilon\}(\varepsilon+|x-y|)^\alpha\\
 &\leq C_{\Omega,\alpha}\|F\|_{C^{0,\alpha}(\overline\Omega)}
 |x-y|^\alpha .
 \end{aligned}
\]
Together with the H\"older estimate for the zero extension of $R$
in Lemma~\ref{lip:lem:source}, this proves the uniform bound for
$\chi_\varepsilon R$ on $\mathbb R^2$. Convolution with
$\rho_\varepsilon$ preserves the bound. Moreover, each point $y$
contributing to either convolution satisfies $|x-y|\leq\varepsilon/2$
and $\delta(y)>2\varepsilon$, so $\delta(y)$ is comparable to
$\delta(x)$. We thus obtain
\begin{equation}\label{lip:eq:regularized-field-bounds}
\begin{aligned}
 \|R_\varepsilon\|_{C^{0,\alpha}(\mathbb R^2)}
 &\leq C_{\Omega,\alpha}
       \|F\|_{C^{0,\alpha}(\overline\Omega)},\\
 |R_\varepsilon(x)|
 &\leq C_{\Omega,\alpha}
       \|F\|_{C^{0,\alpha}(\overline\Omega)}\delta(x)^\alpha,\\
 |g_\varepsilon(x)|
 &\leq C_{\Omega,\alpha}
       \|F\|_{C^{0,\alpha}(\overline\Omega)}\delta(x)^{\alpha-1}.
\end{aligned}
\end{equation}
The last bound implies \eqref{lip:eq:mass} for $g_\varepsilon$,
so we can estimate its dyadic blocks as in \eqref{lip:eq:dyadic-source-bound}.
With the H\"older bound for $R_\varepsilon$ we then conclude, as in
the proof of \eqref{lip:eq:source-bound}, that
\[
 \|g_\varepsilon\|_{B^{\alpha-1}_{\infty,\infty}(\mathbb R^2)}
 +\|T_\varepsilon\|_{B^{\alpha-2}_{\infty,\infty}(\mathbb R^2)}
 \leq C_{\Omega,\alpha}\|F\|_{C^{0,\alpha}(\overline\Omega)}.
\]
For $p_\varepsilon:=\N T_\varepsilon$, it follows from
\eqref{lip:eq:MM-green-bound} with $\sigma=\alpha$ that
\[
 \|p_\varepsilon\|_{C^{0,\alpha}(\overline\Omega)}
 \leq C_{\Omega,\alpha}\|T_\varepsilon\|_{B^{\alpha-2}_{\infty,\infty}(\mathbb R^2)}
 \leq C_{\Omega,\alpha}\|F\|_{C^{0,\alpha}(\overline\Omega)}.
\]
By \eqref{lip:eq:MM-smooth-neumann}, $p_\varepsilon\in H^1(\Omega)$
has zero mean. By the Arzel\`a--Ascoli theorem,
a subsequence converges uniformly on $\overline\Omega$ to a mean-zero
function $p_F$ satisfying the same H\"older bound.

To identify $p_F$, we cannot rely on distributional convergence of
$T_\varepsilon$ alone, since $w=\N f$ need not be smooth up to
the boundary. For any $f\in\Ccz(\Omega)$, the variational equations
for $p_\varepsilon$ and $w$ imply
\[
 \begin{aligned}
 \int_\Omega p_\varepsilon f\dd x
 &=\int_\Omega\nabla p_\varepsilon\cdot\nabla w\dd x
   =\int_\Omega T_\varepsilon w\dd x\\
 &=\int_\Omega R_\varepsilon:D^2w\dd x
   -\int_\Omega g_\varepsilon\cdot\nabla w\dd x,
 \end{aligned}
\]
where the last equality follows by integration by parts since
$R_\varepsilon$ and $g_\varepsilon$ have compact support in $\Omega$.
In the boundary strips, \eqref{lip:eq:potential-boundary-estimate} and
\eqref{lip:eq:regularized-field-bounds} give the integrable majorant in
\eqref{lip:eq:pairing-boundary-estimate}, uniformly in $\varepsilon$.
On the remaining compact subset of $\Omega$, both integrands converge uniformly.
We conclude by dominated convergence that
\[
 \int_\Omega p_F f\dd x
 =\int_\Omega R:D^2\N f\dd x
  -\int_\Omega g\cdot\nabla\N f\dd x
 =\Lambda(F,f).
\]

For $f=\partial_i\zeta$ with $\zeta\in C_c^\infty(\Omega)$ and $i=1,2$,
this identity determines the distributional gradient of $p_F$.
Uniqueness follows from connectedness of $\Omega$ and the zero-mean condition.
\end{proof}

To identify the Euler pressure through \eqref{lip:eq:pairing},
we would like to test the momentum equation with $\nabla\N f$.
By \eqref{lip:trace}, the velocity is orthogonal to this gradient
for a.e.\ $t$. However, $\nabla\N f$ need not have compact support
in $\Omega$. In the following lemma we construct admissible spatial
test fields with the same divergence $-f$ and determine the limit
of the nonlinear term.

\begin{lemma}\label{lip:lem:approximation}
Let $\Omega\subset\mathbb R^2$ be a bounded connected Lipschitz domain.
For every $f\in\Ccz(\Omega)$ there exist fields
$\varphi_\varepsilon\in C_c^\infty(\Omega;\mathbb R^2)$ depending only on $f$
such that
\[
 \diver\varphi_\varepsilon=-f,
 \qquad
 \varphi_\varepsilon\longrightarrow\nabla\N f
 \quad\text{in }L^2(\Omega;\mathbb R^2).
\]
For every $0<\alpha<1$ and $F\in C^{0,\alpha}(\overline\Omega;\mathbb R^{2\times2})$,
\begin{equation}\label{lip:eq:weighted-limit}
 \lim_{\varepsilon\to0}
 \int_\Omega F:\nabla\varphi_\varepsilon\dd x
 =\Lambda(F,f).
\end{equation}
\end{lemma}

\begin{proof}
To obtain compactly supported test fields, we localize $\nabla\N f$,
translate the pieces near the boundary into the interior and mollify.
Since this procedure may change the divergence, we correct it at the end
by means of the Bogovski\u\i\ operator.

Set $X:=\nabla\N f$. Since
\[
 \int_\Omega X\cdot\nabla\psi\dd x=\int_\Omega f\psi\dd x
 \qquad\text{for every }\psi\in H^1(\Omega),
\]
we have $\diver X=-f$ in $\Omega$ and $X$ has zero normal trace.
By interior elliptic regularity, $X$ is smooth in $\Omega$.

Let $\{\chi_j\}$ be a finite smooth partition of unity
subordinate to interior and boundary neighborhoods $U_j$,
with $\operatorname{supp}\chi_j\Subset U_j$.
In each boundary chart let $e_j$ be the inward vertical unit vector,
and in each interior chart set $e_j=0$. For a standard mollifier
$\rho_\varepsilon$ supported in $B_\varepsilon$, define
\[
 Z_{j,\varepsilon}(x)
 :=\int_\Omega\rho_\varepsilon(x-y-a\varepsilon e_j)\chi_j(y)X(y)\dd y,
 \qquad Z_\varepsilon:=\sum_j Z_{j,\varepsilon}.
\]
Here $a>2+2L$ is fixed, where $L$ is a common Lipschitz bound
for the boundary graphs.
Translation increases the vertical distance above each
graph by $a\varepsilon$, while convolution decreases it
by at most $(1+L)\varepsilon$.
Since $\operatorname{supp}\chi_j\Subset U_j$, the translated and
mollified supports remain in $U_j$ for all sufficiently small
$\varepsilon$. It follows that
$Z_\varepsilon\in C_c^\infty(\Omega;\mathbb R^2)$.

The zero normal trace of $X$ ensures that no boundary measure
appears in the divergence of the zero extension. Indeed, the
variational identity with test function $\chi_j\psi$ for
$\psi\in C_c^\infty(\mathbb R^2)$ implies
\[
 \diver(\mathbf1_\Omega\chi_jX)
 =\mathbf1_\Omega(\chi_j\diver X+\nabla\chi_j\cdot X)
 \qquad\text{in }\mathcal D'(\mathbb R^2).
\]
Both terms on the right belong to $L^2(\mathbb R^2)$.
Translations and mollification commute with divergence and converge
to the identity in $L^2$. Since $\sum_j\chi_j=1$ and
$\sum_j\nabla\chi_j=0$ on $\Omega$, we conclude that
\[
 Z_\varepsilon\longrightarrow X,
 \qquad
 \diver Z_\varepsilon\longrightarrow-f
 \quad\text{in }L^2(\Omega).
\]
By interior smoothness of $X$, the convergence $Z_\varepsilon\to X$
also holds in $C^\infty_{\mathrm{loc}}(\Omega;\mathbb R^2)$.

The convergence of $Z_\varepsilon$ in $L^2$ does not control its
derivatives, and $F$ need only be H\"older continuous. To pass to
the limit in the integral of $F:\nabla Z_\varepsilon$, we split $F$
as $F=R+SF$. The remainder $R$ vanishes on the boundary.
Integrating $(SF)_{ij}\partial_j(Z_\varepsilon)_i$ by parts gives the term
$-g\cdot Z_\varepsilon$. In view of \eqref{lip:eq:smoothing},
it therefore suffices to control the integrals of
$\delta^\alpha|\nabla Z_\varepsilon|$ and
$\delta^{\alpha-1}|Z_\varepsilon|$ near $\partial\Omega$.

Since $f$ has compact support in $\Omega$, the components of $X$
are harmonic on $\{\delta<2r_0\}$ for some $r_0>0$.
In each boundary chart $U_j$, write the boundary as $x_2=\phi_j(x_1)$,
with $\Omega$ locally above the graph, and set $Q_{j,r}(s):=(s,\phi_j(s)+r)$.
Since $\operatorname{supp}\chi_j\Subset U_j$, a smaller interval $I_j$
in the base of the chart contains the horizontal projections of
$\operatorname{supp}\chi_j$ and $\operatorname{supp}Z_{j,\varepsilon}$
for all sufficiently small $\varepsilon$. After decreasing $r_0$, we have
$c_\Omega r\leq\delta(Q_{j,r}(s))\leq r$ for $s\in I_j$ and
$0<r<r_0$. Let $N_jX(s)$ denote the nontangential maximal function
of $X$ at $Q_{j,0}(s)$ with a fixed sufficiently large aperture.
By the Neumann estimate used in the proof of
\eqref{lip:eq:potential-boundary-estimate},
$N_jX\in L^2(I_j)\subset L^1(I_j)$.

We claim that at each fixed height $0<r<r_0$,
\begin{equation}\label{lip:eq:translated-field-bound}
 \int_{I_j}\bigl(
 |Z_{j,\varepsilon}(Q_{j,r}(s))|
 +r|\nabla Z_{j,\varepsilon}(Q_{j,r}(s))|
 \bigr)\dd s
 \leq C_\Omega\|N_jX\|_{L^1(I_j)}
\end{equation}
uniformly for $0<\varepsilon<\varepsilon_0$, with $\varepsilon_0$
sufficiently small. For $x=Q_{j,r}(s)$ we distinguish two cases.

If $\delta(x)\geq 2(a+1)\varepsilon$, the convolution samples
only points $y=x-a\varepsilon e_j-z$ with $|z|\leq\varepsilon$, so
\[
 |y-x|\leq(a+1)\varepsilon\leq\delta(x)/2,\qquad
 \tfrac12\delta(x)\leq\delta(y)\leq\tfrac32\delta(x).
\]
Every point in $B_{\delta(x)/4}(y)$ has distance to the boundary
between $\delta(x)/4$ and $7\delta(x)/4<2r_0$. Since
$|x-Q_{j,0}(s)|=r\leq C_\Omega\delta(x)$, this ball lies in the
enlarged cone based at $Q_{j,0}(s)$. By the interior gradient
estimate for harmonic functions,
\[
 |X(y)|+\delta(x)|\nabla X(y)|
 \leq C_\Omega\sup_{B_{\delta(x)/4}(y)}|X|
 \leq C_\Omega N_jX(s).
\]
Since the convolution involves only interior points, we may
differentiate $\chi_jX$ under the integral. By the bounds on
$\chi_j$ and its first derivatives,
\[
 |Z_{j,\varepsilon}(x)|+r|\nabla Z_{j,\varepsilon}(x)|
 \leq C_\Omega N_jX(s).
\]

If $\delta(x)<2(a+1)\varepsilon$, then $r\leq C_\Omega\varepsilon$.
To avoid differentiating $X$ near the boundary, we differentiate
the mollifier instead. The points $y=Q_{j,t}(\sigma)$ contributing
to the convolution satisfy
$|\sigma-s|\leq\varepsilon$ and $0<t\leq C_\Omega\varepsilon$
by the Lipschitz bound on $\phi_j$. At these points
$|X(y)|\leq N_jX(\sigma)$. Since
$|\rho_\varepsilon|+r|\nabla\rho_\varepsilon|\leq C_\Omega\varepsilon^{-2}$,
integration in $t$ yields
\[
 |Z_{j,\varepsilon}(x)|+r|\nabla Z_{j,\varepsilon}(x)|
 \leq \frac{C_\Omega}{\varepsilon}
 \int_{I_j\cap(s-\varepsilon,s+\varepsilon)}N_jX(\sigma)\dd\sigma.
\]
For fixed $\sigma$, the set of $s\in I_j$ with
$|s-\sigma|<\varepsilon$ has length at most $2\varepsilon$.
Thus, by Fubini's theorem,
\[
 \frac{1}{\varepsilon}\int_{I_j}
 \int_{I_j\cap(s-\varepsilon,s+\varepsilon)} N_jX(\sigma)
 \dd\sigma\dd s\leq 2\|N_jX\|_{L^1(I_j)}.
\]
The bound \eqref{lip:eq:translated-field-bound} follows by integrating
the two estimates over the respective subsets of $I_j$.

On $\{\delta<\tau\}$ we have $r\leq C_\Omega\tau$ in the
boundary charts, and the interior pieces vanish for small $\tau$
and $\varepsilon_0$. The graph coordinates have Jacobian one.
We multiply \eqref{lip:eq:translated-field-bound} by $r^{\alpha-1}$,
integrate over $0<r<C_\Omega\tau$ and sum over the boundary charts
to obtain
\begin{equation}\label{lip:eq:tail}
 \sup_{0<\varepsilon<\varepsilon_0}
 \int_{\{\delta<\tau\}}
 \left(
 \delta^{\alpha-1}|Z_\varepsilon|
 +\delta^\alpha|\nabla Z_\varepsilon|
 \right)\dd x
 \leq C_{\Omega,\alpha}\tau^\alpha
       \sum_{j:\,e_j\ne0}\|N_jX\|_{L^1(I_j)}
\end{equation}
for sufficiently small $\tau>0$.
For $X$ itself we deduce in the same way from
\eqref{lip:eq:potential-boundary-estimate} that
\begin{equation}\label{lip:eq:original-field-tail}
 \int_{\{\delta<\tau\}}
 \left(\delta^{\alpha-1}|X|+\delta^\alpha|\nabla X|\right)\dd x
 \leq C_{\Omega,\alpha}\tau^\alpha
       \sum_{j:\,e_j\ne0}\|N_jX\|_{L^1(I_j)}.
\end{equation}

For $F\in C^{0,\alpha}(\overline\Omega;\mathbb R^{2\times2})$,
let $SF$ be any smoothing as in Lemma~\ref{lip:lem:source}.
Since $Z_\varepsilon$ has compact support in $\Omega$,
integration by parts yields
\[
 \int_\Omega F:\nabla Z_\varepsilon\dd x
 =
 \int_\Omega R:\nabla Z_\varepsilon\dd x
 -
 \int_\Omega g\cdot Z_\varepsilon\dd x.
\]
For fixed $\tau>0$, both integrals over $\{\delta\geq\tau\}$ converge
as $\varepsilon\to0$ by local smooth convergence of $Z_\varepsilon$.
On $\{\delta<\tau\}$, we deduce from the bounds for $R$ and
$g$ and from \eqref{lip:eq:tail} that the absolute value
of each integral is at most
\[
 C_{\Omega,\alpha}
 \|F\|_{C^{0,\alpha}(\overline\Omega)}
 \tau^\alpha\sum_{j:\,e_j\ne0}\|N_jX\|_{L^1(I_j)},
\]
where the constant is independent of $\varepsilon$.
By \eqref{lip:eq:original-field-tail}, the same estimate holds
with $X$ in place of $Z_\varepsilon$. We can therefore pass
to the limit first as $\varepsilon\to0$ and then as $\tau\to0$
to obtain
\[
 \lim_{\varepsilon\to0}
 \int_\Omega F:\nabla Z_\varepsilon\dd x
 =
 \int_\Omega R:D^2\N f\dd x
 -
 \int_\Omega g\cdot\nabla\N f\dd x
 =\Lambda(F,f).
\]

It remains to enforce the identity $\diver\varphi_\varepsilon=-f$.
The error $h_\varepsilon:=\diver Z_\varepsilon+f$ is smooth,
compactly supported in $\Omega$ and has zero integral.
Since $\diver Z_\varepsilon\to-f$ in $L^2(\Omega)$,
$\|h_\varepsilon\|_{L^2(\Omega)}\to0$.
By the Bogovski\u\i\ estimate of Gei\ss ert, Heck and
Hieber~\cite[Theorem~2.5]{GHH2006}
(see Lemma~\ref{lem:local-bogovskii}), we obtain
\[
 \varphi_\varepsilon:=Z_\varepsilon-\mathcal B h_\varepsilon
 \in C_c^\infty(\Omega;\mathbb R^2),\qquad
 \diver\varphi_\varepsilon=-f.
\]
Since $\|\mathcal B h_\varepsilon\|_{H^1(\Omega)}
\le C_\Omega\|h_\varepsilon\|_{L^2(\Omega)}$, we have
$\varphi_\varepsilon\to X$ in $L^2(\Omega;\mathbb R^2)$.
Finally,
\[
 \left|
 \int_\Omega F:\nabla\mathcal B h_\varepsilon\dd x
 \right|
 \leq C_\Omega
 \|F\|_{L^2(\Omega)}
 \|h_\varepsilon\|_{L^2(\Omega)}
 \longrightarrow0.
\]
This proves \eqref{lip:eq:weighted-limit}. For fixed $f$ the same
fields $\varphi_\varepsilon$ work for all $F$ and all $0<\alpha<1$.
Since the integrals on the left are linear in $F$ and do not
involve $SF$, the pairing $\Lambda(F,f)$ is linear in $F$ and
independent of the smoothing. In particular,
if $F$ belongs to two H\"older classes, the two definitions of
$\Lambda(F,f)$ agree. By uniqueness in
Proposition~\ref{lip:prop:classical}, the map $F\mapsto p_F$
is likewise linear and consistent across the admissible exponents.
\end{proof}

The proof of Theorem~\ref{lip:thm:main} begins by identifying the pressure
at almost every time with the solution of the Neumann problem for
$u(t,\cdot)\otimes u(t,\cdot)$. For $\alpha>1/2$, we improve the initial $C^{0,1/2}$
bound to $C^{0,\alpha}$ by comparing the pressure with its time average
and iterating the spatial oscillation estimate.

\begin{proof}[Proof of Theorem~\ref{lip:thm:main}]
The pressure term in \eqref{lip:momentum} vanishes for divergence-free
tests, and \eqref{lip:trace} extends to $H^1(\Omega)$ by density.
In view of \eqref{lip:regularity}, Proposition~\ref{prop:pressure-recovery}
applies to $u$. By uniqueness of the normalized pressure,
\[
 p(t,\cdot)=p_{u(t)\otimes u(t)}\qquad\text{for every }t\in E,
\]
where $E\subset(0,T)$ is a set of full measure on which
$u(t,\cdot)\in C^{0,\alpha}(\overline\Omega;\mathbb R^2)$.
For $0<\alpha<(1+\varepsilon_\Omega)/2$, it follows directly from
Proposition~\ref{lip:prop:classical} at exponent $\alpha$ that
\begin{equation}\label{lip:eq:pressure-holder}
\|p(t,\cdot)\|_{C^{0,\alpha}(\overline\Omega)}
 \leq C_{\Omega,\alpha}
       \|u(t,\cdot)\otimes u(t,\cdot)\|_
         {C^{0,\alpha}(\overline\Omega)} \leq C_{\Omega,\alpha}
       \|u(t,\cdot)\|_{C^{0,\alpha}(\overline\Omega)}^2,
 \qquad t\in E.
\end{equation}
This proves the assertion for $0<\alpha\leq1/2$.
If $\partial\Omega$ is $C^1$, we may take $\varepsilon_\Omega=1$
in Lemma~\ref{lip:lem:neumann-green-bound}, so
\eqref{lip:eq:pressure-holder} holds for every $0<\alpha<1$.

Now suppose $1/2<\alpha<1$ on a general Lipschitz domain and let $U$ be
as in Subsection~\ref{subsec:corner-pressure}.
After discarding a null set from $E$, we have
$\|u(t)\|_{C^{0,\alpha}(\overline\Omega)}\leq U$ for every $t\in E$.
Hence by Proposition~\ref{prop:pressure-recovery},
\[
 \sup_{t\in E}\|p(t)\|_{C^{0,1/2}(\overline\Omega)}
 \leq C_{\Omega,\alpha}U^2.
\]
Until the final iteration, $C$ depends only on $\Omega$, $\alpha$ and $U$.

To compare the pressure with its time average, we first estimate its
temporal increments in terms of those of the velocity. By linearity,
$p(b)-p(a)=p_{(u\otimes u)(b)-(u\otimes u)(a)}$ for $a,b\in E$. Since
\[
 \|(u\otimes u)(b)-(u\otimes u)(a)\|_{L^\infty(\Omega)}\leq 2U\|u(b)-u(a)\|_{L^\infty(\Omega)},
 \qquad [(u\otimes u)(b)-(u\otimes u)(a)]_{C^{0,\alpha}(\overline\Omega)}\leq 4U^2,
\]
it follows from Proposition~\ref{lip:prop:classical} at exponent
$1/2$ and interpolation between $L^\infty(\Omega)$ and $C^{0,\alpha}(\overline\Omega)$ that
\[
 \|p(b)-p(a)\|_{C^{0,1/2}(\overline\Omega)}
 \leq C\|u(b)-u(a)\|_{L^\infty(\Omega)}^{1-1/(2\alpha)},
 \qquad a,b\in E.
\]

For each $X\in C_c^\infty(\Omega;\mathbb R^2)$, the pairing
$t\mapsto\int_\Omega u(t)\cdot X\dd x$ has an absolutely continuous
representative by \eqref{lip:momentum}. A countable family of tests
dense in the $C^1$ norm on a compact exhaustion of $\Omega$ suffices
to remove a single null set from $E$ so that, for every such $X$
and all $a,b\in E$ with $a<b$,
\begin{equation}\label{lip:eq:integrated-momentum}
 \int_\Omega (u(b)-u(a))\cdot X\dd x
 =\int_a^b\!\int_\Omega\bigl((u\otimes u):\nabla X+p\,\diver X\bigr)\dd x\dd t .
\end{equation}

The key is to estimate the time increments of the velocity
in terms of the pressure oscillation on a larger spatial scale. Set
\[
 P(r):=\sup_{\substack{t\in E,\ x,z\in\overline\Omega\\|x-z|\leq r}}
                     |p(t,x)-p(t,z)|,
 \qquad
 V(h):=\sup_{\substack{a,b\in E\\|b-a|\leq h}}
                     \|u(b)-u(a)\|_{L^\infty(\Omega)}.
\]
The Lipschitz property allows us to estimate $V(h)$ up to the boundary
by averaging over interior balls. Indeed, there
are constants $c,r_0>0$ depending only on $\Omega$ such that
$B_\rho(x)\cap\Omega$ contains a ball of radius $c\rho$ whenever
$x\in\overline\Omega$ and $0<\rho<r_0$.
We test each component of \eqref{lip:eq:integrated-momentum} with a
fixed smooth mollifier of mass one rescaled to this interior ball.
At either endpoint the velocity average differs from the value at $x$
by at most $U\rho^\alpha$. Since the derivatives of the mollifier
have integral zero, we may subtract
$(u\otimes u)(t,x)$ and $p(t,x)$ in the space-time integral. The $L^1(\Omega)$ norm
of the gradient of the mollifier is at most $C/\rho$. Thus, on taking
the supremum over $x$ and all $a,b\in E$ with $0<b-a\leq h$,
\[
 V(h)\leq C\rho^\alpha+C\,\frac{h}{\rho}
                 \bigl(\rho^\alpha+P(\rho)\bigr).
\]

Conversely, we estimate $P(r)$ in terms of $V(h)$ by averaging
the momentum equation in time.
For fixed $t\in E$ and $0<h<T/2$, we choose an interval $J=[a,b]$ having $t$
as one endpoint, both endpoints in $E$, and $h/2\leq |J|\leq h$.
Bars denote time averages on $J$, taken pointwise in space.
For each $x\in\overline\Omega$, the function $t\mapsto p(t,x)$ is
measurable since it is the limit of spatial averages over
$B_\rho(x)\cap\Omega$ as $\rho\to0$. It follows from \eqref{lip:eq:integrated-momentum} that
\[
 \nabla\overline p=-\diver\overline{u\otimes u}-\frac{u(b)-u(a)}{|J|}
 \qquad\text{in }\mathcal D'(\Omega).
\]
We claim that, if $x,z\in\overline\Omega$ and $|x-z|\leq r<r_0$,
then
\[
 |\overline p(x)-\overline p(z)|
 \leq C\bigl(r^\alpha+rV(h)/h\bigr).
\]
Since the segment $[x,z]$ need not lie in $\overline\Omega$,
we compare interior averages of $\overline p$ at $x$ and $z$.
After decreasing $r_0$ if necessary, we may work in a single
interior or Lipschitz boundary chart containing both points.
For a smooth nonnegative function $\varrho$ of mass one supported
in the unit ball, define
\[
 q_\ell(y):=\int\varrho(w)\,\overline p(y+\ell(e+w))\dd w .
\]
In an interior chart let $e=0$. In a boundary chart let $e$ point
vertically inward with $|e|>3(1+L_0)$, where $L_0$ bounds the slopes
of the boundary graphs. The shifted
balls lie in $\Omega$ for $y=x,z$ and $0<\ell\leq r$. At $\ell=r$
they also lie in $\Omega$ for every $y$ on the segment $[x,z]$,
because in a graph chart $\{y_2>\gamma(y_1)\}$ the quantity
$y_2-\gamma(y_1)$ is at least $-(1+L_0)r$ on $[x,z]$, and the shift
increases it by at least $r(|e|-1-L_0)$. By covering the boundary with finitely many
smaller charts, we can make these choices uniform.

To compare averages at different points and scales, we estimate
both $\nabla_y q_\ell$ and $\partial_\ell q_\ell$.
In terms of the shifted kernel
$K_{\ell,y}(\xi):=\ell^{-2}\varrho((\xi-y)/\ell-e)$, we have
\[
 \nabla_y q_\ell(y)=\langle\nabla\overline p,K_{\ell,y}\rangle,
 \qquad
 \partial_\ell q_\ell(y)
 =\left\langle\nabla\overline p,
             \frac{\xi-y}{\ell}K_{\ell,y}(\xi)\right\rangle .
\]
Indeed, $\partial_\ell K_{\ell,y}
=-\operatorname{div}_\xi((\xi-y)K_{\ell,y}/\ell)$.
Both test kernels have bounded $L^1(\Omega)$ norms, and the $L^1(\Omega)$ norms
of their spatial derivatives are at most $C/\ell$.
In the term involving $\diver\overline{u\otimes u}$ we may subtract the
constant tensor $\overline{u\otimes u}(y+\ell e)$ before integrating by parts.
For every $\xi$ in the shifted ball,
$|\overline{u\otimes u}(\xi)-\overline{u\otimes u}(y+\ell e)|\leq 2U^2\ell^\alpha$.
Since $h/2\leq |J|\leq h$, we deduce from the equation for
$\nabla\overline p$ that
\[
 |\nabla_y q_\ell(y)|+|\partial_\ell q_\ell(y)|
 \leq C\bigl(\ell^{\alpha-1}+V(h)/h\bigr).
\]
To return to the point values of $\overline p$, we write
\[
 |\overline p(x)-\overline p(z)|
 \leq |\overline p(x)-q_r(x)|+|q_r(x)-q_r(z)|
       +|q_r(z)-\overline p(z)|.
\]
The uniform $C^{0,1/2}$ bound ensures that $\overline p$ is
continuous up to the boundary. Thus $q_\ell(y)\to\overline p(y)$
as $\ell\to0$ for $y=x,z$. We bound the first and last terms
by integrating $\partial_\ell q_\ell$ from $0$ to $r$ at the
two endpoints. For the middle term we integrate $\nabla_y q_r$
along $[x,z]$, where the shifted balls of radius $r$ lie in
$\Omega$. This proves the claim.

It remains to compare $\overline p$ with $p(t)$. For $|x-z|\leq r$,
we deduce from the estimate for the temporal increments of $p$ that
\[
 |(p(t,x)-\overline p(x))-(p(t,z)-\overline p(z))|
 \leq \frac{r^{1/2}}{|J|}
        \int_J [p(t)-p(s)]_{C^{0,1/2}(\overline\Omega)}\dd s
 \leq Cr^{1/2}V(h)^{1-1/(2\alpha)}.
\]
Together with the bound for the oscillation of $\overline p$,
this implies
\[
 P(r)\leq C\bigl(r^\alpha+rV(h)/h+r^{1/2} V(h)^{1-1/(2\alpha)}\bigr).
\]
For $h=r<T/2$, Young's inequality yields
$r^{1/2} V(r)^{1-1/(2\alpha)}\leq r^\alpha+V(r)$, so
\begin{equation}\label{lip:eq:pressure-oscillation}
 P(r)\leq C\bigl(r^\alpha+V(r)\bigr).
\end{equation}
To make the coefficient of the pressure oscillation small, we
estimate $V(r)$ at the larger spatial scale $\rho=Lr$, where
$L\geq2$ and $Lr<r_0$. The bound for $V(h)$ then reads
\begin{equation}\label{lip:eq:velocity-increment}
 V(r)\leq C(Lr)^\alpha+\frac{C}{L}P(Lr).
\end{equation}
After division by $r^\alpha$, it follows from
\eqref{lip:eq:pressure-oscillation} and \eqref{lip:eq:velocity-increment} that
\[
 \frac{P(r)}{r^\alpha}
 \leq C(1+L^\alpha)
        +C L^{\alpha-1}\frac{P(Lr)}{(Lr)^\alpha}.
\]
The constants here are independent of $L$ and $r$. Since $\alpha<1$,
we can choose $L$ so that $CL^{\alpha-1}\leq1/2$. For
$r\geq\min\{r_0/L,T/2\}$, the uniform $C^{0,1/2}$ bound implies
$P(r)/r^\alpha\leq Cr^{1/2-\alpha}\leq C(\Omega,\alpha,T,U)$.
For smaller $r$, we iterate the estimate for $P(r)/r^\alpha$ until
$L^kr\geq\min\{r_0/L,T/2\}$.
The geometric series is bounded independently of $r$, and hence
$P(r)\leq C(\Omega,\alpha,T,U)r^\alpha$. Together with the
uniform $L^\infty$ bound for $p$, this proves that for $1/2<\alpha<1$,
\[
 \|p(t,\cdot)\|_{C^{0,\alpha}(\overline\Omega)}
 \le C(\Omega,\alpha,T,U)\qquad\text{for a.e. }t\in(0,T).\qedhere
\]
\end{proof}

\section{Optimality of the pressure estimates}\label{sec:optimality}
In this section, we prove the optimality of the pressure exponents
$2\alpha$ in Theorem~\ref{thm:main} and $\alpha$ in
Theorem~\ref{lip:thm:main}. At $\alpha=1/2$, the uniform modulus
of continuity implied by the Zygmund estimate in
Theorem~\ref{thm:main} is also sharp.

\subsection{Circular sectors and polygons}\label{sec:corner-sharpness}

\begingroup

We first construct a stationary Euler flow consisting of circular
vortices accumulating at a prescribed vertex $v$. The pressure has
pointwise H\"older exponent $2\alpha$ at $v$, independently of the
opening angle. The flow is smooth elsewhere.

\begin{example}\label{ex:corner-sharpness}
Let $\Omega$ be a bounded circular sector or the interior of a simple
polygon and let $v$ be any genuine vertex of $\Omega$. For every
$0<\alpha<1$ there is a stationary weak Euler solution $(u,p)$,
smooth away from $v$, with $u\in C^{0,\alpha}(\overline\Omega;\mathbb R^2)$,
$u=0$ on $\partial\Omega$ and $\int_\Omega p\,\dd x=0$, such that
$p$ has pointwise H\"older exponent $2\alpha$ at $v$.
In every neighborhood of $v$ the following assertions hold.
\begin{itemize}
\item If $0<\alpha<1/2$, then $p\notin C^{0,\beta}$ for every
$2\alpha<\beta\le1$.
\item If $\alpha=1/2$, then $p$ is Lipschitz but $\nabla p$ has no
continuous extension to $v$.
Along the axis of an interior cone at $v$, even the one-sided
directional derivative of $p$ at $v$ fails to exist.
\item If $1/2<\alpha<1$, then $p\notin C^{1,\beta}$ for every
$2\alpha-1<\beta\le1$.
\end{itemize}

\begin{proof}[Construction]
Let $e$ be the unit vector pointing into $\Omega$ along the axis
of an interior cone at $v$. We place disks along this axis with
radii proportional to the distances of their centers from $v$.
More precisely, set
\[
 d_j:=2^{-j}d_0,\qquad x_j:=v+d_je,\qquad \rho_j:=c d_j,
 \qquad j\ge1.
\]
For $d_0>0$ and $0<c<1/3$ both sufficiently small, the closed
disks $\overline B_{\rho_j}(x_j)$ lie inside $\Omega$ and are pairwise
disjoint, as illustrated in Figure~\ref{fig:corner-vortices}.

In each disk the velocity is circular, and the radial momentum
equation $\partial_r q=|u|^2/r$ determines the pressure up to a constant.
For a fixed nonnegative, nonzero $f\in C_c^\infty((1/4,3/4))$,
define the fields in polar coordinates centered at $x_j$ by
\[
 u:=\rho_j^\alpha f(r/\rho_j)e_\theta,\qquad
 q:=-\rho_j^{2\alpha}\int_{r/\rho_j}^1\frac{f(a)^2}{a}\dd a,
 \qquad 0<r<\rho_j.
\]
The velocity vanishes outside the shaded annulus
$\rho_j/4<r<3\rho_j/4$ in Figure~\ref{fig:corner-vortices}.

\begin{figure}[htbp]
\centering
\begin{tikzpicture}[>=Stealth,font=\small,line cap=round,line join=round]
\draw[thick] (6.35,2.08)--(0,0)--(6.35,-2.08);
\draw[densely dashed] (0,0)--(6.50,0);
\draw[->,semithick] (6.05,0)--(6.73,0) node[above] {$e$};
\fill (0,0) circle (1.35pt) node[left] {$v$};
\foreach \d in {4.8,2.4,1.2,.6,.3,.15}{
  \draw[semithick] (\d,0) circle[radius={\d/4}];
  \fill[black!16,even odd rule] (\d,0) circle[radius={3*\d/16}]
                                (\d,0) circle[radius={\d/16}];
}
\foreach \j/\d in {1/4.8,2/2.4}{
  \fill (\d,0) circle (1.15pt) node[below=2pt,inner sep=1pt] {$x_\j$};
}
\draw[->,thin] (4.8,0)--(4.8,1.2) node[midway,right] {$\rho_1$};
\begin{scope}[xshift=10.72cm]
  \draw[thick] (0,0) circle (1.68);
  \fill[black!16,even odd rule] (0,0) circle (1.26) (0,0) circle (.42);
  \draw[densely dotted] (0,0) circle (1.26) (0,0) circle (.42);
  \draw[densely dashed] (-1.68,0)--(1.68,0);
  \fill (0,0) circle (1.4pt) node[below] {$x_j$};
  \fill (-1.68,0) circle (1.4pt) node[left] {$x_j-\rho_j e$};
  \fill (1.68,0) circle (1.4pt) node[right] {$x_j+\rho_j e$};
  \foreach \a in {12,192}
    \draw[->,semithick] (\a:.84) arc[start angle=\a,delta angle=148,radius=.84];
\end{scope}
\end{tikzpicture}
\caption{Circular vortices near a vertex.}
\label{fig:corner-vortices}
\end{figure}
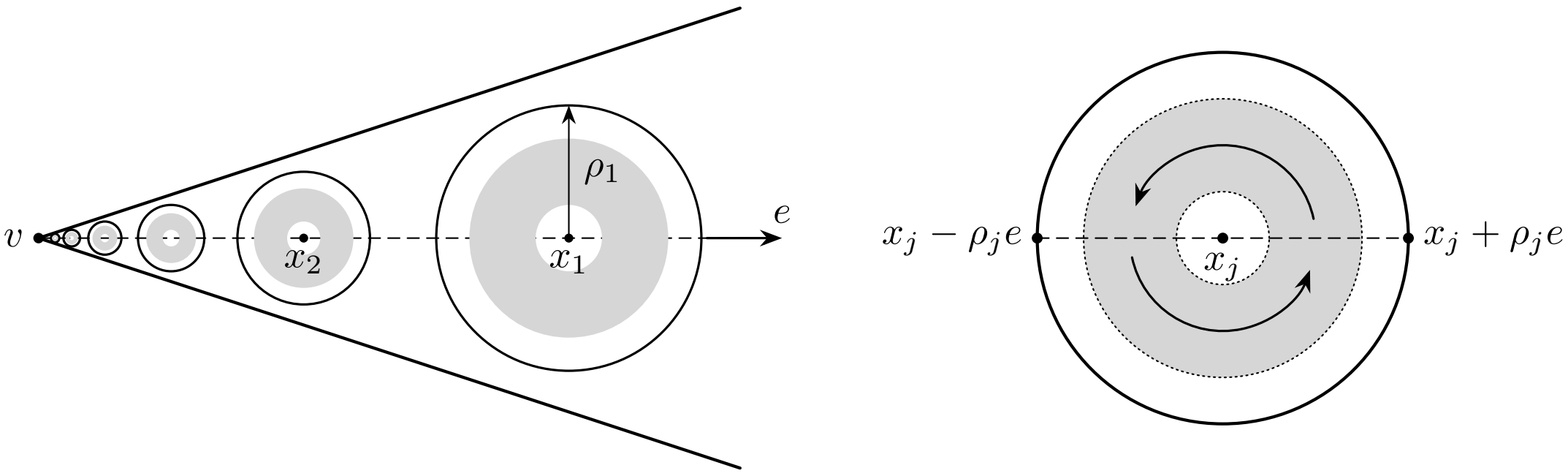

Near the center of each disk, $u$ vanishes and $q$ is constant,
whereas both vanish near its boundary. We may therefore extend
the fields smoothly across the centers and by zero outside the disks.
The normalized pressure is $p:=q-|\Omega|^{-1}\int_\Omega q\,\dd x$.
In each disk,
\[
 \operatorname{div}u=0,\qquad
 (u\cdot\nabla)u=-\frac{|u|^2}{r}e_r=-\nabla q .
\]
Each finite collection of disks thus defines a smooth stationary
solution. Since $|u|\le C\rho_j^\alpha$ and $|q|\le C\rho_j^{2\alpha}$
in the $j$-th disk, the velocities and normalized pressures converge
uniformly as the number of disks tends to infinity. This uniform
convergence allows passage to the limit in the weak formulation.

By scaling, each velocity extended by zero has uniformly bounded
$\alpha$-H\"older seminorm. At most two disks contribute to a difference
of velocities, so $u\in C^{0,\alpha}(\overline\Omega;\mathbb R^2)$.
For $2\alpha\le1$, the same argument applies to $q$ with exponent
$2\alpha$.

Every point $x\in B_{\rho_j}(x_j)$ satisfies $|x-v|\ge(1-c)d_j$.
Since $q$ vanishes off the disks,
\[
 |p(x)-p(v)|=|q(x)|\le C|x-v|^{2\alpha},
 \qquad x\in\overline\Omega .
\]
When $2\alpha>1$, this estimate implies that $p$ is differentiable
at $v$ with $\nabla p(v)=0$. The same scaling argument as for $u$
then shows that $\nabla p$ is $(2\alpha-1)$-H\"older continuous.

The pressure at the centers of the disks shows that the exponent
at $v$ is sharp. Indeed, with $A:=\int_0^1 f(a)^2\,\dd a/a>0$, we have
\[
 p(x_j)-p(v)=-A\rho_j^{2\alpha}
             =-Ac^{2\alpha}|x_j-v|^{2\alpha}.
\]
In particular, no higher H\"older exponent is possible for $0<\alpha<1/2$.

At $\alpha=1/2$, the pressure is Lipschitz, but the difference
quotients along $e$ satisfy
\[
 \frac{p(v+d_je)-p(v)}{d_j}=-Ac,\qquad
 \frac{p(v+(d_j+\rho_j)e)-p(v)}{d_j+\rho_j}=0 ,
\]
since $q(x_j+\rho_j e)=q(v)=0$. As $j\to\infty$, both $d_j$ and $d_j+\rho_j$ tend to zero.
Hence $p$ has no one-sided directional derivative at $v$ along $e$,
which also rules out a continuous extension of $\nabla p$
to $v$.

Finally, suppose $1/2<\alpha<1$. At both endpoints of the diameter
in Figure~\ref{fig:corner-vortices} the pressure equals $p(v)$, so
\[
 p(x_j+\rho_j e)-2p(x_j)+p(x_j-\rho_j e)=2A\rho_j^{2\alpha}.
\]
If $p$ belonged to $C^{1,\beta}$ near $v$ for some $\beta>2\alpha-1$,
Taylor's formula along this diameter would bound the second difference
by $C\rho_j^{1+\beta}=o(\rho_j^{2\alpha})$, a contradiction.
\end{proof}
\end{example}

At $\alpha=1/2$, Theorem~\ref{thm:main} provides a linear bound
for pressure increments from each vertex. For arbitrary pairs of
points, a logarithmic factor is necessary even on a single side
of the square $Q=(0,\pi)^2$. Recall that every
$p\in C_*^1(\overline Q)$ satisfies
\begin{equation}\label{eq:square-log-modulus}
 |p(x)-p(z)|\le C\|p\|_{C_*^1(\overline Q)}\,|x-z|
 \left(1+\log\frac{\pi}{|x-z|}\right),
 \qquad 0<|x-z|\le\pi/4 .
\end{equation}
Indeed, any coordinate segment of length $d\le\pi/4$ can be oriented
so that it extends from its starting endpoint to a length of at least
$\pi/2$ within $\overline Q$. For the increment $\Delta_d p$ from
that endpoint, it follows from the definition of the Zygmund seminorm that
\[
 |\Delta_d p|\le \tfrac12|\Delta_{2d}p|+\tfrac12 d[p]_{C_*^1(\overline Q)} .
\]
If $m$ is the smallest integer such that $2^md>\pi/4$, iteration yields
\[
 |\Delta_d p|\le 2^{1-m}\|p\|_{L^\infty(Q)}
                   +\tfrac m2 d[p]_{C_*^1(\overline Q)} .
\]
Since $2^{-m}\le 4d/\pi$ and $m\le 1+\log_2(\pi/(4d))$, we obtain
\eqref{eq:square-log-modulus} on each coordinate segment. The general
case follows by joining $x$ to $z$ by two such segments and using the
monotonicity of $d(1+\log(\pi/d))$ on $(0,\pi)$.

We now construct a family of smooth Euler flows on $Q$ for which
the boundary pressure increments over a distance $h$ attain the order $h\log(1/h)$.

\begin{example}\label{ex:endpoint-sharpness}
Let $Q=(0,\pi)^2$, $x_0=(\pi/4,0)$ and $e_1=(1,0)$.
For each sufficiently small $h>0$, there exists a smooth Euler solution
$(u_h,p_h)$ on $Q$ with impermeable boundary and mean-zero pressure
such that, on a time interval $0<t<\tau_h$ of positive length,
\[
 \|u_h(t)\|_{C^{0,1/2}(\overline Q)}\le C,\qquad
 |p_h(t,x_0+h e_1)-p_h(t,x_0)|\ge c h\log(1/h),
\]
where $c,C>0$ are independent of $h$. 
The interval length $\tau_h$ may depend on $h$.
Consequently no modulus $o(h\log(1/h))$ as $h\to0$ can hold uniformly
under a fixed bound on $\|u(t,\cdot)\|_{C^{0,1/2}(\overline Q)}$.
In particular, the Zygmund estimate in Theorem~\ref{thm:main}
cannot be improved to a uniform Lipschitz estimate.

\begin{proof}[Construction]
We adapt the multiscale construction of Li and
Zhang~\cite[Proposition~4.1]{LiZhangPressure} to the square.
The frequencies $m_j:=5^j$ have two useful properties. Their geometric
growth ensures a uniform H\"older bound on the velocity, while the
congruence $m_j\equiv1\pmod 4$ makes the individual pressure
increments at $x_0$ have the same sign.

Let $N$ be the largest integer with $m_Nh\le1/8$. For each
$\varepsilon\in\{-1,1\}^N$ we prescribe the $2\pi$-periodic initial velocity
\[
 u_\varepsilon(0,x)=\sum_{j=1}^N\varepsilon_j v_{m_j}(x),
 \qquad v_k(x):=k^{-1/2}
 \begin{pmatrix}
 \sin(kx_1)\cos(kx_2)\\
 -\cos(kx_1)\sin(kx_2)
 \end{pmatrix}.
\]
Each $v_k$ is divergence-free, and its increments over distance $d$ are
bounded by $C\min\{k^{1/2}d,k^{-1/2}\}$. We sum the geometric series
for $m_j\le1/d$ and $m_j>1/d$ separately to bound the initial
$C^{0,1/2}(\overline Q)$ norm independently of $N$ and $\varepsilon$.
Smooth periodic data generate a unique smooth two-dimensional Euler flow.
By uniqueness, the normal velocity remains odd and the tangential
velocity even across each coordinate axis, as in the corresponding
argument for vorticity in Zlato\v{s}~\cite[Section~1]{ZlatosTorus}.
It follows from these symmetries and $2\pi$-periodicity that the
normal velocity vanishes on all four sides of $Q$.

For each choice of signs, let $p_\varepsilon$ denote the periodic
pressure normalized to have mean zero on $Q$. Since the pressure
solves $-\Delta p=\partial_i\partial_j(u_i u_j)$ on the torus,
$p_\varepsilon(0,\cdot)$ depends quadratically on the initial velocity.
For a single mode we have
\[
 (v_k\cdot\nabla)v_k=-\nabla q_k,\qquad
 q_k(x):=\frac{\cos(2kx_1)+\cos(2kx_2)}{4k}.
\]
Here each $q_k$ already has mean zero on $Q$.
Figure~\ref{fig:square-modes} shows the circulation of $v_5$ and
the pressure increments for $k=5$ (solid) and $k=25$ (dashed)
along the marked segment of the lower side of $Q$. Since $m_j\equiv1\pmod 4$, all the profiles
$x_1\mapsto q_{m_j}(x_1,0)$ have slope $-1/2$ at $x_1=\pi/4$.

\begin{figure}[htbp]
\centering
\begin{tikzpicture}[>=Stealth,font=\small,line cap=round,line join=round]
\begin{scope}[x=.80cm,y=.80cm]
  \draw[thick] (0,0) rectangle (5,5);
  \foreach \i in {1,...,4}
   \draw[densely dashed,thin] (0,\i)--(5,\i) (\i,0)--(\i,5);
  \foreach \i in {0,...,4}{
    \foreach \j in {0,...,4}{
      \pgfmathtruncatemacro{\sgn}{1-2*mod(\i+\j,2)}
      \begin{scope}[shift={(\i+.5,\j+.5)}]
        \draw[-{Stealth[length=1.35mm,width=1.16mm]},semithick]
          ({90+40*\sgn}:.255)
          arc[start angle={90+40*\sgn},delta angle={280*\sgn},radius=.255];
      \end{scope}
    }
  }
  \draw[line width=1.45pt] (1,0)--(2,0);
  \fill (1.25,0) circle (1.7pt) node[below=1pt] {$x_0$};
  \node[below left] at (0,0) {$(0,0)$};
  \node[below] at (5,0) {$(\pi,0)$};
  \node[above] at (2.5,5) {$v_5$};
\end{scope}
\begin{scope}[shift={(6.25,2)},x=6.05cm,y=1.73cm]
  \draw[->] (-.03,0)--(1.085,0) node[right] {$x_1$};
  \draw[->] (0,-1.10)--(0,1.18);
  \node[above] at (.50,1.155) {$q_k(x_1,0)-q_k(x_0)$};
  \foreach \v in {-1,1}{
    \draw (-.012,\v)--(.012,\v);
  }
  \node[left] at (-.01,1) {$1/20$};
  \node[left] at (-.01,-1) {$-1/20$};
  \draw[thick,domain=0:1,samples=121] plot (\x,{cos(360*\x)});
  \draw[densely dashed,semithick,domain=0:1,samples=241]
    plot (\x,{.2*cos(1800*\x)});
  \draw[densely dotted] (.25,0)--(.25,-1.15);
  \fill (.25,0) circle (1.5pt);
  \node[below] at (.25,-1.15) {$\pi/4$};
  \node[below left] at (0,0) {$\pi/5$};
  \draw (1,.048)--(1,-.048) node[below right,inner sep=1.5pt] {$2\pi/5$};
\end{scope}
\end{tikzpicture}
\caption{Circulation and pressure increments.}
\label{fig:square-modes}
\end{figure}
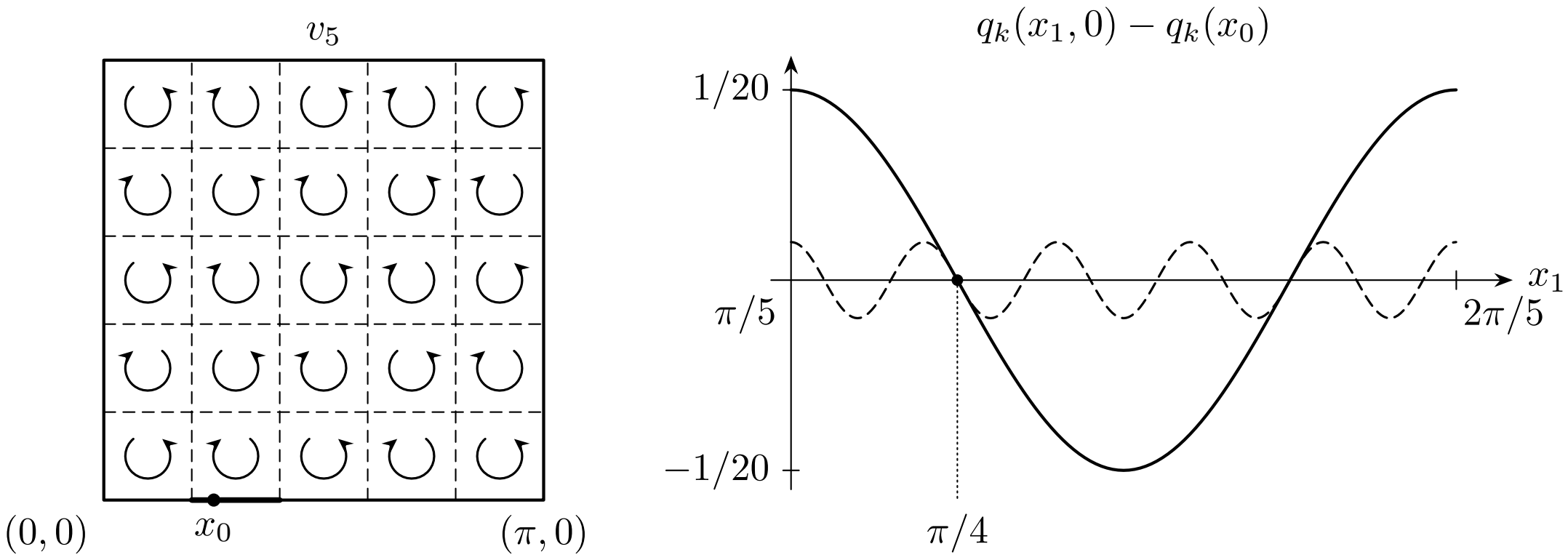

To eliminate the mixed terms in the pressure at time zero, we
average over all choices of signs. Since
$2^{-N}\sum_{\varepsilon}\varepsilon_i\varepsilon_j=\delta_{ij}$,
only the individual modes contribute to the average, so
\[
 2^{-N}\sum_{\varepsilon}p_\varepsilon(0,x)
   =\sum_{j=1}^N q_{m_j}(x).
\]
By maximality of $N$, $1/40<m_Nh\le1/8$, so $N$ is comparable
to $\log(1/h)$ for small $h$. For each $j\le N$, the bound
$0<2m_jh\le1/4$ implies $\sin(2m_jh)\ge c m_jh$. It follows that
\[
 2^{-N}\sum_{\varepsilon}
 \big(p_\varepsilon(0,x_0)-p_\varepsilon(0,x_0+h e_1)\big)
 =\sum_{j=1}^N\frac{\sin(2m_jh)}{4m_j}
 \ge cNh\ge c' h\log(1/h).
\]
At least one choice of signs attains this lower bound. For this choice of signs,
take $(u_h,p_h)=(u_\varepsilon,p_\varepsilon)$. By smoothness in
time, on a sufficiently short interval the pressure increment retains
at least half its initial magnitude and the velocity norm is at most
twice its initial value. Both bounds thus hold for a set of times of
positive measure, with constants independent of $h$.
\end{proof}

\end{example}
\endgroup

\subsection{General Lipschitz domains}\label{sec:lip-sharpness}

We prove the optimality of the exponent in Theorem~\ref{lip:thm:main}
by constructing a stationary Euler flow of constant vorticity on a
strictly convex $C^{1,\alpha}$ domain arbitrarily close to the unit disk.

\begin{example}\label{lip:thm:example}
For every $0<\alpha<1$, there exist a bounded strictly convex
$C^{1,\alpha}$ domain $\Omega\subset\mathbb R^2$ and a stationary weak Euler solution
$(u,p)$ with $u\cdot\nu=0$ on $\partial\Omega$
and $\int_\Omega p\,\dd x=0$ such that
\[
 \operatorname{curl}u=1,\qquad
 u\in C^{0,\alpha}(\overline\Omega;\mathbb R^2),
 \qquad p\in C^{0,\alpha}(\overline\Omega).
\]
For this pressure,
\[
p\notin C^{0,\tau}(\overline\Omega)
 \qquad\text{for every }\alpha<\tau\leq1.
\]
The boundary can be chosen smooth except at one point, with a
parametrization arbitrarily close to $\theta\mapsto e^{i\theta}$
in $C^{1,\alpha}([0,2\pi])$.
\begin{proof}[Construction]
We perturb the identity map so that its derivative has pointwise
H\"older exponent $\alpha$ at one boundary point.
Fix $0<\lambda<2^{-\alpha-1}$ and denote by $x_0$ the point $1$
on the boundary of the unit disk $\D$.
Since $1-z$ lies in the right half-plane for $z\in\D$,
we use the branch $1-z=re^{i\beta}$ with
$r>0$ and $-\pi/2<\beta<\pi/2$. Set
\begin{equation*}
 \Phi(z):=z+\frac{\lambda}{1+\alpha}(1-z)^{1+\alpha}.
\end{equation*}
At $x_0$, we extend the added term by zero, so $\Phi(x_0)=x_0$.
The map is holomorphic in $\D$, with
\begin{equation}\label{lip:eq:map-jacobian}
 \Phi'(z)=1-\lambda(1-z)^\alpha.
\end{equation}
Its real Jacobian $D\Phi(z)$ is multiplication by $\Phi'(z)$.
To see that $(1-z)^\alpha$ is $\alpha$-H\"older continuous on
$\overline\D$, consider distinct $x,y\in\overline\D$.
If $|x-x_0|\le2|x-y|$, then $|y-x_0|\le3|x-y|$, so both powers have
modulus at most $(3|x-y|)^\alpha$. Otherwise the segment joining $x$
and $y$ stays at distance at least $|x-x_0|/2$ from $x_0$, and
\[
 |(1-x)^\alpha-(1-y)^\alpha|
 \leq C_\alpha |x-y|\,|x-x_0|^{\alpha-1}\leq C_\alpha |x-y|^\alpha.
\]
Thus $\Phi\in C^{1,\alpha}(\overline\D;\mathbb R^2)$.

By \eqref{lip:eq:map-jacobian}, the operator norm satisfies
$\|D\Phi-I_2\|_{L^\infty(\D)}\leq\lambda2^\alpha<1/2$,
where $I_2$ is the identity matrix.
Because the disk is convex, we may integrate $D\Phi-I_2$
along segments to obtain
\begin{equation}\label{lip:eq:bilip}
 \frac12|x-y|
 \leq|\Phi(x)-\Phi(y)|
 \leq\frac32|x-y|,
 \qquad x,y\in\overline\D.
\end{equation}
The derivative of $\Phi$ also satisfies
\begin{equation}\label{lip:eq:map-scale}
 D\Phi^T D\Phi=qI_2,\qquad \det D\Phi=q,\qquad q=|\Phi'|^2
 =1-2\lambda r^\alpha\cos(\alpha\beta)+\lambda^2r^{2\alpha},
\end{equation}
with $1/4\leq q\leq9/4$.
Thus $\Phi$ is an injective conformal map on $\D$.
The domain $\Omega=\Phi(\D)$ is bounded and simply connected.
The curve
$\theta\mapsto\Phi(e^{i\theta})$ is a regular
$C^{1,\alpha}$ parametrization of $\partial\Omega$ since its derivative
has length at least $1/2$ by \eqref{lip:eq:map-scale}.
The boundary is smooth away from $x_0$.
From the preceding estimates on $(1-z)^\alpha$ we deduce
\[
 \big\|\Phi(e^{i\cdot})-e^{i\cdot}\big\|_{C^{1,\alpha}([0,2\pi])}
 \le C_\alpha\lambda .
\]
To verify strict convexity, we take $z=e^{i\theta}$ with $0<\theta<2\pi$
and write $1-z=re^{i\beta}$ as above. Since $|\beta|<\pi/2$,
we have $\cos((1-\alpha)\beta)\ge\cos\beta>0$. Hence, for
$\lambda r^\alpha<1/2$,
\[
 \operatorname{Re}\frac{(1-z)^{\alpha-1}}{\Phi'(z)}
 =r^{\alpha-1}
 \frac{\cos((1-\alpha)\beta)-\lambda r^\alpha\cos\beta}{|\Phi'(z)|^2}>0 .
\]
As $\operatorname{Re}\Phi'>1/2$, the tangent angle
$\theta+\pi/2+\arg\Phi'(e^{i\theta})$ is continuous on $[0,2\pi]$
and increases by $2\pi$ over one turn. Its derivative on $(0,2\pi)$ is
\[
 \operatorname{Re}\left(1+\frac{z\Phi''(z)}{\Phi'(z)}\right)
 >1-\frac{\alpha\lambda r^\alpha}{1-\lambda r^\alpha}>1-\alpha ,
\]
where we used $z=1-(1-z)$ and $\Phi''(z)=\alpha\lambda(1-z)^{\alpha-1}$.
Thus the tangent angle is strictly increasing through a full turn,
including across $x_0$ by continuity. Projection onto any fixed line
has exactly one maximum and one minimum on the curve.
Consequently every tangent is a supporting line with a single point
of contact, so $\Omega$ is strictly convex.
Figure~\ref{fig:sharp-domain} shows how $\Phi$ maps the two marked radii
of $\D$ and fixes the boundary point $x_0$.
Both domains are drawn to the same scale for $\alpha=1/2$ and
$\lambda=1/3$. The dotted line is tangent to $\partial\Omega$ at $x_0$.

\SharpDomainFigure

To construct a stationary Euler flow of constant vorticity on this
domain, we seek a stream function $\psi$ satisfying $\Delta\psi=1$ in $\Omega$
and $\psi=0$ on $\partial\Omega$. Since $\Delta\Phi=0$ and
$D\Phi D\Phi^T=qI_2$, the chain rule yields
\[
 \Delta(\psi\circ\Phi)=q\,((\Delta\psi)\circ\Phi).
\]
Thus $W:=\psi\circ\Phi$ must solve the Dirichlet problem
\begin{equation}\label{lip:eq:disk-poisson}
 \Delta W=q\quad\text{in }\D,
 \qquad W=0\quad\text{on }\partial\D.
\end{equation}
It follows from \eqref{lip:eq:map-jacobian}--\eqref{lip:eq:bilip}
and the inverse derivative formula that
$\Phi^{-1}\in C^{1,\alpha}(\overline\Omega)$.
Since $q\in C^{0,\alpha}(\overline\D)$ is smooth in $\D$, Schauder
theory on the disk yields
$W\in C^{2,\alpha}(\overline\D)\cap C^\infty(\D)$.
Thus $\psi:=W\circ\Phi^{-1}$ belongs to
$C^{1,\alpha}(\overline\Omega)\cap C^\infty(\Omega)$ and vanishes
on $\partial\Omega$. Since $q>0$, we deduce from
\eqref{lip:eq:disk-poisson} that $\Delta\psi=1$ in $\Omega$.

The velocity is $u:=-\nabla^\perp\psi$, and the normalized pressure is
\begin{equation}\label{lip:eq:flow}
 p:=\psi-\frac12|u|^2
    -\frac1{|\Omega|}\int_\Omega\left(\psi-\frac12|u|^2\right)\dd x .
\end{equation}
Both fields are $\alpha$-H\"older continuous on $\overline\Omega$
and smooth in $\Omega$. By construction, $\diver u=0$,
$\curl u=\Delta\psi=1$, and $u\cdot\nu=0$ on $\partial\Omega$.
In particular,
\[
 (u\cdot\nabla)u
 =\nabla\left(\frac12|u|^2\right)
   +(\curl u)(-u_2,u_1)
 =\nabla\left(\frac12|u|^2\right)-\nabla\psi
 =-\nabla p.
\]
Thus the stationary fields satisfy \eqref{lip:momentum}.
Moreover, since $\psi\in H_0^1(\Omega)$, we can approximate $\psi$
in $H^1(\Omega)$ by functions in $C_c^\infty(\Omega)$ and integrate
by parts to obtain \eqref{lip:trace}. Hence $(u,p)$ satisfies
Definition~\ref{lip:def:weak-euler} on every finite time interval.

To determine the behavior of the pressure near $x_0$, we first show
that the velocity does not vanish there. For this purpose we estimate
the normal derivative of $W$ at $x_0$. Since
$1/4\leq q\leq9/4$, it follows from the maximum principle applied
to \eqref{lip:eq:disk-poisson} that
\[
 \frac9{16}(|x|^2-1)
 \leq W(x)
 \leq\frac1{16}(|x|^2-1).
\]
Since $W(x_0)=0$, the bounds at $x=(1-h,0)$ imply, after division
by $-h$ and passage to the limit as $h\downarrow0$, that
\begin{equation}\label{lip:eq:a-bound}
 \frac18\leq \partial_1W(x_0)\leq\frac98.
\end{equation}
The tangential derivative of $W$ vanishes on $\partial\D$.
Since $|\nabla W|^2=q\,|u\circ\Phi|^2$ by \eqref{lip:eq:map-scale},
$\Phi(x_0)=x_0$ and $q(x_0)=1$, we obtain
$|u(x_0)|=|\nabla W(x_0)|=\partial_1W(x_0)>0$.

On $\partial\Omega$, the sum $p+|u|^2/2$ is constant by
\eqref{lip:eq:flow}. Hence
\begin{equation}\label{lip:eq:p-boundary}
 p(\Phi(e^{i\theta}))-p(x_0)
 =\frac{|u(x_0)|^2}{2}-\frac{|\nabla W(e^{i\theta})|^2}{2q(e^{i\theta})}.
\end{equation}
Since $W\in C^{2,\alpha}(\overline\D)$, we have
$|\nabla W(e^{i\theta})|^2=|u(x_0)|^2+O(|\theta|)$.
As $|\theta|=o(|\theta|^\alpha)$, it remains to identify the term
of order $|\theta|^\alpha$ in $q(e^{i\theta})^{-1}$.

For $0<|\theta|<\pi$, the polar coordinates of $1-e^{i\theta}=re^{i\beta}$
satisfy
\[
 r=2|\sin(\theta/2)|,\qquad
 \beta=
 \begin{cases}
  \theta/2-\pi/2,&\theta>0,\\
  \theta/2+\pi/2,&\theta<0.
 \end{cases}
\]
Thus $r/|\theta|\to1$ and $\cos(\alpha\beta)\to\cos(\pi\alpha/2)$.
From \eqref{lip:eq:map-scale} we deduce
\[
 \frac{1}{q(e^{i\theta})}-1
 =\frac{2\lambda r^\alpha\cos(\alpha\beta)-\lambda^2r^{2\alpha}}
 {q(e^{i\theta})}
 =2\lambda\cos\left(\frac{\pi\alpha}{2}\right)
 |\theta|^\alpha+o(|\theta|^\alpha).
\]
Substitution into \eqref{lip:eq:p-boundary} yields
\begin{equation}\label{lip:eq:asymptotic}
 p(\Phi(e^{i\theta}))-p(x_0)
 =-\lambda |u(x_0)|^2\cos\left(\frac{\pi\alpha}{2}\right)
       |\theta|^\alpha+o(|\theta|^\alpha).
\end{equation}
The coefficient is nonzero by \eqref{lip:eq:a-bound} and
$\cos(\pi\alpha/2)>0$. Since $D\Phi(x_0)=I_2$,
$|\Phi(e^{i\theta})-x_0|/|\theta|\to1$. Hence for every $\alpha<\tau\leq1$,
\[
 \frac{|p(\Phi(e^{i\theta}))-p(x_0)|}
      {|\Phi(e^{i\theta})-x_0|^\tau}
 \longrightarrow\infty
 \qquad\text{as }\theta\to0,
\]
so $p\notin C^{0,\tau}(\overline\Omega)$.
Figure~\ref{fig:sharp-scale} compares $q(e^{i\theta})^{-1}-1$
(solid) with its leading term (dashed) for $\alpha=1/2$ and
$\lambda=1/3$.
\end{proof}
\end{example}

\SharpScaleFigure

\begin{remark}\label{lip:rem:upper-counterexample}
At every genuine vertex $v_j$ in Theorem~\ref{thm:main}, the velocity
vanishes for a.e.\ $t\in(0,T)$ by continuity and tangency to both
incident boundary pieces. In Example~\ref{lip:thm:example}, however,
the boundary is $C^{1,\alpha}$ and $|u(x_0)|>0$.
Consequently, the term of order $|\theta|^\alpha$ in
$q(e^{i\theta})^{-1}$ contributes to the boundary pressure through
\eqref{lip:eq:p-boundary}, as seen in \eqref{lip:eq:asymptotic}.
\end{remark}

\appendix
\refstepcounter{section}
\section*{Appendix}\label{app:proofs}
\subsection{Proofs of auxiliary results}\label{app:auxiliary-proofs}
We first construct the curves used in Proposition~\ref{prop:green-pole-difference}
to estimate differences of the Green function as the pole moves in a circular sector.

\begin{proof}[Proof of Lemma~\ref{lem:pole-curves}]
In polar coordinates let $x_i=(r_i,\theta_i)$, $i=1,2$, with
$0<\theta_i<\omega$ and, after relabeling if necessary, $r_1\leq r_2$.
We join $x_2$ to $(r_1,\theta_2)$ along
the radial segment and then to $x_1$ along the circular arc of radius
$r_1$ with angles between $\theta_1$ and $\theta_2$.
This curve $\gamma$ lies in $\Omega$ even for $\omega>\pi$, so we may
take $\rho_\Omega=1$.

By the law of cosines, the distance $\rho=|x_1-x_2|$ satisfies
\[
 \rho^2=(r_2-r_1)^2+4r_1r_2\sin^2\left(\frac{\theta_1-\theta_2}{2}\right).
\]
The ratio $\theta/\sin(\theta/2)$ is bounded for $0<\theta\leq\omega<2\pi$.
Consequently,
\begin{equation}\label{eq:pole-curve-segment-lengths}
 r_2-r_1\leq\rho,\qquad r_1|\theta_1-\theta_2|\leq C_\omega\rho.
\end{equation}
It follows that $\operatorname{length}(\gamma)\leq C_\Omega\rho$ and
$|z-\overline x|\leq\operatorname{length}(\gamma)+\rho/2$ for $z\in\gamma$,
which proves \eqref{eq:pole-curve-geometry}.

For $4\rho\leq\delta\leq1$, the only possible singularity of
$\W_1(\cdot,\delta)$ is at the origin. Since $|z|\geq r_1$ on $\gamma$,
we deduce from \eqref{eq:sector-green-weight} that
\[
 \int_\gamma\W_1(z,\delta)\dd s_z
 \leq \operatorname{length}(\gamma)\W_1(x_1,\delta)
 \leq C_\Omega\rho\bigl[\W_1(x_1,\delta)+\W_1(x_2,\delta)\bigr].
\]
It remains to bound this integral by $C_\Omega\delta$.
The constant term in $\W_1$ contributes at most $C_\Omega\rho$, which
suffices when $\kappa\geq1$. For $0<\kappa<1$, we integrate over the
segment and the arc separately to obtain
\[
 \int_\gamma\left(\frac{\delta}{|z|}\right)^{1-\kappa}\dd s_z
 =\delta^{1-\kappa}
 \left(\frac{r_2^\kappa-r_1^\kappa}{\kappa}
        +r_1^\kappa|\theta_1-\theta_2|\right).
\]
By \eqref{eq:pole-curve-segment-lengths},
\[
 r_2^\kappa-r_1^\kappa\leq(r_2-r_1)^\kappa\leq\rho^\kappa,\qquad
 r_1^\kappa|\theta_1-\theta_2|
 \leq \bigl(r_1|\theta_1-\theta_2|\bigr)^\kappa\omega^{1-\kappa}
 \leq C_\omega\rho^\kappa.
\]
Thus the singular term contributes at most
$C_\omega\delta^{1-\kappa}\rho^\kappa\leq C_\omega\delta$,
completing the proof of \eqref{eq:pole-curve-weighted}.
\end{proof}

We next prove the integral estimates used in Proposition~\ref{prop:vertex-rate}
to bound the weighted Hessian integrals near and away from a vertex.

\begin{proof}[Proof of Lemma~\ref{lem:weight-integrals}]
For $x_0\in\mathbb R^2$ and $0\leq r\leq1$, set
\[
 V_{x_0}(r):=\int_{\Omega\cap B_r(x_0)}\W_2(y,|y-x_0|)\dd y .
\]
If $\omega=\pi$ or $\kappa\geq2$, then $\W_2=1$ by
\eqref{eq:sector-green-weight} and $V_{x_0}(r)\leq\pi r^2$.
Otherwise, $\W_2(y,\delta)=1+(\delta/|y|)^{2-\kappa}$.
Since $|y|^{\kappa-2}$ is radially decreasing, we deduce from the
Hardy--Littlewood rearrangement inequality~\cite[Theorem~3.4]{LiebLoss2001} that
\begin{equation}\label{eq:single-corner-weight-integral}
 \int_{B_r(x_0)}|y|^{\kappa-2}\dd y
 \leq\int_{B_r(0)}|y|^{\kappa-2}\dd y
 =2\pi\int_0^r s^{\kappa-1}\dd s=\frac{2\pi}{\kappa}r^\kappa .
\end{equation}
As $|y-x_0|\leq r$ on $B_r(x_0)$, we obtain
\[
 V_{x_0}(r)\leq \pi r^2+r^{2-\kappa}
 \int_{B_r(x_0)}|y|^{\kappa-2}\dd y\leq C_\Omega r^2.
\]
This proves \eqref{eq:weight-mass} in all cases.

By polar integration about $x_0$, the function $V_{x_0}$ is absolutely
continuous. For $0<a<r\leq1$ and $b>0$, integration by parts yields
\[
\begin{aligned}
 &\int_{\Omega\cap\{a<|y-x_0|<r\}}
 |y-x_0|^{-b}\W_2(y,|y-x_0|)\dd y
 =\int_a^r s^{-b}V_{x_0}'(s)\dd s\\
 &\qquad =r^{-b}V_{x_0}(r)-a^{-b}V_{x_0}(a)
          +b\int_a^r s^{-b-1}V_{x_0}(s)\dd s .
\end{aligned}
\]
For $x_0=x\in\Omega$ and $b=2-\alpha$, the lower endpoint term is
$O(a^\alpha)$. By monotone convergence as $a\to0$,
\[
 \int_{\Omega\cap B_r(x)}|y-x|^{\alpha-2}\W_2(y,|y-x|)\dd y
 \leq C_\Omega\left(r^\alpha+2\int_0^r s^{\alpha-1}\dd s\right)
 \leq C_{\Omega,\alpha}r^\alpha,
\]
as claimed in \eqref{eq:pole-integral}. For $r=1$ and any $b>0$,
we can discard the nonpositive term $-a^{-b}V_{x_0}(a)$ and bound the
remaining terms by $C_\Omega(1+b\int_a^1 s^{1-b}\dd s)$.
This proves \eqref{eq:hardy-integral}.
\end{proof}

For $1/2<\alpha<1$, the following expansion is used in the proofs of
Lemma~\ref{lem:super-local-regularity} for sectors in Section~\ref{sec:sectors}
and Theorem~\ref{thm:main} for polygons in Section~\ref{sec:polygons}.
Once the lower modes vanish, we also bound the resonant coefficient uniformly in scale.

We use $H(t)$ and $U$ from Subsections~\ref{subsec:local-estimates}
and~\ref{subsec:corner-pressure}, respectively, and the local notation
introduced before Lemma~\ref{lem:super-local-regularity}.
After a translation and a rotation, the vertex $v$ is the origin and
the two sides lie on the rays $\theta=0$ and $\theta=\omega$.
As in Section~\ref{sec:sectors}, $\kappa=\pi/\omega$.

\begin{lemma}\label{lem:super-sector-expansion}
Let $\Omega$ be a bounded circular sector or the interior of a simple
polygon, with two straight sides meeting at a vertex $v$ of angle
$\omega\ne\pi$. Assume that $\Omega\cap B_{32r_0}(v)$ is a sector of
opening $\omega$ centered at $v$.
Suppose that $(u,p)$ is a weak solution of the Euler equations
\eqref{eq:euler} with the pressure normalized by \eqref{eq:pressure-normalization}
and that $u\in L^\infty((0,T);C^{0,\alpha}(\overline\Omega;\mathbb R^2))$
for some $1/2<\alpha<1$.

For a.e.\ $t\in(0,T)$ and every $j\ge0$, the pressure has the expansion
\begin{equation}\label{eq:super-sector-expansion}
p(t,x)=p(t,0)+\sum_{0<n\kappa<2\alpha}c_n(t)S_{n\kappa}(x)
       +b_j(t)S_{2\alpha}(x)+R_j(t,x),\qquad x\in A_j^*.
\end{equation}
For $0<n\kappa<2\alpha$, the coefficients satisfy $|c_n(t)|\leq CH(t)^2$.
The term $b_jS_{2\alpha}$ occurs only when $2\alpha=n\kappa$ for a positive integer
$n$, in which case $|b_j(t)|\le CH(t)^2(1+j)$. The remainder satisfies
\[
\|R_j(t)\|_{L^\infty(A_j^*)}
 +r_j\|\nabla R_j(t)\|_{L^\infty(A_j^*)}
 +r_j^{2\alpha}[\nabla R_j(t)]_{C^{0,2\alpha-1}(\overline{A_j^*})}
 \le CH(t)^2r_j^{2\alpha} .
\]
Here $C$ depends only on $\Omega$, $\alpha$ and $r_0$.
If $2\alpha=n\kappa$ and $c_m=0$ a.e.\ for every $0<m\kappa<2\alpha$, then
\[
 \sup_{j\ge0}\|b_j\|_{L^\infty(0,T)}\le C(\Omega,\alpha,r_0,T,U).
\]
\end{lemma}

\begin{proof}
\textit{Step 1. Construction of a particular solution.}
For a.e.\ $t$, the velocity is divergence free and tangent to the boundary.
Since the two tangents at the vertex are distinct, $u(t,0)=0$ and
$|u(t,x)|\le H(t)|x|^\alpha$. By the endpoint estimate in
Subsection~\ref{subsec:sector-proof} for sectors and
Subsection~\ref{subsec:polygon-proof} for polygons, $p(t,\cdot)$ has a
continuous representative with $\|p(t,\cdot)\|_{L^\infty(\Omega)}\le C_{\Omega,\alpha}H(t)^2$.

We fix such a time when the pressure identity holds. If $H(t)=0$, both
fields vanish. Otherwise, in Steps~1 and~2 we write $u,p$ for
$u(t,\cdot)/H(t),p(t,\cdot)/H(t)^2$. This preserves the spatial pressure
identity and ensures $|u(x)|\le |x|^\alpha$.
For a smooth $\phi$ with $\partial_\nu\phi=0$ on the boundary,
the sector identity \eqref{eq:transposed-pressure-equation} also holds on polygons.
Indeed, $-\Delta\phi$ has zero mean and
$\N(-\Delta\phi)=\phi-|\Omega|^{-1}\int_\Omega\phi\,\dd x$, so the identity follows
from \eqref{poly:eq:pressure-duality} in Proposition~\ref{poly:prop:pressure-identity}.

On the truncated sector we choose a stream function $\psi$ with
$u=\nabla^\perp\psi$ and $\psi(0)=0$. By tangency, $\psi$ vanishes
on both rays, and
$|\psi(x)|\le C|x|^{1+\alpha}$ by integration along radial segments.
We extend $\psi$ across each ray by odd reflection in a narrow exterior
angular interval, multiplying the reflections by smooth angular cutoffs
equal to one near the respective rays and zero before the intervals
meet. After extending by zero on the rest of the exterior, we apply
a radial cutoff equal to one for $r\le16r_0$ and zero for $r\ge 24r_0$.
The first derivatives agree across each ray since the tangential derivative
of $\psi$ vanishes there. On $a<r<2a$, the rescaled functions
$a^{-1-\alpha}\psi(a\,\cdot)$ have uniformly bounded $C^{1,\alpha}$
norm on $\{1<|y|<2,\ 0<\theta<\omega\}$. After reflection and
angular cutoff, this bound holds on the full annulus $\{1<|y|<2\}$.
After rescaling, the $C^{0,\alpha}$ seminorm of the extended gradient
is uniformly bounded on annuli of the form $a<r<2a$.
For $|x|\ge2|y|$, the extended gradient satisfies
$|\nabla\psi(x)-\nabla\psi(y)|\le C(|x|^\alpha+|y|^\alpha)
\le C|x-y|^\alpha$ since $|x-y|\ge|x|/2$.
Thus $\widetilde u=\nabla^\perp\psi$ is divergence free, agrees with
$u$ in $\Omega\cap B_{16r_0}(0)$, and is supported in $\overline{B_{24r_0}(0)}$ with
$\|\widetilde u\|_{C^{0,\alpha}(\mathbb R^2)}\le C$.

By the whole-space estimate of De Rosa, Latocca and Stefani~\cite[Section~4.2,
Eq.~(4.4)]{DLS2023} (see Lemma~\ref{app:lem:plane-disk-pressure}),
the solution vanishing at infinity of
$-\Delta q=\sum_{i,k=1}^2\partial_i\partial_k(\widetilde u_i\widetilde u_k)$
satisfies $\|q\|_{C^{1,2\alpha-1}(\mathbb R^2)}
\le C\|\widetilde u\|_{C^{0,\alpha}(\mathbb R^2)}^2$.
Since $1<2\alpha<2$, we subtract the first-order Taylor polynomial
at the vertex. The particular solution $Q(x):=q(x)-q(0)-\nabla q(0)\cdot x$
then satisfies
\[
 |Q(x)|\le C|x|^{2\alpha},\qquad
 |\nabla Q(x)|\le C|x|^{2\alpha-1},\qquad
 [\nabla Q]_{C^{0,2\alpha-1}(\mathbb R^2)}\le C .
\]
Thus $p-Q$ is harmonic in the sector for $r<16r_0$.
We next determine its Neumann data on the two rays.

Let $B$ be a disk centered on either open straight side and small
enough to meet no other part of the boundary. We extend $p$ and the
tangential component of $u$ evenly across the side, and the normal
component of $u$ oddly. For each $\phi\in C_c^\infty(B)$, the sum of
$\phi$ and its reflection has zero normal derivative on the side.
Hence the reflected fields satisfy the interior pressure equation
throughout $B$ by the pressure identity. The reflected velocity
belongs to $C^{0,\alpha}(\overline B;\mathbb R^2)$ and is divergence
free by tangency. To extend the velocity to the plane while preserving
zero divergence, we multiply its stream function by a smooth cutoff
supported in $B$ and equal to one on a smaller disk.
By the whole-space estimate, the pressure of this extended velocity is $C^{1,2\alpha-1}$.
On the smaller disk, this pressure and the even extension of $p$ solve
the same Poisson equation, so their difference is harmonic. The even extension of $p$ is therefore
$C^{1,2\alpha-1}$ across the side and has zero normal derivative there. In particular,
$\partial_\nu(p-Q)=-\partial_\nu Q$ on both rays away from the origin.

\smallskip
\noindent\textit{Step 2. Expansion near the vertex.}
In the variable $\xi:=\log(12r_0/r)$, the harmonic equation becomes
$(p-Q)_{\xi\xi}+(p-Q)_{\theta\theta}=0$. Let $a_0(\xi)$ denote the angular
average of $p-Q$ and, for $n\ge1$, set
\[
 a_n(\xi):=\frac2\omega\int_0^\omega (p-Q)(r,\theta)\cos(n\kappa\theta)\dd\theta .
\]
To determine the contribution from the two sides, we project the
equation onto $\cos(n\kappa\theta)$ in the sense of distributions in
$\xi$. Since $p-Q$ is $C^{1,2\alpha-1}$ up to the open sides, the boundary
terms from integration by parts in $\theta$ on
$(\varepsilon,\omega-\varepsilon)$ converge as $\varepsilon\to0$.
Using $\partial_\nu(p-Q)=-\partial_\nu Q$ on the rays, we obtain for $n\ge1$
\[
 a_n''-(n\kappa)^2a_n=f_n,\qquad
 f_n(\xi)=\frac{2r}{\omega}
 \bigl(\partial_\nu Q(r,0)+(-1)^n\partial_\nu Q(r,\omega)\bigr).
\]
For $n=0$ the same formula holds with $1/\omega$ in place of $2/\omega$.
The gradient bound on $Q$ shows that each $f_n$ is continuous and
$|f_n(\xi)|\le Ce^{-2\alpha\xi}$ uniformly in $n$. Thus the equations hold
classically. The cosine coefficients $a_n$ are bounded since $p$ and $Q$ are bounded.

The derivative $a_0'$ has a limit at infinity because $a_0''=f_0$ is
integrable, and this limit must vanish by boundedness of $a_0$.
Since $p$ is continuous and $Q(0)=0$, we have $a_0(\xi)\to p(0)$. Thus
\[
 a_0(\xi)-p(0)=\int_\xi^\infty(v-\xi)f_0(v)\dd v=O(e^{-2\alpha\xi}).
\]
For $\lambda=n\kappa>0$, the bounded solution satisfies
\[
a_n'(\xi)+\lambda a_n(\xi)
  =-\int_\xi^\infty e^{-\lambda(v-\xi)}f_n(v)\dd v .
\]
Boundedness of $a_n$ excludes an $e^{\lambda\xi}$ term. The integral is bounded by $Ce^{-2\alpha\xi}/(2\alpha+\lambda)$.

We compare $e^{-\lambda\xi}$ with $e^{-2\alpha\xi}$.
If $\lambda<2\alpha$, then $(e^{\lambda\xi}a_n)'$ is integrable at infinity.
Thus $a_n(\xi)=c_n r^\lambda+O(r^{2\alpha})$ with $|c_n|\le C$, and
$Q=O(r^{2\alpha})$ gives
\[
 c_n=(12r_0)^{-\lambda}\lim_{\xi\to\infty}e^{\lambda\xi}a_n(\xi)
 =\lim_{r\downarrow0}\frac{2}{\omega r^\lambda}
  \int_0^\omega p(r,\theta)\cos(\lambda\theta)\dd\theta .
\]
For $\lambda>2\alpha$, integration from the initial point $\xi=0$ yields
\[
|a_n(\xi)|\le |a_n(0)|e^{-\lambda\xi}
                 +\frac{Ce^{-2\alpha\xi}}{\lambda^2-4\alpha^2}.
\]
For $r\le8r_0$, the sum of these bounds over $n\kappa>2\alpha$ is $O(r^{2\alpha})$.
Indeed, $|a_n(0)|\le C$, the series $\sum_{n\kappa>2\alpha}((n\kappa)^2-4\alpha^2)^{-1}$
converges and
$e^{-n\kappa\xi}\le (r/(12r_0))^{2\alpha}(2/3)^{n\kappa-2\alpha}$.

In the remaining case $\lambda=2\alpha$, we write $a_n=r^{2\alpha} b(\xi)$.
Since $a_n'+2\alpha a_n=r^{2\alpha} b'$, the integral bound implies $|b'(\xi)|\le C$.
Consequently, $b_j:=b(\log(12r_0/r_j))$ satisfies
$|b_j|\le C(1+j)$, and on $r_j/4<r<8r_j$,
$r^{2\alpha}|b(\xi)-b_j|\le Cr^{2\alpha}|\log(r_j/r)|\le Cr_j^{2\alpha}$.
For each such $r$, the cosine series converges absolutely to $(p-Q)(r,\cdot)$.
Spatial averages recover $p$ pointwise, so each $c_n$ is measurable in time.
Since $\widetilde u$ is jointly measurable, the double Riesz transforms
yield a measurable map $t\mapsto q$ in $L^2(\mathbb R^2)$. Spatial averaging
and difference quotients then give measurability of $b_j$.

On the larger annulus $r_j/4<r<8r_j$, we define $R_j$ by subtracting
from $p$ the constant and the modes in \eqref{eq:super-sector-expansion}.
The same subtraction from $p-Q$ leaves a harmonic function $R_j-Q$
with normal derivative $-\partial_\nu Q$ on the rays. By the bounds
on the cosine coefficients, $|R_j-Q|\le Cr_j^{2\alpha}$ there.
On each side, the normal derivative of $r_j^{-2\alpha}(R_j-Q)(r_j y)$
is $-r_j^{1-2\alpha}\partial_\nu Q(r_j y)$. Since
$|\nabla Q(x)|\le C|x|^{2\alpha-1}$, this derivative is uniformly bounded
for $1/4<|y|<8$. Its $(2\alpha-1)$-H\"older seminorm is bounded by
$[\nabla Q]_{C^{0,2\alpha-1}(\mathbb R^2)}$ since the powers of $r_j$ cancel.
By interior Schauder estimates and local Neumann estimates along the two rays,
\[
 \big\|r_j^{-2\alpha}(R_j-Q)(r_j\,\cdot)\big\|_
 {C^{1,2\alpha-1}(\overline{r_j^{-1} A_j^*})}\le C .
\]
The constant is independent of $j$ since $\overline{r_j^{-1} A_j^*}$ admits a fixed finite cover
by interior balls and half-balls meeting one ray each, all contained in $1/4<|y|<8$.
The estimate for $R_j$ follows by scaling back
and adding $Q$. After restoring the factor $H(t)^2$, we have $|c_n(t)|\le CH(t)^2$
for $0<n\kappa<2\alpha$ and, in the resonant case,
\[
 |b_j(t)|\le CH(t)^2(1+j),\qquad
 |b_j(t)-b_k(t)|\le CH(t)^2|j-k|.
\]
The spatial argument controls the change between successive annuli
but still allows the coefficient to grow linearly in $j$.

\smallskip
\noindent\textit{Step 3. Estimate of the resonant coefficient.}
Suppose that $2\alpha=n\kappa$ for a positive integer $n$ and that $c_m=0$
a.e.\ for every $0<m\kappa<2\alpha$. The momentum equation controls the average
of $b_j$ over a short time interval. To compare $b_j(t)$ with this
average, we first express the coefficient up to a bounded error as
an integral of $u\otimes u$ against the Hessian of a truncated harmonic
function.

Let $A_j:=\{x\in\Omega:r_j<|x|<2r_j\}$.
We choose a smooth function $\zeta$ on $[0,\infty)$ equal to zero on
$[0,1]$ and to one on $[2,\infty)$, and a smooth radial cutoff $a$
equal to one on $[0,2r_0]$ and to zero on $[4r_0,\infty)$.
Set
\[
\Phi_j(r,\theta):=a(r)\zeta(r/r_j)r^{-2\alpha}\cos(2\alpha\theta),
\qquad \mathcal J_j(t):=\int_\Omega (u\otimes u)(t,x):D^2\Phi_j(x)\,\dd x .
\]
The normal derivative of $\Phi_j$ vanishes on both sides.
On $A_j$, the Laplacian in polar coordinates reads
\[
 \Delta\Phi_j=r^{-2\alpha}\cos(2\alpha\theta)
 \left(\frac{\zeta''(r/r_j)}{r_j^2}
       +(1-4\alpha)\frac{\zeta'(r/r_j)}{rr_j}\right).
\]
Outside $A_j$, the Laplacian is supported in $2r_0\le r\le4r_0$
and is independent of $j$. Integrating first in $\theta$ and then in $\sigma=r/r_j$, we obtain
\[
 \int_{A_j}S_{2\alpha}\,\Delta\Phi_j\,\dd x
 =\frac{\omega}{2}\int_1^2
 \bigl(\sigma\zeta''(\sigma)+(1-4\alpha)\zeta'(\sigma)\bigr)\,\dd\sigma
 =-2\alpha\omega .
\]
Since $\partial_\nu\Phi_j=0$, it follows from \eqref{eq:transposed-pressure-equation} that
$\mathcal J_j(t)=-\int_\Omega p(t,x)\,\Delta\Phi_j(x)\,\dd x$.
On $A_j$, the constant $p(t,0)$ drops out by angular integration.
The contribution of $R_j$ is at most $CH(t)^2$ since
$|\Delta\Phi_j|\le Cr_j^{-2\alpha-2}$ and $\|R_j(t,\cdot)\|_{L^\infty(A_j)}\le CH(t)^2r_j^{2\alpha}$.
On the fixed outer annulus we use $\|p(t,\cdot)\|_{L^\infty(\Omega)}\le CH(t)^2$.
Consequently,
\begin{equation}\label{eq:super-moment-coefficient}
|\mathcal J_j(t)-2\alpha\omega b_j(t)|\le C H(t)^2 .
\end{equation}

We now compare $b_j(t)$ with its time average as in the proof of
Proposition~\ref{prop:sector-resonance}.
The case $U=0$ is immediate, so suppose $U>0$.
On a common set $E\subset(0,T)$ of full measure,
the integrated momentum identity \eqref{eq:res-momentum} holds for
all smooth tangent tests, $H(t)\le U$, and the expansion holds for
every $j$ with all lower coefficients equal to zero.
The test field $V_{2\alpha}(x/r_j)$ from \eqref{eq:angular-test}
isolates the mode of degree $2\alpha$. Indeed, by \eqref{eq:euler-detecting-test},
\[
 \int_\Omega p(\tau,x)\operatorname{div}_x[V_{2\alpha}(x/r_j)]\dd x
 =r_j^{1+2\alpha}\big(J_{2\alpha} b_j(\tau)+O(U^2)\big),\qquad J_{2\alpha}>0 .
\]
The time increment of the velocity pairing is $O(Ur_j^{2+\alpha})$,
and the convection term is $O(U^2r_j^{1+2\alpha})$ at each time. Thus
for $t,b\in E$,
\begin{equation}\label{eq:super-time-average}
 \left|\int_t^b b_j(\tau)\dd\tau\right|
 \le C\big(Ur_j^{1-\alpha}+U^2|b-t|\big).
\end{equation}

For $r_j^{1-\alpha}\le UT/2$, we choose a one-sided interval
$I\subset(0,T)$ with endpoint $t$ and length $|I|=r_j^{1-\alpha}/U$.
This balances the two terms on the right when $|b-t|=|I|$.
For $\ell=2^m r_j$ with $0\le m<j$, we use the expansion on
$A_{j-m}^*$ and replace $b_{j-m}$ by $b_j$ at a cost of at most
$CU^2m$ in the coefficient. By \eqref{eq:super-time-average} and
continuity up to the inner circle of the annulus, we obtain
\[
 \left|\int_t^b(p(\tau,w)-p(\tau,0))\dd\tau\right|
 \le CU^2|I|\,\ell^{2\alpha}(1+m),
 \quad \ell/2\le |w|\le 3\ell,\quad b\in I\cap E.
\]
For $\ell\le |y|<2\ell$ and $0<\delta\le1$, choose a smooth mollifier
$\eta$ of mass one supported in a disk of radius $c\delta\ell$
contained in $\Omega\cap B_{\delta\ell/2}(y)$, with
$\|\nabla\eta\|_{L^1(\Omega)}\le C/(\delta\ell)$.
We test \eqref{eq:res-momentum} with $X=\eta e_i$.
Since $\int_\Omega\partial_i\eta\dd w=0$, we may subtract $p(\tau,0)$
from the pressure. Integrating the pressure difference in time before
taking absolute values, we obtain from the preceding estimate a bound
of $CU^2|I|\,\ell^{2\alpha-1}(1+m)/\delta$ for the pressure term.
On the support of $\eta$, $|u(\tau,w)|\le CU\ell^\alpha$, so the
convection term is bounded by $CU^2|I|\,\ell^{2\alpha-1}/\delta$.
Replacing the velocity averages at $t$ and $b$ by the values at $y$
costs at most $CU(\delta\ell)^\alpha$. Since $U|I|=r_j^{1-\alpha}$
and $\ell=2^m r_j$, we conclude that
\[
\begin{aligned}
 |u(b,y)-u(t,y)|
 &\le CU(\delta\ell)^\alpha
       +CU^2|I|\,\ell^{2\alpha-1}(1+m)/\delta\\
 &\le CU\ell^\alpha
 \left(\delta^\alpha+(1+m)2^{-m(1-\alpha)}/\delta\right).
\end{aligned}
\]
Taking $\delta=2^{-m(1-\alpha)/2}$ and using
$|u(b,y)|+|u(t,y)|\le CU\ell^\alpha$, we obtain
\[
 |(u\otimes u)(b,y)-(u\otimes u)(t,y)|
 \le CU^2\ell^{2\alpha}(1+m)2^{-m\alpha(1-\alpha)/2},
 \qquad \ell\le|y|<2\ell .
\]
The $L^1$ norm of $D^2\Phi_j$ on this annulus is at most $C\ell^{-2\alpha}$,
including the transition at $r_j$. Thus $\ell^{2\alpha}$ cancels and the errors
are summable in $m$. On $r_0\le r\le4r_0$ the same norm is uniformly
bounded. Hence $|\mathcal J_j(b)-\mathcal J_j(t)|\le CU^2$, and by
\eqref{eq:super-moment-coefficient}, $|b_j(b)-b_j(t)|\le CU^2$ for all
$b\in I\cap E$. For any such $b$ with $|b-t|\ge |I|/2$, we deduce from \eqref{eq:super-time-average}
that
\[
 |b-t|\,|b_j(t)|
 \le \left|\int_t^b b_j(\tau)\dd\tau\right|
      +\int_I |b_j(\tau)-b_j(t)|\dd\tau
 \le CU^2|I| .
\]
Thus $|b_j(t)|\le CU^2$ whenever $r_j^{1-\alpha}/U\le T/2$.
For the finitely many remaining indices, the bound $CU^2(1+j)$ from
Step~2 suffices. This proves the uniform estimate.
\end{proof}

\subsection{Pressure under weaker assumptions}\label{app:time-relaxation}
We first construct the unique zero-mean pressure from the velocity alone
and then relax the time integrability assumption in Theorems~\ref{thm:main}
and~\ref{lip:thm:main}. In this subsection we write
\[
 H_\alpha(t):=\|u(t,\cdot)\|_{C^{0,\alpha}(\overline\Omega)}.
\]

\begin{proposition}\label{prop:pressure-recovery}
Let $\Omega\subset\mathbb R^2$ be a bounded connected Lipschitz domain.
Suppose that $u\in L^\infty((0,T);L^2(\Omega;\mathbb R^2))$ is jointly
measurable and that $H_\alpha\in L^2_{\mathrm{loc}}(0,T)$ for some $0<\alpha<1$.
Assume that, for a.e.\ $t$,
\[
 \int_\Omega u(t,x)\cdot\nabla q(x)\,\dd x=0
 \qquad\text{for every }q\in H^1(\Omega),
\]
and that
\[
 \int_0^T\!\!\int_\Omega
 \bigl(u\cdot\partial_t\varphi+(u\otimes u):\nabla\varphi\bigr)
 \,\dd x\dd t=0
\]
for every divergence-free $\varphi\in C_c^\infty((0,T)\times\Omega;\mathbb R^2)$.
Then there exists a unique $p\in L^1_{\mathrm{loc}}((0,T);L^1(\Omega))$
of zero spatial mean for a.e.\ $t$ such that $(u,p)$ satisfies the full
Euler momentum equation in distributions. Moreover,
\[
 p(t,\cdot)=p_{u(t)\otimes u(t)},\qquad
 \|p(t,\cdot)\|_{C^{0,\min\{\alpha,1/2\}}(\overline\Omega)}
 \le C_{\Omega,\alpha} H_\alpha(t)^2\qquad\text{for a.e. }t.
\]
Here $p_F$ denotes the mean-zero solution of
$\int_\Omega p_F f\,\dd x=\Lambda(F,f)$ for all $f\in\Ccz(\Omega)$.
On a circular sector or the interior of a simple polygon, the momentum
identity also holds for smooth test fields tangent to the boundary
and compactly supported in time.
\end{proposition}

\begin{proof}
For a.e.\ $t$, we define $p(t):=p_{u(t)\otimes u(t)}$ by
Proposition~\ref{lip:prop:classical} at exponent $\min\{\alpha,1/2\}$.
The stated estimate follows from $\|(u\otimes u)(t)\|_{C^{0,\alpha}(\overline\Omega)}\le CH_\alpha(t)^2$
and the H\"older embedding.
To interchange the pressure operator and time integration, we first
establish strong measurability in the weaker H\"older space $C^{0,\alpha/2}$.
By Lemma~\ref{lip:lem:approximation}, the pairing $\Lambda$ is
linear in the tensor and independent of the smoothing.
Since $\alpha/2<\min\{\alpha,1/2\}$, uniqueness ensures that the
pressure operators at these two exponents agree on
$C^{0,\min\{\alpha,1/2\}}$.

On a countable dense subset of $\Omega$, point values of $(u\otimes u)(t)$ are
measurable as limits of spatial averages and determine the $C^{0,\alpha/2}$
distance to any fixed field. Moreover, the range is essentially separable
since bounded sets in $C^{0,\alpha}$ are relatively compact in $C^{0,\alpha/2}$
by uniform compactness and interpolation. Thus $u\otimes u$ is strongly measurable
in $C^{0,\alpha/2}$ with $\|(u\otimes u)(t)\|_{C^{0,\alpha/2}(\overline\Omega)}\le CH_\alpha(t)^2$.
In particular, $p\in L^1_{\mathrm{loc}}((0,T);L^1(\Omega))$ and, for
$\eta\in C_c^\infty(0,T)$,
\[
 F_\eta:=\int_0^T\eta(t)\bigl(u(t)\otimes u(t)\bigr)\,\dd t,\qquad
 \int_0^T\eta(t)p(t)\,\dd t=p_{F_\eta}
 \quad\text{in } C^{0,\alpha/2}.
\]
Hence $\int_\Omega p_{F_\eta}f\,\dd x=\Lambda(F_\eta,f)$ for every
$f\in\Ccz(\Omega)$.

For an arbitrary $X\in C_c^\infty(\Omega;\mathbb R^2)$,
Lemma~\ref{lip:lem:approximation} applied to $-\diver X\in\Ccz(\Omega)$
provides $\varphi_\varepsilon\in C_c^\infty(\Omega;\mathbb R^2)$ such that
\[
 \diver\varphi_\varepsilon=\diver X,\qquad
 \varphi_\varepsilon\longrightarrow\nabla\N(-\diver X)
 \quad\text{in }L^2(\Omega;\mathbb R^2).
\]
Thus $\eta(X-\varphi_\varepsilon)$ is an admissible divergence-free
test field. For $V_\eta:=\int_0^T\eta'(t)u(t,\cdot)\,\dd t$,
orthogonality to gradients implies
\[
 \int_\Omega V_\eta\cdot\varphi_\varepsilon\,\dd x
 \longrightarrow\int_\Omega V_\eta\cdot\nabla\N(-\diver X)\,\dd x=0.
\]
It follows from the velocity formulation and \eqref{lip:eq:weighted-limit} that
\[
 \int_\Omega (V_\eta\cdot X+F_\eta:\nabla X)\,\dd x
 =\lim_{\varepsilon\to0}\int_\Omega F_\eta:\nabla\varphi_\varepsilon\,\dd x
 =\Lambda(F_\eta,-\diver X).
\]
The identity for $p_{F_\eta}$ therefore yields
\[
 \int_\Omega\bigl(V_\eta\cdot X+F_\eta:\nabla X
                 +p_{F_\eta}\diver X\bigr)\dd x=0 .
\]
By density of finite sums of product tests, the full momentum identity
holds in distributions. On sectors and polygons it extends to smooth tangent
fields by Remark~\ref{lip:rem:weak-formulations}. Two such pressures have
the same spatial gradient, so they coincide by connectedness and the
zero-mean condition.
\end{proof}

We now show that local square integrability in time of the spatial
H\"older norm suffices for the pressure estimates.

\begin{proposition}\label{prop:time-relaxation}
Let $(u,p)$ be a weak solution of the Euler equations on a bounded
connected Lipschitz domain $\Omega\subset\mathbb R^2$, with
$\int_\Omega p(t,x)\,\dd x=0$ for a.e.\ $t\in(0,T)$. Suppose that
\[
 u\in L^\infty((0,T);L^2(\Omega;\mathbb R^2)),\qquad
 H_\alpha\in L^2_{\mathrm{loc}}(0,T)
\]
for some $0<\alpha<1$. Then $p(t,\cdot)\in C^{0,\alpha}(\overline\Omega)$
for a.e.\ $t\in(0,T)$. If $\Omega$ is a circular sector or the interior
of a simple polygon, then for a.e.\ $t\in(0,T)$,
\[
 p(t,\cdot)\in
 \begin{cases}
 C^{0,2\alpha}(\overline\Omega), & 0<\alpha<1/2,\\
 C_*^1(\overline\Omega), & \alpha=1/2,\\
 C^{1,2\alpha-1}(\overline\Omega), & 1/2<\alpha<1.
 \end{cases}
\]
The estimates in Theorems~\ref{thm:main} and~\ref{lip:thm:main}
remain valid with the following modification. For every compact
interval $I\subset(0,T)$ of positive length and a.e.\ $t\in I$,
we replace $C\bigl(\Omega,\alpha,T,\|H_\alpha\|_{L^\infty(0,T)}\bigr)$ by $C(\Omega,\alpha,|I|,M)$,
where $M=M(t,I)$ is defined by
\begin{equation}\label{eq:l2-average}
 M^2:=\sup_{\substack{t\in J\subset I\\ |J|>0}}
 \frac{1}{|J|}\int_J H_\alpha(\tau)^2\dd\tau
\end{equation}
and $J$ ranges over subintervals of $I$ containing $t$.
\end{proposition}

\begin{proof}
By Remark~\ref{lip:rem:weak-formulations},
Definition~\ref{lip:def:weak-euler} applies also to sectors and polygons.
Since \eqref{lip:trace} extends to $H^1(\Omega)$ by density and the pressure
term vanishes on interior divergence-free tests, we deduce from
Proposition~\ref{prop:pressure-recovery} and uniqueness that, for a.e.~$t$,
\begin{equation}\label{eq:l2-initial-bound}
 p(t)=p_{u(t)\otimes u(t)},\qquad
 \|p(t)\|_{C^{0,\min\{\alpha,1/2\}}(\overline\Omega)}\le C H_\alpha(t)^2.
\end{equation}
Here we apply Proposition~\ref{lip:prop:classical} with exponent $\min\{\alpha,1/2\}$.

On a compact interval $I\subset(0,T)$ of positive length, the pairings
of $u$ with interior test fields have absolutely continuous representatives
since $u\otimes u,p\in L^1(I;L^1(\Omega))$.
In each admissible class of test fields, we choose a countable family
dense in that class with respect to the $C^1(\overline\Omega)$ norm.
As in the proof of Theorem~\ref{lip:thm:main}, this ensures that \eqref{lip:eq:integrated-momentum}
holds for all interior test fields and all $t,b$ in a common full-measure
set $E\subset I$, with the integral oriented from $t$ to $b$.
On sectors and polygons, the same argument applies to
smooth tangent fields by Remark~\ref{lip:rem:weak-formulations}, so
\eqref{eq:res-momentum} holds as well. We restrict $E$ to times
when \eqref{eq:l2-initial-bound} holds and $u(t),p(t)$ are continuous.
Their point values are measurable in time as limits of spatial averages.

At every Lebesgue point $t\in E\cap I^\circ$ of $H_\alpha^2$, the averages in
\eqref{eq:l2-average} tend to $H_\alpha(t)^2$ as $|J|\to0$. Since $H_\alpha^2\in L^1(I)$,
it follows that $H_\alpha(t)\le M<\infty$. In particular,
$\int_J H_\alpha^2\dd\tau\le |J|M^2$ for every interval $J\subset I$ containing $t$,
even when $H_\alpha$ is unbounded near $t$. If $M=0$, then $p(t)=0$ by
\eqref{eq:l2-initial-bound}.

\smallskip
\noindent\emph{General Lipschitz domains.}
For $\alpha\le1/2$ the assertion follows from \eqref{eq:l2-initial-bound}.
Suppose $\alpha>1/2$ and fix such a Lebesgue point $t$ with $M>0$.
We compare the spatial oscillation of the pressure at time $t$ with
the root mean square change in velocity over a short interval. Set
\[
 \operatorname{osc}_r f:=\sup_{\substack{x,z\in\overline\Omega\\|x-z|\le r}}
 |f(x)-f(z)|,\qquad P(r):=M^{-2}\operatorname{osc}_r p(t).
\]
For $0<r<M|I|/2$, fix an interval $K\subset I$ with endpoint $t$
and length $|K|=r/M$ and set
\[
 w(b):=\|u(b)-u(t)\|_{L^\infty(\Omega)},\qquad
 D(r):=\frac1M\left(\frac1{|K|}\int_K w(b)^2\dd b\right)^{1/2}.
\]
Here $w$ is defined on $K\cap E$ and extended by zero to $K$. For $b\in K\cap E$, the $L^\infty(\Omega)$ and $C^{0,\alpha}(\overline\Omega)$ norms of $(u\otimes u)(b)-(u\otimes u)(t)$ are bounded
by $(H_\alpha(b)+H_\alpha(t))w(b)$ and $C(H_\alpha(b)+H_\alpha(t))^2$, respectively.
By interpolation between $L^\infty(\Omega)$ and $C^{0,\alpha}(\overline\Omega)$,
it follows from Proposition~\ref{lip:prop:classical} at exponent $1/2$ that
\[
 \|p(b)-p(t)\|_{C^{0,1/2}(\overline\Omega)}
 \le C(H_\alpha(b)+H_\alpha(t))^{1+1/(2\alpha)}w(b)^{1-1/(2\alpha)}.
\]
Since the two exponents on the right sum to two, we deduce from
H\"older's inequality in time and \eqref{eq:l2-average} that
\begin{equation}\label{eq:l2-time-difference}
 \frac1{|K|}\int_K\operatorname{osc}_\rho(p(b)-p(t))\dd b
 \le CM^2\rho^{1/2}D(r)^{1-1/(2\alpha)}.
\end{equation}

For $x\in\overline\Omega$ and $0<\rho<r_0(\Omega)$, we test
\eqref{lip:eq:integrated-momentum} with a smooth unit-mass mollifier times a
coordinate vector in a ball of radius $c_\Omega\rho$ contained in
$\Omega\cap B_\rho(x)$. At the two times the error in replacing the
averages by the point values is at most $(H_\alpha(b)+M)\rho^\alpha$.
The gradient of the mollifier has $L^1(\Omega)$ norm at most $C/\rho$.
Since the derivatives of the mollifier have integral zero, we may subtract
$(u\otimes u)(\tau,x)$ and $p(\tau,x)$ inside the integral. The bound is uniform
in $x$, so
\[
 w(b)\le C(H_\alpha(b)+M)\rho^\alpha+
 \frac C\rho\int_K\big(H_\alpha(\tau)^2\rho^\alpha+
                  \operatorname{osc}_\rho p(\tau)\big)\dd\tau,
 \qquad b\in K\cap E.
\]
By \eqref{eq:l2-time-difference}, the average of
$\operatorname{osc}_\rho p(\tau)$ over $K$ is at most
$M^2P(\rho)+CM^2\rho^{1/2}D(r)^{1-1/(2\alpha)}$.
Since $|K|M=r$, it follows on taking the quadratic mean of the bound
for $w(b)$ over $K$ and dividing by $M$ that
\[
 D(r)\le C\rho^\alpha+C\frac r\rho
       \big(\rho^\alpha+P(\rho)+\rho^{1/2}D(r)^{1-1/(2\alpha)}\big).
\]
By Young's inequality,
$\rho^{1/2}D(r)^{1-1/(2\alpha)}\le\rho^\alpha+D(r)$.
For $\rho=Lr<r_0$ and $L$ large enough, the term in $D(r)$ on the
right can be absorbed into the left-hand side. This proves the
analogue of \eqref{lip:eq:velocity-increment},
\[
 D(r)\le C(Lr)^\alpha+\frac CL P(Lr),
\]
where $C$ is independent of $L$ and $r$.

To estimate $P(r)$ in terms of $D(r)$, we choose $b\in K\cap E$
with $|b-t|\ge |K|/2$ and $w(b)\le2MD(r)$. This is possible since
the set where the latter inequality fails has measure at most $|K|/4$.
Bars denote time averages between $t$ and $b$, taken pointwise in space.
The interval contains $t$, so by \eqref{lip:eq:integrated-momentum}
and \eqref{eq:l2-average},
\[
 \nabla\overline p=-\diver\overline{u\otimes u}-\frac{u(b)-u(t)}{b-t},
 \qquad \|\overline{u\otimes u}\|_{C^{0,\alpha}(\overline\Omega)}\le CM^2 .
\]
As in the proof of Theorem~\ref{lip:thm:main}, we average $\overline p$
over balls shifted into $\Omega$ at scale $\ell$. The oscillation of
$\overline{u\otimes u}$ on each ball is at most $CM^2\ell^\alpha$, and the velocity
quotient is bounded by $4MD(r)/|K|$. Thus the spatial and scale derivatives
of the averages are bounded by $C(M^2\ell^{\alpha-1}+MD(r)/|K|)$.
Integration in scale from $0$ to $r$ at both points and then along
the segment joining them at scale $r$ yields
\[
 \operatorname{osc}_r\overline p\le C(M^2r^\alpha+rMD(r)/|K|).
\]
Here the limit at scale zero follows from continuity of $\overline p$
by \eqref{eq:l2-initial-bound}.
Since $|K|/|b-t|\le2$, we deduce from \eqref{eq:l2-time-difference}
with $\rho=r$ the analogue of \eqref{lip:eq:pressure-oscillation},
\[
 P(r)\le C\big(r^\alpha+D(r)+r^{1/2}D(r)^{1-1/(2\alpha)}\big)
 \le C\big(r^\alpha+D(r)\big).
\]
Substitution of the bound for $D(r)$ yields
\[
 \frac{P(r)}{r^\alpha}\le C(1+L^\alpha)
          +CL^{\alpha-1}\frac{P(Lr)}{(Lr)^\alpha}.
\]
Since $\alpha<1$, we can fix $L$ so that $CL^{\alpha-1}\le1/2$.
For $r\ge\min\{r_0/L,M|I|/2\}$,
it follows from \eqref{eq:l2-initial-bound} and $H_\alpha(t)\le M$ that
\[
 \frac{P(r)}{r^\alpha}\le Cr^{1/2-\alpha}
 \le C\min\{r_0/L,M|I|/2\}^{1/2-\alpha}.
\]
For smaller $r$ we iterate until $L^kr\ge\min\{r_0/L,M|I|/2\}$. The geometric sum
is bounded independently of $r$, so
$\|p(t)\|_{C^{0,\alpha}(\overline\Omega)}\le C(\Omega,\alpha,|I|,M)$.

\smallskip
\noindent\emph{Sectors and polygons.}
We first justify the spatial pressure identities under the weaker
time assumption. By \eqref{eq:l2-initial-bound},
$p\in L^1(I;L^4(\Omega))$. For $f\in\Ccz(\Omega)$, we use the tangent
approximations $\varphi_\varepsilon$ of $\nabla\N f$ with divergence
$-f$ from the proofs of Propositions~\ref{prop:pressure-identity}
and~\ref{poly:prop:pressure-identity}.
For $\eta\in C_c^\infty(I^\circ)$ the nonlinear approximation
error is bounded by
\[
 \|\eta\|_{L^\infty(I)}
 \|\nabla\varphi_\varepsilon-D^2\N f\|_{L^{4/3}(\Omega)}
 \int_I\|u(\tau)\|_{L^8(\Omega)}^2\dd\tau\longrightarrow0 .
\]
Indeed, $H_\alpha\in L^2(I)$ and $\Omega$ is bounded. The term involving
the time derivative tends to zero by the energy bound,
$W^{1,4/3}(\Omega)\hookrightarrow L^2(\Omega)$ and orthogonality to
$\nabla\N f$. The pressure term is unchanged.

The pressure identity therefore holds on a common set of full measure for
a countable family in $\Ccz(\Omega)$ dense in $L^{4/3}_0(\Omega)$. It extends
to all $f\in L^{4/3}_0(\Omega)$ since $p(\tau)\in L^4(\Omega)$ and
$\N:L^{4/3}_0(\Omega)\to W^{2,4/3}(\Omega)$ is bounded.
Similarly, $u(\tau)\in L^\infty(\Omega)$ permits the use of
$W^{1,1}(\Omega)$ tests in the incompressibility identity. Thus, after
removing a null set from $E$, we have
\eqref{eq:pressure-duality}--\eqref{eq:time-slice-incompressibility}
or \eqref{poly:eq:pressure-duality}--\eqref{poly:eq:time-slice-incompressibility}
on the respective domains.

We may now assume $\operatorname{diam}\Omega=1$. Indeed,
the dilation \eqref{eq:euler-rescaling} takes $I$ to $I/\operatorname{diam}\Omega$,
and the rescaled value of $M$ is at most
$\max\{1,(\operatorname{diam}\Omega)^\alpha\}M$ by \eqref{eq:holder-rescaling}.

At a genuine vertex $v$ formed by straight sides, let $r_0>0$ be
small enough that $\Omega\cap B_{32r_0}(v)$ is a sector of opening
$\omega$. We use the local polar coordinates and notation of
Lemma~\ref{lem:super-sector-expansion} at $v$.
By tangency, $u(\tau,v)=0$, so $|u(\tau,x)|\le H_\alpha(\tau)r^\alpha$.
For $\alpha<1/2$, the spatial expansions in
Propositions~\ref{prop:strict-corner-remainder}
and~\ref{poly:prop:strict-corner-remainder} apply when $\kappa<2\alpha$.
For $\alpha>1/2$ we use Steps~1 and~2 in the proof of
Lemma~\ref{lem:super-sector-expansion}, including the case $\kappa=2\alpha$.
Only the spatial identity and the bounds on $u(\tau)$ and
$\|p(\tau)\|_{L^\infty(\Omega)}$ at that time are needed.
For $\alpha\ne1/2$ and $\kappa<2\alpha$, we subtract the constant, the lower modes
$0<n\kappa<2\alpha$ and any resonant term of degree $2\alpha$. The remainder
on $r_j<r<2r_j$ is bounded by $CH_\alpha(\tau)^2r_j^{2\alpha}$.
Each lower coefficient is measurable and bounded by $CH_\alpha(\tau)^2$,
hence integrable on $I$.

For each $\lambda=n\kappa<2\alpha$ and $\eta\in C_c^\infty(I^\circ)$,
we test the momentum equation with $\eta(\tau)V_\lambda((x-v)/r_j)$
from \eqref{eq:angular-test} in the local coordinates. By
\eqref{eq:euler-detecting-test}, only the $S_\lambda$ mode and the
remainder contribute to the pressure pairing. The coefficient of
$S_\lambda$ is multiplied by $J_\lambda r_j^{1+\lambda}$.
After division by $r_j^{1+\lambda}$, the remaining errors are bounded by
\[
 C r_j^{1+\alpha-\lambda}\int_I|\eta'|H_\alpha\dd\tau+
 C r_j^{2\alpha-\lambda}\int_I|\eta|H_\alpha^2\dd\tau\longrightarrow0
 \qquad\text{as }j\to\infty .
\]
Both powers of $r_j$ are positive since $\lambda<2\alpha<1+\alpha$.
As $\eta$ is arbitrary, each lower coefficient vanishes a.e.

For $\alpha=1/2$, we repeat this argument at an exponent $0<\sigma<1/2$
such that $2\sigma>\kappa$ at every reentrant vertex. The first
coefficient is independent of $\sigma$. The linear bound at each vertex
and the Zygmund estimates on annuli then follow as in the proof of
Lemma~\ref{lem:endpoint-vertex} and the endpoint proofs for sectors and polygons.
For $\alpha>1/2$, the disk and harmonic estimates in the sector proof bound
the gradient near each endpoint of the circular arc by $CH_\alpha(\tau)^2$.
Since this bound is integrable on $I$, the same limiting argument in
the momentum equation yields $\nabla p(\tau,v)=0$ there for a.e.\ $\tau$.
All remaining estimates away from resonances involve only the spatial
norms at the chosen time.

\smallskip
\noindent\emph{Resonant vertices.}
Suppose $2\alpha=n\kappa$ for a positive integer $n$. Since $\kappa>1/2$
and $\kappa\ne1$ at a genuine vertex, $\alpha\ne1/2$. We remove from $E$
the exceptional times in the preceding spatial expansions and
cancellations. This is possible simultaneously for all vertices and
all dyadic radii.
For $\alpha<1/2$, let $c_d$ denote the truncated Green coefficient at $v$
defined in the proof of Proposition~\ref{prop:sector-resonance} or
Proposition~\ref{prop:polygon-resonance}. For $\alpha>1/2$, set
\[
 c_d(\tau):=\frac1{2\alpha\omega}
 \int_{\Omega\cap\{d<r<2r_0\}}
 (u\otimes u)(\tau,x):D^2\big(r^{-2\alpha}\cos(2\alpha\theta)\big)\dd x .
\]
In the latter case, $|c_{r_j}(\tau)-b_j(\tau)|\le CH_\alpha(\tau)^2$.
Indeed, the integrands of $\mathcal J_j(\tau)$ and $2\alpha\omega c_{r_j}(\tau)$
agree outside $r_j<r<2r_j$ and $2r_0<r<4r_0$, up to sets of measure zero.
On either annulus $a<r<2a$, the two kernels are bounded by
$Cr^{-2\alpha-2}$. Since $|(u\otimes u)(\tau,x)|\le H_\alpha(\tau)^2r^{2\alpha}$, the error on that
annulus is at most $CH_\alpha(\tau)^2\int_a^{2a}r^{-1}\dd r\le CH_\alpha(\tau)^2$.
The claim follows from the spatial calculation leading to
\eqref{eq:super-moment-coefficient}, with \eqref{eq:l2-initial-bound}
controlling the contribution of the outer annulus.

In either case the kernel defining $c_d$ has $L^1$ norm at most
$C\ell^{-2\alpha}$ on $\ell<r<2\ell$ near $v$ and is integrable on the
fixed exterior region. For some $d_0>0$ depending only on $\Omega$
and $\alpha$, the following estimates hold for $\tau\in E$, $0<d,e\le 3d_0$
and $x\in\overline\Omega$ with $0<r\le 3d_0$.
\begin{align}
 |c_d(\tau)-c_e(\tau)|&\le CH_\alpha(\tau)^2|\log(d/e)|,
       \label{eq:l2-shift}\\
 |p(\tau,x)-p(\tau,v)-c_r(\tau)S_{2\alpha}(x)|&\le CH_\alpha(\tau)^2 r^{2\alpha} .
       \label{eq:l2-radial}
\end{align}
For $\alpha<1/2$ these are the spatial estimates \eqref{eq:res-scale}
and \eqref{eq:res-radial} and their polygonal counterparts.
For $\alpha>1/2$, the first follows by radial integration and the second by
\eqref{eq:super-sector-expansion} at $r_j$ comparable to $r$,
together with \eqref{eq:l2-shift}.

For the time comparison, let $t\in E\cap I^\circ$ be a Lebesgue point
of $H_\alpha^2$ with $M>0$ and set
\[
 d_*:=\min\{d_0,(M|I|/2)^{1/(1-\alpha)}\}.
\]
For $0<d\le d_*$, choose an interval $K\subset I$ with endpoint $t$
and length $|K|=d^{1-\alpha}/M\le |I|/2$. On the support of $V_{2\alpha}((x-v)/d)$, the radius
satisfies $d<r<2d$. By \eqref{eq:l2-shift} we may replace $c_r$ by $c_d$ in
\eqref{eq:l2-radial}. The pressure term at time $\tau$ in
\eqref{eq:res-momentum} is therefore $d^{1+2\alpha}(J_{2\alpha} c_d(\tau)+O(H_\alpha(\tau)^2))$.
For $b\in K\cap E$, the velocity pairing changes by at most
$Cd^{2+\alpha}(M+H_\alpha(b))$ between $t$ and $b$, and the convection term
at time $\tau$ is bounded by $Cd^{1+2\alpha}H_\alpha(\tau)^2$. Since
$|K|M=d^{1-\alpha}$, division by $d^{1+2\alpha}$ yields
\begin{equation}\label{eq:l2-signed}
 \left|\int_t^b c_d(\tau)\dd\tau\right|
 \le C\left(d^{1-\alpha}(M+H_\alpha(b))+\int_K H_\alpha^2\dd\tau\right)
 \le C|K|M(M+H_\alpha(b)).
\end{equation}
For $\ell=2^m d\le d_0$ with $m\ge0$ and $\ell/2\le r\le3\ell$,
the bound $|c_r(\tau)-c_d(\tau)|\le CH_\alpha(\tau)^2(1+m)$ follows from
\eqref{eq:l2-shift}. Hence, by \eqref{eq:l2-radial} and \eqref{eq:l2-signed},
\[
 \left|\int_t^b(p(\tau,x)-p(\tau,v))\dd\tau\right|
 \le C|K|M(M+H_\alpha(b))\ell^{2\alpha}(1+m).
\]
For $\ell\le|y-v|<2\ell$, we average \eqref{eq:res-momentum} over
an interior ball of radius $c\delta\ell$ in $B_{\delta\ell/2}(y)$,
$0<\delta\le1$, as in the proof of Proposition~\ref{prop:sector-resonance}.
The mollifier gradient has $L^1(\Omega)$ norm at most $C/(\delta\ell)$.
Since \eqref{eq:l2-signed} controls the signed integral, we subtract
$p(\tau,v)$ and integrate the pressure difference in time before taking
absolute values. On the same ball,
$\int_K |(u\otimes u)(\tau,x)|\dd\tau\le C|K|M^2\ell^{2\alpha}$. With $|K|M=d^{1-\alpha}$
we thus obtain
\[
 |u(b,y)-u(t,y)|\le C(M+H_\alpha(b))\ell^\alpha
 \left(\delta^\alpha+(1+m)2^{-m(1-\alpha)}/\delta\right).
\]
To estimate the difference of the tensors, we take $\delta=2^{-m(1-\alpha)/2}$
and multiply the bound by the sum of speeds, for which
$|u(b,y)|+|u(t,y)|\le C(M+H_\alpha(b))\ell^\alpha$.
Upon integration against the kernel, $\ell^{2\alpha}$ cancels
the factor $\ell^{-2\alpha}$. The fixed exterior region contributes at most
$C(M+H_\alpha(b))^2$ by integrability of the kernel. Consequently,
\[
 |c_d(b)-c_d(t)|
 \le C(M+H_\alpha(b))^2
 \left(1+\sum_{m\ge0}(1+m)2^{-m\alpha(1-\alpha)/2}\right)
 \le C(M+H_\alpha(b))^2 .
\]
Since $\int_K H_\alpha^2\dd\tau\le |K|M^2$, the set where $H_\alpha>2M$ has measure
at most $|K|/4$. We may therefore choose $b\in K\cap E$ with $|b-t|\ge |K|/2$
and $H_\alpha(b)\le2M$. With this endpoint bound in \eqref{eq:l2-signed},
integration of the estimate for $|c_d(\tau)-c_d(t)|$ over the
intermediate times yields
\[
 |b-t|\,|c_d(t)|
 \le\left|\int_t^b c_d(\tau)\dd\tau\right|
    +C\int_K(M+H_\alpha(\tau))^2\dd\tau\le C|K|M^2 .
\]
Hence $|c_d(t)|\le CM^2$ for $0<d\le d_*$. For $d_*<d\le d_0$,
comparison with $c_{d_*}(t)$ in \eqref{eq:l2-shift} yields
\[
 |c_d(t)|\le CM^2\bigl(1+\log(d_0/d_*)\bigr).
\]
This bound is uniform in $d$ and depends only on $\Omega$, $\alpha$,
$|I|$ and $M$.

For $\alpha<1/2$, we apply \eqref{eq:res-pair} or its polygonal counterpart
to nearby points and compare each pressure value with $p(t,v)$ for the
remaining pairs. This proves the local $C^{0,2\alpha}$ bound as in the proof of
Proposition~\ref{prop:sector-resonance}.
For $\alpha>1/2$ we bound $b_j(t)$ by comparison with $c_{r_j}(t)$ for
$r_j\le d_0$ and by $CH_\alpha(t)^2(1+j)$ for the finitely many larger radii.
The argument on enlarged annuli in the proof of
Lemma~\ref{lem:super-local-regularity} and its polygonal counterpart
then yields local $C^{1,2\alpha-1}$ regularity.

The finite covers in the proof of Theorem~\ref{thm:main} extend
these estimates to $\overline\Omega$. The vertex estimate follows from
the $C^{0,2\alpha}$ bound for $\alpha<1/2$ and the linear bound at the vertex for
$\alpha=1/2$. For $\alpha>1/2$ we integrate along segments from $v$ and use
$\nabla p(t,v)=0$ to obtain $|p(t,x)-p(t,v)|\le C|x-v|^{2\alpha}$ near $v$.
Away from $v$ the supremum bound suffices.

Only the estimates involving $\|H_\alpha\|_{L^\infty(0,T)}$ require the dependence on $|I|$ and
$M$. The others retain their dependence on $H_\alpha(t)$ alone for fixed
$\Omega$ and $\alpha$. We conclude by exhausting $(0,T)$ with a
countable family of compact intervals.
\end{proof}

\subsection{Definitions and known results}\label{app:literature-results}
We collect the results used in Sections~\ref{sec:sectors}--\ref{sec:lipschitz}
and in Subsection~\ref{app:auxiliary-proofs}. In Proposition~\ref{prop:G-ex}
we construct the normalized Neumann Green function on a circular sector
from the formula of Akel, Begehr and Mohammed~\cite[Appendix, disc sector]{ABM2022}
on the unit sector. The quadratic correction in that proof cancels the
nonzero normal derivative of $N_1$ on the circular arc.

For $0<\omega<2\pi$, set
\[
 S_\omega:=\{re^{i\theta}:0<r<1,\ 0<\theta<\omega\},\qquad
 \kappa:=\frac{\pi}{\omega},
\]
with the branch $0<\arg(\cdot)<\omega$ for $z,\zeta\in S_\omega$.
\begin{lemma}\label{app:lem:unit-sector-neumann}
For distinct $z,\zeta\in S_\omega$, the Neumann function is
\[
 N_1(z,\zeta)=-\log\left|(\zeta^\kappa-z^\kappa)
 (\zeta^\kappa-\overline{z^\kappa})
 (1-\zeta^\kappa\overline{z^\kappa})(1-\zeta^\kappa z^\kappa)\right|^2.
\]
\noindent\textup{(i)} For fixed $z$, the function $N_1(z,\zeta)+\log|\zeta-z|^2$ extends
harmonically across $\zeta=z$, and
$-\Delta_\zeta N_1(z,\cdot)=4\pi\delta_z$ in $S_\omega$.

\noindent\textup{(ii)} At $\zeta=re^{i\theta}$ on either open radial
side or the open arc, the normal derivative is
\[
 \partial_{\nu_\zeta}N_1(z,\zeta)=
 \begin{cases}
 0, & 0<r<1,\quad \theta\in\{0,\omega\},\\
 -4\pi/\omega, & r=1,\quad 0<\theta<\omega.
 \end{cases}
\]
Moreover, $\int_0^\omega N_1(z,e^{i\theta})\,\dd\theta=0$.
\end{lemma}

For the $W^{2,4/3}$ estimate in Lemma~\ref{lem:neumann-inverse}, we use
Dauge's Neumann regularity criterion~\cite[Definition~3.1, Hypotheses~6.2
and~6.3, Theorem~6.4]{Dauge1992}. For $n=2$, $k=0$ and $p=4/3$, the
upper endpoint $k+2-n/p=1/2$ is nonintegral and exceeds $1-n/2=0$.

\begin{definition}\label{def:dauge-injectivity}
Let $\Gamma$ be an infinite planar sector of opening $\omega_\Gamma\in(0,2\pi)$.
A generalized homogeneous function of degree $\lambda\in\mathbb C$ is a finite sum
\[
U(r,\theta)=r^\lambda\sum_{q=0}^Q(\log r)^q U_q(\theta),
\qquad U_q\in H^1(0,\omega_\Gamma),
\]
in polar coordinates. Injectivity modulo polynomials at degree $\lambda$
means that every such $U$ is a polynomial in Cartesian coordinates
whenever, for some polynomial $P$,
\[
\int_\Gamma\nabla U\cdot\nabla\psi\,\dd x
=\int_\Gamma P\psi\,\dd x
\]
for all $\psi\in H^1(\Gamma)$ with compact support in
$\overline\Gamma$, with both integrals finite. In particular, a smooth test may be nonzero at the vertex.
\end{definition}

We use the local annular estimate that Dauge applies to obtain~\cite[Eq.~(6.11)]{Dauge1992}.
For an infinite sector $\Gamma$, set
\[
 \Gamma_\ell:=\{x\in\Gamma:2^{-\ell}<|x|<2^\ell\},
 \qquad \ell=1,2.
\]

\begin{lemma}\label{lem:dauge-regularity}
Let $\Gamma$ be an infinite planar sector of opening $0<\omega_\Gamma<2\pi$.
Suppose that the following two conditions hold.
\begin{enumerate}
\item[(i)] For each $F\in L^{4/3}(\Gamma_2)$, every $U\in H^1(\Gamma_2)$ satisfying
\[
 \int_{\Gamma_2}\nabla U\cdot\nabla\psi\,\dd x
 =\int_{\Gamma_2} F\psi\,\dd x
\]
for all $\psi\in H^1(\Gamma_2)$ vanishing near both circular arcs obeys
\begin{equation}\label{eq:dauge-annular-estimate}
\|U\|_{W^{2,4/3}(\Gamma_1)}
\leq C\bigl(\|F\|_{L^{4/3}(\Gamma_2)}
+\|U\|_{H^1(\Gamma_2)}\bigr).
\end{equation}

\item[(ii)] Injectivity modulo polynomials holds for every $\lambda$ with $0\le \operatorname{Re}\lambda\le1/2$.
\end{enumerate}
If $U\in H^1(\Gamma)$ has compact support in $\overline\Gamma$ and
satisfies
\[
\int_\Gamma\nabla U\cdot\nabla\psi\,\dd x
=\int_\Gamma F\psi\,\dd x
\quad\text{for every }\psi\in H^1(\Gamma)
\]
for some $F\in L^{4/3}(\Gamma)$, then $U\in W^{2,4/3}(\Gamma)$.
\end{lemma}

To verify condition~\textup{(ii)} of Lemma~\ref{lem:dauge-regularity},
we use Dauge's description of the exceptional exponents for the Neumann problem
\cite[Section~3, immediately after Theorem~3.2]{Dauge1992}.

\begin{lemma}\label{app:lem:dauge-sector-spectrum}
Let $\Gamma$ be an infinite planar sector with opening
$0<\omega_\Gamma<2\pi$ and homogeneous Neumann conditions on both rays.
If $\lambda\in\mathbb C$ satisfies
\[
 \lambda\notin
 \left\{\frac{k\pi}{\omega_\Gamma}:k\in\mathbb Z\setminus\{0\}\right\},
\]
then injectivity modulo polynomials holds at degree $\lambda$.
\end{lemma}

We use the plane estimate after reflection across a straight side and
the disk estimate near a circular arc. For $\alpha=1/2$, both estimates
can be found in De Rosa, Latocca and Stefani~\cite[Theorems~3.2 and~1.1]{DLS2024}.
For $1/2<\alpha<1$ they state the estimate of Colombo and
De Rosa~\cite[Proposition~3.1]{CDR2020} in the planar form used here
and prove the disk estimate~\cite[Eq.~(4.4) and Theorem~1.1(ii)]{DLS2023}.

\begin{lemma}\label{app:lem:plane-disk-pressure}
Let $B$ be a disk of radius $R$ and suppose that $\Omega=\mathbb R^2$ or $\Omega=B$.
Assume that $V\in C^{0,\alpha}(\overline\Omega;\mathbb R^2)$,
$1/2\leq\alpha<1$, is divergence free.
If $\Omega=\mathbb R^2$ and $\operatorname{supp}V\subset\overline B$, there is
a unique solution $q$ of $-\Delta q=\diver\diver(V\otimes V)$
that tends to zero at infinity. If $\Omega=B$ and $V\cdot\nu=0$ on
$\partial B$, there is a unique $q\in C(\overline B)$ with $\int_Bq\,\dd x=0$ satisfying
\[
 \int_Bq(-\Delta\phi)\,\dd x
 =\int_B(V\otimes V):D^2\phi\,\dd x
 \qquad\text{for }\phi\in C^2(\overline B),\quad \partial_\nu\phi=0\text{ on }\partial B.
\]
In either case,
\[
 \begin{aligned}
 \|q\|_{C_*^1(\overline\Omega)}
 &\le C_R\|V\|_{C^{0,1/2}(\overline\Omega)}^2
 &&\text{if }\alpha=1/2,\\
 \|q\|_{C^{1,2\alpha-1}(\overline\Omega)}
 &\le C_{\alpha,R}\|V\|_{C^{0,\alpha}(\overline\Omega)}^2
 &&\text{if }1/2<\alpha<1.
 \end{aligned}
\]
\end{lemma}

On the disk, every $f\in\Ccz(B)$ is of the form $-\Delta\phi$ for an
admissible Neumann test function $\phi$. Thus the identity determines
the zero-mean pressure uniquely.

In Subsection~\ref{subsec:polygon-green} we extend the conformal map
$\mathcal F:\Omega\to\D$ to the polygonal boundary by applying the
Carath\'eodory--Osgood theorem
to $\mathcal F^{-1}$ (see also~\cite[Section~1.1]{DriscollTrefethen2002}).

\begin{lemma}\label{app:lem:conformal-extension}
A conformal bijection from $\D$ onto a bounded planar domain whose
boundary is a simple closed curve extends to a homeomorphism of their
closures.
\end{lemma}

The formula for the zero-mean Neumann Green function of the unit disk
used in Lemma~\ref{lem:disk-neumann} is taken from
Kolokolnikov, Titcombe and Ward~\cite[Eqs.~(1.5a,b) and~(4.3a)]{KTW2005}.

\begin{lemma}\label{app:lem:disk-kernel}
For $z\in\D$, let $G_{\D}(z,\cdot)$ be the Neumann Green function satisfying
\[
 -\Delta_w G_{\D}(z,\cdot)=\delta_z-1/\pi\quad\text{in }\D,\qquad
 \partial_\nu G_{\D}(z,\cdot)=0\quad\text{on }\partial\D,\qquad
 \int_{\D}G_{\D}(z,w)\dd w=0.
\]
Then for $z\ne0$ and $w\ne z$,
\[
 G_{\D}(z,w)=\frac1{2\pi}\left(-\log|w-z|
 -\log\left|\,|z|w-\frac{z}{|z|}\right|
 +\frac{|z|^2+|w|^2}{2}-\frac34\right).
\]
Since $\bigl|\,|z|w-z/|z|\,\bigr|=|1-\bar z w|$, the formula extends to $z=0$ for $w\ne0$.
\end{lemma}

To estimate $\nabla\N f$ near the boundary in
Proposition~\ref{lip:prop:classical}, we use the case $p=2$ of the
Neumann theorem recalled by Stefanov and
Verchota~\cite[Section~1.1, part~(2)]{LipSV2000}.
Verchota~\cite{LipVerchota1984} develops the layer potential approach.
Mitrea and Taylor~\cite[Theorem~5.6]{MT2001Neumann} prove a related
estimate on Riemannian manifolds of dimension greater than two.

For a bounded planar Lipschitz domain $\Omega$ and a fixed
sufficiently large aperture $A$, set
\[
 M(\nabla h)(Q):=\sup_{\substack{x\in\Omega\\|x-Q|<A\dist(x,\partial\Omega)}}|\nabla h(x)|,
 \qquad Q\in\partial\Omega.
\]
\begin{lemma}\label{lip:lem:neumann-maximal}
Let $\Omega\subset\mathbb R^2$ be a bounded connected Lipschitz domain.
For each $k\in L^2(\partial\Omega)$ with $\int_{\partial\Omega}k\dd S=0$,
there is a harmonic $h$ with nontangential normal derivative $k$ and
\begin{equation}\label{lip:eq:L2-neumann-maximal}
 \|M(\nabla h)\|_{L^2(\partial\Omega)}
 \leq C_\Omega\|k\|_{L^2(\partial\Omega)}.
\end{equation}
The solution is unique modulo constants in the class $M(\nabla h)\in L^2(\partial\Omega)$.
\end{lemma}

For Lemma~\ref{lip:lem:source} we distinguish sources supported in
$\overline\Omega$ from potentials defined on $\Omega$, following Mayboroda
and Mitrea~\cite[Eq.~(1.1)]{LipMM2004}.

\begin{definition}\label{app:def:besov-domain}
For a bounded planar Lipschitz domain $\Omega$ and $s\in\mathbb R$,
the space $B^s_{\infty,\infty}(\Omega)$ consists
of restrictions to $\Omega$ of elements of $B^s_{\infty,\infty}(\mathbb R^2)$,
with norm
\[
 \|h\|_{B^s_{\infty,\infty}(\Omega)}
 =\inf_{\widetilde h|_\Omega=h}\|\widetilde h\|_{B^s_{\infty,\infty}(\mathbb R^2)} .
\]
For distributions supported in $\overline\Omega$, we use the
$B^s_{\infty,\infty}(\mathbb R^2)$ norm. For vector and tensor fields
the definitions apply componentwise.
\end{definition}

The Besov estimates used in Lemma~\ref{lip:lem:source} and
Proposition~\ref{lip:prop:classical} are recalled by De Rosa, Latocca
and Stefani~\cite[Section~2.3, Theorem~2.4 and Eq.~(2.9)]{DLS2024}.

\begin{lemma}\label{app:lem:besov-estimates}
For $0<s<1$, the elements of $B^s_{\infty,\infty}(\mathbb R^2)$ are the bounded
$s$-H\"older functions, identified with their distributions, and
\[
 C_s^{-1}\|h\|_{C^{0,s}(\mathbb R^2)}
 \leq\|h\|_{B^s_{\infty,\infty}(\mathbb R^2)}
 \leq C_s\|h\|_{C^{0,s}(\mathbb R^2)}.
\]
On a bounded planar Lipschitz domain $\Omega$, the spaces
$B^s_{\infty,\infty}(\Omega)$ and $C^{0,s}(\overline\Omega)$
coincide with equivalent norms.
For every $s\in\mathbb R$, $h\in B^s_{\infty,\infty}(\mathbb R^2)$ and $i=1,2$,
\[
 \|\partial_i h\|_{B^{s-1}_{\infty,\infty}(\mathbb R^2)}
 \leq C_s\|h\|_{B^s_{\infty,\infty}(\mathbb R^2)}.
\]
The constants may depend on the dyadic decomposition.
\end{lemma}
The equivalence on $\Omega$ follows by restriction and bounded H\"older
extension. For the derivative estimate we apply Bernstein's inequality
$\|\partial_i\Delta_j h\|_{L^\infty(\mathbb R^2)}\le C2^j\|\Delta_j h\|_{L^\infty(\mathbb R^2)}$ on each block, $j\ge-1$.

In Proposition~\ref{lip:prop:classical} we use the Neumann Green operator
$\mathcal G_N$ of Mayboroda and Mitrea~\cite[Theorems~3.2 and~4.1]{LipMM2004}.
For $T\in\Ccz(\Omega)$, the potential $\mathcal G_N T$ has zero mean,
satisfies $\Delta\mathcal G_N T=T$ and has zero Neumann data.
For $p=q=2$ and $s=1/2$, the solution space is $B^1_{2,2}(\Omega)=H^1(\Omega)$
and the normal derivative in~\cite[Eq.~(2.3)]{LipMM2004} is the variational
one. Hence $\mathcal G_N T=-\N T$ by uniqueness.
For $p=q=\infty$ and $s=\sigma$, the planar range in~\cite[Eq.~(3.4)]{LipMM2004}
reduces to $0<\sigma<(1+\varepsilon_\Omega)/2$, with source exponent
$\sigma-2$. The desired estimate follows from~\cite[Eq.~(4.2)]{LipMM2004}
and Lemma~\ref{app:lem:besov-estimates}.

\begin{lemma}\label{lip:lem:neumann-green-bound}
Let $\Omega\subset\mathbb R^2$ be a bounded connected Lipschitz domain.
There is $\varepsilon_\Omega\in(0,1]$ such that, whenever
$0<\sigma<(1+\varepsilon_\Omega)/2$, the zero-mean Neumann potential satisfies
\begin{equation}\label{lip:eq:MM-green-bound}
 \|\N T\|_{C^{0,\sigma}(\overline\Omega)}
 \leq C_{\Omega,\sigma}\|T\|_{B^{\sigma-2}_{\infty,\infty}(\mathbb R^2)},
 \qquad T\in\Ccz(\Omega).
\end{equation}
Here $T$ is extended by zero, and $\N T$ is the mean-zero $H^1(\Omega)$ solution of
\begin{equation}\label{lip:eq:MM-smooth-neumann}
 \int_\Omega\nabla\N T\cdot\nabla\psi\dd x=\int_\Omega T\psi\dd x,
 \qquad \psi\in H^1(\Omega).
\end{equation}
If $\partial\Omega$ is $C^1$, one may take $\varepsilon_\Omega=1$.
\end{lemma}

To correct the divergence of the smooth fields in Lemma~\ref{lip:lem:approximation},
we use the case $s=0$, $p=2$ of the Bogovski\u\i\ operator estimate
of Gei{\ss}ert, Heck and Hieber~\cite[Theorem~2.5]{GHH2006}.

\begin{lemma}\label{lem:local-bogovskii}
For every bounded connected Lipschitz domain $\Omega\subset\mathbb R^2$ there is a
linear operator $\mathcal B:\Ccz(\Omega)\to C_c^\infty(\Omega;\mathbb R^2)$
such that
\[
 \diver\mathcal B h=h,\qquad
 \|\mathcal B h\|_{H^1(\Omega)}\le C_\Omega\|h\|_{L^2(\Omega)},
 \qquad h\in\Ccz(\Omega).
\]
\end{lemma}

\raggedbottom
\medskip
\noindent\textbf{Acknowledgement.}
XB is supported by the Postdoctoral Fellowship Program of CPSF No.~GZC20261643.
SL is supported by NSFC Projects 12331008 \& 12411530065,
the Young Elite Scientists Sponsorship Program by CAST 2023QNRC001,
National Key Research \& Development Programs 2023YFA1010900 and
2024YFA1014900, Shanghai Rising-Star Program 24QA2703600,
 Qi-Guang Scholarship, and Shanghai Frontiers Science Center of Modern~Analysis.
TT is supported by NSFC No.~12371246.

\medskip
\noindent\textbf{Statement of competing interests.}
We declare that there are no conflicts of interest involved.

\medskip
\noindent\textbf{Data Availability Statement.}
We declare that no data are associated with this work.

\medskip
\noindent\textbf{AI Statement.}
This paper has grown out of a series of interactions of the authors
with ChatGPT 6.1 and 6.2 Astra AI models. When initialising this project,
the authors had the idea that the Neumann Green function approach of
Bardos--Boutros--Titi~\cite{BBT2025} and Li--Wang~\cite{LiWang2026}
may lead to double H\"older regularity of the Euler pressure on planar
domains with corners. The AI models helped develop the Green function
framework and the time-averaging argument in their final form.
They also assisted in constructing examples showing sharpness.
The authors assume full responsibility for the mathematical content
and the final version of the paper.

\end{document}